\documentclass[12pt,reqno]{amsart}
\ifdefined\XeTeXversion
  \usepackage[no-math]{fontspec}
  \DeclareFontShape{OT1}{cmr}{bx}{n}{<-6>cmbx5<6-7>cmbx6<7-8>cmbx7<8-9>cmbx8<9-12>cmbx10<12->cmbx12}{}
  \DeclareFontShape{OT1}{cmss}{m}{n}{<-9>cmss8<9->cmss10}{}
\else
  \usepackage[T1]{fontenc}
  \usepackage{lmodern}
\fi
\usepackage[a4paper,textwidth=16.4cm,textheight=22.5cm,centering]{geometry}
\usepackage{amsmath,amsfonts,amssymb,amsthm,mathtools}
\usepackage{microtype,enumitem,booktabs,graphicx,tikz,xcolor,xurl,cite}
\usetikzlibrary{arrows.meta,calc,patterns,positioning}
\definecolor{phaseblue}{RGB}{37,80,119}
\definecolor{phasegreen}{RGB}{29,112,98}
\definecolor{phasegray}{RGB}{104,110,118}
\definecolor{renorm}{HTML}{19665F}
\definecolor{transverse}{HTML}{385B87}
\definecolor{softgray}{HTML}{818181}
\definecolor{ink}{HTML}{1F242B}
\definecolor{slate}{HTML}{6B737C}
\definecolor{mist}{HTML}{F3F5F7}
\definecolor{mistdark}{HTML}{E4E9EF}
\definecolor{oxblue}{HTML}{274C77}
\definecolor{terracotta}{HTML}{8E4A3B}
\definecolor{Ink}{HTML}{162F43}
\definecolor{Pine}{HTML}{006F6A}
\definecolor{Dusk}{HTML}{4D6073}
\definecolor{Rust}{HTML}{B54E26}
\definecolor{Ocean}{HTML}{365CA2}
\definecolor{Fog}{HTML}{EAF0F4}
\definecolor{Sea}{HTML}{DDF0EC}
\definecolor{Sand}{HTML}{F9E9DD}
\definecolor{Rule}{HTML}{BBCBD1}
\tikzset{>={Latex[length=2mm]}, every picture/.style={line cap=round,line join=round},
  figaxis/.style={draw=softgray!65,thin}, figlabel/.style={font=\small,align=center},
  figsmall/.style={font=\footnotesize,align=center},
  lab/.style={font=\sffamily\footnotesize,text=Ink,inner sep=2pt},
  sub/.style={font=\sffamily\scriptsize,text=Dusk,inner sep=1.5pt},
  pan/.style={font=\sffamily\bfseries\footnotesize,text=Ink,anchor=west,inner sep=0pt},
  smallarr/.style={-{Latex[length=1.8mm,width=1.25mm]}},
  axis/.style={draw=Rule,line width=.55pt},
  hot/.style={circle,fill=Ink,inner sep=1.75pt,draw=white,line width=.5pt},
  trace/.style={line width=1.0pt},
  rdot/.style={circle,draw=Ink,fill=white,inner sep=1.7pt,line width=.8pt}}
\usepackage[hidelinks,bookmarksnumbered]{hyperref}
\hypersetup{
  pdftitle={Power Improvements: Maxima of Sine Sums, the Circle and Divisor Problems, and Point-to-Point Geodesic Counting on Translation Surfaces},
  pdfauthor={Xiyu Hu},
  pdfsubject={Bourgain--Konyagin sine-sum problem, Gauss circle problem, Dirichlet divisor problem, polygonal billiards, translation surfaces},
  pdfkeywords={sine sums, Bourgain--Konyagin sine-sum problem, subset-sum polynomials, Gaussian smoothing, Gauss circle problem, Dirichlet divisor problem, polygonal billiards, translation surfaces, Frostman measures}
}
\numberwithin{equation}{section}
\newtheorem{theorem}{Theorem}[section]
\newtheorem{proposition}[theorem]{Proposition}
\newtheorem{lemma}[theorem]{Lemma}
\newtheorem{corollary}[theorem]{Corollary}
\theoremstyle{definition}
\newtheorem{definition}[theorem]{Definition}
\theoremstyle{remark}
\newtheorem{remark}[theorem]{Remark}
\newcommand{\N}{\mathbb N}
\newcommand{\Z}{\mathbb Z}
\newcommand{\R}{\mathbb R}
\newcommand{\T}{\mathbb T}
\newcommand{\C}{\mathbb C}
\newcommand{\E}{\mathbb E}
\newcommand{\Prob}{\mathbb P}
\newcommand{\eps}{\varepsilon}
\newcommand{\dd}{\,\mathrm d}
\newcommand{\norm}[1]{\lVert#1\rVert}

\newcommand{\supp}{\operatorname{supp}}
\newcommand{\sgn}{\operatorname{sgn}}

\newcommand{\msin}{m_{\mathrm{sin}}}
\newcommand{\dist}{\operatorname{dist}}
\newcommand{\Area}{\operatorname{Area}}
\newcommand{\sys}{\operatorname{sys}}
\newcommand{\one}{\mathbf 1}
\newcommand{\KL}{D_{\mathrm{KL}}}
\newcommand{\TV}{\mathrm{TV}}
\providecommand{\fint}{\mathop{\mathchoice{\mkern3mu\rlap{\raisebox{.5ex}{\scriptsize$-$}}\mkern-3mu\int}{\mkern2mu\rlap{\raisebox{.35ex}{\tiny$-$}}\mkern-2mu\int}{\int}{\int}}\nolimits}
\allowdisplaybreaks[2]
\setlist[enumerate]{label=\textup{(\roman*)},leftmargin=2.3em,itemsep=.25em}

\numberwithin{figure}{part}
\numberwithin{table}{part}
\newcommand{\researchpart}[1]{\clearpage\part{#1}\setcounter{section}{0}}
\title[Power improvements in sine sums, lattice points, and billiards]{Power Improvements: Maxima of Sine Sums, the Circle and Divisor Problems, and Point-to-Point Geodesic Counting on Translation Surfaces}
\author{Xiyu Hu}
\address{School of Mathematical Sciences, University of Chinese Academy of Sciences, China}
\email{hxypqr@gmail.com}
\date{}
\thanks{In the second version (\href{https://arxiv.org/abs/2612.02554v2}{arXiv:2612.02554v2}), Part~I was rewritten with a new argument improving the sine-sum lower bound from $N^{4/7}/(\log(2N))^{9/7}$ (in Part~I of \href{https://arxiv.org/abs/2612.02554v1}{arXiv:2612.02554v1}, also posted as \href{https://hexagonmath.org/2612.00177v2}{Hexagon 2612.00177v2}) to $N^{2/3-o(1)}$ and determining the power exponent $2/3$. In this third version, Part~III has been expanded and rewritten to establish the universal point-to-point billiard asymptotic for arbitrary bounded simple polygons (outside a source set of Hausdorff dimension zero), together with a quantitative $L^2(P\times P)$ maximal bound and joint velocity equidistribution in the irrational-angle case, while retaining the power-saving translation-surface and rational-polygon theorems of earlier versions. Part~II is unchanged from the second version, and Part~I is unchanged in its theorems and proofs apart from minor historical and expository clarifications in Section~I.1.}
\begin{document}
\begin{abstract}
We establish three quantitative results concerning sine-sum maxima, the circle and divisor problems, and point-to-point billiard and geodesic counting. First, for every set $A$ of $N$ distinct positive integers with $L=\log(2N)$, we prove $\max_{t\in\mathbb R/\mathbb Z}|\sum_{a\in A}\sin(2\pi at)|\ge cN^{2/3}\exp(-C\sqrt{L}\,[\log(2+L)]^{3/2}) = N^{2/3-o(1)}$ for absolute constants $c,C>0$, matching Bourgain's probabilistic upper bound $O(N^{2/3})$ up to a subpolynomial factor and determining the power exponent $2/3$ in the Bourgain--Konyagin sine-sum problem (improving the $N^{4/7}/(\log(2N))^{9/7}$ bound of the first version). Second, we develop higher-order spacing estimates in the Bombieri--Iwaniec method and obtain $O_\epsilon(X^{295/949+\epsilon})$ bounds for the error terms in Gauss's circle problem (in squared-radius normalization) and Dirichlet's divisor problem. Third, for every bounded simple Euclidean polygon $P$ of area $A$, we prove that the number $N_R(x,y)$ of regular billiard trajectories of length at most $R$ from $x$ to $y$ satisfies $N_R(x,y)\sim \pi R^2/A$ as $R\to\infty$ for every $x\in P$ outside a Borel set of Hausdorff dimension zero and almost every $y\in P$ (with joint velocity equidistribution when $P$ has an irrational angle), together with an $L^2(P\times P)$ maximal bound of order $(\log L)^{-1/4}$; for compact translation surfaces of genus $g\ge 2$ and rational polygons, the exceptional source set is empty and the spatial squared error obeys a power saving $O(R^{4-\eta_g})$. The proofs combine single-step signed convolution against a subset-sum law with edge capping and multiscale reverse Gaussian smoothing, arithmetic constraints and higher-order decoupling, and overlap estimates with Teichm\"uller renormalization alongside multiscale regularization on cone doubles.
\end{abstract}
\maketitle
\tableofcontents
\bigskip
\noindent\textbf{Organization and viewpoint.}
The three parts concern different problems and can be read independently. Their common motivation is to turn structural information about a family of representations, frequencies, or trajectories into a quantitative gain. In Part~I, testing a single signed convolution against a nonnegative subset-sum law, combined with pre-expansion edge capping, multiscale reverse Gaussian smoothing, and a low-cost separable directional test, matches the probabilistic $2/3$ exponent up to a subpolynomial factor. In Part~II, additional algebraic relations among transformed frequencies and Farey sampling points are used to strengthen spacing estimates. In Part~III, a decomposition of the endpoint-map overlap into transverse and nearly parallel regimes yields power-saving geodesic counts on compact translation surfaces and rational polygons, while multiscale spectral regularization on the cone double and time-averaging bounds for Frostman source measures establish the universal point-to-point billiard asymptotic for arbitrary simple polygons outside a source set of Hausdorff dimension zero. Each part contains its own background, statements, proofs and acknowledgments; references are collected at the end.
\researchpart{The power exponent in the Bourgain--Konyagin sine-sum problem}
\section{Introduction}\label{sine:sec:intro}

Let $\T = \R/\Z$, and let $A$ be a nonempty finite set of positive integers. We define its \emph{maximum sine sum} by
\begin{equation}\label{sine:eq:maximum-sine}
 M(A) = \max_{t \in \T} |S_A(t)|,
 \qquad S_A(t) = \sum_{a \in A} \sin(2\pi a t).
\end{equation}
Our object is the nested extremal quantity
\begin{equation}\label{sine:eq:minimax}
 \msin(N) \coloneqq
 \inf_{\substack{a_1,\ldots,a_N \in \N \\ a_1 < \cdots < a_N}}
 \ \max_{t \in \T}
 \left|\sum_{j=1}^N \sin(2\pi a_j t)\right|
 = \inf_{\substack{A \subset \N \\ |A| = N}} M(A).
\end{equation}
Thus the frequencies are fixed first, and the phase $t$ may then depend on the whole frequency set. We refer to the problem of determining the order of $\msin(N)$ as the \emph{Bourgain--Konyagin sine-sum problem}, in recognition of the upper and lower bounds of Bourgain and Konyagin discussed below. As recalled next, this sine-sum formulation was isolated by Bourgain in connection with a related problem of Harald Bohr on bounded exponential polynomials.

Orthogonality gives
\[
 \int_\T S_A(t)^2 \dd t = \frac{N}{2},
 \qquad\text{and hence}\qquad
 \msin(N) \ge \sqrt{N/2}.
\]
Although the sine waves may exhibit substantial cancellation at individual phases, the natural question is whether such cancellation can remain effective at every phase. More precisely, do there exist absolute constants $\delta > 0$ and $c_\delta > 0$ such that
\[
 \msin(N) \ge c_\delta N^{1/2 + \delta}
\]
for every positive integer $N$, uniformly over all sets $A$ of $N$ distinct positive integer frequencies?

The historical background begins with Harald Bohr's 1951 paper on the uniform convergence of Dirichlet series and its connection with ordinary polynomials~\cite{Bohr1951}. Bohr's original question was not yet phrased directly in terms of unweighted sine sums: rather, for $N$-term exponential polynomials $P(t) = \sum_{j=1}^N a_j e^{i\lambda_j t}$ with positive integer frequencies $\lambda_1 < \cdots < \lambda_N$ normalized by $\norm{P}_\infty = \sup_{t \in \R}|P(t)| \le 1$, he asked for the order of magnitude of the maximal partial coefficient sum
\[
 \varphi(N) = \sup_{\norm{P}_\infty \le 1}\,\sup_{1 \le m \le N} |a_1 + \cdots + a_m|,
\]
for which $c\log N \le \varphi(N) \le \sqrt{N}$ is elementary. In 1983, Bourgain~\cite{Bourgain1983}---motivated by lower bounds for the vector-valued Hilbert transform on finite-dimensional Banach spaces and simultaneously addressing Bohr's question---isolated the sine-sum minimax problem for $\msin(N)$ and used a probabilistic construction (Theorem~1 of~\cite{Bourgain1983}) to produce sets of $N$ positive integer frequencies satisfying
\begin{equation}\label{sine:eq:bourgain-upper}
 \msin(N) \ll N^{2/3},
\end{equation}
which in particular yields $\varphi(N) \gg N^{1/3}$ for Bohr's problem (since multiplying $S_A(t)$ by a large frequency shift produces a $2N$-term exponential polynomial of $L^\infty$-norm $M(A)$ whose $N$-th partial coefficient sum has modulus $N/2$).
He also investigated the limitations of the random-selection method. His Theorem~2 establishes that, for independent Bernoulli random variables $\xi_k$ with $\E\xi_k \le 1 - \varepsilon$,
\[
 \left(\E\left\|\sum_k \xi_k \sin(2\pi k t)\right\|_\infty^2\right)^{1/2}
 \ge c_\varepsilon \left(\sum_k \E\xi_k\right)^{2/3}.
\]
Thus the exponent $2/3$ is a natural barrier for independent random selection, although this does not exclude better deterministic constructions.

In unpublished notes preceding the first version of this paper (when only the $N^{4/7}/(\log(2N))^{9/7}$ bound of~\cite{Hu2026PartI} was known), the author explored several variants of Bourgain's probabilistic construction, including modifications involving additional greedy selection procedures, none of which improved upon the exponent $2/3$. This led the author to conjecture in the first version that $2/3$ is indeed the optimal exponent for the general Bourgain--Konyagin sine-sum problem, in the sense that
\[
 \msin(N) \gg_\varepsilon N^{2/3 - \varepsilon}
\]
for every $\varepsilon > 0$. This prediction has now been settled: as stated in Theorem~\ref{sine:thm:msin} below (established in the second version of this paper), the exponent $2/3$ is achieved up to a subpolynomial factor.

On the lower-bound side, the question of improving the elementary estimate $\msin(N) \ge \sqrt{N/2}$ has a long history. In Problem~54 of his 1994 book~\cite{Montgomery1994}, Montgomery recorded this sine-sum question and traced its origin to Bohr.

In 1997, Konyagin~\cite{Konyagin1997} established the lower bound
\begin{equation}\label{sine:eq:konyagin}
 \msin(N) \gg
 \left(\frac{N\log N}{\log\log N}\right)^{1/2}.
\end{equation}
This improves the elementary square-root bound by a factor tending to infinity, but does not yield a fixed positive power improvement in $N$.

The corresponding lower-bound question was subsequently recorded by Green~\cite{GreenProblems} in the comments to Problem~81 of his collection \emph{100 Open Problems}. While Problem~81 itself concerns Chowla's cosine problem, Green discusses the corresponding question for sine sums: whether there exists an absolute constant $\delta > 0$ such that
\[
 \msin(N) \gg N^{1/2 + \delta}
\]
uniformly over all sets of $N$ distinct positive integer frequencies.

\medskip
\noindent\textbf{The companion cosine problem.}
For comparison, write
\[
 K(A) = -\min_{t \in \T} \sum_{a \in A} \cos(2\pi a t),
 \qquad \mathcal{K}(N) = \inf_{\substack{A \subset \N \\ |A| = N}} K(A).
\]
Chowla's 1965 conjecture predicted that $\mathcal{K}(N) \gg \sqrt{N}$~\cite{Chowla1965}. In contrast to the Bourgain--Konyagin sine-sum problem, orthogonality by itself does not give the conjectured one-sided bound: the cosine sum can have large positive peaks. After the earlier subpolynomial bounds, a breakthrough in 2025 was the establishment of polynomial lower bounds, independently by Bedert~\cite{Bedert2025Chowla} and by Jin, Milojevi\'c, Tomon and Zhang~\cite{JMTZ2025}. The latter obtained $N^{1/10 - o(1)}$ in their revised manuscript, while Bedert successively improved his exponent from $1/12$ to $1/7 - o(1)$ and then, in July 2026, to $1/5 - o(1)$. Shankar~\cite{Shankar2026Fifth} removed the subpolynomial loss at exponent $1/5$ in September 2026, and in November obtained the uniform quarter-power bound
\[
 \mathcal{K}(N) \gg \left(\frac{N}{\log(2N)}\right)^{1/4}
 \qquad\text{\cite{Shankar2026Quarter}}.
\]
On 26 November 2026, Zhang~\cite{Zhang2026} reported a counterexample to the square-root conjecture: for every $\varepsilon > 0$ there exist arbitrarily large finite sets $A$ with $K(A) < \varepsilon\sqrt{|A|}$. The accompanying project reports that the proof was generated by Astra 6.2 under Zhang's prompting and subsequently formalized in Lean. Thus the square-root conjecture for the cosine minimum is false, whereas the question about the optimal power of the cosine minimum remains open. These developments highlight both the progress on the companion problem and the need to distinguish its one-sided extremum from the absolute sine maximum studied here.

\medskip
\noindent\textbf{Main results.}
In Part~I of the first version of this paper (\href{https://arxiv.org/abs/2612.02554v1}{arXiv:2612.02554v1}, Theorem~I.1.1; see~\cite{Hu2026PartI}, also posted separately as~\cite{Hu2026Hexagon}), the author established the first fixed-power improvement over the orthogonality bound, proving $\msin(N) \gg N^{4/7}/(\log(2N))^{9/7}$ and answering the fixed-power question in the comments to Problem~81 of Green's collection. Starting from the second version, Part~I replaces that $N^{4/7}/L^{9/7}$ argument with a new proof that determines the power exponent $2/3$ (matching Bourgain's upper bound~\eqref{sine:eq:bourgain-upper} up to a subpolynomial factor). Throughout the remainder of Part~I we write $L = \log(2N)$ (all logarithms natural).

\begin{theorem}\label{sine:thm:msin}
There exist absolute constants $c, C > 0$ such that, for every positive integer $N$,
\begin{equation}\label{sine:eq:msin-main}
 \msin(N) \ge c N^{2/3} \exp\!\left(-C\sqrt{L}\,[\log(2+L)]^{3/2}\right).
\end{equation}
In particular, $\msin(N) \gg_\delta N^{2/3 - \delta}$ for every fixed $\delta > 0$.
\end{theorem}

Combining Theorem~\ref{sine:thm:msin} with Bourgain's construction \eqref{sine:eq:bourgain-upper} yields
\[
 c N^{2/3} \exp\!\left(-C\sqrt{L}\,[\log(2+L)]^{3/2}\right)
 \le \msin(N) \le C' N^{2/3}.
\]
The question of whether the subpolynomial loss in \eqref{sine:eq:msin-main} can be removed to give $\msin(N) \gg N^{2/3}$ remains open.

We deduce Theorem~\ref{sine:thm:msin} from a stronger tradeoff between the maximum sine sum $M(A)$ and the maximal dyadic concentration
\[
 D(A) = \sup_{u > 0} |A \cap [u, 2u]|.
\]
Write $M = M(A)$ and $D = D(A)$ when $A$ is fixed.

\begin{theorem}\label{sine:thm:main}
There exist absolute constants $c_1, C_1 > 0$ such that every finite set $A \subset \N$ of cardinality $N \ge 1$ satisfies
\begin{equation}\label{sine:eq:main}
 M(A)\sqrt{D(A)} \ge c_1 N \exp\!\left(-C_1\sqrt{L}\,[\log(2+L)]^{3/2}\right),
\end{equation}
uniformly in the largest frequency $\max A$.
\end{theorem}

Theorem~\ref{sine:thm:main} separates two competing mechanisms that force a large sine sum: either some dyadic interval $[u, 2u]$ is crowded, or the frequencies are spread thinly across scales and \eqref{sine:eq:main} forces $M(A)$ to be even larger. A crowded dyadic interval immediately produces a large value of $|S_A(t)|$: integrating $S_A(t)$ against the probability density $2\pi u e^{-2\pi u t}$ on $(0,\infty)$ yields
\[
 \int_0^\infty 2\pi u e^{-2\pi u t} S_A(t)\dd t
 = \sum_{a \in A} \frac{au}{a^2 + u^2}
 \le M(A),
\]
in which every term is positive and each $a \in [u, 2u]$ contributes at least $2/5$. Taking the supremum over $u > 0$ gives the elementary bound
\begin{equation}\label{sine:eq:dyadic-M}
 D(A) \le \frac{5}{2} M(A)
\end{equation}
(compare \cite[Lemma~I.3.1]{Hu2026PartI} and \cite[Lemma~3.1]{Hu2026Hexagon}). Combining \eqref{sine:eq:main} with \eqref{sine:eq:dyadic-M} yields $\sqrt{5/2}\,M^{3/2} \ge M\sqrt{D}$, which gives Theorem~\ref{sine:thm:msin} upon taking the infimum over $A$. Furthermore, \eqref{sine:eq:main} and \eqref{sine:eq:dyadic-M} imply that any sequence of sets $A_N \subset \N$ with $|A_N| = N$ and $M(A_N) \le N^{2/3+o(1)}$ satisfies $D(A_N) = N^{2/3+o(1)}$, locating $N^{2/3+o(1)}$ frequencies in a single dyadic interval; conversely, $D(A) \le N^{2/3-\alpha}$ with fixed $\alpha > 0$ forces $M(A) \ge N^{2/3+\alpha/2-o(1)}$.

\medskip
\noindent\textbf{Overview of the proof and the $4/7$ barrier.}
To see where the exponent $2/3 - o(1)$ originates, it is instructive to recall the mechanism behind the $N^{4/7}/L^{9/7}$ bound in Part~I of arXiv:2612.02554v1~\cite{Hu2026PartI} (and its standalone version~\cite{Hu2026Hexagon}). That argument encodes signed walks of length $h$ in the Laurent polynomial $\mathcal{P}_h(w,z) = (2N)^{-h}(\sum_{a\in A}(w^a + zw^{-a}))^h = \sum_y \Pi_y(z) w^y$, where $\Pi_y(1)$ is the probability that a random $h$-step signed sum equals $y$, and $\Pi_y(-1)$ is its signed counterpart. Letting $T(x,y) = \one_A(y-x) - \one_A(x-y)$ be the signed convolution matrix on $\ell^2(\Z)$, one has the exact identity
\begin{equation}\label{sine:eq:intro-power}
 (T^h)(0,y) = (2N)^h \Pi_y(-1).
\end{equation}
Because the Fourier multiplier of $T$ is $\pm 2i S_A$, Parseval bounds the $\ell^2$ norm of $\Pi_y(-1)$ by $(M/N)^h$. However, a single walk length $h$ has to perform two incompatible tasks in \eqref{sine:eq:intro-power}: it must be at least $M^2/N$ to force Fourier cancellation, yet small enough that the negative-sign counts on each sum fiber $y$ can be recovered from Taylor derivatives of $\Pi_y(z)$ at $z=-1$. Deleting exceptional representations whose minus counts vary widely incurs an exponential Taylor amplification $9^h$, forcing the deleted mass to be exponentially small. In turn, bounding that exceptional mass via witness enumeration introduces both a shell probability $p_{\mathrm{sh}} \asymp Mh/N$ and a comparison-window count $K \asymp M^2 h/N = h^2$ on the boundary $h \asymp M^2/N$. Requiring $K p_{\mathrm{sh}} = h^2 (Mh/N) = M^7/N^4$ to be small traps that method at $M \asymp N^{4/7}$.

The starting point of the present proof is to separate the two roles played by $h$ in \eqref{sine:eq:intro-power}. Instead of taking a high power $T^h$, we let $T$ act \emph{only once} (using $\|T\|_{2\to 2} = 2M$) and place the long additive sum inside the nonnegative coefficients of the subset-sum polynomial
\begin{equation}\label{sine:eq:intro-Q}
 Q(w) = \prod_{a \in A} (1 - p + p w^a) = \sum_{x \in \Z} P(x) w^x,
 \qquad 0 < p \le \frac{1}{2}.
\end{equation}
Here $P$ is the probability law of $X = \sum_{a\in A} a\xi_a$ for independent $\mathrm{Bernoulli}(p)$ variables $\xi_a$, so $h = Np$ represents the \emph{mean} subset size rather than a rigid integer walk length. Setting $f(x) = \sqrt{P(x)}$ gives $\|f\|_2 = 1$, and factoring out a single term $(1 - p + pw^a)$ from $Q$ supplies a lower bound $\sum_x f(x)f(x+a) \ge \sqrt{p(1-p)}$ that survives arbitrary additive collisions among subset sums; in particular, \eqref{sine:eq:intro-Q} keeps the entire set $A$ with all additive relations intact.

By antisymmetry of $T$, the bare quadratic form $\sum_{x,y} T(x,y)f(x)f(y)$ vanishes identically. To prevent cancellation between the forward edge $x \to x+a$ and backward edge $x \to x-a$, we weight $T(x,y)f(x)f(y)$ by a kernel $K(x,y)$ that detects the sign of $y - x$ while maintaining a small bilinear factorization cost (so that $|\sum T(x,y)f(x)f(y)K(x,y)| \le 2MB$). Exact rank ordering on $\supp P$ costs $O(\log|\supp P|)$, which can be linear in $N$ and thus far too large. Two structural mechanisms reduce this cost to $N^{o(1)}$ uniformly in $\max A$:
\begin{enumerate}[label=(\roman*),leftmargin=1.8em]
\item \emph{Pre-expansion edge capping.} Rather than amplifying bad configurations by $9^h$ after expanding a recovery functional, we build an asymmetric cap $G(x,y) = \min\{1, \sqrt{p}\,f(x)/f(y)\}$ into the kernel $K = G\widetilde\Phi$ (at Fourier cost $O(L)$). The resulting weight $W(x,y) = \min\{f(x)f(y), \sqrt{p}\,P(x)\}$ retains the full forward mass $\sum_x W(x,x+a) \ge \sqrt{p}(1-p)$, yet satisfies $W(x,y) \le \sqrt{p}\,P(x)$ pointwise \emph{before} we approximate the ideal bounded sign test $\Phi$ ($|\Phi| \le 9$). Misreading an edge therefore incurs only an $O(1)$ penalty per unit probability under $P \times \mathrm{Unif}(A)$, allowing us to tolerate a small constant fraction of bad edges and take $h = Np$ as large as $\asymp N/(D\log(2D))$.

\item \emph{Dual estimates for one reverse Gaussian chain.} Because $P(x)$ mixes frequencies from all scales, conditioning on the exact sum $X = x$ leaves no displacement to detect. Instead, we smooth $P$ along dyadic Gaussian scales $R_j = 2^j$ and inspect the reverse conditional density $r_R(w,v) = p_{R/2}(v)\gamma_{\sigma_R}(w-v)/p_R(w)$ between resolution $R/2$ and $R$ ($\sigma_R = \sqrt{3}R/2$). Its sine expectation $s_R(w) = \int \sin((w-v)/R)\,r_R(w,v)\dd v$ is simultaneously $e^{-3/32}\operatorname{Im} A_R(w, 3/4)$ for a ratio $A_R(w, 3/4)$ of tilted polynomial evaluations $Q_R(z)$, and a step observable whose deviations from the single-atom step profile $b(t) = e^{-3/32}\sin(3t/4)$ telescope in conditional relative entropy to $H(P) \le Np\log(e/p)$ (yielding the averaged single-atom response $m(t) = e^{-3/8}\sin(3t/4)$ for $u_R(x) = \E[s_R(x + RZ)]$, Lemma~\ref{sine:lem:kl-fidelity}). Simultaneously, the Hellinger affinity between $r_R(w,\cdot)$ and its translate $r_R(w-a,\cdot)$ preserves the exact transition kernel $\gamma_{\sigma_R}(w-v)$ under the geometric mean $\sqrt{p_R(w)p_R(w-a)}$, yielding an exponential tail bound on the total squared change $\sum_j |u_{R_j}(x+a)-u_{R_j}(x)|^2$ (Lemma~\ref{sine:lem:edge-energy}).
\end{enumerate}

To assemble the scales without losing sign information to dense fine-scale frequencies, we define a scale-ordered cubic-exponential test $\Phi(d) = \sum_{i=1}^n d_i^3 e^{-\beta S_i(d)}$ over the $n \le N$ occupied dyadic scales $j_1 > \cdots > j_n$ ($S_i(d) = \sum_{k<i} d_k^2$). On a typical edge $(x, x+\sigma a)$, the backward contraction keeps $|\Phi| \le 9$ and locks in the sign at $j(a) = \lceil\log_2 a\rceil$, while Lemma~\ref{sine:lem:kl-fidelity} controls the $O(1)$ nearby coarser scales at failure probability $O(DH(P)/N)$ (Lemma~\ref{sine:lem:direction}). Finally, Lemma~\ref{sine:lem:edge-energy} lets us restrict the separable approximation $\widetilde\Phi \approx \Phi$ to the Euclidean ball $\sum_i d_i^2 \le 64L$; there, Poisson--Chebyshev truncation, cyclic Fourier separation of the order constraint $k < i$ on $\Z/(2n)\Z$, and centered second- and third-moment realizations produce a kernel $\widetilde\Phi$ of total cost $\exp(O(\sqrt{L}[\log(2+L)]^{3/2})) = N^{o(1)}$ (Lemma~\ref{sine:lem:ordered-approx}). Balancing $N\sqrt{p} \gg M$ against $DH(P)/N \ll 1$ gives $M^2 D = N^{2-o(1)}$, proving Theorem~\ref{sine:thm:main} and hence Theorem~\ref{sine:thm:msin}.

\medskip
\noindent\textbf{Limitations and remaining obstructions.}
Two barriers remain in this approach. First, the subpolynomial factor in \eqref{sine:eq:main} arises both from Lemma~\ref{sine:lem:ordered-approx} (specifically the Chebyshev truncation degree $\sqrt{L\log L}$ multiplied by $\log L$ from the per-factor kernel cost in order separation and periodic realization) and from the logarithmic losses $L\sqrt{\log(2D)}$ coming from the $O(L)$ cost of the asymmetric cap $G$ and the entropy bound $H(P) \le Np\log(e/p)$. Even replacing Lemma~\ref{sine:lem:ordered-approx} by a constant-cost approximation would still leave $L\sqrt{\log(2D)}$, so matching Bourgain's upper bound up to absolute constants, $\msin(N) \gg N^{2/3}$, requires new ideas on both the endpoint weight and the entropy estimate. Second, the present argument cannot pass the exponent $2/3$ because the union bound over frequencies at a fixed dyadic scale requires $Dh\log(eN/h) \ll N$, which meets $h \gg M^2/N$ at $M^2 D = N^2$ and reduces to $M \ge N^{2/3-o(1)}$ via \eqref{sine:eq:dyadic-M}.

\medskip
\noindent\textbf{Organization of Part~I.}
Section~\ref{sine:sec:setup} sets up the single-step convolution operator $T$, the subset-sum polynomial $Q$, kernel cost, and the asymmetric weight cap $G$. Section~\ref{sine:sec:gaussian-obs} constructs the Gaussian smoothing observables and relates them to tilted polynomial evaluations and reverse increments. Section~\ref{sine:sec:two-estimates} proves the two complementary estimates for the reverse kernel (Lemmas~\ref{sine:lem:kl-fidelity} and~\ref{sine:lem:edge-energy}). Section~\ref{sine:sec:scale-test} introduces the backward-damped ordered test $\Phi$ and bounds the exceptional starting points (Lemma~\ref{sine:lem:direction}). Section~\ref{sine:sec:approx} constructs the low-cost separable approximation $\widetilde\Phi$ (Lemma~\ref{sine:lem:ordered-approx}), and Section~\ref{sine:sec:proof} completes the proof of Theorem~\ref{sine:thm:main} (and hence Theorem~\ref{sine:thm:msin}) and discusses the parameter balances. Throughout Part~I, implied constants in $\ll$ and $O(\cdot)$ are absolute unless subscripts indicate parameter dependence.

\medskip
\noindent\textbf{AI Statement.}
The author began exploring the Bourgain--Konyagin sine-sum problem with AI in August 2026, initially using GPT-5.6 and GPT-6 to test variants of Bourgain's probabilistic construction and greedy or search-based refinements, which did not improve the known exponents. In November--December 2026, an AI-assisted multi-agent system in which GPT-6.1 Solo coordinated up to twenty Hunyuan~4 subagents under the author's direction---investigating how structural methods from the author's joint work with Yifan Jing~\cite{HuJing2026} on the Lonely Runner Conjecture could transfer to sine sums---developed the $N^{4/7}/L^{9/7}$ bound in Part~I of arXiv:2612.02554v1~\cite{Hu2026PartI} (also posted as~\cite{Hu2026Hexagon}). Starting from that first version, the multiscale Gaussian construction and the proof of the $N^{2/3 - o(1)}$ bound presented in Part~I were developed with assistance from GPT-6.3 Astra, and Part~I was reorganized, audited, and polished for publication with assistance from Gemini~4 Neon. The author has examined the proofs in detail and takes full responsibility for the mathematical content of Part~I and its verification.

\medskip
\noindent\textbf{Acknowledgments.}
The author thanks Benjamin Bedert for helpful discussions on the distinction between Chowla's cosine problem and the Bourgain--Konyagin sine-sum problem, particularly their different extremal behavior, the heuristic role of nearly geometric frequency configurations in the latter, and for sharing his perspective that $2/3$ may be the correct power exponent. The author is especially grateful to Yifan Jing for completing the arithmetic-complexity and geometric dichotomy arguments in their joint work on the Lonely Runner Conjecture~\cite{HuJing2026}, and for encouraging the author to seek further applications of that proof; this encouragement led back to the sine-sum problem and to the investigation of how structural decompositions on representation spaces can yield power improvements here.

\section{From signed walks to a single edge}\label{sine:sec:setup}

In this section we make the passage from iterated signed convolutions to a single weighted action of $T$ precise. We define the subset-sum law $P$, establish its collision-proof overlap property, and isolate the bilinear kernel cost and asymmetric endpoint cap needed to turn directional information into a bound on $M$.

\subsection{Signed walks and the convolution operator}

Write $e(t) = \exp(2\pi i t)$. Following \cite[Sections~I.2 and~I.6]{Hu2026PartI} (equivalently, \cite[Sections~2 and~6]{Hu2026Hexagon}), the signed walk of length $h \in \N$ on $A$ is encoded by the Laurent polynomial
\[
 \mathcal{P}_h(w, z) = \left(\frac{1}{2N}\sum_{a \in A}\left(w^a + z w^{-a}\right)\right)^h
 = \sum_{y \in \Z} \Pi_y(z)\,w^y.
\]
Choose $h$ independent uniform elements of $A$ with replacement, each paired with an independent fair sign $\pm 1$. If $Y$ is the resulting signed sum and $k$ is the number of minus signs, then the coefficient of $z^k$ in $\Pi_y(z)$ is the probability $\Prob(Y = y \text{ and } k \text{ minus signs})$. Consequently,
\begin{equation}\label{sine:eq:Pi-eval}
 \Pi_y(1) = \Prob(Y = y), \qquad
 \frac{\Pi_y(-1)}{\Pi_y(1)} = \E\bigl[(-1)^k \mid Y = y\bigr]
\end{equation}
whenever $\Pi_y(1) > 0$. For example, when $A = \{1, 2, 3\}$ and $h = 2$, the sum $y = 2$ arises from $(1,1)$, $(3,-1)$, and $(-1,3)$, so $36\Pi_2(z) = 1 + 2z$, giving fiber mass $3/36$ and average sign $-1/3$. On the circle, $\mathcal{P}_h(e(t), -1) = (i S_A(t)/N)^h$, whence Parseval gives
\[
 \sum_{y \in \Z} |\Pi_y(-1)|^2 = \int_0^1 \left|\frac{S_A(t)}{N}\right|^{2h}\dd t \le \left(\frac{M}{N}\right)^{2h}.
\]
While $\sum_y \Pi_y(1) = 1$ tracks total mass, the Fourier bound controls only the alternating evaluation $\Pi_y(-1)$. In \cite{Hu2026PartI} (see also \cite{Hu2026Hexagon}), recovering $\Pi_y(1)$ from derivatives at $z = -1$ required confining $k$ on each retained fiber to a narrow interval.

Now define the signed convolution operator $T$ on $\ell^2(\Z)$ by
\[
 T(x, y) = \one_A(y - x) - \one_A(x - y), \qquad
 (Tg)(x) = \sum_{a \in A} \bigl(g(x+a) - g(x-a)\bigr).
\]
Expanding matrix products shows that $(T^h)(0,y) = (2N)^h \Pi_y(-1)$, since each matrix factor appends one signed step and multiplies by its sign. On $\ell^2(\Z)$, the Fourier multiplier of $T$ is $2i S_A(t)$ (up to the sign convention in the Fourier transform), so
\[
 \|T\|_{2 \to 2} = 2M.
\]
Rather than taking a high power $T^h$, we will test a single copy of $T$ directly against vectors built from a positive polynomial.

\subsection{The subset-sum polynomial and Riesz products}

Fix $0 < p \le 1/2$. For $S \subset A$, write $\pi(S) = \sum_{a \in S} a$ and $\omega(S) = p^{|S|}(1-p)^{N-|S|}$. Expanding the product gives
\[
 Q(w) = \prod_{a \in A} (1 - p + p w^a), \qquad
 P(x) = [w^x] Q(w) = \sum_{\pi(S) = x} \omega(S),
\]
where $[w^x]Q(w)$ denotes the coefficient of $w^x$. For instance, with $A = \{1, 2, 3\}$ we have $P(3) = p(1-p)^2 + p^2(1-p)$ from $\{3\}$ and $\{1,2\}$, both contributing positively. Since $Q(1) = 1$ and $P \ge 0$, $P$ is a probability law on $\Z$: if $(\xi_a)_{a \in A}$ are independent Bernoulli random variables of mean $p$, then
\[
 X = \sum_{a \in A} a \xi_a \quad\text{has law}\quad
 P = \mathop{*}_{a \in A}\bigl((1-p)\delta_0 + p\delta_a\bigr).
\]
Here $h = Np$ plays the role of the mean subset size without needing to be an integer.

\begin{figure}[htbp]
\centering
\resizebox{.92\linewidth}{!}{%
\begin{tikzpicture}[>=Latex,x=0.5pt,y=0.5pt]
\path[use as bounding box] (0,0) rectangle (960,376);
\path[fill=mistdark] (175,320) -- (275,243) -- (176,166) -- (76,243) -- cycle;
\path[fill=mist] (176,166) -- (275,243) -- (261,177) -- (162,100) -- cycle;
\path[fill=black!2] (76,243) -- (176,166) -- (162,100) -- (62,177) -- cycle;
\path[draw=ink,line width=0.8pt] (175,320) -- (76,243) -- (176,166) -- (275,243) -- cycle;
\path[draw=ink,line width=0.8pt] (76,243) -- (62,177) -- (162,100) -- (261,177) -- (275,243);
\path[draw=ink,line width=0.8pt] (176,166) -- (162,100);
\path[draw=slate,line width=0.65pt,dash pattern=on 2.75pt off 2.5pt] (175,320) -- (161,254) -- (62,177);
\path[draw=slate,line width=0.65pt,dash pattern=on 2.75pt off 2.5pt] (161,254) -- (261,177);
\path[draw=white,line width=0.65pt,fill=ink] (76,243) circle[radius=2.1pt];
\path[draw=white,line width=0.65pt,fill=ink] (275,243) circle[radius=2.1pt];
\path[draw=white,line width=0.65pt,fill=ink] (176,166) circle[radius=2.1pt];
\path[draw=white,line width=0.65pt,fill=ink] (62,177) circle[radius=2.1pt];
\path[draw=white,line width=0.65pt,fill=ink] (261,177) circle[radius=2.1pt];
\path[draw=slate,line width=0.7pt,fill=white] (161,254) circle[radius=1.8pt];

\path[fill=mistdark] (799,320) -- (899,243) -- (800,166) -- (700,243) -- cycle;
\path[fill=mist] (800,166) -- (899,243) -- (885,177) -- (786,100) -- cycle;
\path[fill=black!2] (700,243) -- (800,166) -- (786,100) -- (686,177) -- cycle;
\path[draw=ink,line width=0.8pt] (799,320) -- (700,243) -- (800,166) -- (899,243) -- cycle;
\path[draw=ink,line width=0.8pt] (700,243) -- (686,177) -- (786,100) -- (885,177) -- (899,243);
\path[draw=ink,line width=0.8pt] (800,166) -- (786,100);
\path[draw=slate,line width=0.65pt,dash pattern=on 2.75pt off 2.5pt] (799,320) -- (785,254) -- (686,177);
\path[draw=slate,line width=0.65pt,dash pattern=on 2.75pt off 2.5pt] (785,254) -- (885,177);
\path[draw=white,line width=0.65pt,fill=ink] (700,243) circle[radius=2.1pt];
\path[draw=white,line width=0.65pt,fill=ink] (899,243) circle[radius=2.1pt];
\path[draw=white,line width=0.65pt,fill=ink] (800,166) circle[radius=2.1pt];
\path[draw=white,line width=0.65pt,fill=ink] (686,177) circle[radius=2.1pt];
\path[draw=white,line width=0.65pt,fill=ink] (885,177) circle[radius=2.1pt];
\path[draw=slate,line width=0.7pt,fill=white] (785,254) circle[radius=1.8pt];

\path[draw=oxblue,line width=1.1pt,->] (183,320) -- (791,320);
\path[draw=oxblue,line width=1.1pt,->] (170,100) -- (778,100);

\path[draw=white,line width=2.8pt] (175,320) -- (386,210);
\path[draw=slate,line width=0.95pt,dash pattern=on 3.5pt off 3pt,->] (183.87,315.38) -- (378,214.15);
\path[draw=white,line width=2.8pt] (162,100) -- (386,210);
\path[draw=slate,line width=0.95pt,dash pattern=on 3.5pt off 3pt,->] (170.98,104.41) -- (378,206.07);
\path[draw=white,line width=2.8pt] (799,320) -- (574,210);
\path[draw=slate,line width=0.95pt,dash pattern=on 3.5pt off 3pt,->] (790.02,315.61) -- (582,213.91);
\path[draw=white,line width=2.8pt] (786,100) -- (574,210);
\path[draw=slate,line width=0.95pt,dash pattern=on 3.5pt off 3pt,->] (777.12,104.61) -- (582,205.85);

\path[draw=white,line width=0.65pt,fill=oxblue] (175,320) circle[radius=3.5pt];
\path[draw=white,line width=0.65pt,fill=oxblue] (799,320) circle[radius=3.5pt];
\path[draw=white,line width=0.65pt,fill=oxblue] (162,100) circle[radius=3.5pt];
\path[draw=white,line width=0.65pt,fill=oxblue] (786,100) circle[radius=3.5pt];

\path[draw=ink,line width=1.5pt,->] (395,210) -- (565,210);
\path[draw=ink,line width=0.95pt,fill=white] (386,210) circle[radius=4.5pt];
\path[fill=ink] (386,210) circle[radius=2.1pt];
\path[draw=ink,line width=0.95pt,fill=white] (574,210) circle[radius=4.5pt];
\path[fill=ink] (574,210) circle[radius=2.1pt];

\node[text=ink] at (175,354) {\scalebox{1.2}{$\{d\}$}};
\node[text=ink] at (799,354) {\scalebox{1.2}{$\{d,a\}$}};
\node[text=ink] at (162,65) {\scalebox{1.2}{$\{b,c\}$}};
\node[text=ink] at (786,65) {\scalebox{1.2}{$\{b,c,a\}$}};
\node[text=oxblue] at (487,351) {\scalebox{1.15}{$\cup\{a\}$}};
\node[text=oxblue] at (474,67) {\scalebox{1.15}{$\cup\{a\}$}};
\node[text=ink] at (386,179) {\scalebox{1.3}{$x$}};
\node[text=ink] at (574,179) {\scalebox{1.25}{$x+a$}};
\node[text=ink] at (480,238) {\scalebox{1.25}{$+a$}};
\node[text=slate] at (335,269) {\scalebox{1.1}{$\pi$}};
\node[text=slate] at (332,150) {\scalebox{1.1}{$\pi$}};
\node[text=slate] at (630,270) {\scalebox{1.1}{$\pi$}};
\node[text=slate] at (627,150) {\scalebox{1.1}{$\pi$}};
\node[text=ink] at (480,22) {\scalebox{1.1}{$\pi(S)=\sum_{s\in S}s,\qquad x=d=b+c$}};
\end{tikzpicture}%
}
\caption{Two representations, one directed edge. The subsets $\{d\}$ and $\{b,c\}$ project under $\pi$ to the same sum $x = d = b+c$. Adjoining $a$ shifts each subset injectively to $\{d,a\}$ and $\{b,c,a\}$, inducing the same directed edge $x \to x+a$ on $\Z$.}
\label{sine:fig:cube-edge}
\end{figure}
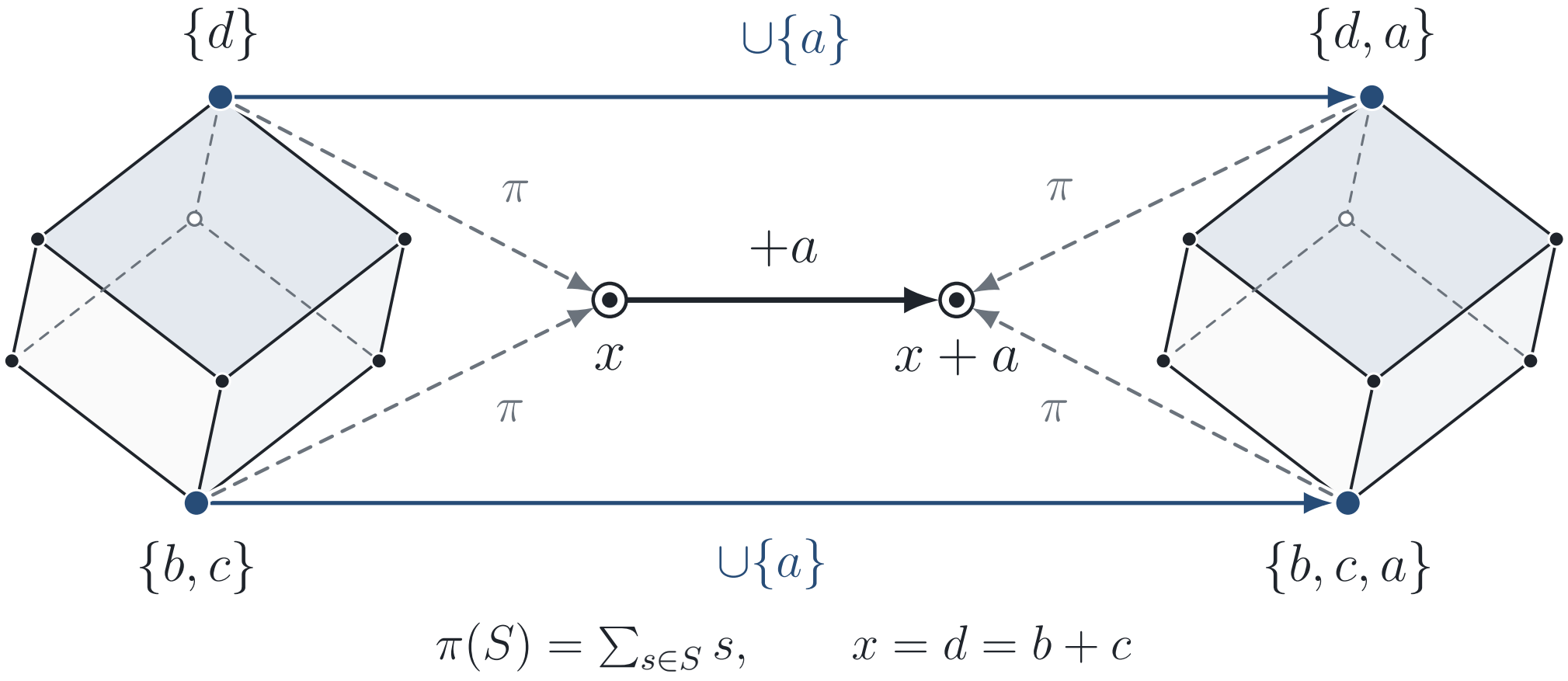

Removing a single factor $a \in A$ via $Q(w) = (1 - p + pw^a) Q_{-a}(w)$ and setting $P_{-a}(x) = [w^x] Q_{-a}(w)$ gives the pair of pointwise inequalities
\[
 P(x) \ge (1-p) P_{-a}(x), \qquad P(x+a) \ge p P_{-a}(x),
\]
because $P(x) = (1-p)P_{-a}(x) + pP_{-a}(x-a)$ and $P_{-a} \ge 0$. Defining $f(x) = \sqrt{P(x)}$, we have $\|f\|_2 = 1$ and, upon summing over $x \in \Z$,
\begin{equation}\label{sine:eq:overlap}
 \sum_{x \in \Z} f(x) f(x+a) \ge \sqrt{p(1-p)} \sum_{x \in \Z} P_{-a}(x) = \sqrt{p(1-p)}.
\end{equation}
Because the same coefficient $P_{-a}(x)$ bounds both $P(x)$ and $P(x+a)$ from below, \eqref{sine:eq:overlap} survives arbitrary additive collisions among subset sums. Geometrically, adjoining $a$ acts injectively on the Boolean cube $\mathcal{P}(A)$ before projecting down to the directed edge $x \to x+a$ (Figure~\ref{sine:fig:cube-edge}).

It is helpful to record the Fourier interpretation of $Q$. Put $c_p = (1-p)^2 + p^2$ and $\tau = 2p(1-p)/c_p$. Then
\begin{equation}\label{sine:eq:riesz}
 |Q(e(t))|^2 = \prod_{a \in A}\bigl(1 - 4p(1-p)\sin^2(\pi a t)\bigr)
 = c_p^N \prod_{a \in A}\bigl(1 + \tau\cos(2\pi a t)\bigr).
\end{equation}
The first product exhibits how simultaneous alignment of the phases depresses $|Q(e(t))|$, while the second is a finite Riesz-type product whose constant coefficient measures additive relations in $A$: by Parseval,
\[
 \frac{1}{c_p^N}\sum_{x \in \Z} P(x)^2
 = \sum_{\substack{\varepsilon \in \{-1,0,1\}^A \\ \sum_{a \in A}\varepsilon_a a = 0}}
 (\tau/2)^{|\supp \varepsilon|}.
\]
For a dissociated set only the zero relation $\varepsilon = 0$ survives, which is how Riesz products are typically normalized on $\T$ (as in \cite[proof of Lemma~3.1]{Bedert2025LRC}). Here we normalize the coefficients by $Q(1) = 1$ and leave all additive relations unrestricted; the gain comes directly from \eqref{sine:eq:overlap} tested against $f = \sqrt{P}$.

\subsection{Kernel cost and the asymmetric edge cap}

The total forward overlap summed over $a \in A$ in \eqref{sine:eq:overlap} is at least $N\sqrt{p(1-p)}$, which is of order $\sqrt{Nh}$. Because $T$ is antisymmetric, however, $\sum_{x,y} T(x,y)f(x)f(y) = 0$. To break this cancellation, let $E = \supp P \subset \Z_{\ge 0}$ and introduce a bounded kernel $K \colon E \times E \to \C$. Writing $f = \sqrt{P}$ (supported on $E$), a change of variables $x \mapsto x+a$ in the backward sum gives the exact identity
\begin{equation}\label{sine:eq:weighted-T}
 \sum_{x,y \in E} T(x,y)f(x)f(y)K(x,y)
 = \sum_{a \in A}\sum_{x \in \Z} f(x)f(x+a)\bigl(K(x, x+a) - K(x+a, x)\bigr),
\end{equation}
with the conventions that $f(x) = 0$ outside $E$ and $K$ is extended by zero outside $E \times E$. Choosing $K(x,y) = \sgn(y-x)$ would make every nonzero summand on the right of \eqref{sine:eq:weighted-T} equal to $2 f(x) f(x+a)$, but we must simultaneously bound the left-hand side in terms of $\|T\|_{2\to 2} = 2M$.

\begin{definition}\label{sine:def:cost}
A kernel $K \colon E \times E \to \C$ has \emph{cost at most $B$} if it admits an integral representation
\[
 K(x,y) = \int_\Theta g_\theta(x) h_\theta(y)\dd\nu(\theta)
 \qquad (x, y \in E),
\]
for a complex measure $\nu$ of total variation $\|\nu\|_{\TV} \le B$ on a measurable space $\Theta$ and measurable functions $g_\theta, h_\theta \colon E \to \C$ satisfying $|g_\theta(x)| \le 1$ and $|h_\theta(y)| \le 1$ for all $x, y \in E$ and $\theta \in \Theta$.
\end{definition}

Note that the trivial bound $|K(x,y)| \le \|\nu\|_{\TV} \le B$ holds everywhere on $E \times E$. Moreover, by linearity and Fubini's theorem for finite product measures, costs are subadditive under sums, submultiplicative under pointwise products, and unchanged by complex conjugation. Diagonal multiplication by a function of modulus at most $1$ is a contraction on $\ell^2(E)$, so for any nonnegative $f$ supported on $E$ with $\|f\|_2 = 1$ and any kernel $K$ of cost at most $B$,
\begin{equation}\label{sine:eq:cost-bound}
 \left|\sum_{x,y \in E} T(x,y)f(x)f(y)K(x,y)\right|
 \le \int_\Theta \|T\|_{2\to 2} \|g_\theta f\|_2 \|h_\theta f\|_2 \dd|\nu|(\theta)
 \le 2 M B.
\end{equation}
In particular, for any map $u \colon E \to \R^n$ and any vector $v \in \R^n$, the rank-one exponential kernel $\exp(i\langle v, u(y)-u(x)\rangle) = e^{-i\langle v, u(x)\rangle} e^{i\langle v, u(y)\rangle}$ has cost $1$. By contrast, applying the cyclic Fourier expansion of Section~\ref{sine:sec:approx} directly to the exact order relation on $E$ gives only a cost bound of $O(\log(2|E|))$, which can grow linearly in $N$ since $|E|$ may be as large as $2^N$. We therefore seek a test of cost $N^{o(1)}$ that still detects the orientation on most edges.

A subtle difficulty arises if a starting point $x \in E$ has tiny mass $P(x)$ while its neighbor $y = x+a$ carries large mass, making $f(x)f(y)$ far larger than $\sqrt{p}\,P(x)$. When an edge is misread by the directional test, we want to pay for that error under the probability law $P$ rather than against the inflated geometric mean $f(x)f(y)$. To reconcile the two weights before expanding any approximation, define on $E \times E$
\[
 G(x,y) = \min\!\left\{1,\ \sqrt{p}\,\frac{f(x)}{f(y)}\right\}, \qquad
 W(x,y) = \min\!\left\{f(x)f(y),\ \sqrt{p}\,P(x)\right\},
\]
and extend $W$ by zero outside $E \times E$. Thus $W(x,y) = f(x)f(y)G(x,y)$ on $E \times E$. Because $0 < p \le 1/2$, we have $\sqrt{1-p} \ge 1-p$, so the factor-removal bounds preceding \eqref{sine:eq:overlap} show that both entries in the minimum defining $W(x, x+a)$ are at least $\sqrt{p}(1-p)P_{-a}(x)$. Summing over $x \in \Z$ yields the two-sided control
\begin{equation}\label{sine:eq:W-bounds}
 0 \le W(x,y) \le \sqrt{p}\,P(x)
 \qquad\text{and}\qquad
 \sum_{x \in \Z} W(x, x+a) \ge \sqrt{p}(1-p) \quad (a \in A).
\end{equation}
Cutting off $f(x)f(y)$ by $G(x,y)$ loses at most a constant factor in the forward lower bound, while keeping the cost of $G$ logarithmic in $N$.

\begin{lemma}\label{sine:lem:G-cost}
Assume $N \ge 2$ and $N^{-2} \le p \le 1/2$. Then the kernel $G$ on $E \times E$ has cost at most $C L$ for an absolute constant $C > 0$.
\end{lemma}

\begin{proof}
Since $p \le 1/2 \le 1-p$, every subset $S \subset A$ satisfies $\omega(S) = p^{|S|}(1-p)^{N-|S|} \ge p^N$. Hence $p^N \le P(x) \le 1$ for all $x \in E$, which implies $|\log f(x) - \log f(y)| \le \frac{1}{2} N\log(1/p) < F := 1 + N\log(1/p)$. Define $g(s) = \min\{1, \sqrt{p}\,e^s\}$ on $[-F, F]$, extend it to $[-F, 3F]$ by reflection across $s = F$ ($g(s) = g(2F-s)$ for $s \in [F, 3F]$), and extend $4F$-periodically to $\R$. The resulting function $\tilde g$ is continuous, piecewise smooth, and satisfies $0 < \tilde g \le 1$.

Its piecewise derivative $\tilde g'$ is bounded by $1$, integrates in absolute value over $[-F, 3F]$ to $2(g(F) - g(-F)) \le 2$, and has jump discontinuities only at $s \equiv \frac{1}{2}\log(1/p)$, $s \equiv 2F - \frac{1}{2}\log(1/p)$, and $s \equiv -F \pmod{4F}$ (note that $0 < \frac{1}{2}\log(1/p) < F$), so the total variation of $\tilde g'$ per period is at most $4$. Expanding $\tilde g(s) = \sum_{k \in \Z} \hat g_k e^{2\pi i k s/(4F)}$, we have $|\hat g_0| \le 1$, and one and two Riemann--Stieltjes integrations by parts give, for $k \ne 0$,
\[
 |\hat g_k| \le \min\!\left\{\frac{1}{\pi |k|},\ \frac{4F}{\pi^2 k^2}\right\}.
\]
Summing over $k \in \Z$ gives $\sum_{k \in \Z} |\hat g_k| = O(\log(2F)) = O(L)$ since $p \ge N^{-2}$ implies $F \le 1 + 2N\log N$. Evaluating $\tilde g(\log f(x) - \log f(y)) = G(x,y)$ separates each Fourier mode into a product of unimodular functions of $x$ and $y$, proving the lemma.
\end{proof}

Our kernel in \eqref{sine:eq:cost-bound} will take the form $K = G\widetilde\Phi$, where $\widetilde\Phi$ is a low-cost approximation to a bounded antisymmetric test $\Psi(x,y)$ satisfying $\Psi(x, x+a) \ge c_0$ and $\Psi(x, x-a) \le -c_0$ off a set of small $(P \times \mathrm{Unif}(A))$-measure. Because $G$ is asymmetric, both signs must be distinguished by $\Psi$ starting from the same base point $x$.

\section{Gaussian smoothing and the reverse increment}\label{sine:sec:gaussian-obs}

Conditioning on an exact sum $X = x$ collapses all representations of $x$ to a single point and leaves no spatial displacement to test. To measure the direction of an edge $x \to x \pm a$ using only the probability law $P$, we introduce an auxiliary real observation $w$ blurred at scale $R > 0$ and ask where $X$ is likely to lie relative to $w$.

\subsection{Normalized weights and tilted polynomial evaluation}

For $R > 0$, denote the centered Gaussian density of variance $R^2$ by
\[
 \gamma_R(v) = \frac{1}{\sqrt{2\pi}\,R} e^{-v^2/(2R^2)}, \qquad
 p_R(w) = \sum_{x \in \Z} P(x) \gamma_R(w - x).
\]
Notice that $\gamma_b * \gamma_c = \gamma_{\sqrt{b^2+c^2}}$ lets us step repeatedly from scale $R/2$ to scale $R$ by a positive Gaussian convolution. At a fixed real observation $w \in \R$, the normalized conditional weights of $X = x$ given $X + RZ = w$ (where $Z \sim \mathcal{N}(0,1)$ is independent of $X$) are
\begin{equation}\label{sine:eq:pi-Rw}
 \pi_{R,w}(x) = \frac{P(x)\gamma_R(w-x)}{p_R(w)}.
\end{equation}
Because $P$ has finite nonempty support and $\gamma_R > 0$ everywhere, $p_R(w) > 0$ and $\sum_x \pi_{R,w}(x) = 1$. Crucially, every subset $S \subset A$ with $\pi(S) = x$ contributes to the single coefficient $P(x)$ and receives the same factor $\gamma_R(w-x)$; there is no internal cancellation inside $P(x)$ to resolve.

To read the sign of the displacement $w - x$ at scale $R$, we test $\pi_{R,w}$ against a complex exponential at a normalized frequency $\theta \in \R$:
\[
 A_R(w, \theta) = \sum_{x \in \Z} \pi_{R,w}(x)\exp\bigl(i\theta(w-x)/R\bigr).
\]
Algebraically, $A_R(w,\theta)$ is simply a quotient of two evaluations of the Gaussian-tilted polynomial
\[
 Q_R(z) = \sum_{x \in \Z} P(x) e^{-x^2/(2R^2)} z^x.
\]
Indeed, expanding $(w-x)^2 = w^2 - 2wx + x^2$ in \eqref{sine:eq:pi-Rw} cancels the common prefactor $\gamma_R(w) = (2\pi)^{-1/2} R^{-1} e^{-w^2/(2R^2)}$ between numerator and denominator and yields
\begin{equation}\label{sine:eq:AR-quotient}
 A_R(w, \theta) = e^{i\theta w/R}\,\frac{Q_R\bigl(e^{w/R^2 - i\theta/R}\bigr)}{Q_R\bigl(e^{w/R^2}\bigr)}.
\end{equation}
Whereas $\Pi_y(z)$ in \eqref{sine:eq:Pi-eval} marked the number of minus signs in $z$, the exponent in \eqref{sine:eq:AR-quotient} marks the sum $x$ itself. Rotating the argument by $-i\theta/R$ inserts the directional phase, while the prefactor centers that phase around $w$.

\subsection{The reverse increment between adjacent scales}

To compare scales $R/2$ and $R$ consistently across arbitrarily many dyadic steps, put $\sigma_R = \sqrt{3}\,R/2$, so that $(R/2)^2 + \sigma_R^2 = R^2$ and hence $p_{R/2} * \gamma_{\sigma_R} = p_R$. Imagine observing $X$ first at resolution $R/2$ (obtaining $v = X + \frac{R}{2} Z_1$) and then adding independent noise of variance $\sigma_R^2$ (obtaining $w = v + \sigma_R Z_2$). Reversing the conditioning defines the transition density from $w$ back to $v$:
\[
 r_R(w, v) = \frac{p_{R/2}(v)\gamma_{\sigma_R}(w-v)}{p_R(w)},
 \qquad \int_\R r_R(w, v)\dd v = 1.
\]
Testing the normalized step $(w-v)/R$ with a sine defines the observation-level function
\[
 s_R(w) = \int_\R \sin\!\left(\frac{w-v}{R}\right) r_R(w, v)\dd v.
\]
Let us compute the contribution of a single starting point $x$ to $r_R(w,v)$. Completing the square in $v$ gives the exact factorization
\begin{equation}\label{sine:eq:complete-sq}
 \gamma_{R/2}(v-x)\gamma_{\sigma_R}(w-v) = \gamma_R(w-x)\,g_{R,x}(w, v),
 \qquad
 g_{R,x}(w, v) = \gamma_{\sqrt{3}R/4}\!\left(v - \frac{3x+w}{4}\right).
\end{equation}
Multiplying \eqref{sine:eq:complete-sq} by $P(x)/p_R(w)$ and summing over $x$ expresses $r_R(w,v)$ as the mixture
\[
 r_R(w, v) = \sum_{x \in \Z} \pi_{R,w}(x) g_{R,x}(w, v).
\]
Under each Gaussian component $g_{R,x}(w, \cdot)$, the increment $(w-v)/R$ is normal with mean $3(w-x)/(4R)$ and variance $3/16$. Since $\E\sin Y = e^{-\sigma^2/2}\sin\mu$ for $Y \sim \mathcal{N}(\mu,\sigma^2)$, the expectation of $\sin((w-v)/R)$ under $g_{R,x}(w,\cdot)$ equals $b((w-x)/R)$, where
\[
 b(t) = e^{-3/32}\sin(3t/4).
\]
Averaging over $x$ with weights $\pi_{R,w}(x)$ establishes the dual identity
\begin{equation}\label{sine:eq:sR-dual}
 s_R(w) = e^{-3/32}\operatorname{Im} A_R(w, 3/4)
 = \frac{\sum_x P(x)\gamma_R(w-x)\,b((w-x)/R)}{\sum_x P(x)\gamma_R(w-x)}.
\end{equation}
Thus $s_R(w)$ fixes the frequency parameter in \eqref{sine:eq:AR-quotient} at $\theta = 3/4$ across all scales and simultaneously represents a single reverse step between scales $R$ and $R/2$.

\subsection{Endpoint observables and the single-atom response}

Since the edges of $T$ connect integer sums $x$ and $y$, we return from the continuous observation $w$ to any proposed starting value $x \in \R$ by averaging $s_R(w)$ over the observations $w = x + RZ$ that would arise from $x$:
\[
 u_R(x) = \int_\R \gamma_R(w-x) s_R(w)\dd w = \E_Z\bigl[s_R(x + RZ)\bigr],
 \qquad Z \sim \mathcal{N}(0,1).
\]
Whereas \eqref{sine:eq:pi-Rw} fixed $w$ and varied $x$, $u_R(x)$ fixes $x$ and averages over $w$, allowing the edge difference $u_R(x+a) - u_R(x)$ to be coupled with the same normal variable $Z$. Because $|s_R(w)| \le 1$ everywhere, we have $|u_R(x)| \le 1$, and differentiating the Gaussian convolution kernel yields the global Lipschitz estimate
\begin{equation}\label{sine:eq:uR-lip}
 |u_R(x+t) - u_R(x)|
 \le \int_\R |\gamma_R(w - x - t) - \gamma_R(w - x)|\dd w
 \le \|\gamma_R'\|_1 |t| = \sqrt{\frac{2}{\pi}}\,\frac{|t|}{R}.
\end{equation}

In the benchmark case of a single nonzero coefficient $P = \delta_x$, \eqref{sine:eq:sR-dual} simplifies to $s_R(w) = b((w-x)/R)$, and translating by $tR$ produces the exact single-atom response curve
\[
 u_R(x + tR) = \E_Z[b(Z+t)] = e^{-3/8}\sin(3t/4) =: m(t),
\]
where averaging over $Z \sim \mathcal{N}(0,1)$ supplies the additional damping factor $e^{-(3/4)^2/2} = e^{-9/32}$. Notice that $m$ is odd, $m(0) = 0$, $m$ is strictly increasing on $[0, 1]$, and $m(t) \ge m(1/2) > 0$ for $1/2 \le t \le 1$. Thus, at the dyadic scale $R$ just above $a$ (so $a/R \in (1/2, 1]$), a single atom gives an $O(1)$ signal of the correct sign, while for $R \gg a$ the bound \eqref{sine:eq:uR-lip} makes every change small regardless of $P$.

\section{Two complementary estimates for the reverse kernel}\label{sine:sec:two-estimates}

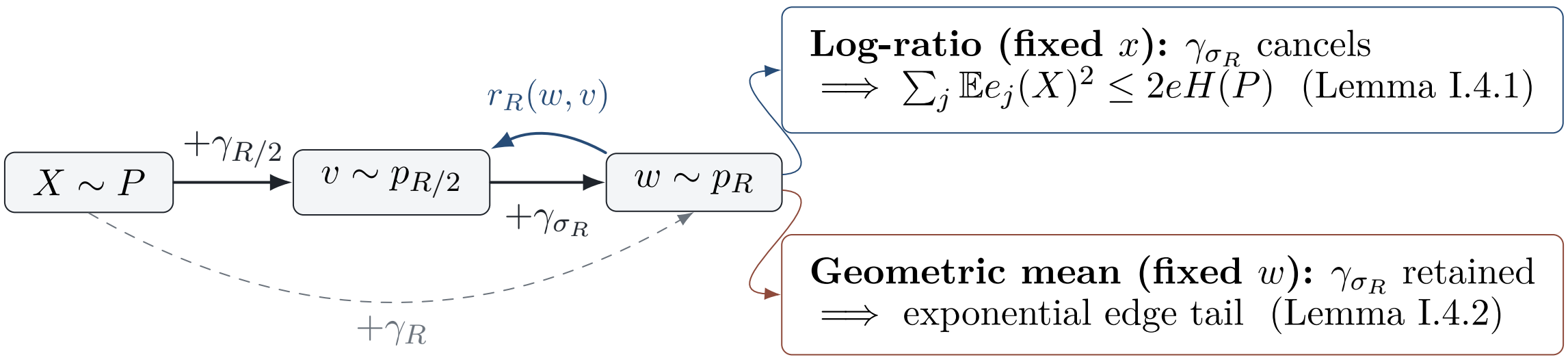
\begin{figure}[htbp]
\centering
\resizebox{.92\linewidth}{!}{%
\begin{tikzpicture}[>=Latex,font=\small]
\node[draw=ink,rounded corners=3pt,fill=mist,inner xsep=8pt,inner ysep=5pt] (X) at (0,0) {$X \sim P$};
\node[draw=ink,rounded corners=3pt,fill=mist,inner xsep=8pt,inner ysep=5pt] (V) at (3.1,0) {$v \sim p_{R/2}$};
\node[draw=ink,rounded corners=3pt,fill=mist,inner xsep=8pt,inner ysep=5pt] (W) at (6.2,0) {$w \sim p_R$};

\draw[ink,thick,->] (X) -- node[above] {$+\gamma_{R/2}$} (V);
\draw[ink,thick,->] (V) -- node[below=2pt] {$+\gamma_{\sigma_R}$} (W);
\draw[slate,dashed,->] (X.south) to[bend right=30] node[below] {$+\gamma_R$} (W.south);

\draw[oxblue,thick,->] (W.north west) to[bend right=28] node[above=2pt] {\footnotesize $r_R(w,v)$} (V.north east);

\node[draw=oxblue,rounded corners=3pt,fill=white,inner xsep=8pt,inner ysep=6pt,align=left] (KL) at (11.1,1.15)
  {\textbf{Log-ratio (fixed $x$):} $\gamma_{\sigma_R}$ cancels\\[-1pt]
   $\implies \sum_j \E e_j(X)^2 \le 2e H(P)$ \ (Lemma~\ref{sine:lem:kl-fidelity})};

\node[draw=terracotta,rounded corners=3pt,fill=white,inner xsep=8pt,inner ysep=6pt,align=left] (Hel) at (11.1,-1.15)
  {\textbf{Geometric mean (fixed $w$):} $\gamma_{\sigma_R}$ retained\\[-1pt]
   $\implies$ exponential edge tail \ (Lemma~\ref{sine:lem:edge-energy})};

\draw[oxblue,->] ($(W.east)+(0,0.08)$) .. controls +(0.7,0.05) and +(-0.8,-0.05) .. (KL.west);
\draw[terracotta,->] ($(W.east)+(0,-0.08)$) .. controls +(0.7,-0.05) and +(-0.8,0.05) .. (Hel.west);
\end{tikzpicture}%
}
\caption{The forward Gaussian chain $X \to v \to w$ ($\sigma_R = \sqrt{3}R/2$) and the two ways of reading its reverse transition $r_R(w,v) = p_{R/2}(v)\gamma_{\sigma_R}(w-v)/p_R(w)$. Taking a log-ratio against a single component cancels $\gamma_{\sigma_R}$ and telescopes in relative entropy (Lemma~\ref{sine:lem:kl-fidelity}); taking the geometric mean with its $a$-translate preserves $\gamma_{\sigma_R}$ as a convolution kernel (Lemma~\ref{sine:lem:edge-energy}).}
\label{sine:fig:gaussian-bridge}
\end{figure}

Throughout this section $P$ may be any finitely supported probability law on $\Z$. Fix an arbitrary integer $J \ge 0$ and set $R_j = 2^j$ for $-1 \le j \le J$. To turn $u_{R_j}$ into a reliable multiscale test across arbitrary frequency ranges, we must answer two questions: how often can $u_{R_j}$ near $x \sim P$ deviate substantially from the single-atom response $m(t)$, and how large can the total squared variation $\sum_{j=0}^J |u_{R_j}(x+a) - u_{R_j}(x)|^2$ be along an edge? Remarkably, both questions are answered by the same transition kernel $r_R(w,v)$, viewed in two ways as summarized in Figure~\ref{sine:fig:gaussian-bridge}.

\subsection{Additive fidelity via relative entropy}

For $0 \le j \le J$ and $x \in \Z$, measure the local deviation of $u_{R_j}$ around $x$ from the single-atom profile $m(t)$ by
\[
 e_j(x) = \sup_{|t| \le 1} |u_{R_j}(x + t R_j) - m(t)|.
\]
Let $H(P) = \sum_{x : P(x)>0} P(x)\log(1/P(x))$ be the Shannon entropy of $P$.

\begin{lemma}\label{sine:lem:kl-fidelity}
For every $x \in \Z$ with $P(x) > 0$,
\begin{equation}\label{sine:eq:kl-fidelity}
 \sum_{j=0}^J e_j(x)^2 \le 2e\log\frac{1}{P(x)}, \qquad
 \sum_{j=0}^J \E\bigl[e_j(X)^2\bigr] \le 2e H(P).
\end{equation}
\end{lemma}

\begin{proof}
Fix $x$ with $P(x) > 0$. For $R > 0$, consider the relative entropy of the single-atom Gaussian density against the full mixture $p_R$:
\[
 L_R(x) = \int_\R \gamma_R(w - x) \log\frac{\gamma_R(w - x)}{p_R(w)}\dd w.
\]
Since $P$ is finitely supported, $\log(p_R(w)/\gamma_R(w-x))$ grows at most linearly in $|w|$, so the integral is finite; convexity of $s \mapsto s\log s$ gives $L_R(x) \ge 0$, while $p_R(w) \ge P(x)\gamma_R(w-x)$ gives $L_R(x) \le \log(1/P(x))$.

Writing $\KL(g \Vert r) = \int_\R g\log(g/r)$ for two probability densities, dividing \eqref{sine:eq:complete-sq} (with $\gamma_{\sigma_R}(w-v)$ canceling) by $r_R(w,v)$ yields
\[
 \log\frac{g_{R,x}(w, v)}{r_R(w, v)}
 = \log\frac{\gamma_{R/2}(v-x)}{p_{R/2}(v)} - \log\frac{\gamma_R(w-x)}{p_R(w)}.
\]
Integrate this identity against the joint density $\gamma_R(w-x) g_{R,x}(w,v) = \gamma_{R/2}(v-x)\gamma_{\sigma_R}(w-v)$, whose $v$- and $w$-marginals are $\gamma_{R/2}(v-x)$ and $\gamma_R(w-x)$ respectively. Since $L_{R/2}(x)$ and $L_R(x)$ are finite, Fubini's theorem gives
\[
 \int_\R \gamma_R(w-x)\,\KL\bigl(g_{R,x}(w,\cdot) \Vert r_R(w,\cdot)\bigr)\dd w
 = L_{R/2}(x) - L_R(x).
\]
Summing over $R = R_0, \ldots, R_J$ telescopes to $L_{1/2}(x) - L_{R_J}(x) \le \log(1/P(x))$, with no dependence on $J$.

Recall Pinsker's inequality: for any two probability densities $g, r$ and any measurable function $\phi$ with $|\phi| \le 1$, $|\int \phi(g-r)|^2 \le 2\KL(g \Vert r)$. Indeed, letting $\alpha = \int_{\{g \ge r\}} g$ and $\delta = \int_{\{g \ge r\}} r$, we have $|\int \phi(g-r)| \le \int |g-r| = 2(\alpha-\delta)$; grouping into $\{g \ge r\}$ and its complement cannot increase $\KL$ by convexity, and the binary relative entropy $\alpha\log(\alpha/\delta) + (1-\alpha)\log((1-\alpha)/(1-\delta))$ vanishes to first order at $\alpha = \delta$ with second derivative $[\alpha(1-\alpha)]^{-1} \ge 4$, hence is at least $2(\alpha-\delta)^2$ (with boundary cases $\delta \in \{0,1\}$ immediate).

Applying this to $\sin((w-v)/R)$ at each fixed $w$ and averaging over $w = x + RZ$ gives, by \eqref{sine:eq:sR-dual} and the single-component mean preceding it,
\[
 \E_Z\bigl[|s_R(x+RZ) - b(Z)|^2\bigr] \le 2\bigl(L_{R/2}(x) - L_R(x)\bigr).
\]
To cover all translations $|t| \le 1$ simultaneously, rewrite the shifted Gaussian integral as a Radon--Nikodym change of mean:
\[
 u_R(x+tR) - m(t) = \E_Z\bigl[(s_R(x+RZ) - b(Z)) e^{tZ - t^2/2}\bigr].
\]
Since $\E_Z[(e^{tZ - t^2/2})^2] = e^{t^2} \le e$ for $|t| \le 1$, Cauchy--Schwarz yields $e_j(x)^2 \le 2e\bigl(L_{R_j/2}(x) - L_{R_j}(x)\bigr)$. Summing over $0 \le j \le J$ proves the first inequality in \eqref{sine:eq:kl-fidelity}, and taking expectation over $x \sim P$ proves the second.
\end{proof}

Probabilistically, if $W_{j-1}$ and $W_j$ are the observations of $X$ at scales $R_{j-1}$ and $R_j$, then $\E[L_{R_j/2}(X) - L_{R_j}(X)]$ is the conditional mutual information $I(X; W_{j-1} \mid W_j)$. Lemma~\ref{sine:lem:kl-fidelity} keeps $x$ fixed until the final expectation so that a pointwise entropy bound holds at every coefficient.

\subsection{Multiplicative energy control via Hellinger affinity}

Fix an integer $a \in \Z$. We next establish an exponential tail bound for the total squared variation of $u_{R_j}$ across an edge $(x, x+a)$ under the symmetric edge weight $\sqrt{P(x)P(x+a)}$. This exponential tail is essential in Section~\ref{sine:sec:proof}, because the low-cost separable approximation $\widetilde\Phi$ constructed in Section~\ref{sine:sec:approx} can grow up to $N^{o(1)}$ outside its Euclidean ball of accuracy.

\begin{lemma}\label{sine:lem:edge-energy}
For every integer $a \in \Z$,
\begin{equation}\label{sine:eq:edge-energy}
 \sum_{x \in \Z} \sqrt{P(x)P(x+a)}\,
 \exp\!\left(\frac{1}{8}\sum_{j=0}^J |u_{R_j}(x+a) - u_{R_j}(x)|^2\right) \le 1.
\end{equation}
\end{lemma}

\begin{proof}
For each $R > 0$, let $q_R(w, v) = r_R(w-a, v-a)$ be the reverse transition density for the translated law $x \mapsto P(x-a)$. Define the Hellinger affinity and normalized squared step difference
\[
 \rho_R(w) = \int_\R \sqrt{r_R(w, v) q_R(w, v)}\dd v, \qquad
 Z_R(w) = \frac{1}{8}|s_R(w) - s_R(w-a)|^2.
\]
Both $r_R(w,\cdot)$ and $q_R(w,\cdot)$ are strictly positive probability densities, so their square roots are unit vectors in $L^2(\mathrm{d}v)$ with inner product $\rho = \rho_R(w) \in (0, 1]$. Since $(w-a) - (v-a) = w - v$, the function $\sin((w-v)/R)$ has expectations $s_R(w)$ and $s_R(w-a)$ under $r_R(w,\cdot)$ and $q_R(w,\cdot)$, respectively. Writing $r_R - q_R = (\sqrt{r_R}-\sqrt{q_R})(\sqrt{r_R}+\sqrt{q_R})$ and applying Cauchy--Schwarz (illustrated geometrically in Figure~\ref{sine:fig:two-comparisons}) gives
\[
 |s_R(w) - s_R(w-a)|^2
 \le \|\sqrt{r_R} - \sqrt{q_R}\|_2^2\,\|\sqrt{r_R} + \sqrt{q_R}\|_2^2
 = (2-2\rho)(2+2\rho) = 4(1-\rho^2) \le -8\log\rho,
\]
using $1 - z \le -\log z$ at $z = \rho^2$. Consequently, $\rho_R(w) \le e^{-Z_R(w)}$ everywhere.

\begin{figure}[htbp]
\centering
\resizebox{.92\linewidth}{!}{%
\begin{tikzpicture}[>=Latex,x=0.5pt,y=0.5pt]
\path[use as bounding box] (0,0) rectangle (960,360);
\path[draw=slate!40,line width=0.6pt,fill=white] (211,312) -- (44,107) -- (378,107) -- cycle;
\path[fill=mist] (211,312) -- (147.95,234.6) -- (274.05,234.6) -- cycle;
\path[draw=slate,line width=0.7pt] (44,107) -- (378,107);
\path[draw=terracotta,line width=1.1pt] (211,312) -- (378,107);
\path[draw=oxblue,line width=1.1pt] (211,312) -- (44,107);
\path[draw=ink,line width=1.1pt,dash pattern=on 3pt off 2.5pt] (147.95,234.6) -- (274.05,234.6);
\path[draw=white,line width=0.65pt,fill=ink] (211,312) circle[radius=2.9pt];
\path[draw=white,line width=0.65pt,fill=ink] (44,107) circle[radius=2.9pt];
\path[draw=white,line width=0.65pt,fill=ink] (378,107) circle[radius=2.9pt];
\path[draw=white,line width=0.65pt,fill=oxblue] (147.95,234.6) circle[radius=3.5pt];
\path[draw=terracotta,line width=1.25pt,fill=white] (274.05,234.6) circle[radius=3.2pt];

\path[draw=slate,line width=0.95pt,->] (395,203) -- (505,203);

\path[fill=mist] (524,110) -- (868.48,200.02) -- (892,110) -- cycle;
\path[draw=ink,line width=0.9pt] (524,110) arc[start angle=180,end angle=0,radius=92pt];
\path[draw=ink,line width=1pt] (524,110) -- (892,110);
\path[draw=slate,line width=0.85pt,dash pattern=on 2.5pt off 2pt] (708,110) -- (868.48,200.02);
\path[draw=oxblue,line width=1.35pt] (524,110) -- (868.48,200.02);
\path[draw=terracotta,line width=1.35pt] (868.48,200.02) -- (892,110);
\path[draw=ink,line width=0.8pt] (871.76,187.44) -- (859.19,184.15) -- (855.9,196.73);
\path[draw=ink,line width=0.9pt] (757,110) arc[start angle=0,end angle=29.29,radius=24.5pt];
\path[draw=white,line width=0.65pt,fill=ink] (708,110) circle[radius=2.1pt];
\path[draw=white,line width=0.65pt,fill=ink] (524,110) circle[radius=2.7pt];
\path[draw=white,line width=0.65pt,fill=oxblue] (868.48,200.02) circle[radius=2.9pt];
\path[draw=white,line width=0.65pt,fill=terracotta] (892,110) circle[radius=2.9pt];

\node[text=ink] at (211,342) {\scalebox{1.2}{$g_0$}};
\node[text=ink] at (30,81) {\scalebox{1.15}{$g_-$}};
\node[text=ink] at (392,81) {\scalebox{1.15}{$g_+$}};
\node[text=oxblue] at (126,248) {\scalebox{1.25}{$r$}};
\node[text=terracotta] at (296,248) {\scalebox{1.25}{$q$}};
\node[text=oxblue] at (211,173) {\scalebox{0.96}{$r=(1-\lambda)g_0+\lambda g_-$}};
\node[text=terracotta] at (211,139) {\scalebox{0.96}{$q=(1-\lambda)g_0+\lambda g_+$}};
\node[text=ink] at (450,232) {\scalebox{1.05}{$f\mapsto\sqrt{f}$}};
\node[text=ink] at (211,38) {\scalebox{1.1}{$\mathbb{E}_{X,W_j}D_{\mathrm{KL}}(g_X\Vert r)=I_j$}};
\node[text=ink] at (524,82) {\scalebox{1.1}{$-\sqrt{q}$}};
\node[text=terracotta] at (892,82) {\scalebox{1.1}{$\sqrt{q}$}};
\node[text=ink] at (708,83) {\scalebox{1.02}{$0$}};
\node[text=oxblue] at (896,223) {\scalebox{1.18}{$\sqrt{r}$}};
\node[text=ink] at (776,128) {\scalebox{1.08}{$\theta$}};
\node[text=ink] at (708,248) {\scalebox{1.1}{$\rho=\cos\theta$}};
\node[text=ink] at (708,38) {\scalebox{1.08}{$\|\sqrt{r}-\sqrt{q}\|_2\,\|\sqrt{r}+\sqrt{q}\|_2=2\sin\theta$}};
\end{tikzpicture}%
}
\caption{Two comparisons of the same mixture density $r = r_R(w,\cdot)$, illustrated for equal masses at $x-a, x$ with $w = x$ and $a = R = R_j$. The starting points $x-a, x, x+a$ produce the Gaussian components $g_-, g_0, g_+$, while $r$ and its translate $q$ share $\lambda = (1+e^{1/2})^{-1}$. Left: affine simplex showing the KL comparison against $g_X = g_{R_j, X}(W_j, \cdot)$. Right: unit vectors $\sqrt{r}$ and $\sqrt{q}$ in $L^2(\mathrm{d}v)$, where Thales' right triangle supplies the two Cauchy--Schwarz factors.}
\label{sine:fig:two-comparisons}
\end{figure}
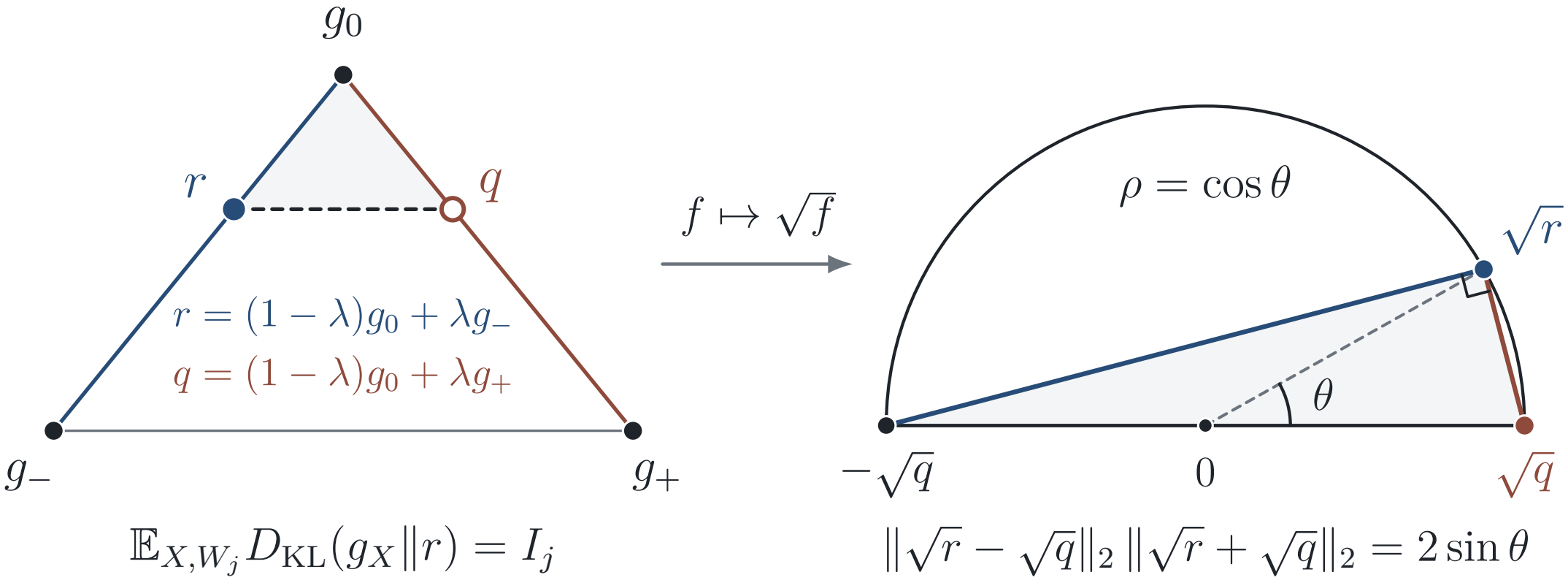

To pass across all scales $R_j$, introduce the geometric means of the original and shifted coefficient sequences,
\[
 H_R(w) = \sqrt{p_R(w) p_R(w-a)} \quad (R > 0), \qquad
 H_0(y) = \sqrt{P(y) P(y-a)} \quad (y \in \Z).
\]
Here $H_0$ is finitely supported on $\Z$, while $H_R$ is integrable on $\R$ and satisfies $\int_\R H_R(w)\dd w \le 1$ by Cauchy--Schwarz (as $p_R$ and $p_R(\cdot-a)$ are probability densities). Because the transition factor $\gamma_{\sigma_R}(w-v)$ appears identically in $r_R(w,v)$ and, since $(w-a)-(v-a)=w-v$, in $q_R(w,v) = r_R(w-a, v-a)$, substituting the quotients into $\rho_R(w) H_R(w)$ gives
\[
 \rho_R(w) H_R(w) = \int_\R \gamma_{\sigma_R}(w-v) \sqrt{p_{R/2}(v) p_{R/2}(v-a)}\dd v = (\gamma_{\sigma_R} * H_{R/2})(w).
\]
Together with $\rho_R(w) \le e^{-Z_R(w)}$, this shows that every step amplifies the convolution by $\exp(Z_R)$:
\begin{equation}\label{sine:eq:HR-step}
 H_R \ge e^{Z_R}(\gamma_{\sigma_R} * H_{R/2}).
\end{equation}

To keep all gains across scales without losing them inside nested convolutions, test \eqref{sine:eq:HR-step} against $\exp(V)$ for any bounded real function $V$. Since $\gamma_{\sigma_R}$ is even, Fubini's theorem and Jensen's inequality give
\[
 \int_\R H_R e^V \dd w
 \ge \int_\R H_{R/2}\bigl(\gamma_{\sigma_R} * e^{V+Z_R}\bigr)\dd v
 \ge \int_\R H_{R/2}\exp\bigl(\gamma_{\sigma_R} * (V + Z_R)\bigr)\dd v.
\]
Note that $0 \le Z_R \le 1/2$ everywhere. Starting at scale $R_J$ with $V_J \equiv 0$ and iterating backward via $V_{j-1} = \gamma_{\sigma_{R_j}} * (V_j + Z_{R_j})$ for $j = J, \ldots, 0$ keeps every $V_j$ bounded and produces
\[
 1 \ge \int_\R H_{R_J} e^{V_J}\dd w \ge \int_\R H_{1/2} e^{V_{-1}}\dd w.
\]
At the discrete base step $R_{-1} = 1/2$, Cauchy--Schwarz in the sum defining $p_{1/2}(w)$ and $p_{1/2}(w-a) = \sum_y P(y-a)\gamma_{1/2}(w-y)$ yields $H_{1/2}(w) \ge (\gamma_{1/2} * H_0)(w)$. One more application of Fubini and Jensen gives
\[
 1 \ge \sum_{y \in \Z} H_0(y) \exp\bigl((\gamma_{1/2} * V_{-1})(y)\bigr).
\]
By induction on $j$, the contribution of $Z_{R_j}$ to $\gamma_{1/2} * V_{-1}$ passes through Gaussian convolutions of total variance
\[
 \left(\frac{1}{2}\right)^2 + \sum_{k=0}^j \sigma_{R_k}^2
 = R_{-1}^2 + \sum_{k=0}^j (R_k^2 - R_{k-1}^2) = R_j^2,
\]
so $\gamma_{1/2} * V_{-1} = \sum_{j=0}^J \gamma_{R_j} * Z_{R_j}$. Finally, convexity of the square and symmetry of $\gamma_R$ imply
\[
 (\gamma_R * Z_R)(y)
 \ge \frac{1}{8}\left|\int_\R \gamma_R(w-y)\bigl(s_R(w) - s_R(w-a)\bigr)\dd w\right|^2
 = \frac{1}{8}|u_R(y) - u_R(y-a)|^2.
\]
Substituting this into the sum and reindexing $y = x + a$ gives \eqref{sine:eq:edge-energy}.
\end{proof}

Notice how both lemmas extract complementary information from the exact same transition factor $\gamma_{\sigma_R}(w-v)$ in $r_R(w,v)$: taking the logarithm of a ratio in Lemma~\ref{sine:lem:kl-fidelity} cancels $\gamma_{\sigma_R}$ and yields telescoping relative entropies, whereas taking the geometric mean in Lemma~\ref{sine:lem:edge-energy} retains $\gamma_{\sigma_R}$ as a convolution kernel that preserves squared edge changes across all scales.

\section{Scale-ordered directional testing}\label{sine:sec:scale-test}

We now assemble the observables $u_{R_j}$ across scales into a single bounded antisymmetric function $\Psi(x,y) = \Phi(d(x,y))$ that correctly reads the direction of typical edges $x \to x \pm a$.

For each $a \in A$, put $j(a) = \lceil \log_2 a \rceil \ge 0$, so that $a/R_{j(a)} \in (1/2, 1]$, and set $J = \max_{a \in A} j(a)$. Retain only the distinct indices in $\{j(a) : a \in A\}$, ordered from coarsest to finest as
\[
 j_1 > j_2 > \cdots > j_n.
\]
Notice that $1 \le n \le N$ even if $\max A$ (and hence $J$) is arbitrarily huge. For an edge $(x, y) \in \R^2$, write
\[
 d_i(x,y) = u_{R_{j_i}}(y) - u_{R_{j_i}}(x) \quad (1 \le i \le n),
 \qquad
 S_i(d) = \sum_{k < i} d_k^2,
\]
with the empty sum $S_1(d) = 0$. At the index $i$ with $j_i = j(a)$, we expect a change $d_i(x, x+\sigma a)$ of constant size matching the sign $\sigma$. Coarser scales $k < i$ are small by \eqref{sine:eq:uR-lip}, while finer scales $k > i$ can behave unpredictably.

\subsection{Backward recursion and tail contraction}

Simply summing the cubes $d_i^3$ would fail if a long tail of small finer-scale changes accumulated to overturn the main term. We therefore damp all finer scales exponentially in the preceding squared energy: for a parameter $\beta \ge 1$ to be chosen absolutely below, define
\begin{equation}\label{sine:eq:Phi-def}
 \Phi(d) = \sum_{i=1}^n d_i^3 e^{-\beta S_i(d)}, \qquad
 \Psi(x,y) = \Phi(d(x,y)).
\end{equation}
Omitting $d_i^2$ from the exponent of the $i$th term preserves the full weight at $i$ while shrinking every subsequent weight by $e^{-\beta d_i^2}$. Moreover, since $S_i(-d) = S_i(d)$, $\Phi$ is odd and hence $\Psi(y,x) = -\Psi(x,y)$.

To track the tail $k > i$ rigorously, write $\Phi(d) = F_1$ via the backward recurrence
\[
 F_{n+1} = 0, \qquad F_i = d_i^3 + e^{-\beta d_i^2} F_{i+1} \quad (1 \le i \le n).
\]
Since $|u_R| \le 1$, we have $|d_i| \le 2$ and $0 \le d_i^2 \le 4$. Concavity of $v \mapsto 1 - e^{-\beta v}$ on $[0, 4]$ implies $1 - e^{-\beta v} \ge \frac{1}{4}(1 - e^{-4\beta}) v$, whence for every $\beta \ge 1$ (since $8/(1-e^{-4}) < 8.15 < 9$),
\[
 |d_i|^3 \le 2 d_i^2 \le \frac{8}{1 - e^{-4\beta}}\bigl(1 - e^{-\beta d_i^2}\bigr)
 \le 9\bigl(1 - e^{-\beta d_i^2}\bigr).
\]
Consequently, the interval $[-9, 9]$ is invariant under each step $z \mapsto d_i^3 + e^{-\beta d_i^2} z$, proving $|F_i| \le 9$ for all $1 \le i \le n+1$ and in particular $|\Phi(d)| \le 9$.

\begin{figure}[htbp]
\centering
\resizebox{.92\linewidth}{!}{%
\begin{tikzpicture}[>=Latex,x=0.5pt,y=0.5pt]
\path[use as bounding box] (0,0) rectangle (960,364);
\path[fill=terracotta!8] (240,291) -- (720,291) -- (360,117) -- (120,117) -- cycle;
\path[fill=oxblue!8] (240,291) -- (720,291) -- (840,117) -- (600,117) -- cycle;

\path[draw=terracotta!65,line width=0.8pt] (240,291) -- (120,117);
\path[draw=terracotta!35,line width=0.4pt] (288,291) -- (144,117);
\path[draw=terracotta!35,line width=0.4pt] (336,291) -- (168,117);
\path[draw=terracotta!35,line width=0.4pt] (384,291) -- (192,117);
\path[draw=terracotta!35,line width=0.4pt] (432,291) -- (216,117);
\path[draw=terracotta!35,line width=0.4pt] (528,291) -- (264,117);
\path[draw=terracotta!35,line width=0.4pt] (576,291) -- (288,117);
\path[draw=terracotta!35,line width=0.4pt] (624,291) -- (312,117);
\path[draw=terracotta!35,line width=0.4pt] (672,291) -- (336,117);
\path[draw=terracotta!65,line width=0.8pt] (720,291) -- (360,117);
\path[draw=terracotta,line width=1.15pt,->] (474,287) -- (247,122);

\path[draw=oxblue!65,line width=0.8pt] (240,291) -- (600,117);
\path[draw=oxblue!35,line width=0.4pt] (288,291) -- (624,117);
\path[draw=oxblue!35,line width=0.4pt] (336,291) -- (648,117);
\path[draw=oxblue!35,line width=0.4pt] (384,291) -- (672,117);
\path[draw=oxblue!35,line width=0.4pt] (432,291) -- (696,117);
\path[draw=oxblue!35,line width=0.4pt] (528,291) -- (744,117);
\path[draw=oxblue!35,line width=0.4pt] (576,291) -- (768,117);
\path[draw=oxblue!35,line width=0.4pt] (624,291) -- (792,117);
\path[draw=oxblue!35,line width=0.4pt] (672,291) -- (816,117);
\path[draw=oxblue!65,line width=0.8pt] (720,291) -- (840,117);
\path[draw=oxblue,line width=1.15pt,->] (486,287) -- (713,122);

\path[draw=slate,line width=0.65pt,dash pattern=on 2.5pt off 3pt] (480,276) -- (480,95);
\path[draw=ink,line width=1.35pt] (240,291) -- (720,291);
\path[draw=white,line width=0.65pt,fill=ink] (240,291) circle[radius=2.8pt];
\path[draw=white,line width=0.65pt,fill=ink] (480,291) circle[radius=2.8pt];
\path[draw=white,line width=0.65pt,fill=ink] (720,291) circle[radius=2.8pt];

\path[draw=slate,line width=0.8pt] (54,117) -- (906,117);
\path[draw=ink,line width=0.9pt] (480,124) -- (480,110);

\path[draw=terracotta,line width=1.75pt] (120,117) -- (360,117);
\path[draw=terracotta,line width=1.15pt] (120,125) -- (120,109);
\path[draw=terracotta,line width=1.15pt] (360,125) -- (360,109);
\path[draw=white,line width=0.65pt,fill=terracotta] (240,117) circle[radius=3.2pt];

\path[draw=oxblue,line width=1.75pt] (600,117) -- (840,117);
\path[draw=oxblue,line width=1.15pt] (600,125) -- (600,109);
\path[draw=oxblue,line width=1.15pt] (840,125) -- (840,109);
\path[draw=white,line width=0.65pt,fill=oxblue] (720,117) circle[radius=3.2pt];

\node[text=ink] at (240,320) {\scalebox{1.1}{$-1$}};
\node[text=ink] at (720,320) {\scalebox{1.1}{$1$}};
\node[text=ink] at (480,331) {\scalebox{1.15}{$z = F_{i+1}/9 \in [-1,1]$}};
\node[text=ink] at (480,78) {\scalebox{1.12}{$0$}};
\node[text=terracotta] at (120,78) {\scalebox{1.1}{$-3/2$}};
\node[text=terracotta] at (360,78) {\scalebox{1.1}{$-1/2$}};
\node[text=terracotta] at (240,78) {\scalebox{1.1}{$-1$}};
\node[text=oxblue] at (600,78) {\scalebox{1.1}{$1/2$}};
\node[text=oxblue] at (840,78) {\scalebox{1.1}{$3/2$}};
\node[text=oxblue] at (720,78) {\scalebox{1.1}{$1$}};
\node[text=terracotta] at (87,230) {\scalebox{1.15}{$t<0$}};
\node[text=oxblue] at (873,230) {\scalebox{1.15}{$t>0$}};
\node[text=terracotta] at (87,190) {\scalebox{1.2}{$-1+\eta z$}};
\node[text=oxblue] at (873,190) {\scalebox{1.2}{$1+\eta z$}};
\node[text=ink] at (480,27) {\scalebox{1.12}{$F_i/|t|^3=\operatorname{sgn}(t)+\eta z,\qquad \eta=9e^{-\beta t^2}/|t|^3\le\tfrac12$}};
\end{tikzpicture}%
}
\caption{Tail contraction in the backward recurrence. For $|t| = |d_i| \ge c_1$, the entire tail enters through $z = F_{i+1}/9 \in [-1,1]$ and contracts into $[-1-\eta, -1+\eta]$ (when $t<0$) or $[1-\eta, 1+\eta]$ (when $t>0$). For $\eta \le 1/2$, the two target intervals remain separated by $(-1/2, 1/2)$, guaranteeing $\sgn(F_i) = \sgn(t)$ regardless of finer scales.}
\label{sine:fig:tail-contraction}
\end{figure}
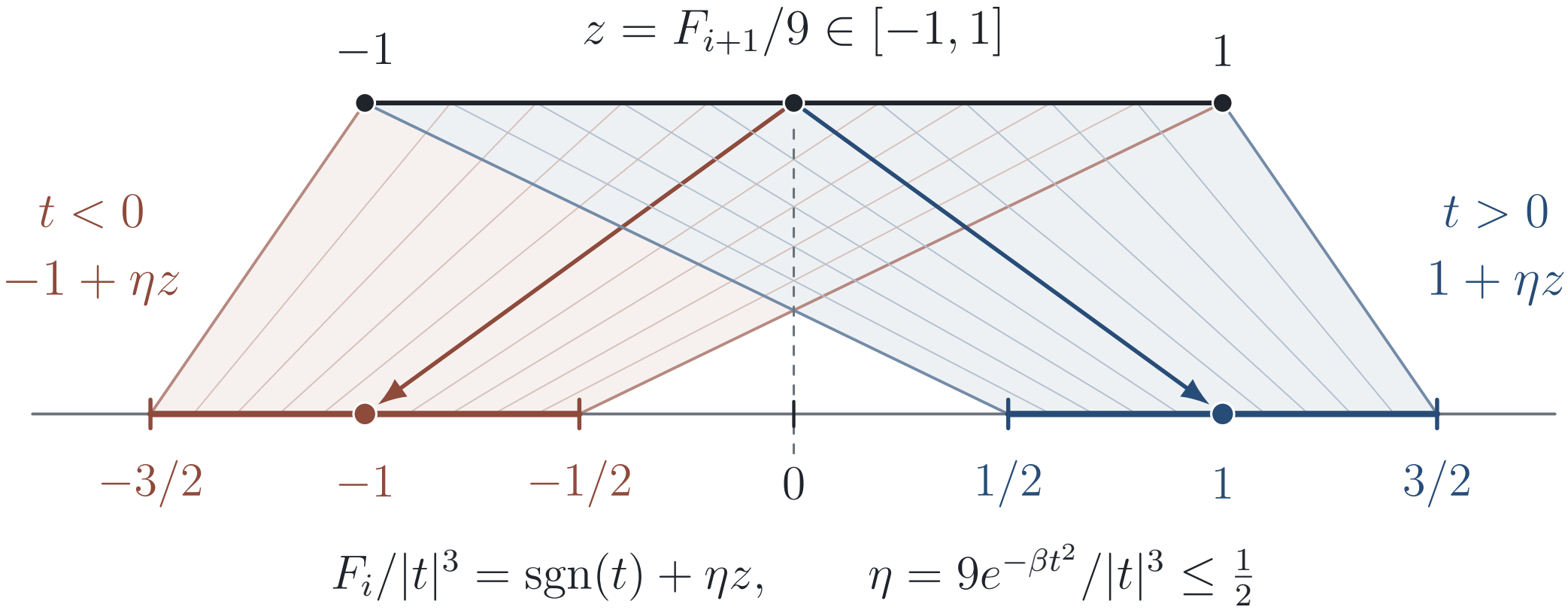

Suppose now that $t = d_i$ satisfies $|t| \ge c_1 > 0$, and fix $\beta \ge 1$ large enough that $9 e^{-\beta c_1^2} \le c_1^3/2$. Setting $z = F_{i+1}/9 \in [-1, 1]$ gives the normalized recurrence
\[
 \frac{F_i}{|t|^3} = \sgn(t) + \eta z, \qquad
 \eta = \frac{9 e^{-\beta t^2}}{|t|^3} \le \frac{9 e^{-\beta c_1^2}}{c_1^3} \le \frac{1}{2}.
\]
Thus $F_i$ shares the sign of $t$ and satisfies $|F_i| \ge |t|^3/2$ simultaneously for every tail $F_{i+1} \in [-9, 9]$ (Figure~\ref{sine:fig:tail-contraction}).

\subsection{Exceptional starting points and dyadic concentration}

Combining the backward contraction for finer scales with Lemma~\ref{sine:lem:kl-fidelity} and \eqref{sine:eq:uR-lip} for coarser scales shows that $\Phi(d(x, x+\sigma a))$ reads both directions simultaneously on almost all pairs $(x,a)$. Notice that the dyadic concentration $D(A)$ enters exclusively at this step, when counting how many frequencies $a \in A$ share a given coarse scale.

\begin{lemma}\label{sine:lem:direction}
There exist absolute constants $\beta \ge 1$, $c_0 > 0$, and $C_0 > 0$ with the following property. Let $x \sim P$ and let $a \in A$ be independent and uniform. Outside an exceptional set of pairs $(x,a)$ of probability at most $C_0 D H(P)/N$, both signs $\sigma = \pm 1$ satisfy
\begin{equation}\label{sine:eq:direction}
 \sigma \Phi\bigl(d(x, x + \sigma a)\bigr) \ge c_0.
\end{equation}
Here $d(x, x+\sigma a)$ is defined by evaluating $u_{R_{j_i}}$ on $\Z$, even when $x+\sigma a$ lies outside $E$.
\end{lemma}

\begin{proof}
Fix $a \in A$, put $j = j(a) = \lceil\log_2 a\rceil$, and let $i \in \{1,\ldots,n\}$ satisfy $j_i = j$. Set $v = a/R_j \in (1/2, 1]$. For $\sigma \in \{+1, -1\}$, because $m(0) = 0$ and $m$ is odd,
\[
 |\sigma d_i(x, x+\sigma a) - m(v)|
 = |u_{R_j}(x+\sigma v R_j) - m(\sigma v) - (u_{R_j}(x) - m(0))|
 \le 2 e_j(x).
\]
Fix $c_1 = m(1/2)/2 > 0$. Whenever $e_j(x) \le c_1/2$, monotonicity of $m$ on $[0,1]$ yields $\sigma d_i(x, x+\sigma a) \ge m(v) - c_1 \ge m(1/2) - c_1 = c_1$. Moreover, for every $k < i$, we have $j_k \ge j + (i-k)$ and $R_{j_k} \ge 2^{i-k} R_j \ge 2^{i-k} a$, so \eqref{sine:eq:uR-lip} (using $\sqrt{2/\pi} < 1$) gives $|d_k| \le 2^{-(i-k)}$. Hence
\[
 S_i(d) = \sum_{k<i} d_k^2 \le \sum_{\ell \ge 1} 4^{-\ell} = \frac{1}{3}.
\]

Choose $\beta \ge 1$ large enough that $9 e^{-\beta c_1^2} \le c_1^3/2$. Applying the backward recurrence separately for $\sigma = \pm 1$, we decompose
\[
 \sigma \Phi(d) = \sum_{k < i} \sigma d_k^3 e^{-\beta S_k} + e^{-\beta S_i} \sigma F_i.
\]
When $e_j(x) \le c_1/2$, the last term satisfies $e^{-\beta S_i}\sigma F_i \ge e^{-\beta/3} c_1^3/2 =: b_0 > 0$.

To control the earlier terms $k < i$ (where $j_k = j + \ell$ with $\ell \ge 1$), fix an integer $K \ge 1$ such that $\sum_{\ell > K} 2^{-3\ell} < b_0/2$. By \eqref{sine:eq:uR-lip}, all terms with $j_k > j+K$ contribute at most $\sum_{\ell > K} 2^{-3\ell} < b_0/2$ in absolute value. For the finitely many indices $1 \le \ell \le K$ with $j + \ell \le J$, notice that $a/R_{j+\ell} = 2^{-\ell} v \in (2^{-K-1}, 1]$. Pick an absolute constant $\epsilon_0$ with
\[
 0 < \epsilon_0 < \min\!\left\{\frac{c_1}{2},\ \frac{m(2^{-K-1})}{3}\right\}.
\]
If $e_{j+\ell}(x) \le \epsilon_0$ for every $0 \le \ell \le K$ with $j+\ell \le J$, then for each retained $k < i$ with $j_k = j+\ell \le j+K$ we have $\sigma d_k \ge m(2^{-K-1}) - 2\epsilon_0 > 0$, so every such term $\sigma d_k^3 e^{-\beta S_k}$ is positive. Dropping those positive terms gives $\sigma \Phi(d) \ge b_0 - b_0/2 = b_0/2 =: c_0$, proving \eqref{sine:eq:direction} simultaneously for both signs $\sigma = \pm 1$.

Finally, for each $r \in \{0, \ldots, J\}$ and each $\ell \in \{0, \ldots, K\}$, how many $a \in A$ satisfy $j(a) = r - \ell$? If $r - \ell < 0$ there are none; if $r - \ell = 0$ then $a = 1$ (at most $1 \le D$ frequencies); if $r - \ell \ge 1$ then $2^{r-\ell-1} < a \le 2^{r-\ell}$, so $a \in [2^{r-\ell-1}, 2^{r-\ell}]$ gives at most $D$ frequencies by definition of $D$. By the union bound, Markov's inequality, and Lemma~\ref{sine:lem:kl-fidelity}, the exceptional probability is at most
\[
 \sum_{r=0}^J \Prob\bigl(e_r(X) > \epsilon_0\bigr) \frac{(K+1)D}{N}
 \le \frac{D(K+1)}{N \epsilon_0^2} \sum_{r=0}^J \E\bigl[e_r(X)^2\bigr]
 \le 2e \frac{(K+1)}{\epsilon_0^2}\,\frac{D H(P)}{N}. \qedhere
\]
\end{proof}

\section{Separable approximation on a Euclidean ball}\label{sine:sec:approx}

Although $|\Phi(d)| \le 9$ everywhere, its nonlinear coupling between coordinates prevents a direct bound on its kernel cost in \eqref{sine:eq:cost-bound}. Expanding $\Phi$ term by term across all $n \le N$ indices would lose a factor $n$. In this section we replace $\Phi(d(x,y))$ by a real kernel $\widetilde\Phi(x,y)$ whose cost on all of $E \times E$ is $N^{o(1)}$, while matching $\Phi(d(x,y))$ uniformly to within $o(1)$ on the Euclidean ball $\sum_{i=1}^n d_i^2 \le R := 64L$. Outside that ball, Lemma~\ref{sine:lem:edge-energy} will absorb the discrepancy. Note that $R = 64L$ here is a radius parameter independent of the dyadic Gaussian scales $R_j$.

\begin{lemma}\label{sine:lem:ordered-approx}
Fix $\beta \ge 1$. There exists a constant $C = C(\beta) > 0$ and a sequence $\epsilon_N \to 0$ (depending only on $N$ and $\beta$) such that the following holds. Let $E$ be a finite set, let $1 \le n \le N$, let $u \colon E \to [-1, 1]^n$ be any map, and write $d = u(y) - u(x)$. For $L = \log(2N)$ sufficiently large and $R = 64L$, there exists a real kernel $\widetilde\Phi \colon E \times E \to \R$ of cost at most
\[
 B_N = \exp\!\left(C \sqrt{L}\,[\log(2+L)]^{3/2}\right)
\]
such that $|\widetilde\Phi(x,y) - \Phi(d)| \le \epsilon_N$ for every pair $(x,y) \in E \times E$ with $\sum_{i=1}^n d_i^2 \le R$.
\end{lemma}

\begin{proof}
We construct $\widetilde\Phi$ in three steps: approximating $e^{-\beta S_i}$ by a Chebyshev polynomial of degree $O(\sqrt{R\log R})$, decoupling the order constraint $k < i$ via finite Fourier analysis on $\Z/(2n)\Z$, and realizing each resulting power sum as a bounded smooth periodic function of a single subgaussian random projection.

\medskip
\noindent\textbf{Step 1: Polynomial approximation in the preceding energy.}
Let $\Lambda = \sum_{m=1}^{\mathcal{M}} \xi_m$, where $(\xi_m)_{m \ge 1}$ are independent fair signs $\pm 1$ and $\mathcal{M} \sim \mathrm{Poisson}(\beta R/2)$ is independent of $(\xi_m)$. For $0 \le t \le R$, choose $\theta \in [0, \pi]$ with $\cos\theta = 1 - 2t/R$. Conditioning on $\mathcal{M}$ gives $\E[\cos(\Lambda\theta) \mid \mathcal{M}] = (\cos\theta)^{\mathcal{M}}$, and averaging over $\mathcal{M}$ produces the exact identity
\[
 e^{-\beta t} = \E[\cos(\Lambda\theta)] = \E\bigl[T_{|\Lambda|}(1 - 2t/R)\bigr],
\]
where $T_k$ is the $k$th Chebyshev polynomial of the first kind. For $|s| \le 1$, $\cosh s - 1 \le s^2$, so the moment generating function satisfies $\E[e^{s\Lambda}] = \exp\bigl((\beta R/2)(\cosh s - 1)\bigr) \le \exp(C_\beta R s^2)$ with $C_\beta = \beta/2$. Choose $C'_\beta > 0$ with $(C'_\beta)^2 / (4C_\beta) \ge 5$, set $m_0 = \lceil C'_\beta \sqrt{R\log R}\rceil$, and define the truncated polynomial
\[
 P_0(t) = \E\bigl[T_{|\Lambda|}(1 - 2t/R)\,\one_{\{|\Lambda| \le m_0\}}\bigr] = \sum_{r=0}^{m_0} c_r t^r.
\]
For $R$ sufficiently large (so that $s := m_0/(2C_\beta R) \le 1$), symmetry and the exponential Markov inequality yield
\[
 \sup_{0 \le t \le R} |e^{-\beta t} - P_0(t)|
 \le \Prob(|\Lambda| > m_0)
 \le 2 e^{-s m_0} \E[e^{s\Lambda}]
 \le 2\exp\!\left(-\frac{m_0^2}{4C_\beta R}\right) \le R^{-4}.
\]
In the monomial basis, $1 - 2t/R$ has coefficient $\ell^1$-norm $1 + 2/R \le 3$ (for $R \ge 1$). From the Chebyshev recurrence $T_{k+1}(q) = 2q T_k(q) - T_{k-1}(q)$, induction shows that $T_k(1 - 2t/R)$ has coefficient $\ell^1$-norm at most $7^k$ (since $6\cdot 7^k + 7^{k-1} < 7^{k+1}$), and hence $\sum_{r=0}^{m_0} |c_r| \le 7^{m_0}$. Because $|d_i| \le 2$, on the ball $\sum_i d_i^2 \le R$ we have $\sum_i |d_i|^3 \le 2\sum_i d_i^2 \le 2R$, so replacing $e^{-\beta S_i}$ by $P_0(S_i)$ in \eqref{sine:eq:Phi-def} alters $\Phi(d)$ by at most $2R^{-3}$.

\medskip
\noindent\textbf{Step 2: Separating the order constraint.}
On the cyclic group $\Z/(2n)\Z$, expand the indicator of $\{1, \ldots, n-1\}$ in its normalized Fourier series:
\begin{equation}\label{sine:eq:order-fourier}
 \one_{k < i} = \sum_{\ell=0}^{2n-1} b_\ell\,\chi_\ell(i)\overline{\chi_\ell(k)}
 \qquad (1 \le i, k \le n),
\end{equation}
where $\chi_\ell(k) = e(\ell k/(2n))$. Because $|i-k| \le n-1$, the difference $i-k$ misses the antipodal residue $n \bmod 2n$ and has no wrap-around ambiguity (Figure~\ref{sine:fig:order-circle}). If $n = 1$ then $b_0 = b_1 = 0$; for $n \ge 2$, the geometric series gives $b_0 = (n-1)/(2n)$ and $|b_\ell| \le \bigl(2n\sin(\pi\ell/(2n))\bigr)^{-1} \le 1/(2\min(\ell, 2n-\ell))$ for $1 \le \ell \le 2n-1$, whence $\sum_{\ell=0}^{2n-1} |b_\ell| \le C\log(2n)$.

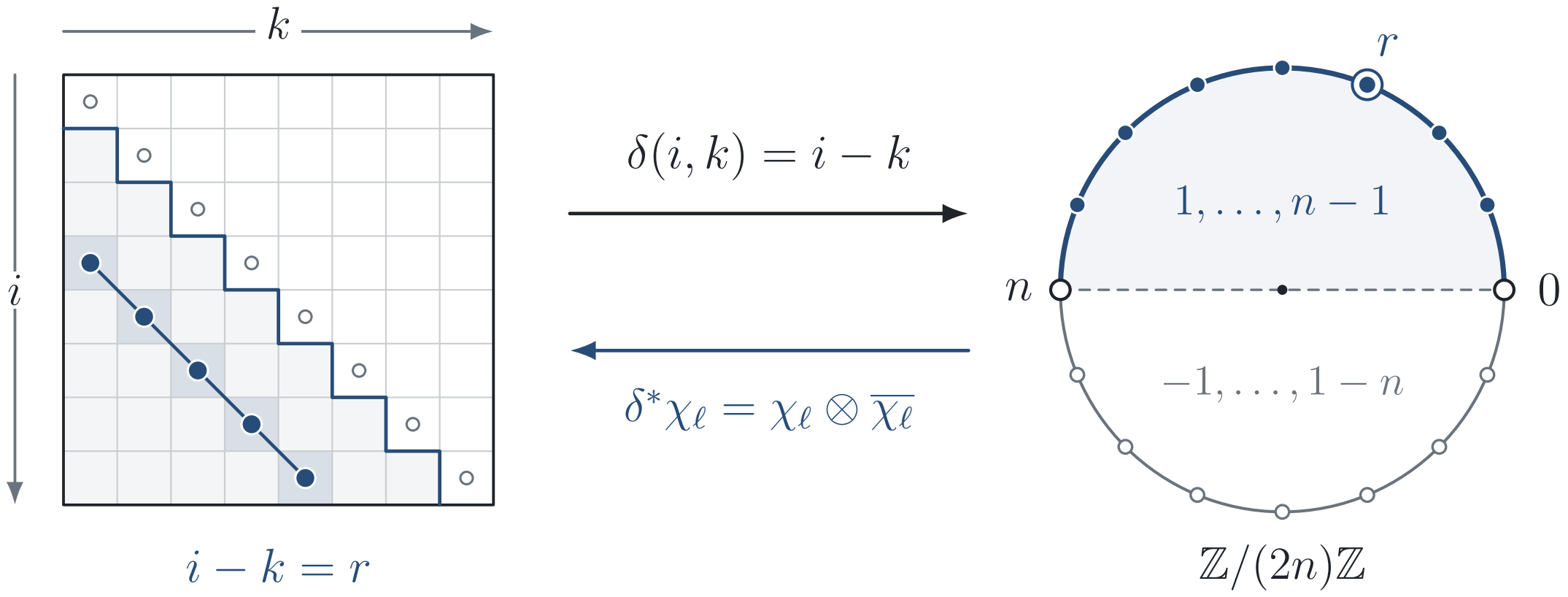
\begin{figure}[htbp]
\centering
\resizebox{.92\linewidth}{!}{%
\begin{tikzpicture}[>=Latex,x=0.5pt,y=0.5pt]
\path[use as bounding box] (0,0) rectangle (960,368);
\path[fill=white] (64,312) -- (95,312) -- (95,281) -- (64,281) -- cycle;
\path[fill=mist] (64,281) -- (95,281) -- (95,64) -- (64,64) -- cycle;
\path[fill=mist] (95,250) -- (126,250) -- (126,64) -- (95,64) -- cycle;
\path[fill=mist] (126,219) -- (157,219) -- (157,64) -- (126,64) -- cycle;
\path[fill=mist] (157,188) -- (188,188) -- (188,64) -- (157,64) -- cycle;
\path[fill=mist] (188,157) -- (219,157) -- (219,64) -- (188,64) -- cycle;
\path[fill=mist] (219,126) -- (250,126) -- (250,64) -- (219,64) -- cycle;
\path[fill=mist] (250,95) -- (281,95) -- (281,64) -- (250,64) -- cycle;

\path[fill=oxblue!18] (64,219) -- (95,219) -- (95,188) -- (64,188) -- cycle;
\path[fill=oxblue!18] (95,188) -- (126,188) -- (126,157) -- (95,157) -- cycle;
\path[fill=oxblue!18] (126,157) -- (157,157) -- (157,126) -- (126,126) -- cycle;
\path[fill=oxblue!18] (157,126) -- (188,126) -- (188,95) -- (157,95) -- cycle;
\path[fill=oxblue!18] (188,95) -- (219,95) -- (219,64) -- (188,64) -- cycle;

\foreach \x in {95,126,157,188,219,250,281} {
  \path[draw=slate!35,line width=0.45pt] (\x,312) -- (\x,64);
}
\foreach \y in {281,250,219,188,157,126,95} {
  \path[draw=slate!35,line width=0.45pt] (64,\y) -- (312,\y);
}
\path[draw=ink,line width=0.8pt] (64,312) rectangle (312,64);

\foreach \t in {0,...,7} {
  \path[draw=slate,line width=0.65pt,fill=white] ({79.5+31*\t},{296.5-31*\t}) circle[radius=1.8pt];
}

\path[draw=oxblue,line width=1pt]
  (64,281) -- (95,281) -- (95,250) -- (126,250) -- (126,219) -- (157,219) --
  (157,188) -- (188,188) -- (188,157) -- (219,157) -- (219,126) -- (250,126) --
  (250,95) -- (281,95) -- (281,64);

\path[draw=oxblue,line width=0.95pt] (79.5,203.5) -- (203.5,79.5);
\foreach \t in {0,...,4} {
  \path[draw=white,line width=0.65pt,fill=oxblue] ({79.5+31*\t},{203.5-31*\t}) circle[radius=2.9pt];
}

\path[draw=slate,line width=0.8pt,->] (64,337) -- (312,337);
\path[draw=slate,line width=0.8pt,->] (36,312) -- (36,64);

\path[fill=oxblue!6] (895,188) arc[start angle=0,end angle=180,radius=64pt] -- cycle;
\path[draw=slate,line width=0.7pt,dash pattern=on 3pt off 2.5pt] (639,188) -- (895,188);
\path[draw=oxblue,line width=1.5pt] (895,188) arc[start angle=0,end angle=180,radius=64pt];
\path[draw=slate,line width=0.85pt] (895,188) arc[start angle=0,end angle=-180,radius=64pt];

\path[draw=ink,line width=0.9pt,fill=white] (895,188) circle[radius=2.8pt];
\path[draw=ink,line width=0.9pt,fill=white] (639,188) circle[radius=2.8pt];
\path[fill=ink] (767,188) circle[radius=1.45pt];
\foreach \ang in {22.5,45,90,112.5,135,157.5} {
  \path[draw=white,line width=0.65pt,fill=oxblue] ({767+128*cos(\ang)},{188+128*sin(\ang)}) circle[radius=2.4pt];
}
\path[draw=oxblue,line width=0.85pt,fill=white] (815.98,306.26) circle[radius=4.3pt];
\path[fill=oxblue] (815.98,306.26) circle[radius=2.3pt];
\foreach \ang in {-22.5,-45,-67.5,-90,-112.5,-135,-157.5} {
  \path[draw=slate,line width=0.7pt,fill=white] ({767+128*cos(\ang)},{188+128*sin(\ang)}) circle[radius=1.95pt];
}

\path[draw=ink,line width=1pt,->] (356,232) -- (586,232);
\path[draw=oxblue,line width=1pt,->] (586,153) -- (356,153);

\node[fill=white,inner xsep=3pt,inner ysep=1pt,text=ink] at (188,342) {\scalebox{1.1}{$k$}};
\node[fill=white,inner xsep=3pt,inner ysep=1pt,text=ink] at (36,188) {\scalebox{1.1}{$i$}};
\node[text=oxblue] at (188,28) {\scalebox{1.15}{$i-k=r$}};
\node[text=oxblue] at (828,329) {\scalebox{1.18}{$r$}};
\node[text=ink] at (921,188) {\scalebox{1.15}{$0$}};
\node[text=ink] at (615,188) {\scalebox{1.15}{$n$}};
\node[text=oxblue] at (767,237) {\scalebox{1.05}{$1,\ldots,n-1$}};
\node[text=slate] at (767,133) {\scalebox{1.02}{$-1,\ldots,1-n$}};
\node[text=ink] at (767,28) {\scalebox{1.1}{$\mathbb{Z}/(2n)\mathbb{Z}$}};
\node[text=ink] at (471,265) {\scalebox{1.15}{$\delta(i,k)=i-k$}};
\node[text=oxblue] at (471,119) {\scalebox{1.12}{$\delta^*\chi_\ell=\chi_\ell\otimes\overline{\chi_\ell}$}};
\end{tikzpicture}%
}
\caption{Separating the order relation $k < i$ via $\delta(i,k) = i-k \bmod 2n$. The lower triangle $\{1 \le k < i \le n\}$ pulls back from the open upper semicircle $\{1, \ldots, n-1\} \subset \Z/(2n)\Z$, with each diagonal $i-k = r$ mapping to one residue $r$. Pulling back characters separates the variables $i$ and $k$.}
\label{sine:fig:order-circle}
\end{figure}

For each $0 \le r \le m_0$, expanding every factor of $S_i(d)^r = \bigl(\sum_{k=1}^n \one_{k<i} d_k^2\bigr)^r$ via \eqref{sine:eq:order-fourier} expresses $\sum_{i=1}^n d_i^3 S_i(d)^r$ as a linear combination of separated products
\begin{equation}\label{sine:eq:factorized-prod}
 \left(\sum_{i=1}^n \theta_i d_i^3\right)
 \prod_{v=1}^r \left(\sum_{k=1}^n \lambda_{v,k} d_k^2\right),
\end{equation}
where all weights satisfy $|\theta_i|, |\lambda_{v,k}| \le 1$ (namely $\theta_i = \prod_{v=1}^r \chi_{\ell_v}(i)$ and $\lambda_{v,k} = \overline{\chi_{\ell_v}(k)}$), and the sum of absolute coefficients in this linear combination is at most $(C\log(2n))^r$.

\medskip
\noindent\textbf{Step 3: Realizing each factor by bounded periodic functions.}
Consider a generic factor $\sum_{k=1}^n w_k d_k^q$ with $q \in \{2, 3\}$ and $|w_k| \le 1$. Splitting real and imaginary parts into positive and negative parts reduces to the case $w_k \in [0, 1]$ at a factor of at most $4$ in both cost and error. Choose independent centered real random variables $\zeta_1, \ldots, \zeta_n$ (independent of $x$ and $y$) bounded by $|\zeta_k| \le 2$ and satisfying $\E[\zeta_k^q] = w_k$: for $q = 2$, let $\zeta_k = \pm \sqrt{w_k}$ each with probability $1/2$; for $q = 3$, let $\zeta_k = (w_k/2)^{1/3}\eta_k$, where $\eta_k$ takes values $-1$ and $2$ with probabilities $2/3$ and $1/3$ (so $\E[\eta_k] = 0$, $\E[\eta_k^3] = 2$, and $|\zeta_k| \le 2^{2/3} < 2$). Writing $Z_d = \sum_{k=1}^n \zeta_k d_k$, independence and $\E[\zeta_k] = 0$ remove all cross terms and give
\[
 \E[Z_d^q] = \sum_{k=1}^n w_k d_k^q.
\]
Here it is essential that $q = 3$ in \eqref{sine:eq:Phi-def}: a centered linear combination has vanishing first moment, whereas a third moment survives while still canceling cross terms.

For any centered variable $Y$ with $|Y| \le 2$, convexity of $y \mapsto e^{sy}$ bounds $\E[e^{sY}] \le \cosh(2s) \le e^{2s^2}$ for all $s \in \R$. Multiplying across $k = 1, \ldots, n$, for every fixed pair $(x,y)$ on the ball $\sum_k d_k^2 \le R$ we have $\E[e^{s Z_d}] \le e^{2s^2 R}$, so setting $s = t/(4R)$ and applying Markov's inequality yields $\Prob(|Z_d| > t) \le 2\exp(-t^2/(8R))$ for all $t > 0$.

Fix a smooth $4$-periodic function $\psi_q \colon \R \to \R$ satisfying $\psi_q(s) = s^q$ for $|s| \le 1$ and $|\psi_q(s)| \le 2^q \le 8$ everywhere (obtained by multiplying $s^q$ by a smooth cutoff in $(-2, 2)$ before $4$-periodizing). Since $\psi_q$ is smooth and $4$-periodic, its Fourier series $\psi_q(s) = \sum_{m \in \Z} \hat\psi_{q,m} e^{2\pi i m s/4}$ satisfies $\sum_{m \in \Z} |\hat\psi_{q,m}| \le C_0$ for an absolute constant $C_0$. Put $U = R^2$ and define the approximating kernel on all of $E \times E$ by
\[
 T_q(x, y) := \E_\zeta\bigl[U^q \psi_q(Z_d / U)\bigr].
\]
For every Fourier mode $m$ and realization $\zeta$, the factor
\[
 \exp\!\left(\frac{i \pi m}{2U} Z_d\right)
 = \exp\!\left(-\frac{i\pi m}{2U}\sum_{k=1}^n \zeta_k u_k(x)\right)
   \exp\!\left(\frac{i\pi m}{2U}\sum_{k=1}^n \zeta_k u_k(y)\right)
\]
has cost $1$ on $E \times E$. Because $\zeta$ is governed by a probability measure independent of $(x,y)$, averaging over $\zeta$ does not inflate the total variation, so $T_q$ has cost at most $C_0 U^q$ everywhere on $E \times E$. Meanwhile, for $(x,y)$ on the ball $\sum_k d_k^2 \le R$, $Z_d^q$ and $U^q \psi_q(Z_d/U)$ agree on $|Z_d| \le U$, so
\begin{align*}
 \bigl|\E[Z_d^q] - T_q(x, y)\bigr|
 &\le \E\bigl[(|Z_d|^q + 8 U^q)\,\one_{\{|Z_d| > U\}}\bigr] \\
 &= 9 U^q \Prob(|Z_d| > U) + \int_U^\infty q t^{q-1} \Prob(|Z_d| > t)\dd t
 \le C_1 U^q e^{-U^2/(8R)} \le C_1 e^{-R^3/16}
\end{align*}
for $R$ sufficiently large, since $U^2/(8R) = R^3/8$.

\medskip
\noindent\textbf{Combining the bounds.}
Let $\widetilde\Phi$ be the real part of the kernel obtained by substituting $T_q$ (for $q = 2, 3$, after four-way splitting) for each factor in \eqref{sine:eq:factorized-prod}, summing over the Fourier expansion \eqref{sine:eq:order-fourier}, and inserting into $P_0$. On the ball $\sum_i d_i^2 \le R$, each original factor in \eqref{sine:eq:factorized-prod} has magnitude at most $\sum_k |d_k|^q \le 2R$. By telescoping a product of $r+1$ factors ($r \le m_0$), each product \eqref{sine:eq:factorized-prod} is approximated within $(r+1)(3R)^r \cdot 4C_1 e^{-R^3/16}$ (for $R$ large enough that the error per factor is $\le R$). Summing over all $0 \le r \le m_0$ and all tuples $(\ell_1,\ldots,\ell_r)$ using $\log(2n) \le L < R$, the total approximation error on the ball is bounded by
\begin{multline*}
 2R^{-3} + 7^{m_0}(m_0+1)\bigl(3 C R\log(2n)\bigr)^{m_0} \cdot 4C_1 e^{-R^3/16} \\
 \le 2R^{-3} + \exp\!\left(O\bigl((m_0+1)\log R\bigr) - \frac{R^3}{16}\right)
 =: \epsilon_N.
\end{multline*}
Since $R = 64L$ and $m_0 \asymp_\beta \sqrt{R\log R}$, we have $m_0\log R = o(R^3)$, so $\epsilon_N \to 0$ as $N \to \infty$ uniformly in $E$, $n$, and $u$. Finally, using $\sum_{r=0}^{m_0} x^r \le (1+x)^{m_0}$ for $x \ge 0$ and $U = R^2$, the total cost of $\widetilde\Phi$ on $E \times E$ is at most
\begin{align*}
 7^{m_0} (4 C_0 U^3) \sum_{r=0}^{m_0} \bigl(4 C C_0 U^2 \log(2n)\bigr)^r
 &\le 7^{m_0} (4 C_0 U^3)\bigl(1 + 4 C C_0 U^2 \log(2n)\bigr)^{m_0} \\
 &\le \exp\!\left(O_\beta\bigl((m_0+1)\log R\bigr)\right) \le B_N,
\end{align*}
since $(m_0+1)\log R \ll_\beta \sqrt{L}\,[\log(2+L)]^{3/2}$. Taking the real part preserves both the cost bound and the approximation error because $\Phi(d)$ is real.
\end{proof}

\section{Proof of Theorem~\ref{sine:thm:main} and parameter balances}\label{sine:sec:proof}

We now assemble the ingredients from Sections~\ref{sine:sec:setup}--\ref{sine:sec:approx} to prove Theorem~\ref{sine:thm:main} (which together with \eqref{sine:eq:dyadic-M} immediately implies Theorem~\ref{sine:thm:msin}). Notice the order in which errors are charged: we first bound misdirected edges under the bounded test $\Phi$ using the capped weight $W \le \sqrt{p}\,P(x)$, and only afterward pass from $\Phi$ to the high-cost separable kernel $\widetilde\Phi$ using Lemma~\ref{sine:lem:edge-energy} outside the Euclidean ball.

\begin{proof}[Proof of Theorem~\ref{sine:thm:main}]
Assume first that $N$ is sufficiently large (in particular $N \ge 2$ and $L = \log(2N)$ satisfies the threshold of Lemma~\ref{sine:lem:ordered-approx}). Let $\beta \ge 1$, $c_0 > 0$, and $C_0 > 0$ be the absolute constants from Lemma~\ref{sine:lem:direction}, and let $P$ be the subset-sum law of Section~\ref{sine:sec:setup} with parameter $p \in [N^{-2}, 1/2]$ to be chosen at the end.

First evaluate the antisymmetric operator $T$ against the capped weight $W$ and the unapproximated bounded test $\Phi(d(x,y))$ from \eqref{sine:eq:Phi-def}:
\[
 \mathcal{I} = \sum_{x, y \in E} T(x,y) W(x,y) \Phi\bigl(d(x,y)\bigr).
\]
Since $W(x,y) = 0$ whenever $(x,y) \notin E \times E$, expanding $T(x,y) = \one_A(y-x) - \one_A(x-y)$ rewrites $\mathcal{I}$ as
\[
 \mathcal{I} = \sum_{a \in A}\sum_{x \in \Z} \Bigl(W(x, x+a)\Phi\bigl(d(x, x+a)\bigr) - W(x, x-a)\Phi\bigl(d(x, x-a)\bigr)\Bigr).
\]
For every pair $(x, a) \in \Z \times A$ outside the exceptional set $\mathcal{E}$ of Lemma~\ref{sine:lem:direction}, both $\Phi(d(x,x+a)) \ge c_0$ and $-\Phi(d(x,x-a)) \ge c_0$ hold simultaneously (even if $x\pm a \notin E$, in which case the corresponding $W$ term is zero anyway). Since $W \ge 0$, every nonexceptional pair contributes at least $c_0 W(x, x+a)$. On an exceptional pair $(x, a) \in \mathcal{E}$, using $|\Phi| \le 9$ and $W(x,y) \le \sqrt{p}\,P(x)$ from \eqref{sine:eq:W-bounds}, the summand is at least $-18\sqrt{p}\,P(x) \ge c_0 W(x, x+a) - (18+c_0)\sqrt{p}\,P(x)$. Summing over $(x, a) \in E \times A$ and applying \eqref{sine:eq:W-bounds} together with $\Prob_{(x,a)}(\mathcal{E}) \le C_0 D H(P)/N$ yields
\begin{equation}\label{sine:eq:I-lower}
 \mathcal{I} \ge c_0 N\sqrt{p}(1-p) - (18+c_0) C_0 \sqrt{p}\,D H(P)
 = N\sqrt{p}\left(c_0(1-p) - C_2\frac{D H(P)}{N}\right),
\end{equation}
where $C_2 = (18+c_0)C_0$. Because the edge weight was capped before expanding $\Phi$, no factor $B_N$ enters the penalty for exceptional edges.

Next, let $R = 64L$ and let $\widetilde\Phi$ be the kernel supplied by Lemma~\ref{sine:lem:ordered-approx} applied to the map $u(x) = (u_{R_{j_1}}(x), \ldots, u_{R_{j_n}}(x)) \in [-1, 1]^n$, so that $\widetilde\Phi$ has cost at most $B_N = \exp(C\sqrt{L}[\log(2+L)]^{3/2})$ on $E \times E$ and $|\widetilde\Phi(x,y) - \Phi(d(x,y))| \le \epsilon_N = o(1)$ whenever $\sum_{i=1}^n d_i(x,y)^2 \le R$. Put
\[
 \widetilde{\mathcal{I}} = \sum_{x, y \in E} T(x,y) f(x) f(y) G(x,y)\widetilde\Phi(x,y)
 = \sum_{x, y \in E} T(x,y) W(x,y) \widetilde\Phi(x,y).
\]
We split $|\mathcal{I} - \widetilde{\mathcal{I}}|$ into edges inside and outside the Euclidean ball $\sum_i d_i^2 \le R$:
\begin{itemize}[leftmargin=1.6em]
\item On edges $(x, x+\sigma a) \in E \times E$ ($a \in A$, $\sigma \in \{\pm 1\}$) with $\sum_{i=1}^n d_i(x, x+\sigma a)^2 \le R$, \eqref{sine:eq:W-bounds} gives $\sum_{x \in E} W(x, x+\sigma a) \le \sqrt{p}$. Summing over $a \in A$ and $\sigma = \pm 1$, the approximation error contributes at most $2N\sqrt{p}\,\epsilon_N$.
\item On edges $(x, x+\sigma a) \in E \times E$ with $\sum_{i=1}^n d_i(x, x+\sigma a)^2 > R$, we use $W(x,y) \le f(x)f(y)$ and $|\Phi - \widetilde\Phi| \le 9 + B_N$ (since $|\widetilde\Phi| \le B_N$ everywhere on $E \times E$). Because $\{j_1,\ldots,j_n\} \subset \{0,\ldots,J\}$ and $d_i(x, x-a) = -d_i(x-a, x)$, Lemma~\ref{sine:lem:edge-energy} (reindexing $x' = x-a$ for $\sigma = -1$) bounds the total edge weight outside the ball for each fixed $a \in A$ and $\sigma \in \{\pm 1\}$ by
\[
 \sum_{\substack{x \in E \\ \sum_i d_i(x, x+\sigma a)^2 > R}} f(x)f(x+\sigma a) \le e^{-R/8}.
\]
Summing over $a \in A$ and $\sigma = \pm 1$ bounds the exterior error by $2N(9 + B_N)e^{-R/8}$.
\end{itemize}
Since $R = 64L$, we have $e^{-R/8} = (2N)^{-8}$, while $\log B_N = o(L)$ and $N\sqrt{p} \ge 1$ for $p \ge N^{-2}$; hence $2N(9+B_N)e^{-R/8} = o(N\sqrt{p})$ uniformly for $p \in [N^{-2}, 1/2]$.

On the operator side, Lemmas~\ref{sine:lem:G-cost} and~\ref{sine:lem:ordered-approx} imply that the pointwise product kernel $G\widetilde\Phi$ has cost at most $C_3 L B_N$ on $E \times E$, so \eqref{sine:eq:cost-bound} gives $|\widetilde{\mathcal{I}}| \le 2 C_3 M L B_N$. To estimate the entropy $H(P)$, observe that $P(\pi(S)) \ge \omega(S)$ for every subset $S \subset A$, so
\begin{align*}
 H(P) = \sum_{x \in E} \sum_{\pi(S)=x} \omega(S)\log\frac{1}{P(x)}
 &\le \sum_{S \subset A} \omega(S)\log\frac{1}{\omega(S)} \\
 &= N\bigl(-p\log p - (1-p)\log(1-p)\bigr) \le N p \log\frac{e}{p},
\end{align*}
using $-(1-p)\log(1-p) \le p$ for $0 < p < 1$. Combining this bound with \eqref{sine:eq:I-lower} and the approximation errors yields
\begin{equation}\label{sine:eq:master-ineq}
 2 C_3 M L B_N \ge N\sqrt{p}\left(c_0(1-p) - C_2 D p \log\frac{e}{p} - o(1)\right).
\end{equation}

Every constant in \eqref{sine:eq:master-ineq} is now absolute. Choose
\[
 p = \frac{\kappa}{D\log(2D)}
\]
for a sufficiently small absolute constant $\kappa \in (0, 1)$. Because $1 \le D \le N$, we have $p \le \kappa/\log 2 \le 1/4$ (once $\kappa \le \frac{1}{4}\log 2$), and $p \ge N^{-2}$ for all sufficiently large $N$. Uniformly for $D \ge 1$,
\[
 D p \log\frac{e}{p} = \kappa\,\frac{\log(e D\log(2D)/\kappa)}{\log(2D)}
 \le C_4 \kappa\bigl(1 + \log(1/\kappa)\bigr).
\]
Choosing $\kappa$ sufficiently small ensures $C_2 D p \log(e/p) \le c_0/4$, so for all sufficiently large $N$ the parenthetical factor in \eqref{sine:eq:master-ineq} is at least $c_0/2$. Rearranging \eqref{sine:eq:master-ineq} gives
\[
 M\sqrt{D} \ge \frac{c_5 N}{L \sqrt{\log(2D)}\,B_N}.
\]
Since $D \le N$ implies $L\sqrt{\log(2D)} \le L^{3/2}$, this logarithmic factor is absorbed into $B_N$ by increasing $C_1$ in \eqref{sine:eq:main}. Finally, for the finitely many remaining small values of $N$, $L^2$ orthogonality gives $M \ge \sqrt{N/2}$ and $D \ge 1$, so decreasing the constant $c_1 > 0$ extends \eqref{sine:eq:main} to all $N \ge 1$.
\end{proof}

\medskip
\noindent\textbf{Two constraints on the mean subset size and the remaining loss.}
Inequality \eqref{sine:eq:master-ineq} exhibits the exact balance fixing the exponent in Theorem~\ref{sine:thm:main}. With $h = Np$ denoting the mean subset size, a single action of $T$ produces a forward signal of size $\sqrt{Nh}$ against an operator bound of order $M$, which forces $h \gg M^2/N$ up to subpower factors. On the other hand, the direction error in Lemma~\ref{sine:lem:direction} enters through $D H(P)/N \ll (Dh/N)\log(eN/h)$, which caps $h$ at $N/D$ up to logarithms. Equating $M^2/N$ and $N/D$ yields $M^2 D = N^2$; only the elementary bound \eqref{sine:eq:dyadic-M} specializes this relation to $M \ge N^{2/3-o(1)}$.

It is also clear why \eqref{sine:eq:main} holds uniformly in $\max A$ and where the subpolynomial loss enters. Although the dyadic height $J = \max_{a\in A}\lceil\log_2 a\rceil$ can be arbitrarily large at fixed $N$, the entropy sum in Lemma~\ref{sine:lem:kl-fidelity} telescopes across all $j$, the variances in Lemma~\ref{sine:lem:edge-energy} add to the required smoothing scale, and the cyclic Fourier separation in Lemma~\ref{sine:lem:ordered-approx} involves only the $n \le N$ occupied scales. At the same time, Lemma~\ref{sine:lem:ordered-approx} isolates a purely analytic question about arbitrary maps $u \colon E \to [-1,1]^n$ from the arithmetic of subset sums; even a constant-cost replacement for $\widetilde\Phi$ would still leave the factor $L\sqrt{\log(2D)}$ arising from the $O(L)$ cost of the endpoint cap $G$ in Lemma~\ref{sine:lem:G-cost} and the logarithmic factor in $H(P) \le Np\log(e/p)$.
\researchpart{Algebraic rigidity in the circle and divisor problems}
\section{Introduction}\label{circle:sec:intro}

Gauss's circle problem and Dirichlet's divisor problem are two of the oldest problems concerning the distribution of integers. Let
\begin{equation}\label{circle:eq:error}
 E(X)=\sum_{a^2+b^2\le X}1-\pi X,
\end{equation}
where the sum is over $(a,b)\in\mathbb Z^2$, and let
\begin{equation}\label{circle:eq:divisor-error}
 \Delta(X)=\sum_{1\le n\le X}d(n)-X\log X-(2\gamma-1)X.
\end{equation}
Here $d(n)=\sum_{a\mid n}1$ is the divisor function and $\gamma$ is Euler's constant. We seek estimates of the form
\[
 E(X)=O_\epsilon(X^{\theta+\epsilon})\qquad\text{and}\qquad
 \Delta(X)=O_\epsilon(X^{\theta+\epsilon}),
\]
with $\theta$ as small as possible. The variable $X$ in the circle problem is the square of the radius.

The elementary geometric argument of Gauss and the hyperbola method of Dirichlet give $\theta=1/2$. In the opposite direction, the work of Hardy and Landau established $1/4$ as a lower obstruction. In particular, Hardy's results \cite{HardyCircle,HardyDivisor,HardyDivisorLong,BKZ} give
\[
 E(X)=\Omega\bigl((X\log X)^{1/4}\bigr),\qquad
 \Delta(X)=\Omega\bigl((X\log X)^{1/4}\bigr).
\]
Here $f(X)=\Omega(g(X))$ means that $|f(X)|\ge c|g(X)|$ along an unbounded sequence for some $c>0$. The conjectures associated with Hardy predict that for every $\epsilon>0$,
\[
 E(X)=O_\epsilon(X^{1/4+\epsilon})
 \qquad\text{and}\qquad
 \Delta(X)=O_\epsilon(X^{1/4+\epsilon}).
\]
Despite considerable progress, the conjectural power $1/4$ has not been reached. Table~\ref{circle:tab:history} records principal stages of the upper-bound history (including some parallel developments, not exclusively strict records). For further historical details and references we refer the reader to the survey of Berndt, Kim and Zaharescu \cite{BKZ} and the tables in \cite{ExpDB,CGZZ}.

\begin{table}[htbp]
\centering\small
\setlength{\tabcolsep}{5pt}\renewcommand{\arraystretch}{1.08}
\begin{tabular}{@{}llcc@{}}
\hline
Year & Work & Circle & Divisor\\\hline
1834; 1849 & Gauss; Dirichlet & $1/2$ & $1/2$\\
1903 & Vorono\"i & -- & $1/3$\\
1906 & Sierpi\'nski & $1/3$ & --\\
1912--13 & Landau & $1/3$ & --\\
1922--23 & van der Corput & $33/100$ & $33/100$\\
1924--25 & Littlewood--Walfisz, Landau; Hardy & $37/112$ & --\\
1927 & Walfisz & $163/494$ & --\\
1928 & Nieland; van der Corput & $27/82$ & $27/82$\\
1934 & Titchmarsh & $15/46$ & --\\
1942 & Hua & $13/40$ & --\\
1950--53 & Chih; Richert & -- & $15/46$\\
1962--63 & Yin (corrected by Chen); Chen & $12/37$ & --\\
1969 & Kolesnik & -- & $12/37$\\
1973 & Kolesnik & -- & $346/1067$\\
1982--84 & Kolesnik; Nowak & $35/108$ & $35/108$\\
1985 & Kolesnik & $139/429$ & $139/429$\\
1988 & Iwaniec--Mozzochi & $7/22$ & $7/22$\\
1993 & Huxley & $23/73$ & $23/73$\\
2003 & Huxley & $131/416$ & $131/416$\\
2023 & Li--Yang \cite{LY} & $\frac{3292+25\sqrt{1717}}{13762}$ & $\frac{3292+25\sqrt{1717}}{13762}$\\
2026 & Earlier first-spacing note \cite{Hu} & $573/1828$ & $573/1828$\\
Oct. 2026 & Cen--Gao--Zhang--Zhang \cite{CGZZ} & $209/670$ & $209/670$${}^{*}$\\
 & Present intermediate bound & $34/109$ & $34/109$\\
 & Present main bound & $295/949$ & $295/949$\\\hline
\end{tabular}
\caption{Selected historical upper bounds in squared-radius normalization for the circle problem and the usual normalization for the divisor problem. The recent entries include preprint bounds. The starred divisor entry is the consequence of the reciprocal-sum estimate in \cite[Theorem~1.2]{CGZZ}, rather than a separately stated divisor theorem there; see Section~\ref{circle:sec:overview}.}\label{circle:tab:history}
\end{table}

One of the earliest steps towards these estimates is itself an algebraic observation. The Dirichlet hyperbola method, applied to the involution $(a,b)\mapsto(b,a)$ of the lattice region $ab\le X$, gives
\[
 \sum_{n\le X}d(n)=2\sum_{a\le\sqrt X}\left\lfloor\frac Xa\right\rfloor-\lfloor\sqrt X\rfloor^2.
\]
The square is precisely the overlap of the two halves. On the circle side, the arithmetic identity
\[
 r_2(n)=4\sum_{d\mid n}\chi_4(d)
\]
plays a similar role; here $\chi_4$ is the nonprincipal character modulo four and $r_2(n)$ counts representations as a sum of two squares. Both identities give access to arithmetic information that is not readily available in a direct lattice-point count. Once an underlying algebraic structure has been found, one may try to exploit it to reduce the error term. This is the point of view we pursue below, now in the transformed exponential sums rather than in the original counting functions.

The Bombieri--Iwaniec method was introduced in \cite{BI} for the pointwise estimation of $|\zeta(1/2+it)|$. Iwaniec and Mozzochi \cite{IM} adapted the method to the circle and divisor problems; Huxley developed its arithmetic spacing theory in a series of works culminating in \cite{HuxleyIII}. The method dissects a long exponential sum by rational approximation to the local slope (a Farey dissection). After local transformations, the double large sieve reduces the estimation to two problems: the distribution of the transformed frequencies (first spacing), and the clustering of the points at which the resulting sums are sampled (second spacing). Huxley's resonance-curve analysis led to $\theta=131/416=0.3149038\ldots$ in 2003, which remained the established bound for twenty years. In his 1996 monograph \cite[p.~280]{Huxley}, he suggested $5/16$ as a possible limit of the method with the techniques then available.

A particularly important development for the method was the introduction of decoupling into exponential-sum estimates. In his work on the zeta function, Bourgain \cite{Bourgain} used decoupling to prove the bound $|\zeta(1/2+it)|\ll_\epsilon |t|^{13/84+\epsilon}$. Bourgain and Watt \cite{BW} subsequently used perturbed-cone estimates in their study of short-interval mean squares of the zeta function. In 2023, Li and Yang \cite{LY} combined the small-cap decoupling of Guth and Maldague \cite{GM} with Huxley's second-spacing theory, obtaining
\[
 E(X)=O_\epsilon(X^{\theta_{\rm LY}+\epsilon}),\qquad
 \Delta(X)=O_\epsilon(X^{\theta_{\rm LY}+\epsilon}),
 \qquad \theta_{\rm LY}=\frac{3292+25\sqrt{1717}}{13762}.
\]
Their work opened a new way to exploit the geometry of first spacing. In an earlier note \cite{Hu}, the author obtained $573/1828=0.3134573304\ldots$ by carrying the amplitude-dependent wave-envelope estimate through the first-spacing calculation more finely. This was a refinement of the machinery of Li and Yang, not a new arithmetic framework.
In particular, the first-spacing estimate in \cite{Hu} improves upon the
interpolation-based estimate of Li and Yang \cite[Lemma~3.7 and Proposition~3.1]{LY}.
At the non-integral moment order $q=9/2$ and the scale $\eta=(KL)^{-1}$,
their estimate gives $G_{9/2}\ll_\epsilon (KL)^{1/2+1/90+\epsilon}$
in the range $L^{11/7}\le K\le L^3$ (with $1\le L<K$), whereas
\cite{Hu} gives $G_{9/2}\ll_\epsilon (KL)^{1/2+\epsilon}$ in this range,
achieving the expected square-root cancellation.
This refinement may also be of independent interest, apart from its
application to the circle and divisor problems.
The question that remained was whether one could obtain genuinely new cancellation by finding additional algebraic structure.

In October 2026, Cen, Gao, Zhang and Zhang \cite{CGZZ} made a striking advance, obtaining $209/670=0.3119402985\ldots$ and thereby crossing the historical threshold $5/16$. To see where the new difficulty lies, let $T$ denote the main parameter, and consider the typical reciprocal exponential sum (with $e(z)=\exp(2\pi i z)$)
\[
 \sum_{h\sim H}\sum_{n\sim M}e\left(\frac{hT}{n}\right),
 \qquad \rho=\frac{HT}{M},\qquad p=\log_T\rho.
\]
The proof of \cite{CGZZ} is naturally divided into three ranges of $p$. In the small-oscillation range classical exponent pairs suffice. In the large-oscillation range they apply the Bombieri--Iwaniec method, keeping the fourth- and sixth-power contributions of a cone distribution estimate separate in the double large sieve.

The first-spacing refinements in \cite{Hu} and \cite[Section~6 and Appendix~B]{CGZZ}
are complementary. The former refines the decomposition of the local
square-function energy to reduce the loss arising from interpolation,
whereas the latter preserves distinct distributional contributions
through a modified double large sieve inequality. Section~\ref{circle:sec:split-distribution}
combines these two refinements by retaining the radial width in the
integer count and treating the radial contribution with its own amplitude
cutoff. This gives a further first-spacing estimate, without changing
the circle and divisor exponents established below.

The most distinctive ingredient of their proof occurs in the intermediate range. They first transform the long reciprocal sum into a sum with a square-root phase, and only then localize the dual variable. The high Taylor coefficients are proportional to
\[
 A_j(h,q)=\binom{1/2}{j}\sqrt{Th}\,q^{1/2-j}.
\]
The degree-five Vinogradov mean value theorem controls the appropriate moment on a fixed leading-coefficient fiber. What remains is to count pairs whose high Taylor coefficients are close at different resolutions. The explicit inversion of the coefficient relations cancels the first-order error in that count. This is a new inverse-type spacing argument: although it replaces the Farey dissection in the intermediate range, it retains the large-sieve principle of controlling a family of local sums by the distribution of their coefficients. The underlying idea is closely related to that of Bombieri and Iwaniec.

Modern decoupling makes it possible to revisit the original Farey-based approach itself. In this paper we develop that approach in two stages. The first is to obtain an estimate below $5/16$ using higher-order decoupling within the Farey dissection. The second is to find further algebraic relations in the transformed frequencies and exploit them in a mixed moment. For the stronger bound we also make use of the complementary inverse-type argument of \cite{CGZZ}.

After the first two van der Corput transformations, the full frequency vector is
\[
 (k\ell,\ell,\ell\sqrt k,\ell/\sqrt k).
\]
The last entry is usually incorporated into the coefficients when applying a three-dimensional cone estimate. The important question is not simply whether a four-dimensional cone estimate is available. We must first put the frequency geometry into a form in which its arithmetic structure can be used at the scales relevant to the large sieve.

Here the physical domain matters. On the actual sampling band, the curvature coordinate is positive and bounded away from zero on its natural scale. The next stationary-phase transformation is therefore uniformly nondegenerate. Temporarily disregarding the lower-order perturbation, the stationary value of $\ell(kv+2\sqrt{uk})-hk$ is
\[
 \frac{\ell u}{h/\ell-v}.
\]
A useful feature of this third transformation is that the new angular variable is a rational slope. With the perturbation restored, a scale-dependent change of variables leads to the frequency functions
\[
 \lambda\left(1,s,\frac{1}{s-c},\frac{1}{(s-c)^2}\right).
\]
After multiplication by $(s-c)^2$, the four functions form a basis of the cubic polynomials. The frequency surface is thus a linear image of the cubic moment-curve cone in $\mathbb R^4$. Crucially, two of its coordinates still correspond to exact integer Fourier characters. The cubic-cone estimates of Ko--Lee--Oh \cite{KLO} and Gan--Maldague--Oh \cite{GMO} allow us to combine this geometry with the arithmetic of the rational slopes.

We first use the elementary fact that distinct reduced rational slopes have a nonzero integer determinant. At sufficiently fine angular resolution the twelfth moment separates these directions, and repeated frequencies on one generator can be treated by orthogonality. On the sampling side, the reciprocal phase supplies a determinant-one relation between pairs of Farey fractions. The resulting second-spacing estimate permits the longer local length $N\asymp M\rho^{-2/5}$. Together these two observations yield the following bound.

\begin{theorem}\label{circle:thm:barrier}
For every $\epsilon>0$ and every real $X\ge4$,
\[
 E(X)=O_\epsilon(X^{34/109+\epsilon})
 \qquad\text{and}\qquad
 \Delta(X)=O_\epsilon(X^{34/109+\epsilon}),
\]
where $34/109=0.3119266055\ldots$.
\end{theorem}

The proof uses classical exponent pairs, the new twelfth-moment and second-spacing estimates, and the distribution estimate of \cite[Sections~5--6]{CGZZ} in the larger-oscillation range. In particular, the Farey-based estimates cover the intermediate range without invoking the coefficient inversion of \cite[Sections~3--4]{CGZZ}. The role of higher-order decoupling in this first step is to make an arithmetic separation property effective at the required resolution.

There is, however, a further difficulty. At coarser relative resolution, several rational directions can lie in a single cap. Separation alone no longer provides enough information. We then use the four-dimensional frequency space differently. In the mixed eighth moment, the four additive constraints allow a test function with a triple zero at the center of one angular interval:
\[
 F_v(s)=\frac{(s-v)^3}{(s-c)^2}.
\]
By putting two endpoints in one interval and six in the other, we can suppress the latter group's contribution to third order and constrain the difference of the former two integer frequencies. The additional cancellation in the resulting strip slope is especially useful: to the required precision the slope is independent of the physical cell in which we froze the moving phase. The detailed argument in Section~\ref{circle:sec:eight} shows how this independence permits an averaged integer count, followed by a three-scale recursion for the near interactions.

We can now use the extra algebraic information also in the range where the twelfth-moment separation argument is insufficient. Combining the strengthened eighth moment with the other spacing estimates leads to our main result.

\begin{theorem}\label{circle:thm:circle}
For every $\epsilon>0$ and every real $X\ge4$,
\[
 E(X)=O_\epsilon(X^{295/949+\epsilon})
 \qquad\text{and}\qquad
 \Delta(X)=O_\epsilon(X^{295/949+\epsilon}),
\]
where $295/949=0.3108535300\ldots$.
\end{theorem}

The difference between the two stages is worth emphasizing. At fine resolution the arithmetic separates distinct directions; when the directions are unresolved, we instead constrain the additive relations between them. In both cases it is the special algebraic structure of the frequency set, rather than the moment order alone, that reduces the possible resonances.

A related algebraic perspective is the work of Jing and Wu \cite{JW}, which gives near-diagonal additive-energy bounds for finite sets on real algebraic surfaces in $\mathbb R^3$ under appropriate nonconcentration hypotheses. To our knowledge, an algebraic counterpart of the mixed cubic-cone estimates of \cite{GMO}, at the anisotropic resolutions and with the radial multiplicities needed here, is not presently available. Such a formulation would be very useful: it could make the proof of the higher-order spacing estimate considerably more transparent. We hope to return to this formulation in subsequent work if the necessary algebraic estimate can be established.

\medskip\noindent\textbf{Organization.}
Section~\ref{circle:sec:overview} introduces notation and reduces the two discrepancy estimates to a common family of reciprocal sums. Section~\ref{circle:sec:sampling} sets up sampling on the Farey arcs. Section~\ref{circle:sec:transfer} performs the third transformation and proves the finite-window normal form, explaining how to pass from a moving reciprocal phase to a fixed cubic cone without losing the two integer Fourier conditions. Sections~\ref{circle:sec:local} and \ref{circle:sec:secondspacing} give the twelfth moment and the new Farey-pair count, respectively; Section~\ref{circle:sec:barrierproof} uses these to prove Theorem~\ref{circle:thm:barrier}. The reader interested in this first bound need not read the mixed-product part of Section~\ref{circle:sec:transfer} or Section~\ref{circle:sec:eight}. The latter section contains the main additional argument of the paper: Hermite interpolation, a triple-zero test, an averaged strip count and the multiscale recursion. Section~\ref{circle:sec:global} combines these estimates with the complementary estimates of \cite{CGZZ} to prove Theorem~\ref{circle:thm:circle}. Section~\ref{circle:sec:outlook} discusses the possibility of iterating the algebraic mechanism. Section~\ref{circle:sec:split-distribution} gives a separate refinement of the quadratic-cone first-spacing estimate and may be read independently of the proofs of the two discrepancy bounds.

\medskip\noindent\textbf{Acknowledgments.}
The author is grateful to Xiaochun Li for his
suggestions on earlier drafts of this work, for
pointing out that an early version had not yet pushed
the exponent below $5/16=0.3125$, and for encouraging
the author to pursue further improvements. The author
also thanks him for drawing attention to the work of
Jing and Wu~\cite{JW} on additive energy on algebraic
surfaces, which was helpful in the preparation of
an earlier version of this manuscript.

The author also thanks Junyong Zhang for his
suggestions and encouragement, and Xuerui Yang for his helpful comments
on the earlier preprint~\cite{Hu}, in particular for drawing attention
to the square-root cancellation at non-integral moment orders.

\medskip\noindent\textbf{AI statement.}
The author began exploring possible improvements
to the 2023 work of Li and Yang~\cite{LY} with AI
in July 2026, initially using GPT-5.6 and
subsequently GPT-6. The earlier first-spacing
refinement~\cite{Hu} was obtained in late August
2026, shortly after the release of GPT-6.
That result should be regarded as a refinement
of the work of Li and Yang, whose analytic
framework it follows.

In mid-November 2026, building on the earlier
first-spacing refinement and the recent work of
Cen, Gao, Zhang and Zhang~\cite{CGZZ}, the author
revisited the problem using a multi-agent system
combining GPT-6.2 and Tencent's Hunyuan 4 models.

In the initial rounds, the author supplied several mathematical
leads. The first prompt asked the agent system to identify the
limiting exponent of the method of Cen et al. and to improve on
$209/670$, drawing on the short-interval Weyl-sum estimates
in~\cite{HuWeyl} and the arithmetic-complexity arguments in the
joint work of Hu and Jing on the Lonely Runner Conjecture~\cite{HuJing2026},
in particular the Green--Walker argument for extracting a structured
subset contained in an arithmetic box.
The motivation for these suggestions was the principle of accepting a
controlled loss of mass in exchange for a simpler arithmetic description
of the remaining object, as illustrated by the compression of GCD graphs
in the work of Koukoulopoulos and Maynard~\cite{KM2020} and the related
work of Green and Walker~\cite{GW2021}. In a broader sense, the classical
Dirichlet hyperbola method is an elementary illustration of how an exact
symmetry can simplify the representation of a counting problem. The
hope was that the symmetry of the circle problem might likewise be
reflected in further algebraic rigidity or low-complexity representations,
and that this structure could be converted into additional cancellation
through Fourier-analytic arguments, ultimately improving the error term.

The author conducted three rounds of exploration in total.
The first two rounds took approximately
twelve hours altogether and yielded only very small improvements over
the bound of Cen et al., without producing a new method.

In the final round, the author provided no mathematical hints or
restrictions on the approach, allowing up to twenty Hunyuan 4
subagents to work in parallel and to use any mathematical method.
This run lasted approximately three hours. The main higher-order spacing argument presented
in this part was generated directly by the AI agent system in this run.
Although the resulting argument does not directly use the GCD-graph
methods, its use of algebraic rigidity to improve spacing estimates
shares something of the motivation described above.
The separate distributional refinement in Section~\ref{circle:sec:split-distribution}
was subsequently developed with AI assistance at the author's suggestion
to compare and combine the earlier first-spacing estimate with the
approach of Cen et al.

AI tools also assisted with parameter calculations
and the preparation and revision of the manuscript.
Responsibility for the mathematical claims and
their verification remains with the author.

\section{Notation and reduction to reciprocal sums}\label{circle:sec:overview}
We collect some conventions used throughout the proof. Write $e(u)=\exp(2\pi i u)$, $\psi(u)=u-\lfloor u\rfloor-1/2$ and $\|u\|_{\mathbb R/\mathbb Z}=\min_{j\in\mathbb Z}|u-j|$. The notation $A\ll B$ means $|A|\le CB$ for a constant independent of the large parameters; a subscript indicates permitted dependence. We write $A\asymp B$ when $A\ll B\ll A$ for positive quantities, and $n\sim M$ for an integer in a dyadic interval of scale $M$. The parameter $\epsilon>0$ may be arbitrarily small, and fixed powers of logarithms are absorbed into $T^\epsilon$. We use $\mathbb T=\mathbb R/\mathbb Z$, and $\fint$ for an integral divided by the measure of its domain. Norms with subscript $\#$ use normalized measures. Unless stated otherwise the implicit constants may depend on fixed comparison constants in the dyadic ranges. The parameters of the Farey dissection and the subsequent changes of coordinates are defined where they first enter. In particular, $p$ always denotes the logarithmic oscillation scale in the original reciprocal sum.

The classical circle reduction, in the form of \cite[Proposition~2.1 and (2.1)]{CGZZ}, reduces the error to dyadic sums of $\psi(f(n))$ with $T=X$, $M\le\sqrt T$, $I\subset[M,2M]$ and one of the phases
\[
 f(n)=\frac{T}{4n+1},\quad\frac{T}{4n-1},\quad
       \frac{T}{4n}+\frac14,\quad\frac{T}{4n}-\frac14 .
\]
For the divisor error the exact hyperbola identity displayed in Section~\ref{circle:sec:intro}, followed by the elementary harmonic-sum expansion, gives
\begin{equation}\label{circle:eq:divisorreduction}
 \Delta(X)=-2\sum_{1\le n\le\sqrt X}\psi(X/n)+O(1).
\end{equation}
We use the same dyadic decomposition with $T=4X$ and $f(n)=T/(4n)$, so again $M\le\sqrt T$. Thus both reductions lead to the family
\[
 f(n)=\frac{T}{4(n+M\alpha)}+\frac{T\kappa}{M},\qquad
 M\alpha\in\{0,1/4,-1/4\},
\]
where the constant term is $0$ or $\pm1/4$. All subsequent phase derivatives, Farey counts and first-spacing arguments apply to this family, including $\alpha=\kappa=0$.
The quantity to estimate, uniformly for \(H\le H'\le2H\), is
\begin{equation}\label{circle:eq:reciprocal}
 \frac{|S|}{H},\qquad
 S=\sum_{H\le h<H'}\ \sum_{n\in I\cap\mathbb Z}e(hf(n)).
\end{equation}
Indeed, for either target exponent \(\beta\in\{34/109,295/949\}\), blocks with \(M<2T^\beta\) contribute \(O(T^\beta)\) to the sawtooth reduction by summing their lengths. Otherwise the standard upper and lower trigonometric approximants to the sawtooth, with cutoff \(\lfloor MT^{-\beta}\rfloor\), have constant-term cost \(O(T^\beta)\) and leaves dyadic \(H\le MT^{-\beta}\). Logarithmic losses from these subdivisions are absorbed into \(T^\epsilon\). Right continuity recovers integral \(X\) from nonintegral \(X\). Write \(\rho=HT/M=T^p\) and \(M=T^m\). All normalized integrals below use probability measure on the indicated domains. Fixed multiplicative changes in dyadic parameters have no effect on the exponents.

Divide the \(n\)-interval at length \(N\) and group the resulting Farey arcs by denominator \(Q\). Two applications of the van der Corput transformation give sums in integers \(k\asymp K,\ell\asymp L\). Each arc selects a point at which such a sum is evaluated. Counting nearby sample points gives a factor involving the second spacing, while the size distribution of the sum on a physical box gives the first spacing. An improvement in either factor is useful only for lengths for which the other is still under control. The sampling inequality \eqref{circle:eq:sampling} keeps these two costs explicit.

To see the origin of the new first spacing, consider the phase \(\ell(kv+2\sqrt{uk})\), with \(u>0\). At a stationary point for the dual integer \(h\) one has \(\sqrt{u/k}=h/\ell-v\). Subtracting \(hk\) gives \(\ell u/(h/\ell-v)\). The perturbation in the true phase supplies a second horizontal character, while \(h\) and \(\ell\) remain integers. After scaling, the relevant four coordinates of a frequency on a small vertical window span
\[
 \lambda\bigl(1,s,(s-c)^{-1},(s-c)^{-2}\bigr),
 \qquad \lambda=\ell/L .
\]
Here \(s\) is a rescaled slope \(h/\ell\), and \(c\) is the center of the window. Multiplication by \((s-c)^2\) turns the four coordinate functions into a basis of the cubics. The cubic cone estimates of \cite{KLO,GMO} are applicable. The two horizontal variables still integrate exactly over a torus. This last fact distinguishes integer conditions from the approximate conditions afforded by the finite vertical window.

For the first theorem it suffices to use the square-sum estimate at $L^{12}$: if $Y\gg W^6$ by a power, the final angular caps are finer than the separation of distinct rational rays. Together with the two-coordinate Farey count, the length $N\asymp M\rho^{-2/5}$ makes this regime available. The resulting bound $T^{5/12-p/6+\epsilon}$ meets the classical exponent-pair bound $T^{(13p+3/2)/31+\epsilon}$ at $p=137/218$. Section~\ref{circle:sec:barrierproof} verifies all size conditions and covers the larger range using the known three-dimensional distribution estimate. This proof needs no mixed eighth moment.

Consider two angular intervals, each of width \(\delta\), at distance \(k_*\delta\) from one another. In this paragraph \(k_*\) denotes their separation in units of their width. Splitting the mixed eighth moment into two factors of degrees two and six leaves only two points on the first interval. If the center of the second is \(s_J\), test the frequency difference against
\[
                 \frac{(s-s_J)^3}{(s-c)^2}.
\]
All six terms there are \(O(\delta^3)\). On the first interval the derivative has size \((k_*\delta)^2\). The difference between its two endpoints therefore gives a narrow strip for their integer differences. Its width contains a term proportional to \(\delta/k_*^2\), where a first-order estimate would give \(\delta/k_*\). The center of the strip can be replaced, with a quantified error, by a point independent of \(c\). We can now average the count over an equally spaced grid. For nearby intervals this test gives little. Positivity instead bounds their contribution by the eighth moment on one finer interval, where the procedure can be repeated. Balancing the cost of the two ranges at three consecutive scales gives \(9/16\) in \eqref{circle:eq:static-eight}.

Finally the new first spacing allows an interval length \(N\asymp M\rho^{-2/5}\) in the range governing the exponent. At that length we use the determinant-one relation between two Farey approximants to bound their simultaneous proximity in reciprocal and curvature coordinates. Here the improved eighth moment gives \(T^{59p/128+\epsilon}\) at the right end of its useful range. The older distribution estimate gives \(T^{(10-p)/30+\epsilon}\) on the other side. Their intersection is \(p=640/949\). The full argument must check that shorter \(M\), other denominators and the middle range never give a larger exponent. For the stronger theorem this is done in Section~\ref{circle:sec:global}.

\section{Sampling on the Farey arcs}\label{circle:sec:sampling}
We return to the double sum on an individual arc before completing its two
interval restrictions. This order preserves the smoothness of its summand
in the variable to which the next van der Corput transformation will be applied.

Throughout this section \(R^2\asymp M^3/(NT)\),
\(R\le Q\le c_*H\), \(R<H<N<M\), and
\[
 \begin{gathered}
 H/R^2+HN^2/(MR^2)\ll1,\qquad t=Q/R,\quad W=H/R,\quad d_0=t^{-2},\\
 K\asymp Nt/R,\qquad L\asymp Wt,\qquad Y=NH/R^2.
 \end{gathered}
\]
We take \(K,L\) dyadic and \(Y\) tending to infinity.
The horizontal coordinates are taken modulo one. Let
\(\gamma_I,b_I,\kappa_I,a_I/d_I\) be the parameters in
\cite[(5.7)--(5.9)]{CGZZ}, put
\[
 x_I=(\bar a_I/d_I,\bar a_I b_I/d_I,t_I,-\kappa_I t_I/2),
 \quad t_I=(\gamma_Id_I^3)^{-1/2},\qquad
 y_{k\ell}=(k\ell,\ell,\ell\sqrt k,\ell/\sqrt k).
\]
In particular \(t_I\asymp d_0\sqrt K\). Denote by \(n_Q\) the number
of arcs with \(d_I\asymp Q\), counted with multiplicity, and by \(B_Q\)
the four-coordinate pair count in \cite[(5.9)]{CGZZ}. For intervals
\(J_1,J_2,J_3\), let \(E_J\) consist of \(k\asymp K,\ell\asymp L\)
with \(k\in J_1,\ell\in J_2,\ell/\sqrt k\in J_3\). Put
\[
 \begin{gathered}
 E=(KL,L,L\sqrt K,L/\sqrt K),\qquad
 b_\mu(k,\ell)=\prod_{i=1}^4(y_{k\ell,i}/E_i)^{\mu_i},
 \\
 F_\mu^*(x)=\sup_J\Big|\sum_{(k,\ell)\in E_J}b_\mu(k,\ell)
 e(x\cdot y_{k\ell})\Big|,\qquad \mu\in\{0,1\}^4.
 \end{gathered}
\]
The norm \(\|\cdot\|_{q,\#}\) here uses probability measure on two
horizontal circles and the rectangular region
\(x_3\asymp d_0\sqrt K,\ |x_4|\le C d_0\sqrt K\).
The comparison constants in the third coordinate are fixed positive
numbers chosen to include all the arcs.
The strict positivity of the third coordinate is essential here. Replacing
this region by the full centered box introduces points where the curvature
of the next phase degenerates.

The error from long arcs, large denominators, and the first two
transformations is \(O_\epsilon(T^\epsilon M\sqrt{H/N})\) in the
unnormalized sum, by the proof of \cite[(5.14),(5.17)]{CGZZ}.
In that proof the Taylor error preceding the two transformations has bounded
mixed variation by \(H/R^2+HN^2/(MR^2)\ll1\).
In (5.17) the stationary coordinates satisfy
\[
 x_*^2=(k-\kappa_I)/(\gamma_Id_I),\qquad
 h_*=\ell/(2\sqrt{\gamma_Id_I(k-\kappa_I)}).
\]
Each belongs to a prescribed interval. For fixed \(\ell\) they give one interval in
\(k-\kappa_I\). Replacing this by the same interval in \(k\) changes at
most two terms, of total size \(O(LR^2/Q)=O(H)\) per arc.
The sum of these errors is \(O(MH/N)\), since \(n_Q\ll(M/N)t^{-2}\).
After factoring out \(R^2/Q\), the amplitude, including the residual
phase
\[
 t_I\ell\big(\sqrt{k-\kappa_I}-\sqrt k+\kappa_I/(2\sqrt k)\big),
\]
has mixed derivatives of orders \(i,j\in\{0,1\}\) bounded by
\(O(K^{-i}L^{-j})\), by the estimates following (5.17).
Two applications of partial summation therefore express it by rectangular
prefixes whose coefficients have bounded total variation. Their intersections
with the stationary restrictions are precisely of the form \(E_J\).
Consequently the contribution of this denominator block, apart from the
errors just recorded, is at most a constant times
\((R^2/Q)\sum_I F_0^*(x_I)\), summed over \(O(1)\) rectangles.

Divide the physical box into \(P\asymp H^4N^2Q^2/R^8\) equal cells
of side lengths comparable to \(1/E_i\). We may take each side a small
fixed multiple of \(1/E_i\). For the cell multiplicities \(n_C\) one
has \(\sum n_C=n_Q\) and \(\sum n_C^2\ll B_Q\). Indeed the relative
distance of two \(t_I\)'s is \(O((d_0KL)^{-1})=O(1/Y)\), and the
distance of the corresponding \(\kappa_I\)'s is
\(O((d_0L)^{-1}+Y^{-1})=O(Q/H)\). The two horizontal conditions are
exactly those at resolutions \(1/(KL)\) and \(1/L\).
A product of four one-dimensional fundamental-theorem-of-calculus bounds
majorizes the supremum on \(C\), for fixed \(J\), by
\(O(\sum_\mu\fint_C F_\mu^*)\). Taking the supremum over \(J\)
preserves this bound. H\"older on cells and interpolation between
\(\ell^1,\ell^2\) for \(n_C\) give, for \(q\ge2\),
\begin{equation}\label{circle:eq:sampling}
 \sum_I F_0^*(x_I)\ll P^{1/q} n_Q^{\,1-2/q} B_Q^{1/q}
       \sum_\mu\|F_\mu^*\|_{q,\#}.
\end{equation}

\section{The third transformation and the physical window}\label{circle:sec:transfer}

\subsection{The stationary phase and exact integer characters}
Set \(v=x_1,\alpha=x_2,\ x_3=2\sqrt u,\ x_4=\omega\sqrt u\).
The longitudinal Jacobian is one, \(u\asymp Kd_0^2\), and
\(|\omega|\ll1\). At fixed \(\ell,J\) the sum over \(k\) runs over
one interval. Its phase is
\[
 \Phi(k)=\ell(kv+2\sqrt{uk}+\omega\sqrt{u/k}).
\]
The second derivative is negative and of size \(Ld_0/K\), and the
\(j\)-th derivative is \(O_j(Ld_0K^{1-j})\) for \(j\ge2\).
The scale parameter is \(KLd_0\asymp Y\); the normalized monomial
amplitude and its derivatives of any fixed order are bounded.
The interval form of \cite[Lemma 5.5.3]{Huxley} gives the sum over
integers \(h\) in the derivative range with its stationary amplitudes,
with error \(O((K/(Ld_0))^{1/2}+\log(2+L))\) per \(\ell\).
The constant stationary-phase factor is absorbed in the amplitude.

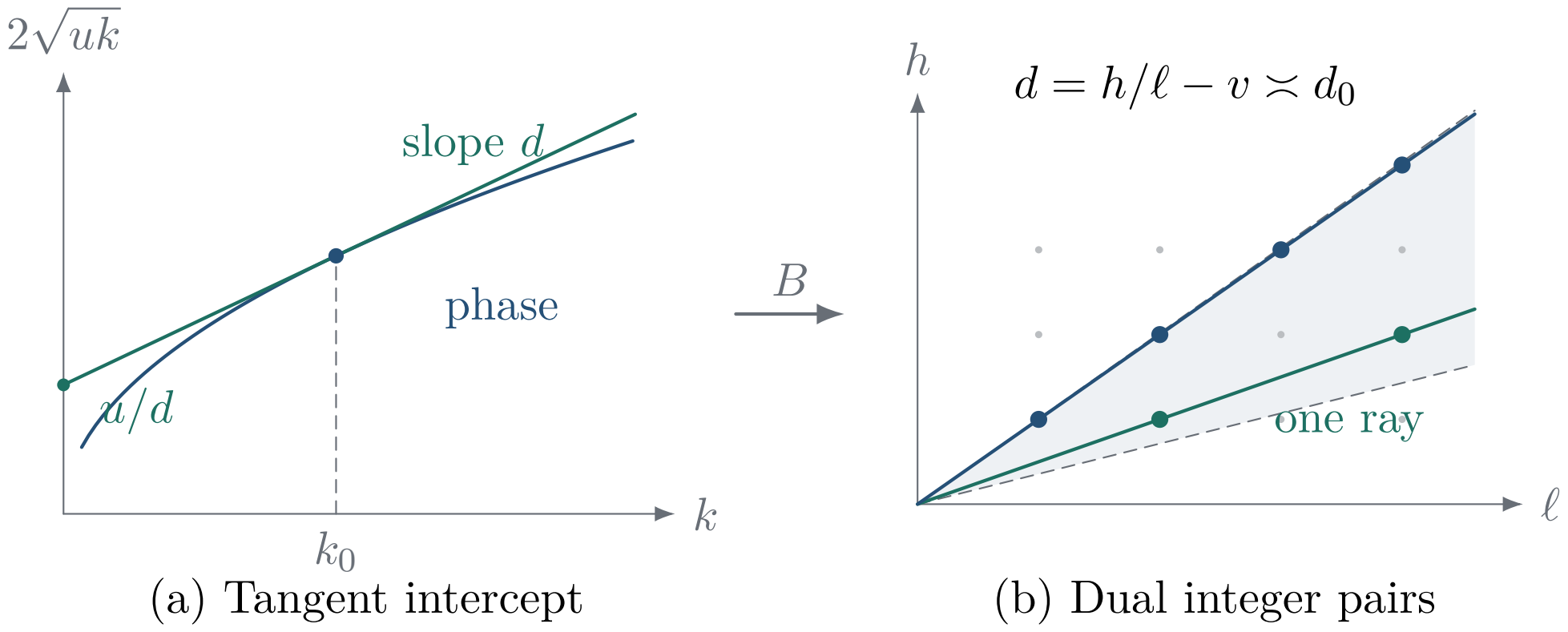
\begin{figure}[htbp]
\centering
\begin{tikzpicture}[x=1cm,y=1cm,>=Latex,font=\small]
  \begin{scope}
   \draw[->,phasegray] (0,0)--(5.05,0) node[right] {$k$};
   \draw[->,phasegray] (0,0)--(0,3.65) node[above] {$2\sqrt{uk}$};
   \draw[phaseblue,thick,domain=0.15:4.7,samples=80] plot (\x,{1.42*sqrt(\x)});
   \draw[phasegreen,thick] (0,1.065)--(4.72,3.299);
   \draw[densely dashed,phasegray] (2.25,0) node[below] {$k_0$} -- (2.25,2.13);
   \fill[phaseblue] (2.25,2.13) circle(1.8pt);
   \fill[phasegreen] (0,1.065) circle(1.5pt);
   \node[anchor=west,phasegreen] at (0.15,0.85) {$u/d$};
   \node[anchor=west,phasegreen] at (2.65,3.05) {slope $d$};
   \node[anchor=west,phaseblue] at (3.0,1.7) {phase};
   \node at (2.5,-0.72) {(a) Tangent intercept};
  \end{scope}
  \draw[->,thick,phasegray] (5.55,1.65)--(6.45,1.65) node[midway,above] {$B$};
  \begin{scope}[shift={(7.05,0.08)}]
    \draw[->,phasegray] (0,0)--(5.0,0) node[right] {$\ell$};
    \draw[->,phasegray] (0,0)--(0,3.4) node[above] {$h$};
    \fill[phaseblue!8] (0,0)--(4.6,1.15)--(4.6,3.25)--cycle;
    \draw[phasegray,densely dashed] (0,0)--(4.6,1.15) (0,0)--(4.6,3.25);
    \foreach \x in {1,...,4}{\foreach \y in {1,...,3}{\fill[phasegray!45] (\x,0.7*\y) circle(0.85pt);}}
    \draw[phasegreen,thick] (0,0)--(4.6,1.61);
    \draw[phaseblue,thick] (0,0)--(4.6,3.22);
    \foreach \x/\y in {2/0.7,4/1.4}{\fill[phasegreen] (\x,\y) circle(2pt);}
    \foreach \x/\y in {1/0.7,2/1.4,3/2.1,4/2.8}{\fill[phaseblue] (\x,\y) circle(2pt);}
    \node[anchor=west] at (0.65,3.45) {$d=h/\ell-v\asymp d_0$};
    \node[anchor=west,phasegreen] at (2.8,0.64) {one ray};
    \node at (2.45,-0.8) {(b) Dual integer pairs};
  \end{scope}
\end{tikzpicture}
\caption{Schematic of the third transformation. In (a) the horizontal linear term $kv$ has been subtracted: $d=h/\ell-v$ and the tangent intercept of $2\sqrt{uk}$ is $u/d$. In (b) the dual integer pairs lie in a sector of rational slopes; multiples of a primitive pair lie on the same ray. The coordinate scales are schematic.}\label{circle:fig:third-transform}
\end{figure}

It is useful to see why this transformation is effective before treating the perturbation. If $\omega=0$, stationarity is the equation
\[
 \frac{h}{\ell}=v+\sqrt{u/k_0},\qquad k_0=\frac{u}{(h/\ell-v)^2}.
\]
In particular, the derivative range is a short interval of slopes of size comparable to $d_0$ after subtracting $v$. The intercept of the tangent line at $k_0$ is $u/(h/\ell-v)$. This is the new reciprocal phase, multiplied by $\ell$. Notice the change of arithmetic variables: $k$ is replaced by an integer $h$ while $\ell$ is unchanged. The angular parameter therefore comes from the pair $(\ell,h)$, and not from an arbitrary real point of a cubic cone. Figure~\ref{circle:fig:third-transform} illustrates the unperturbed transformation.

We now return to the perturbation, retaining it because it is responsible for the second exact horizontal character.

Put \(d=h/\ell-v\), \(k_0=u/d^2\). At the stationary point
\(d=\sqrt{u/k_*}(1-\omega/(2k_*))\), so \(d\asymp d_0\).
Writing \(a=\omega/k_0\) gives \(k_*=k_0 z(a)^2\), where
\(z^3-z^2=-a/2\) and \(z(0)=1\). This analytic root supplies the exact
stationary phase
\[
 \Phi(k_*)-hk_*=\ell u/d+\ell\omega d+
 \ell\omega^2d^3G(a)/u,\qquad
 G(a)=\{2z-z^2+a/z-1-a\}/a^2 .
\]
For completeness, the equation for $z$ follows by substituting $k_*=k_0z^2$ into the stationary equation, which gives $1=z^{-1}-(a/2)z^{-3}$. Since the derivative of $z^3-z^2$ at $z=1$ equals $1$, the implicit function theorem gives a smooth analytic branch for $|a|\ll K^{-1}$. The stationary value, divided by $\ell u/d$, is $2z-z^2+a/z$. Its constant and linear terms in $a$ are $1+a$. This proves that the singularity defining $G$ at zero is removable, and also explains why the next term is quadratic in the perturbation. In particular, the linear term $\ell\omega d=h\omega-\ell\omega v$ is an exact integer character in $h$ after a shear of the other horizontal variable. The final term and all its fixed
derivatives in \(\ell/L,d/d_0\) are \(O_j(Ld_0/K)\). The stationary
amplitude divided by \(t\sqrt{K/L}\) has bounded derivatives in these
same variables. Replacing \(k_*\) by \(k_0\) in the endpoints of the
interval costs \(O(1)\) dual terms per \(\ell\), since \(k_*-k_0=O(1)\)
and \(Ld_0/K\ll1\). Thus all endpoint and transformation errors summed
over \(\ell\) are \(O_\epsilon(T^\epsilon t\sqrt{KL})\).
The three resulting cutoffs are intervals in
\(\ell,h/\ell,h-v\ell\), respectively: \(k_0\in J_1\) translates into
an interval in \(h/\ell\), while \(\ell/\sqrt{k_0}\in J_3\) translates
into one in \(h-v\ell\).

Partition \(v\) into intervals of length a small fixed multiple of \(d_0\),
with centers \(\bar v\). Set
\[
 s=(h/\ell-\bar v)/d_0,\qquad V=(v-\bar v)/d_0,\qquad
 \lambda=\ell/L,\qquad U=Lu/d_0 .
\]
Here \(U\asymp Y\). Subdivide the bounded \(s\)-range a fixed number of
times so that \(s-V\asymp1\) throughout each product region that meets
the stationary range. This follows from the positive lower bound on
\(d/d_0\), on choosing the physical \(V\)-interval sufficiently short.
The derivatives just obtained allow the smooth amplitude, including
the exact residual exponential, to be expanded in a Fourier series in
\((\lambda,s)\) on a fixed larger rectangle. Its coefficients have
an absolutely summable majorant uniform in \(u,v,\omega\), by integration
by parts after a smooth extension. The nonconstant phase left is
\(\ell(\alpha-\omega v)+h\omega+\lambda U/(s-V)\).

For clarity we justify uniformity in the moving endpoints. On the finite
set of frequencies in this macro interval let \(r(\ell,h)\) denote the
rank of \(h/\ell\), assigning equal ranks to ties. The ordering of
\(h-v\ell\) changes only at fractions
\((h-h')/(\ell-\ell')\) with denominator \(O(L)\). If \(v\) is such
a fraction take \(a/b=v\) in lowest terms; between successive fractions
use their mediant, adjoining fixed integer endpoints to the domain.
Then \(b\ll L,\ |a|\ll L\), and \(bh-a\ell\) has precisely the same
weak order as \(h-v\ell\). For a common modulus \(P_*\ll T^C\)
larger than twice the span of each integer label, all three cutoffs are
cyclic intervals in \(\ell,r(\ell,h),bh-a\ell\bmod P_*\).
The \(j\)-th coefficient of a normalized interval Fourier expansion
is bounded by \(C/(1+\min(j,P_*-j))\), by the geometric series.
Insert all three expansions, bound their coefficients by these common
majorants, and only then take the supremum over endpoints. Each resulting
sum has fixed frequency weights, apart from the horizontal translation
\[
 (\alpha,\omega)\longmapsto
 (\alpha-\omega v+(j_1-j_3a)/P_*,\ \omega+j_3b/P_*).
\]
For fixed \(u,v,\omega\) the first translation preserves horizontal
Haar measure in \(\alpha\). The second moves a bounded interval in
\(\omega\), which is covered with bounded multiplicity by full periods.
Minkowski's inequality therefore gives, with
\(S_c=\sum c_{\ell h}e(\ell\alpha+h\omega+\lambda U/(s-V))\),
\begin{equation}\label{circle:eq:static-reduction}
 \frac{\|F_\mu^*\|_{q,\#}}{\sqrt{KL}}
 \ll_\epsilon T^\epsilon\left(t+
       W^{-1}\sup_{\bar v,\,|c_{\ell h}|\le1}\|S_c\|_{q,\#}\right).
\end{equation}
The last norm uses two full horizontal circles, \(U\asymp Y\) and a
\(V\)-interval of bounded length, with normalized measure.
One sums the original macro intervals with their relative measures.
The coefficients in each norm are fixed throughout that whole interval.
The factor \(W^{-1}\) is \(t\sqrt{K/L}/\sqrt{KL}\asymp t/L\).

\subsection{Freezing the moving reciprocal phase}\label{circle:sec:freeze}

There is a difficulty which must be dealt with before applying decoupling. The phase $\lambda U/(s-V)$ is not an extension phase on a fixed frequency surface: the frequency variable $s$ and the physical variable $V$ occur in the same denominator. Freezing $V$ by simply replacing it by its center would require a very small physical window. This would reduce the resolution of the subsequent Fourier estimate. Instead, we change the longitudinal coordinates so that a whole family of nearby phases is represented by the same four frequency functions, up to an error whose derivatives are controlled. The two integer characters must remain exact throughout this operation.

Let $|s-S|\ll D$ be a parent angular interval. Partition the $V$-interval into cells of width $b\le Y^{-\kappa}$ and the $U$-interval into cells of length $H_A$, where
\[
 Yb\le H_A=Y^{1-\kappa},\qquad Yb^2D^4\ll1.
\]
The reason for the second condition will emerge from an exact identity below. Write $c$ for the center of a $V$-cell, $z=S-c$ and $v'=V-c$. The macrointerval construction ensures that $s-V$ and $s-c$ are uniformly bounded away from zero and are of bounded size.

\medskip\noindent\emph{Choice of the new coordinates.}
We look for a rational approximation in the four-dimensional space
\[
 \mathcal V_c=\operatorname{span}\{1,s,(s-c)^{-1},(s-c)^{-2}\}
\]
which matches $U/(s-V)$ to order three at $s=S$. The two affine degrees of freedom can absorb the value and first derivative, so first choose $A,B$ by matching the second and third derivatives. These two equations are
\[
 \frac{2A}{z^3}+\frac{6B}{z^4}=\frac{2U}{(z-v')^3},
 \qquad
 -\frac{6A}{z^4}-\frac{24B}{z^5}=-\frac{6U}{(z-v')^4}.
\]
The determinant is nonzero since $z\ne0$. Solving gives
\[
 A=\frac{Uz^3(z-4v')}{(z-v')^4},\qquad
 B=\frac{Uv'z^4}{(z-v')^4}.
\]
Put $g(s)=U/(s-V)-A/(s-c)-B/(s-c)^2$ and define the affine polynomial $P_1(s)=g(S)+g'(S)(s-S)$. Thus $g-P_1$ and its first three derivatives vanish at $S$. More is true: the remainder is exactly
\begin{equation}\label{circle:eq:freeze-identity}
 \frac{U}{s-V}-P_1(s)-\frac A{s-c}-\frac B{(s-c)^2}
   =\frac{U(v')^2(s-S)^4}{(z-v')^4(s-V)(s-c)^2}.
\end{equation}
To verify the identity, multiply the difference on the left by $(s-V)(s-c)^2$. The result is a polynomial of degree at most four, with a fourth-order zero at $S$. It is therefore a constant multiple of $(s-S)^4$. Evaluating at $s=V$ determines that constant to be $U(v')^2/(z-v')^4$; the case $V=c$ follows by continuity.

The simultaneous powers $(v')^2$ and $(s-S)^4$ in \eqref{circle:eq:freeze-identity} are decisive. A generic Taylor estimate in the angular variable would supply the fourth power alone. Here the change of coordinates also absorbs the term linear in the motion of the physical pole. As a result the residual phase is bounded by $O(Yb^2D^4)$, not $O(YD^4)$.

\medskip\noindent\emph{Preservation of the integer conditions.}
Set $r=(s-S)/D$. On the normalized cap, multiplication of the remainder in \eqref{circle:eq:freeze-identity} by $\lambda$ gives a smooth symbol with every fixed number of derivatives in $(\lambda,r)$ bounded by $O_j(Yb^2D^4)$. This follows directly by differentiating the displayed identity: the denominators are separated from zero and each angular derivative in $r$ carries the factor $D$. The assumed scale condition makes these bounds uniform. After a fixed smooth extension, the residual exponential has a Fourier series in $(\lambda,r)$ with a common absolutely summable majorant for its coefficients. It can consequently be removed at the price of fixed frequency modulations and a bounded norm factor.

The affine phase is harmless for a different reason. Write $P_1(s)=a_0+a_1s$. Since $\lambda=\ell/L$ and $s=(h/\ell-\bar v)/d_0$, we have the exact identity
\[
 \lambda P_1(s)=\frac{a_0-a_1\bar v/d_0}{L}\,\ell
              +\frac{a_1}{Ld_0}\,h.
\]
It translates the two horizontal variables, preserving their Haar measure. No approximation to $\ell$ or $h$ has been made; in a moment expansion the corresponding two signed integer sums are still exactly zero.

\medskip\noindent\emph{The fixed cone and its resolution.}
The resulting four frequency coordinates are
\[
 \lambda(1,s,(s-c)^{-1},(s-c)^{-2})
  =\frac{\lambda}{(s-c)^2}\big((s-c)^2,s(s-c)^2,s-c,1\big).
\]
The entries in parentheses form a basis of the cubic polynomials in $s$, with uniformly bounded change-of-basis matrices on the macrointervals. The radial factor $\lambda/(s-c)^2$ is positive and comparable to one. Thus, after a linear change, the frozen surface is the cone over the cubic moment curve. The horizontal variables in these frequency coordinates are $L(\alpha+\bar v\omega),Ld_0\omega$; their period lattice may be skew.

The longitudinal window in the $(A,B)$ coordinates has widths comparable to $H_A$ and $Yb$ (the precise comparison and inverse map are given below). Consequently the shorter longitudinal width sets the cubic angular scale $\delta\asymp(Yb)^{-1/3}$. After renormalizing a parent of width $D$ to unit width, the effective cone radius is $(D/\delta)^3$. This is a local change of scale, not a single global Taylor approximation. On the first and second generations we may take $b\asymp Y^{-1/2}D^{-2}$; together with $\delta=(Yb)^{-1/3}$ this produces successively the angular powers $1/6$ and $5/18$. At the last generation the small-power cap on the physical width gives the terminal angular scale $Y^{-1/3+O(\kappa)}$. This is the origin of the three grids in \eqref{circle:eq:three-grids}. In particular the same four-dimensional normal form can be used at several scales without changing the exact horizontal arithmetic.

\subsection{Finite-window cone inequalities}\label{circle:sec:finite-window}

We give the local estimates and their passage back to the original
variables. The square-sum estimate is used for both theorems; the
mixed-product estimate is needed only for Theorem~\ref{circle:thm:circle}.
Write $H=\operatorname{diag}(H_A,Yb)$, $y=(A,B)$ and
$\delta=(Yb)^{-1/3}\le D$. Let $G$ be a frozen parent sum, with
frequency vector
\[
 \xi(\lambda,s)=\lambda(1,s,(s-c)^{-1},(s-c)^{-2}),
\]
and let $G_I$ denote its restriction to a fixed child interval $I$
of width comparable to $\delta$. Its coefficients are fixed in
$(x,y)$, where $x$ is the horizontal variable in the coordinates of
Section~\ref{circle:sec:freeze}. Multiplying the coefficients of $G_I$ by
\[
 e\bigl((m_1\lambda+m_2(s-s_I)/\delta)/P\bigr),
 \qquad m=(m_1,m_2)\in\mathbb Z^2,
\]
for a fixed sufficiently large period $P$, defines $G_{I,m}$. These
modes depend on the angular grid but not on the physical cell.
Let $C$ be a longitudinal rectangle with center $y_C$ and widths
comparable to those of $H$. We shall use a nonnegative product weight
$P_y$ with arbitrarily small fixed compact Fourier support and
sufficiently rapid polynomial decay. Set
\[
 \mathcal A_C(f)=\int_{\mathbb T_\Lambda\times\mathbb R^2}
 f(x,y)P_y(H^{-1}(y-y_C))\,dx\,\frac{dy}{|\det H|},
\]
where $dx$ is probability Haar on the horizontal period lattice.
The square-sum and mixed-product estimates are, respectively,
\begin{equation}\label{circle:eq:window-square}
 \left(\fint_{\mathbb T_\Lambda\times C}|G|^q\right)^{1/q}
 \ll_\epsilon T^\epsilon
 \left(\sum_I\mathcal A_C(|G_I|^q)^{2/q}\right)^{1/2},
 \qquad 2\le q\le12,
\end{equation}
\begin{equation}\label{circle:eq:cap-pair}
 \fint_{\mathbb T_\Lambda\times C}|G|^8
 \ll_\epsilon T^\epsilon(D/\delta)^2
 \sum_{I,J,m,n}w_mw_n\,\mathcal A_C(|G_{I,m}|^4|G_{J,n}|^4),
\end{equation}
for a common summable sequence $w_m$. Constant subdivisions of the
radial and angular ranges, as described below, are harmless; the
bounds can be used for each such fixed subfamily separately.

\medskip\noindent\emph{Localization and plate geometry.}
Let $\tau=\delta/D$. A linear frequency map $\mathcal L$ sends
$\xi(\lambda,s)$ to $\rho\nu(r)$, where
\[
 \nu(r)=(1,r,r^2/2,r^3/6),\qquad
 \rho\asymp\lambda/(s-c)^2,
\]
and $r$ is an affine function of $(s-S)/D$ with fixed bounded
nonzero derivative. By a fixed change of scale we may keep $r$ in
a compact subinterval of $(0,1)$. The norm of $\mathcal L$ is
$O(D^{-3})$, by the polynomial basis in Section~\ref{circle:sec:freeze}.
We split the bounded ranges of $\lambda,s,c$ in advance into fixed
sufficiently small intervals and apply a scalar dilation on each
product, so that the radial coordinate lies in a compact subinterval
of the required annulus. The split in $\lambda,s$ is independent
of the physical cells; the split in $c$ just groups the cells.

Choose Schwartz functions $\phi,\psi$ on $\mathbb R^2$ with smooth
Fourier transforms in sufficiently small boxes about zero, with
$\psi$ bounded below in modulus on the required unit box. Apply the
Euclidean estimates to
\[
 F(x,y)=\phi(x/R_*)\psi(H^{-1}(y-y_C))G(x,y),
 \qquad R_*\ge Yb,
\]
after the linear change of frequency coordinates. In those coordinates
its Fourier support lies within $O(D^{-3}/(Yb))=O(\tau^3)$ of the
corresponding cone rays. More precisely, for a plate centered at $r_0$
use the matrix with columns
\[
 T_{r_0,\tau}=(\nu(r_0),\tau\nu'(r_0),
                      \tau^2\nu''(r_0),\tau^3\nu'''(r_0)).
\]
The inverse has norm $O(\tau^{-3})$ uniformly in $r_0$. For
$|r-r_0|\ll\tau$, the exact cubic Taylor formula gives
\begin{equation}\label{circle:eq:plate-frame}
 T_{r_0,\tau}^{-1}\rho\nu(r)
 =\rho\left(1,\frac{r-r_0}{\tau},
       \frac{(r-r_0)^2}{2\tau^2},\frac{(r-r_0)^3}{6\tau^3}\right).
\end{equation}
The enlargement in these plate coordinates has norm bounded by
\[
 O\bigl(\tau^{-3}D^{-3}(R_*^{-1}+(Yb)^{-1})\bigr)=O(1).
\]
By reducing the Fourier support of $\phi,\psi$ the enlargement can
be made smaller than any fixed positive constant. Thus the support
is in the natural cone plates, with angular mesh comparable to
$\tau$. If necessary we use a fixed multiple of $\tau$ and a
bounded number of separated subfamilies of child intervals to fit
exactly the plate conventions in the cited theorems. In particular,
all the intervals of the original child grid remain fixed. The case
$\tau\asymp1$ has only boundedly many children and follows directly
from the triangle inequality. The effective cone radius is
$R'\asymp\tau^{-3}$, and the cone is generated by
$\gamma_4'(r)=\nu(r)$, where
$\gamma_4(r)=(r,r^2/2,r^3/6,r^4/24)$.

Corollary~2.13 of \cite{KLO}, with $N=3$, now gives the square-sum
estimate for the localized child summands. Its exponent range is
$2\le q\le12$. The common linear-change Jacobian cancels.
To pass from Euclidean integrals to the horizontal torus, for any
continuous periodic function $f$ and any integrable Schwartz weight
$w$ we use
\begin{equation}\label{circle:eq:horizontal-mean}
 \lim_{R_*\to\infty}R_*^{-2}\int_{\mathbb R^2}w(x/R_*)f(x)\,dx
 =\left(\int_{\mathbb R^2}w\right)\int_{\mathbb T_\Lambda}f\,dx.
\end{equation}
For characters this is Fourier inversion and decay at nonzero
frequencies; uniform approximation proves the assertion in general.
The finite sums are bounded, and the vertical cutoff is integrable,
so dominated convergence also allows vertical integration. We obtain
\eqref{circle:eq:window-square}, majorizing the vertical Schwartz weight by
$P_y$. The identical argument in dimension three, with a single
vertical variable and the frame for $(1,r,r^2/2)$, gives the quadratic
cone square-sum estimate for $2\le q\le6$ at angular scale equal to
the inverse square root of the vertical window length.

\subsubsection{Mixed products (used only for the stronger theorem)}
For the GMO estimate the projections act on $F$, not on the
unlocalized exponential sum. We specify the uniformity needed for
these projections. On the small neighborhood of the exact cone
used here one may choose the smooth plate partition to depend only
on the angular ratio $\zeta_1/\zeta_0$, for normalized frequencies
$\zeta=(\zeta_0,\zeta_1,\zeta_2,\zeta_3)$. Indeed, take a smooth
partition in this ratio at mesh $\tau$, with supports strictly
inside the angular ranges of the overlapping GMO plates
\cite[(2.6)]{GMO}. To extend this choice off the small neighborhood,
put $r=\zeta_1/\zeta_0$ and
\[
 E_2=\zeta_2-\zeta_0r^2/2,\qquad
 E_3=\zeta_3-\zeta_0r^3/6-rE_2.
\]
Use smooth cutoffs in the interior of the radial annulus, in
$E_2/\tau^2,E_3/\tau^3$, and in the fixed interior angular range.
On their support $\zeta=\zeta_0\nu(r)+E_2\nu''(r)+E_3\nu'''(r)$
is in the corresponding plate. With small fixed Fourier support
in the preceding localization, these cutoffs are one on the
localized frequencies. Interpolating with a smooth adapted partition
on the rest of the cone gives an allowed partition. All these cutoffs
have uniformly bounded derivatives in the rescaled plate frame:
indeed, writing $\zeta=T_{r_0,\tau}z$ with $z=(z_0,z_1,z_2,z_3)$,
we have
\[
 \frac{r-r_0}{\tau}=\frac{z_1}{z_0},\quad
 \frac{E_2}{\tau^2}=z_2-\frac{z_1^2}{2z_0},\quad
 \frac{E_3}{\tau^3}=z_3-\frac{z_1z_2}{z_0}+\frac{z_1^3}{3z_0^2}.
\]
These functions and their fixed order derivatives are bounded on
the compact plate coordinates with $z_0$ separated from zero. This
construction avoids any assumption about derivatives of an
arbitrarily chosen partition.

Let $\sigma_\theta$ be its plate multiplier. After pulling it back
to the original frequency coordinates, its action on the term with
frequency $\xi$, apart from $e(\xi\cdot(x,y))$, is
\[
 \iint\widehat\phi(a)\widehat\psi(b')
 \sigma_\theta\bigl(\mathcal L(\xi+(a/R_*,H^{-1}b'))\bigr)
 e(a\cdot x/R_*+b'\cdot H^{-1}(y-y_C))\,da\,db'.
\]
Only boundedly many child intervals $I$ meet a given plate, and each
child meets boundedly many plates. On such an interval the integrand
has uniformly bounded derivatives of all fixed orders in
$(\lambda,(s-s_I)/\delta,a,b')$: for the frequency argument this is
exactly \eqref{circle:eq:plate-frame} and the bound on
$T_{r_0,\tau}^{-1}\mathcal L$ applied to the increments. After a fixed
smooth extension in the two cap variables, Fourier expansion and
integration by parts in all variables give coefficients bounded by
\[
 C_{j,k}(1+|m|)^{-j}
 (1+|x|/R_*+|H^{-1}(y-y_C)|)^{-k}
\]
for arbitrary fixed $j,k$, uniformly in the cell, plate and $R_*$.
In particular the coefficients multiply the static modes used in
$G_{I,m}$, not frequencies depending on $x$ or $y$.

For the majorant take a product $P_xP_y\le1$ of positive
one-dimensional weights in the four scaled coordinates. Each factor
can be a normalized integer power of the sum of two squared sinc
functions translated by half a period. This has arbitrarily small
fixed compact Fourier support after dilation and is comparable to
a reciprocal polynomial (the squared sine and cosine numerators
sum to one). The power can be chosen as large as required. Thus the
last coefficient bound is at most
$Cw_mP_x(x/R_*)P_y(H^{-1}(y-y_C))$ with $\sum_mw_m<\infty$.
By the inequality $(\sum a_i b_i)^4\le(\sum a_i)^3\sum a_i b_i^4$
for $a_i,b_i\ge0$, and bounded plate overlap, we have
\[
 \sum_\theta |F_\theta|^4
 \ll (P_xP_y)^4\sum_{I,m}w_m|G_{I,m}|^4.
\]
Theorem~5.3 of \cite{GMO} with $n=4,p=8$ bounds $\int|F|^8$
by $O_\epsilon(R'^{\epsilon+2/3})\int(\sum_\theta|F_\theta|^4)^2$.
Here $R'^{2/3}\asymp(D/\delta)^2$. Squaring the preceding
pointwise bound, using $(P_xP_y)^8\le P_xP_y$, and passing to the
torus by \eqref{circle:eq:horizontal-mean} gives \eqref{circle:eq:cap-pair}.
All the $R'^\epsilon$ losses are absorbed in $T^{O(\epsilon)}$.

Crucially, the right side now involves a band-limited weight and
static exponential sums integrated over the full vertical plane.
In a $2+6$ expansion of its mixed products the horizontal sum of
integer frequencies must be exactly zero, while the two vertical
frequency differences must lie in $H^{-1}\operatorname{supp}\widehat
P_y$. This follows by integrating each exponential, not by a
pointwise absolute-value estimate for its Fourier coefficients.
It remains valid after inserting any of the static modes.

\subsubsection{Reassembly in the original variables}
The change of coordinates is quantitatively reversible. Directly
from the formulas in Section~\ref{circle:sec:freeze},
\[
 \left|\frac{\partial(A,B)}{\partial(U,V)}\right|
 =U|z/(z-v')|^8,\qquad v'=\frac{zB}{zA+4B},\qquad
 U=A(1-v'/z)^4/(1-4v'/z).
\]
An original cell $C^0$ about $(U_i,c)$ of side lengths $H_A,b$
maps into a fixed multiple of the rectangle $C$ about $(U_i,0)$,
since $A/U=1+O((v')^2)$. Let $\mathcal Q$ denote the original
macrorectangle. For $0<\eta\ll\kappa$ the $Y^\eta$-dilate of $C$
pulls back into
\[
 |V-c|\ll Y^\eta b,\qquad |U-U_i|\ll Y^{2\eta}H_A,
\]
and there the Jacobian is comparable to $Y$. Indeed $A\asymp Y$,
$|B|\ll Y^{1+\eta}b$, and the inverse formulas give these bounds.
The pullbacks have overlap $O(Y^{3\eta})$ on the original grid.
They stay within a fixed enlargement $\mathcal Q^+$, since
$Y^\eta b=o(1)$ and $Y^{2\eta}H_A=o(Y)$. The positive distance
from the pole is maintained by taking the macrointervals initially
with a fixed margin.

We record precisely the order of the summations. For a fixed child
$I$, let $S_{I,a}$ denote the original sum with a coefficient array
$a$ of modulus at most one. Fix such an array and any previously
inserted static modes. Let $G_{C,I}$ be the corresponding frozen
sum in the cell $C$. On the enlarged rectangle we can recover it
from the original phase by removing the affine horizontal
translation and multiplying by the inverse residual exponential
from \eqref{circle:eq:freeze-identity}. The latter has derivatives in the
normalized parent variables bounded by $Y^{O_j(\eta)}$ at each fixed
order $j$, since $Yb^2D^4\ll1$. Its Fourier series has a common
summable majorant $Y^{O(\eta)}v_m$ with $\sum_m v_m\ll1$, by choosing
one fixed sufficiently large derivative order. The modes here are
functions of $(\lambda,(s-S)/D)$, independent of the cell. Jensen's
inequality, the measure comparison $dy\asymp Y\,dU\,dV$, and
$|\det H|=YH_Ab$ give, for each fixed mode and $2\le q\le12$,
\[
 \frac{|C^0|}{|\mathcal Q|}\mathcal A_C(|G_{C,I}|^q)
 \ll\frac{Y^{O(\eta)}}{|\mathcal Q|}
 \sum_m v_m\int_{\mathbb T_\Lambda\times\widetilde C^0}
 |S_{I,a_m}|^q\,dx\,dU\,dV+O(Y^{-A_0})\frac{|C^0|}{|\mathcal Q|}.
\]
Here $\widetilde C^0$ is the above pullback and each $a_m$ is the
fixed input array multiplied by a fixed frequency mode. The error
comes from the tail outside the enlarged rectangle: the number of
frequencies is polynomial in $Y$ in the ranges used below, and
choosing the fixed decay order of $P_y$ sufficiently large in
terms of $A_0,\eta$ bounds this tail by $O(Y^{-A_0})$. This is a
homogeneous estimate after factoring out the maximum coefficient
modulus. The tail may also be absorbed after taking the coefficient
supremum, since on a nonempty child that supremum is at least one.
The same estimate applies to the modes arising from freezing the
original parent on $C^0$; their common majorant is bounded by
Section~\ref{circle:sec:freeze}.

Summing this inequality over $C^0$ first, bounded overlap gives
\begin{equation}\label{circle:eq:window-reassembly}
 \sum_{C^0}\frac{|C^0|}{|\mathcal Q|}\mathcal A_C(|G_{C,I}|^q)
 \ll Y^{O(\eta)}\sup_{|a|\le1}
       \fint_{\mathbb T_\Lambda\times\mathcal Q^+}|S_{I,a}|^q
       +O(Y^{-A_0}).
\end{equation}
The common Fourier majorants are summed before the supremum is
applied. In the square-sum estimate the additional exchange of
norms is Minkowski's inequality
$\ell^q_C(\ell^2_I)\le\ell^2_I(\ell^q_C)$ for $q\ge2$.
For mixed products we retain the full band-limited integral when
imposing the frequency restrictions for separated children.
For the near pairs we first bound the mixed product by the sum of
two individual eighth powers and then use
\eqref{circle:eq:window-reassembly}. Thus no vertical restriction or
unfreezing is performed before the Fourier support test. A fixed
number of iterations uses only nested fixed macro-enlargements;
$\eta\ll\kappa\ll\epsilon$ absorbs their power losses.

\section{Twelfth moment: separation of rational rays}
\label{circle:sec:local}

We use the variables in \eqref{circle:eq:static-reduction}. Thus
\(1\le t\ll W\), \(L\asymp Wt\), \(d_0=t^{-2}\), and the terms of
the sum are indexed by \(\ell\asymp L\) and \(h\in\mathbb Z\).
The slope \(s=(h/\ell-\bar v)/d_0\) belongs to a fixed bounded
interval. The rectangle \(U\asymp Y,\ V\in\mathcal V\) has side
lengths comparable to \(Y\) and one, respectively. Throughout it the
differences \(s-V\) have the same sign and are bounded away from zero
and infinity. Put \(\lambda=\ell/L\) and write
\[
 S=\sum_{\ell,h}c_{\ell h}
 e\bigl(\ell\alpha+h\omega+\lambda U/(s-V)\bigr).
\]
All norms use probability measure on the two horizontal circles and
normalized Lebesgue measure on the vertical rectangle. The coefficients
are arbitrary fixed complex numbers of modulus at most one.

\begin{proposition}\label{circle:prop:static-spacing}
If $Y\gg W^4$, with $2\le W,Y,L\ll T^{O(1)}$, then
\begin{equation}\label{circle:eq:static-twelve}
 \frac{\|S\|_{12}}{Wt}\ll_\epsilon T^\epsilon
 (1+W^2Y^{-1/3})^{1/4}.
\end{equation}
The constant is uniform under the preceding hypotheses on the slope interval and on $s-V$.
\end{proposition}

\begin{proof}
Take nested angle grids of widths \(\delta_j=Y^{-a_j}\), where
\begin{equation}\label{circle:eq:three-grids}
 (a_0,a_1,a_2,a_3)=(0,1/6,5/18,1/3),\qquad
 B_j=\delta_{j-1}/\delta_j,\qquad M_j=W^2\delta_j .
\end{equation}
Rounding grid sizes to powers of two changes the bounds by absolute
constants. On a parent of width \(D=\delta_{j-1}\) use \(V\)-intervals
of widths \(b_1=Y^{-1/2}, b_2=Y^{-1/6}, b_3=Y^{-\kappa}\)
and a common first vertical length \(H_A=Y^{1-\kappa}\).
Here \(0<\kappa\ll\epsilon\).
The three exponents express the two conditions
\(Y b_j^2D^4\ll1\) and \(\delta_j\asymp(Yb_j)^{-1/3}\):
the former controls the remainder in \eqref{circle:eq:freeze-identity} and
the latter gives the child width for the frozen cubic cone.
At the last step the width is \(Y^{-(1-\kappa)/3}\); below we suppress
the resulting factors \(Y^{O(\kappa)}\). All estimates below use a
bounded number of sums, products and fixed powers of the widths.
We use the actual last width for the Fourier support test.

Write the reduced fraction \(h/\ell=u/v\) with \(v>0\), and consider
one dyadic range \(g\le L/v<2g\). Values \(g\asymp1\) include
\(v\asymp L\). Each ray contains \(O(g)\) points. Two distinct slopes
in this range differ in \(s\) by at least a constant times
\(g^2/(d_0L^2)\asymp g^2/W^2\), by the nonzero integer determinant
of the two reduced fractions. Thus an interval of width \(D\) contains
\(O(1+W^2D/g^2)\) rays, including its endpoints. On a single ray the
horizontal frequency pairs are distinct. Interpolating horizontal
orthogonality with the counting bound gives the \(L^q\) norm
\(O(g^{1-1/q})\), uniformly in the vertical variables.

On applying the cubic cone square-sum inequality at each of the three
scales, the resulting upper bound is \(T^\epsilon\) times the
\(\ell^2\) sum of the individual last-cap norms, with independent
static weights on the caps. Indeed the cell norms are summed in
\(\ell^q\) and
\[
 \left(\sum_C\Big(\sum_I z_{CI}^2\Big)^{q/2}\right)^{1/q}
 \le \left(\sum_I\Big(\sum_C z_{CI}^q\Big)^{2/q}\right)^{1/2}.
\]
The cell measures can be incorporated in \(z_{CI}\); the reassembly
after \eqref{circle:eq:cap-pair} applies to the individual positive
integrals on the right. Here the cubic cone estimate is
\cite[Corollary~2.13]{KLO} with \(N=3\) and \(q=12\).

In the range used for Theorem~\ref{circle:thm:barrier}, $Y/W^6$ grows by a fixed power of $T$. Choose $\kappa$ smaller than this margin. The last caps have width $Y^{-(1-\kappa)/3}\ll W^{-2}$, so each contains only a bounded number of distinct rays. The preceding separation and square-sum bound then immediately give
\[
 \|S_g\|_{12}\ll_\epsilon T^\epsilon g^{11/12}(1+W^2/g^2)^{1/2}
 \ll_\epsilon T^\epsilon(W+L^{11/12}).
\]
Here $S_g$ is the portion in the indicated multiplicity range. This is the elementary arithmetic mechanism sufficient for crossing $5/16$. The following paragraph treats the more general range needed for the stronger theorem.

For \eqref{circle:eq:static-twelve} we use the same square-sum argument for
every \(g\). At fixed \(V\) the three frequencies are
\(\lambda(1,s,1/(s-V))\). After factoring out \(\lambda/(s-V)\),
the remaining entries span the quadratic polynomials. A linear change of coordinates
therefore gives a quadratic cone, after splitting into a fixed number
of pieces to keep the radial parameter in a compact interval. On a
last cap the \(U\)-window of length \(\asymp Y\) permits subdivision
to width \(W^{-2}\), since \(Y\gg W^4\). When the last cap is already
narrower, no subdivision is needed. The finite-window square-sum
inequality with \(N=2,q=6\) gives \(T^\epsilon e_I^{1/2}g^{5/6}\)
for the sixth norm on a cap containing \(e_I\) rays: at most a bounded
number of rays meet each subinterval of width \(W^{-2}\).
The supremum bound is \(O(e_Ig)\). Interpolating the two bounds gives
\(T^\epsilon e_I^{3/4}g^{11/12}\) for its twelfth norm. As
\(\max_I e_I\ll1+M_3/g^2\) and \(\sum_Ie_I\ll1+W^2/g^2\),
the square sum over last caps is at most
\[
 T^\epsilon g^{11/12}(1+M_3/g^2)^{1/4}(1+W^2/g^2)^{1/2}
 \ll T^\epsilon(1+M_3)^{1/4}(W+L^{11/12}).
\]
Summing the logarithmically many \(g\)-ranges proves
\eqref{circle:eq:static-twelve}.

\end{proof}

\section{Pairs of Farey arcs}\label{circle:sec:secondspacing}

A good moment bound, by itself, does not yet give a good bound for the original sum. The Farey sample points may cluster exactly where the Fourier sum is large. We must now turn to the other side of the large sieve: the first-spacing estimate controls a norm with respect to Lebesgue measure, whereas its transfer to the arcs requires an arithmetical count. We give this estimate in two of the four sampling coordinates. Write \(n_Q\) for the number of arcs in the denominator range \(q\asymp Q=tR\), counted with their original multiplicities. Throughout this section, \(Y=HN/R^2\) and \(W=H/R\).

\begin{lemma}\label{circle:lem:pairs}
Let \(X_0\ge1\), \(q\asymp Q\), \(B\asymp X_0Q\), and let \(\mathcal A\) be a set of coprime positive integer pairs \((q,B)\), of size \(n\). Write \(\bar B\) for the multiplicative inverse of \(B\) modulo \(q\). For fixed implied constants, let \(\mathcal B\) count the ordered pairs in \(\mathcal A^2\) satisfying
\begin{equation}\label{circle:eq:pairconditions}
 \left\|\frac{\bar B}{q}-\frac{\overline{B'}}{q'}\right\|
 \ll \frac{R^2}{YQ^2},\qquad |qB-q'B'|\ll X_0Q^2/Y .
\end{equation}
For \(Q=tR\), \(t\ge1\), and \(Y\ge2\),
\begin{equation}\label{circle:eq:pairbound}
 \mathcal B\ll n(1+X_0/Y)+X_0^2(1+t^2)(R^2/Y)^2.
\end{equation}
\end{lemma}

\begin{proof}
Complete each pair to a matrix of determinant one by setting
\[
 g=\begin{pmatrix}\bar B&(\bar B B-1)/q\\q&B\end{pmatrix},
 \qquad 0\le\bar B<q .
\]
For the primed point add an integral multiple of the lower row to the upper row to realize the distance modulo one. There are boundedly many choices. Put
\[
 g^{-1}g'=\begin{pmatrix}u&b\\v&x\end{pmatrix},\qquad
 q'=qu+Bv,\qquad B'=qb+Bx .
\]
The first condition of \eqref{circle:eq:pairconditions} gives \(|v|\ll Z=R^2/Y\).
If \(v=0\), the two reduced fractions coincide modulo one, so \(q'=q\) and \(B'\equiv B\bmod q\). The second condition gives \(O(1+X_0/Y)\) choices for \(B'\).

On a dyadic range \(C\le |v|<2C\), \(C\ge1\), the identities \(u=(q'-Bv)/q\) and \(x=(q+vB')/q'\) give \(|u|,|x|\ll X_0C\). Choose \(u,v\) in \(O(X_0 C^2)\) ways. Since \(ux-vb=1\), \(x\) belongs to one class modulo \(|v|\), giving \(O(X_0)\) choices, and \(b\) is then determined. For a fixed matrix put \(\nu=B/q\). The second test becomes \(|F(\nu)|\ll X_0/Y\), where
\[
 F(\nu)=(u+v\nu)(b+x\nu)-\nu,\qquad F'(\nu)=2v(b+x\nu).
\]
On the interval where \(b+x\nu=B'/q\asymp X_0\), the derivative has fixed sign and magnitude \(\gg C X_0\). The permitted \(\nu\) therefore occupy an interval of length \(O((CY)^{-1})\). Distinct reduced fractions \(B/q\) have spacing \(\gg Q^{-2}\). Each matrix contributes \(O(1+Q^2/(CY))\) first points and each determines the next lower row. Summing over dyadic \(C\ll Z\) gives \(O(X_0^2(Z^2+ZQ^2/Y))\), with an empty sum allowed. This proves \eqref{circle:eq:pairbound}.
\end{proof}

For the reciprocal phase the rational \(a/q\) selected by the derivative determines the positive integer \(B=j_0q-a\), where \(j_0\) is the integer added to the derivative in \cite[(5.1)--(5.3)]{CGZZ}. Here \(X_0=T/M^2\), and \(M\alpha\in\{0,1/4,-1/4\}\) is the shift in the denominator of the reciprocal phase. The first coordinate is \(-\bar B/q\bmod1\). At the point \(\xi\) with derivative \(a/q\) one has \(\xi+M\alpha=\tfrac12\sqrt{Tq/B}\). At the nearest integer \(m_I\),
\[
 \gamma_Iq^3=\frac{Tq^3}{4(m_I+M\alpha)^3}
 =2T^{-1/2}(qB)^{3/2}(1+O(M^{-1})).
\]
The first and second tests in \cite[(5.9)]{CGZZ} imply \eqref{circle:eq:pairconditions}, since \(Y\ll M\) in the ranges below. Each rational occurs in at most two of the derivative intervals used to select it: their interiors are disjoint and the derivative is strictly monotone. Thus \eqref{circle:eq:pairbound} applies to the original indices, with a bounded multiplicity factor.

Set \(\rho=HT/M\). The particular length \(N\asymp M\rho^{-2/5}\) results from balancing the off-diagonal term in \eqref{circle:eq:pairbound} against \(n_0=M/N\). Indeed
\[
 X_0 R^2\asymp n_0,\qquad Y\asymp\rho(N/M)^2.
\]
The balance \(n_0^2/Y^2\asymp n_0\) gives this length. If \(X_0\ll Y\), then \(n_Q\ll n_0t^{-2}\) by \cite[(5.7)]{CGZZ}, and hence
\begin{equation}\label{circle:eq:deepBQ}
 B_Q\ll n_0t^2.
\end{equation}
In the remaining range we use the second estimate of \cite[Lemma~8.1]{Watt} at the actual height. Let \(N_{\rm I},N_{\rm II},N_{\rm III}\) be the three lengths in \cite[(5.1)]{CGZZ} and put
\[
 \mathfrak b=\frac{M^2R^4}{H^2N^4}(Q/H)^{2/3}.
\]
With \(N\ll N_{\rm III}\) and \(H^2N^3\ll MR^4\) (with the fixed constant required in \cite[(8.14)]{Watt}), the estimate needed is
\begin{equation}\label{circle:eq:wattext}
 B_Q\ll_\epsilon T^\epsilon\mathfrak b
  \left(1+(N/N_{\rm II})^{7/3}t^{-2/3}\right).
\end{equation}
For clarity, take the modulus in Watt's lemma equal to one and his parameters \((M_*,H_*,T_*)=(2M,2H,2T)\). The arc point and the four widths agree with \cite[(5.8)--(5.9)]{CGZZ} up to constant factors. In \cite[(8.11), (8.22)]{Watt} subdivide the first coordinate with \(V=1+4\Delta_1 Q^2\), where \(\Delta_1 Q^2\asymp R^4/(HN)\asymp (N_{\rm III}/N)^3\). Cauchy's inequality costs \(O(V)\). The second bound in \cite[(8.16)]{Watt} does not require his (8.15). The additional term relative to \(\mathfrak b\) is \(O((HN/R^2)(H/Q)^{2/3}NR^2/M)=O((N/N_{\rm II})^{7/3}t^{-2/3})\). Fixed dilations of the widths cost a bounded factor by covering and Cauchy's inequality, using the logarithm of the second coordinate. At the standard length specified in \cite[(5.1)]{CGZZ}, their (5.10) gives \(B_Q\ll_\epsilon T^\epsilon\mathfrak b\).

\section{The first bound: twelfth moment and Farey spacing}\label{circle:sec:barrierproof}

\begin{proof}[Proof of Theorem~\ref{circle:thm:barrier}]
Let \(\beta_0=34/109\), \(s_0=7\beta_0/2-1=10/109\), and write
\(\rho=T^p,\ M=T^m,\ H=T^h\), so that \(h=m+p-1\). By the reduction in Section~\ref{circle:sec:overview}, with cutoff \(\lfloor MT^{-\beta_0}\rfloor\), we have \(m\le1/2\) and \(p\le1-\beta_0\). The two classical exponent pairs \((2/7,4/7)\) and \((13/31,16/31)\) (see \cite{GK} or \cite[(2.2)]{CGZZ}) give
\[
 \frac{|S|}{H}\ll_\epsilon T^\epsilon
 \min\{(HT)^{2/7},\rho^{13/31}M^{3/31}\}+O(1).
\]
Here the usual additional term \(M^2/(HT)\) is at most one. Consequently we are done when \(h\le s_0\) or \(p\le p_0=137/218\), since
\[
 \frac{2(1+s_0)}7=\frac{13p_0+3/2}{31}=\beta_0.
\]
Let \(p_1=70/109\). The remaining range is divided at \(p_1\).

\medskip\noindent\textit{The new twelfth-moment range.}
For \(p_0\le p\le p_1\) and \(1-p+s_0\le m\le1/2\), take
\[
 N\asymp M\rho^{-2/5},\quad R^2\asymp M^3/(NT),\quad n_0=M/N.
\]
In the notation \(N=T^n, R\asymp T^r, W\asymp T^w, Y\asymp T^y\), the power exponents are
\begin{equation}\label{circle:eq:barrier-powers}
 n=m-2p/5,\quad r=m+p/5-1/2,\quad
 w=4p/5-1/2,\quad y=p/5.
\end{equation}
All comparisons are up to fixed multiplicative constants. The following are exact minima of the indicated affine expressions over this closed trapezoid (obtained at its four vertices):
\[
\begin{array}{c|c@{\qquad}c|c}
 n-1/10&101/1090&r&17/218\\
 h-r&3/1090&n-h&11/109\\
 m-n&137/545&2r-h&7/109\\
 4m-h-3n-1&137/1090&n-r-2w&19/218\\
 y+2m-1&3/109&y-6w&5/109\\
 m-y&35/109&&
\end{array}
\]
Thus the hypotheses of Sections~\ref{circle:sec:sampling} and \ref{circle:sec:transfer} hold with power margins; in particular \(N/R\gg W^2\), \(X_0\ll Y\ll M\), and \(Y\gg W^6\). The exponent of \(H^2N^3/(MR^4)\) is zero. If a small fixed constant is required in the inherited Farey hypotheses, choose the fixed constant in \(N\asymp M\rho^{-2/5}\) sufficiently small: this ratio is proportional to \(N^5\) at fixed \(H,M,T\), so the condition is achieved without changing any exponent. The radius convention for \(R\) and the phase derivative hypotheses are those in \cite[(5.2)--(5.3)]{CGZZ}.

By \eqref{circle:eq:deepBQ}, \(B_Q\ll n_0t^2\) and \(n_Q\ll n_0t^{-2}\). Also \(P\asymp W^2Y^2t^2\asymp W^2n_0t^2\). By \eqref{circle:eq:static-twelve} and \eqref{circle:eq:static-reduction}, the common normalized norm \(D_{12}=\sup_\mu\|F_\mu^*\|_{12,\#}/\sqrt{KL}\) is \(\ll_\epsilon T^\epsilon t\). Applying \eqref{circle:eq:sampling} with \(q=12\), multiplying by \(R^2\sqrt{KL}/(HQ)\asymp\sqrt{N/H}\), we obtain for each denominator block the bound
\[
 \frac{M}{\sqrt{HN}}W^{1/6}t^{-4/3}D_{12}
 \ll_\epsilon T^\epsilon\frac{M}{\sqrt{HN}}W^{1/6}t^{-1/3}.
\]
The transformation errors in Section~\ref{circle:sec:sampling} are dominated by the same bound after summation over denominators. Summing the blocks and substituting \eqref{circle:eq:barrier-powers} gives
\begin{equation}\label{circle:eq:barrier12}
 \frac{|S|}{H}\ll_\epsilon T^{5/12-p/6+\epsilon}\le T^{\beta_0+\epsilon}.
\end{equation}
The final inequality uses \(p\ge p_0\), and equality of the exponents holds at \(p=p_0\).

\medskip\noindent\textit{The larger-oscillation range.}
For \(p_1\le p\le1-\beta_0\) and \(h\ge s_0\), use the three standard lengths of \cite[(5.1)]{CGZZ} and their distribution-based estimate (5.4), not their Sections 3--4. Put \(\tau=1-p\). To justify use at these slightly different endpoints, the size computations of their Section 5.2 apply with \(s=s_0\) and \(\tau\in[34/109,39/109]\). The three candidate exponents of \(N\) have lower bounds
\[
 \tau+s_0+(22\tau-17)/35,\quad (6\tau+s_0-1)/7,\quad
 (6\tau+5s_0-2)/3.
\]
The upper bounds for the powers of \(H/R^2,H/N,R/H,N/M,HN^3T/M^4,H^2N^3/(MR^4)\) are respectively the maxima of the pairs
\[
\begin{gathered}
 ((8-33\tau)/70,(1-3\tau-s_0)/3),\quad
 ((17-57\tau)/35,(2-6\tau-2s_0)/3),\\
 (3(8\tau-3)/35,(3\tau-2s_0-1)/6),\quad
 ((22\tau-17)/35,(-\tau-6s_0-1)/7),\\
 ((31\tau-16)/35,(\tau-1)/5),\quad ((8\tau-3)/7,(8\tau-3)/16).
\end{gathered}
\]
At the two endpoints the least of the lower bounds is respectively \(12/109,135/763\), and the largest upper bound is respectively \(-1/109,-15/1744\). Affinity verifies the inequalities throughout. In particular the standard Farey and Watt hypotheses used in (5.4) are satisfied. This verification does not invoke their middle-range pair count.

The two terms of (5.4) are \(A=M(HN)^{-1/2}W^{2/9}\) and \((H/M)^{1/2}A^{3/2}\). By (5.5) of the same reference, the first term is bounded by the sum of powers with exponents \((10-p)/30\), \((2m+1)/6\) (only if \(10m<5-p\)), and \((14-4p-7m)/27\). The first is at most \(\beta_0\) since \(p\ge p_1\); in its branch the second is no larger than the first. The third is at most
\[
 \frac{7+3p-7s_0}{27}\le
 \frac{10-3\beta_0-7s_0}{27}=\beta_0.
\]
Since \(H/M=T^{-\tau}\) with \(\tau\ge\beta_0\), the second term of (5.4) is also \(O(T^{\beta_0})\). This proves the required bound on all dyadic blocks. The Fourier reduction concludes the proof for both errors. Notice what has happened: the entire intermediate range has been absorbed into the Farey-based method itself. The next section asks how much further the same frequency geometry can take us.
\end{proof}

\begin{remark}
The overlap calculation is transparent: the classical bound \((13p+3/2)/31\) increases in \(p\), whereas the new twelfth-moment bound \(5/12-p/6\) decreases. Their intersection is \(p_0\), not the old transition \(5/8\). At the balanced length, \(W=T^{4p/5-1/2+o(1)}\) and \(Y=T^{p/5+o(1)}\). The inequality \(Y\gg W^6\) near this transition is the reason the high moment is available without a further power cost. The separation mechanism of Section~\ref{circle:sec:local} and the determinant-one count of Section~\ref{circle:sec:secondspacing} are both essential to this argument. The eighth-moment calculation below is not used.
\end{remark}

\section{Eighth moment: high-order vanishing and integer strips}\label{circle:sec:eight}
The twelfth-moment argument in Section~\ref{circle:sec:local} uses the nonzero determinant of two distinct reduced slopes. Its most favorable range is $Y\gg W^6$, where the terminal cubic cap is fine enough to resolve distinct rays. In the range relevant to our stronger bound this separation is no longer available uniformly. A cap can contain several distinct rational slopes, so it is necessary to understand their additive relations rather than just count the rays.

We now exploit the fourth frequency function in a different way. The key observation is that a signed frequency relation is a linear functional on a four-dimensional space of rational functions. We can choose the test function in this space to have a prescribed high-order zero. A carefully chosen zero suppresses one group of frequencies, and the remaining terms then satisfy an additional arithmetic constraint. This is the part of the proof in which the geometry of the cubic cone yields more than a generic moment estimate. We return to the notation of Section~\ref{circle:sec:local}.

\begin{proposition}\label{circle:prop:static-eight}
For $Y=W^\zeta$, $10/3\le\zeta\le51/10$, and $2\le W,Y,L\ll T^{O(1)}$, under the standing hypotheses on the slope interval and $s-V$,
\begin{equation}\label{circle:eq:static-eight}
 \frac{\|S\|_8}{Wt}\ll_\epsilon T^\epsilon
 (1+W^2Y^{-1/2})^{1/4}(1+W^2Y^{-9/16})^{1/8}.
\end{equation}
\end{proposition}

We give the proof in stages. After cone localization the eighth power gives a product of two
fourth powers on angular intervals. Estimating each interval by its
total number of points disregards how the two sums can have opposite
horizontal frequencies. We pass to a second power on one interval
and a sixth power on the other. The second power has just two
endpoints. A function with a triple zero on the second interval then
constrains the difference of these endpoints to a narrow strip in
\(\mathbb Z^2\). The center of the strip is independent of the
vertical cell used to linearize the phase. This is the point to watch closely: a narrower strip for each cell would not, by itself, give the required averaged bound. It is this independence that permits counting the strips over the whole slope interval.

\begin{proof}
\medskip\noindent\emph{Step 1: multiplicities and a local sixth moment.}
Use the grids of \eqref{circle:eq:three-grids}, the same physical windows, and the dyadic multiplicity $g$ from the preceding twelfth-moment proof. The cubic square-sum estimate and the cell reassembly also apply with $q=8$. 
For \(g>\sqrt{M_3}\) each last cap contains \(O(1)\) rays, so the
eighth norm is at most
\[
 T^\epsilon g^{7/8}(1+W^2/g^2)^{1/2}
 \ll T^\epsilon(W+L^{7/8}).
\]
We may therefore restrict to \(g\le\sqrt{M_3}\) in the proof of
\eqref{circle:eq:static-eight}. In particular every child of width \(\delta_j\)
contains \(O(M_j/g^2)\) rays and \(O(M_j/g)\) points.

The sixth moment will control the group that is not being isolated by the polynomial test. It is important to obtain a bound for this group which is uniform in its horizontal Fourier coefficient. We first estimate its zero coefficient, the sixth moment itself.
Use the frozen vertical coordinates \(A,B\) of \eqref{circle:eq:freeze-identity},
and fix \(B\). The \(B\)-phase can be absorbed into the coefficients.
The first vertical phase is \(\lambda A/(s-c)\), where \(c\) is the
physical cell center. The same quadratic cone estimate now splits
each child of width \(\delta=\delta_j\) to width \(H_A^{-1/2}\).
This follows also directly by normalizing the child to unit width:
the change of polynomial basis enlarges a vertical frequency increment
by \(O(\delta^{-2})\), so an increment of size \(H_A^{-1}\)
is admissible at the rescaled radius \(H_A\delta^2\).
Put \(R_0=1+W^2Y^{-1/2}\). For the numbers \(n_i\) of rays in
the subintervals we have
\(\max n_i\ll Y^{O(\kappa)}(1+R_0/g^2)\) and
\(\sum n_i\ll M_j/g^2\). The sixth norm on one subinterval is
\(O((n_i g)^{5/6})\) by horizontal orthogonality and the supremum
bound. Cubing the sum of its squared bounds, and using
\(\sum n_i^{5/3}\le(\max n_i)^{2/3}\sum n_i\), gives
\begin{equation}\label{circle:eq:child-six}
 \fint |S_I|^6\ll_\epsilon
 T^\epsilon M_j^3g^{-1}(1+R_0/g^2)^2
 \ll T^\epsilon M_j^3 R_0^2.
\end{equation}
Here the average includes both horizontal variables and a translated
\(A\)-interval of length \(H_A\). The estimate applies also with the
decaying product weight of \eqref{circle:eq:cap-pair}, by summation over
translates. With \(V\) fixed it holds for the original phase on a
last cap, by the same argument with \(c=V\).

\medskip\noindent\emph{Step 2: the four constraints and the two-point difference.}
Consider two children \(I,J\) of one parent whose centers
\(u=s_I,v=s_J\) are separated by \(|u-v|=k\delta\).
Write \(r_I=\bar v+d_0u,\ r_J=\bar v+d_0v\).
For \(k\) larger than a fixed constant, bound the \(4+4\) product
in \eqref{circle:eq:cap-pair} by the half-sum of the \(2+6\) and \(6+2\)
products. Explicitly, for nonnegative $A_1,A_2$,
\[
 A_1^4A_2^4\le\tfrac12(A_1^2A_2^6+A_1^6A_2^2).
\]
This change of moment is useful because one group now consists of precisely one positive and one negative frequency, rather than two of each. By symmetry take $I$ as that group, with endpoints $(\ell_+,h_+)$ and $(\ell_-,h_-)$. Expand the $2+6$ moment against the positive band-limited weight.
For a surviving tuple, if \(\mathcal D(f)=\sum\pm\lambda f(s)\)
denotes its total signed difference, horizontal orthogonality and
vertical Fourier support imply
\[
 \mathcal D(1)=\mathcal D(s)=0,\qquad
 |\mathcal D((s-c)^{-1})|+|\mathcal D((s-c)^{-2})|\ll\delta^3.
\]
The first two conditions are exact because the horizontal integration is over the integer torus. The remaining two are approximate: the Fourier support of the vertical weight confines their differences to $O((Yb)^{-1})=O(\delta^3)$. These constraints act on any element of $\mathcal V_c$ in Section~\ref{circle:sec:freeze}. In particular, if $P(s)=a_0+a_1s+a_2(s-c)^{-1}+a_3(s-c)^{-2}$, then
\[
 |\mathcal D(P)|\ll (|a_2|+|a_3|)\delta^3.
\]
This is the point at which the analytic cone estimate becomes an algebraic problem.

Let $a=\ell_+-\ell_-$ and $b'=h_+-h_-$ for the two endpoints in $I$. We first need separate control of their radial difference and their angular difference. A single triple-zero test will ultimately control a combination of the two, but it cannot by itself control the signed Taylor remainder. We therefore begin with two Hermite interpolation functions. To construct them put \(d=v-u,\ z=(s-u)/d,\ q_0=u-c\), and define
\[
 P_0(s)=\frac{q_0^2(1-3z^2+2z^3)+2q_0d(z-2z^2+z^3)}{(s-c)^2},
 \qquad P_1(s)=\frac{q_0^2d(z-2z^2+z^3)}{(s-c)^2}.
\]
These are the usual cubic Hermite basis polynomials, adjusted by $(s-c)^2$ so that they belong to $\mathcal V_c$. They satisfy
\[
\begin{array}{c|rrrr}
 &P(u)&P'(u)&P(v)&P'(v)\\ \hline
 P_0&1&0&0&0\\
 P_1&0&1&0&0
\end{array}
\]
Indeed, the numerator of $P_0$ has value $q_0^2$ and derivative $2q_0$ at $u$, whereas the numerator of $P_1$ has value zero and derivative $q_0^2$. Both numerators vanish to second order at $v$. In the basis
\(1,s,(s-c)^{-1},(s-c)^{-2}\), the last two coefficients are
\(O(|d|^{-3})\) for \(P_0\) and \(O(|d|^{-2})\) for \(P_1\),
by polynomial division. Their second derivatives within the two
caps are \(O(|d|^{-2})\) and \(O(|d|^{-1})\), directly from the displayed polynomials. Applying the preceding bound for $\mathcal D(P)$, the errors from evaluating either test on the six points in $J$ are at most $O(\delta^2/|d|^2)$ and $O(\delta^2/|d|)$, respectively. The same Taylor bounds apply to the two points of $I$ after subtracting their constant or linear main terms. Thus
\[
 \frac{|a|}{L}\ll \frac{\delta^3}{|d|^3}+\frac{\delta^2}{|d|^2},\qquad
 |\sigma|\ll\frac{\delta^3}{|d|^2}+\frac{\delta^2}{|d|}.
\]
With $|d|=k\delta$ and $k\gg1$, this gives
\[
 |a|/L\ll k^{-2},\qquad
 |\sigma|=\left|\lambda_+(s_+-u)-\lambda_-(s_--u)\right|
 =\frac{|b'-r_Ia|}{Ld_0}\ll\delta/k .
\]
In particular $|s_+-s_-|\ll\delta/k$. To see this explicitly, use
\[
 \sigma=\lambda_+(s_+-s_-)+(a/L)(s_--u),\qquad |s_--u|\ll\delta,
\]
and $\lambda_+\asymp1$. We have obtained a preliminary thin region for the two integer differences. The next step strengthens this control by exploiting a different vanishing condition.

\medskip\noindent\emph{Step 3: the triple-zero test and a cell-independent strip.}
The preceding tests vanish to order two at the center of $J$. In the same four-dimensional space we can impose a zero of order three at $v$. This is the algebraic observation on which the improvement rests. Take
\[
 F(s)=\frac{(s-v)^3}{(s-c)^2},\qquad F(v)=F'(v)=F''(v)=0.
\]
There is a methodological parallel with the use of prescribed high-order vanishing in Green's presentation of the Landau--Siegel zero argument \cite[Section~3 and Appendix~A]{GreenSiegel}, discussed by Tao \cite[Section~2]{TaoSiegel}. In that setting, resultants bound the total multiplicity of zeros of a polynomial of controlled degree, while a basis adapted to Frobenius yields extra divisibility. Here the signed frequency functional and Hermite interpolation turn a prescribed high-order zero into an integer strip. We use no resultants or zero-free-region theorem in the present proof.

The coefficients of $F$ in the same basis
are bounded, and \(F=O(\delta^3)\) on \(J\). We obtain
\(|\lambda_+F(s_+)-\lambda_-F(s_-)|\ll\delta^3\).
The crucial issue is the accuracy with which we can linearize the two surviving terms. Taken separately, the two quadratic Taylor errors can have size $O(|d|\delta^2)$, larger than the required $O(\delta^3)$ by a factor $k$. We must estimate their signed difference instead. On $I$ the remainder $E_1$ after the linear Taylor polynomial of $F$ at $u$ has size \(O(|d|\delta^2)\) and derivative
\(O(|d|\delta)\). Its signed two-term difference is bounded by
\[
 O\bigl(|d|\delta^2 |a|/L+|d|\delta |s_+-s_-|\bigr)=O(\delta^3).
\]
Thus \(|F(u)a/L+F'(u)\sigma|\ll\delta^3\), where \(\sigma\) in
this identity is signed. Direct differentiation gives
\[
 |F'(u)|\asymp |d|^2,\qquad
 \frac{F(u)}{F'(u)}=
 \frac{(u-v)(u-c)}{(u-c)+2(v-c)}
 =\frac{u-v}{3}+O(d^2).
\]
The common sign of $u-c,v-c$ bounds the denominator away from zero. More explicitly, the difference of the displayed quotient from $(u-v)/3$ is
\[
 \frac{2(u-v)^2}{3\big((u-c)+2(v-c)\big)}.
\]
This is where the dependence on the freezing center is reduced to a quadratic error in the separation. Dividing the signed relation by $F'(u)$ therefore gives
\[
 \left|\sigma+\frac{u-v}{3}\frac aL\right|
 \ll \frac{\delta^3}{|d|^2}+|d|^2\frac{|a|}{L}
 \ll \frac{\delta}{k^2}+\delta^2.
\]
Here it is essential to use the first estimate of Step 2 for $a$. Since $Ld_0\sigma=b'-r_Ia$ and $d_0(u-v)=r_I-r_J$, multiplying by \(Ld_0\) and using \(|d|^2|a|\ll L\delta^2\) gives
\begin{equation}\label{circle:eq:triple-strip}
 |a|\ll A_0=L/k^2,\qquad |b'-r_*a|\ll E_0
 =Ld_0(\delta/k^2+\delta^2),\qquad r_*=(2r_I+r_J)/3 .
\end{equation}
This is stronger than just a bound on the distance of two slopes. It confines the two-dimensional integer difference $(a,b')$ to a thin strip, and the slope $r_*=(2r_I+r_J)/3$ of that strip has no dependence on the physical center $c$. The smaller width and the independence of $c$ must both be kept: they are what makes an averaged arithmetic bound possible. Figure~\ref{circle:fig:triple-zero} illustrates the mechanism.

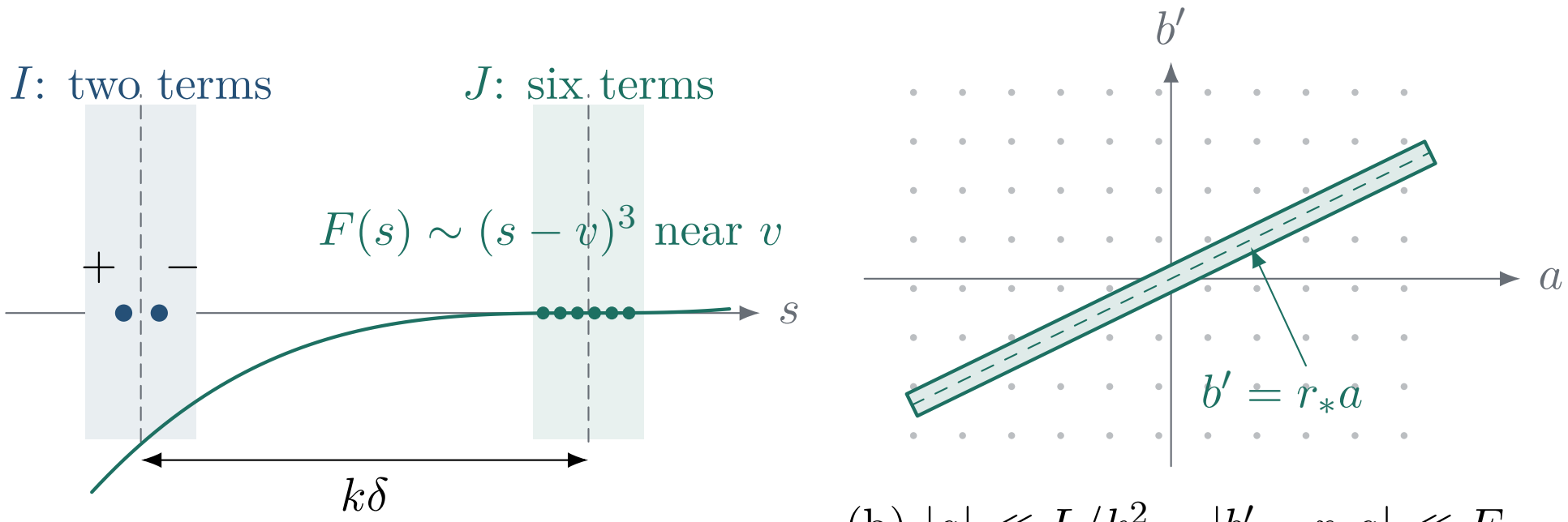
\begin{figure}[htbp]
\centering
\begin{tikzpicture}[x=1cm,y=1cm,>=Latex,font=\small]
\begin{scope}
 \draw[->,phasegray] (0,1.25)--(6.15,1.25) node[right] {$s$};
 \fill[phaseblue!10] (0.65,0.22) rectangle (1.55,2.95);
 \fill[phasegreen!10] (4.3,0.22) rectangle (5.2,2.95);
 \draw[phasegray,densely dashed] (1.1,0.2)--(1.1,3.03) (4.75,0.2)--(4.75,3.03);
 \draw[phasegreen,thick,domain=0.7:5.9,samples=80] plot (\x,{1.25+0.022*(\x-4.75)^3});
 \foreach \x in {0.96,1.25}{\fill[phaseblue] (\x,1.25) circle(2.0pt);}
 \foreach \x in {4.38,4.52,4.66,4.80,4.94,5.08}{\fill[phasegreen] (\x,1.25) circle(1.5pt);}
 \node[phaseblue] at (1.1,3.13) {$I$: two terms};
 \node[phasegreen] at (4.75,3.13) {$J$: six terms};
 \node[above] at (1.1,1.35) {$+\quad-$};
 \node[phasegreen,anchor=west] at (2.4,1.92) {$F(s)\sim (s-v)^3$ near $v$};
 \draw[<->] (1.1,0.05)--(4.75,0.05) node[midway,below] {$k\delta$};
 \node at (3.0,-0.65) {(a) Suppress the six terms to third order};
\end{scope}
\begin{scope}[shift={(7.0,0)}]
 \draw[->,phasegray] (0,1.53)--(5.35,1.53) node[right] {$a$};
 \draw[->,phasegray] (2.5,0)--(2.5,3.3) node[above] {$b'$};
 \foreach \x in {0.4,0.8,...,4.8}{\foreach \y in {0.25,0.65,...,3.05}{\fill[phasegray!45] (\x,\y) circle(0.8pt);}}
 \begin{scope}[shift={(2.5,1.53)},rotate=26]
  \fill[phasegreen!14] (-2.35,-0.10) rectangle (2.35,0.10);
  \draw[phasegreen,thick] (-2.35,-0.10) rectangle (2.35,0.10);
  \draw[phasegreen,dashed] (-2.35,0)--(2.35,0);
 \end{scope}
 \node[anchor=west,phasegreen] at (2.6,0.6) {$b'=r_*a$};
 \draw[->,phasegreen] (3.6,0.82)--(3.15,1.79);
 \node[align=center] at (2.6,-0.50) {(b) $|a|\ll L/k^2$,\quad $|b'-r_*a|\ll E_0$};
\end{scope}
\end{tikzpicture}
\caption{The two groups in the mixed $2+6$ moment and the resulting integer strip. The left panel depicts the cubic behavior at $v$; the actual test is $F(s)=(s-v)^3/(s-c)^2$. The right panel is a schematic in the $(a,b')$ lattice, not a claim about the actual number of points on any one strip. Its central slope is independent of the physical freezing cell.}\label{circle:fig:triple-zero}
\end{figure}

\medskip\noindent\emph{Step 4: averaging over the strips.}
For fixed signed index difference of the two children, the $r_*$
form a translated grid of spacing \(\asymp d_0\delta\) across all
parents. In particular, it is possible to average the integer
condition in \eqref{circle:eq:triple-strip} before optimizing over parent
coefficients.

Set the three cutoffs \(k_{j,*}=C Y^{u_j}\), where
\[
 (u_1,u_2,u_3)=(11/144,1/36,0)
\]
and \(C\) is a sufficiently large constant. For a far pair
\(k>k_{j,*}\) we have \(E_0\ll1\): the smallest of
\(a_j+2u_j\) is \(23/72\), \(2a_j\ge1/3\), and
\(W Y^{-23/72}\le W^{-7/108}\).
The term \(a=0\) contributes \(O(1)\) choices. For each
\(1\le|a|\ll A_0\) there are \(O(1+d_0|a|)\) possible integers
\(b'\) as \(r_*\) ranges over the macrointerval. For fixed \(b'\)
the fraction of grid positions in the strip is
\(O(\delta+E_0/(d_0|a|))\), by dividing its length by the grid spacing
and adding one endpoint. The point of averaging is that a particular narrow strip can contain many lattice points if its slope happens to be arithmetically special. Rather than assert a uniform area estimate for every strip, we sum over its grid of slopes. For $a\ne0$, multiplication of the number of possible $b'$ by the fraction of admissible grid positions gives the bound
\[
 \sum_{1\le |a|\ll A_0}(1+d_0|a|)
       \left(\delta+\frac{E_0}{d_0|a|}\right)
 \ll \delta A_0+d_0\delta A_0^2
       +\frac{E_0}{d_0}\log(2+A_0)+E_0A_0 .
\]
Adding the $a=0$ contribution, substituting $A_0,E_0$ from \eqref{circle:eq:triple-strip}, and using $d_0 L^2\asymp W^2$ and $M_j=W^2\delta$, the average number of differences is at most
\begin{equation}\label{circle:eq:mean-strips}
 T^\epsilon\bigl(1+L\delta/k^2+L\delta^2+M_j/k^4+
                         M_j\delta/k^2\bigr).
\end{equation}
The normalization counts all grid positions, including empty caps.

We now put this arithmetic estimate back into the mixed moment. For a fixed vertical point $y$, write $x=(\alpha,\omega)$ in the original integer-character coordinates (or pull the skew period lattice back to these coordinates), and expand the horizontal Fourier series
\[
 |S_I(x,y)|^2=\sum_{\mathbf d\in\mathbb Z^2}A_{I,\mathbf d}(y)e(\mathbf d\cdot x),
 \qquad |S_J(x,y)|^6=\sum_{\mathbf d\in\mathbb Z^2}C_{J,\mathbf d}(y)e(\mathbf d\cdot x).
\]
The horizontal integral pairs $A_{I,\mathbf d}$ with $C_{J,-\mathbf d}$. After integration against the vertical weight, all differences outside \eqref{circle:eq:triple-strip} have zero contribution, by the four constraints proved above. It is only at this point that we take absolute values of the surviving Fourier coefficients. For each retained horizontal difference the coefficient of
\(|S_I|^2\) has modulus \(O(M_j)\), since specifying one endpoint
determines the other. The modulus of the complementary horizontal
coefficient of \(|S_J|^6\) is at most its horizontal mean.
Equation \eqref{circle:eq:child-six} bounds its weighted vertical integral.
Thus the cost per difference is \(O_\epsilon(T^\epsilon M_j^4R_0^2)\).
In this argument all tuples with an impermissible difference were
removed from the integral by Fourier support before estimating the
remaining coefficients in absolute value.

\medskip\noindent\emph{Step 5: the far--near recursion.}
At a given angular scale the strip count is useful for separated children, but it would be wasteful to apply it when their separation is comparable to their widths. We retain the near pairs as single-cap eighth moments and let a finer scale deal with them. This gives a recursion for the positive moments, rather than treating the two classes by independent worst-case bounds.

For each level let
\[
 Z_j=W^{-8}\delta_{j-1}^{-3}
 \sum_{|P|=\delta_{j-1}}\sup_{|c_{\ell h}|\le1}\fint |S_P|^8 ,
\]
with the bounded macrorectangle enlargements of the preceding
localization argument. Write \(B=B_j\), \(k_*=k_{j,*}\).
At dyadic distances \(k<|i-i'|\le2k\) there are \(O(k)\) choices
of signed grid displacement. This range therefore has relative
weight \(O(k/B)\) among all pairs. The normalization of the point
count is
\[
 W^{-8}\delta_{j-1}^{-3}B^2(\delta_{j-1}^{-1}B^2)M_j^4=1.
\]
Indeed, there are $O(\delta_{j-1}^{-1})$ parents and $O(B^2)$ ordered child pairs per parent. The factor $M_j^4$ is the cost per horizontal difference and $B^2$ is the eighth-power coefficient of the cubic cone
estimate \cite[Theorem~5.3]{GMO}, and the parent and child pairs
account for the term in parentheses. Sum \eqref{circle:eq:mean-strips} with
weight \(k/B\) for \(k>k_*\). The two area terms cost
\(O(M_j/(Bk_*^3)+M_j\delta/(Bk_*))\), and \(k_*^2\delta\ll1\)
absorbs the latter. The endpoint errors \(L\delta^2+L\delta/(Bk_*)\)
are \(O(t)\) using \eqref{circle:eq:three-grids} and \(Y\ge W^{10/3}\).
For \(k\le k_*\), use \(|S_I|^4|S_J|^4\le
(|S_I|^8+|S_J|^8)/2\). A child has \(O(k_*)\) partners. These
positive single-cap integrals reassemble across physical cells with
the same static Fourier modes, before the supremum in \(Z_{j+1}\)
is taken. As \(\delta_{j-1}^{-3}B^3=\delta_j^{-3}\), we have proved
\begin{equation}\label{circle:eq:eight-recurrence}
 Z_j\ll_\epsilon T^\epsilon
 \bigl(R_0^2(1+t+M_j/(Bk_*^3))+(k_*/B)Z_{j+1}\bigr).
\end{equation}
Finally \(\|S_I\|_\infty\ll M_3\) on a last cap. Multiplying
\eqref{circle:eq:child-six} by \(M_3^2\) and summing over the
\(O(\delta_3^{-1})\) last caps gives \(Z_4\ll_\epsilon
T^\epsilon M_3 R_0^2\).

\medskip\noindent\emph{Step 6: balancing the three scales.}
The recursion \eqref{circle:eq:eight-recurrence} isolates two opposing costs. Taking a larger separation threshold decreases the far-pair strip-counting term, but increases the coefficient of the next-level moment. To see the choice of cutoffs, put $e_4=a_3$. If the next level
costs \(W^2Y^{-e_{j+1}}\), the two nonconstant costs in
\eqref{circle:eq:eight-recurrence} have exponents of decay in \(Y\)
given by \(2a_j-a_{j-1}+3u_j\) and
\(e_{j+1}+a_j-a_{j-1}-u_j\). Equating these exponents gives
\[
 u_j=\frac{e_{j+1}-a_j}{4},\qquad
 e_j=2a_j-a_{j-1}+3u_j.
\]
Starting from the terminal bound $e_4=a_3=1/3$ yields the following values, in the order in which the recursion is evaluated:
\[
\begin{array}{c|cccc}
 j & a_{j-1}&a_j &u_j&e_j\\\hline
 3&5/18&1/3&0&7/18\\
 2&1/6&5/18&1/36&17/36\\
 1&0&1/6&11/144&9/16
\end{array}
\]
Thus the power $9/16$ comes from the cubic vanishing estimate for the separated pairs and the re-use of the moment estimate at the finer scale for the near pairs. The scale gains are not independent numerical optimizations.
The three choices obey \(1\ll k_*\ll B\) up to fixed endpoint
constants. With \(\kappa\) small enough in terms of \(\epsilon\),
we conclude that \(Z_1\ll_\epsilon T^\epsilon
R_0^2(1+t+W^2Y^{-9/16})\). Taking eighth roots and adding back
the large-ray ranges proves \eqref{circle:eq:static-eight}.
\end{proof}

\section{The stronger bound: combining the spacing estimates}\label{circle:sec:global}

\begin{proof}[Proof of Theorem~\ref{circle:thm:circle}]
Write \(\beta=295/949\), \(p=\log_T\rho\), \(\tau=1-p\), \(m=\log_T M\), \(h=m-\tau\), and \(s=7\beta/2-1\). It suffices to treat \(m\le1/2,\ \tau\ge\beta\). Integer roundings of the power-scale lengths below affect only fixed factors. Small perturbations of the exponents will be denoted by \(\eta>0\), chosen sufficiently small in terms of \(\epsilon\).

To specify precisely the analytic input to the optimization, let \(D_q\) denote the common upper bound for the normalized complete-prefix norms \(\|(F_\mu)^*\|_{L^q_\#}/\sqrt{KL}\), including the finitely many derivative indices in the sampling inequality. By \eqref{circle:eq:static-reduction}, \eqref{circle:eq:static-eight} and \eqref{circle:eq:static-twelve}, the bounds required below are
\begin{align}
 D_{12}&\ll_\epsilon T^\epsilon t(1+W^2Y^{-1/3})^{1/4}
 &&(Y\gtrsim W^4),\label{circle:eq:input12}\\
 D_8&\ll_\epsilon T^\epsilon t(1+W^2Y^{-1/2})^{1/4}
             (1+W^2Y^{-9/16})^{1/8}
 &&(W^{10/3}\lesssim Y\lesssim W^{51/10}).\label{circle:eq:input8}
\end{align}
These inequalities follow from Propositions~\ref{circle:prop:static-spacing} and~\ref{circle:prop:static-eight} and \eqref{circle:eq:static-reduction}, including the endpoint and derivative terms. For a block \(Q=tR\) the sampling inequality \eqref{circle:eq:sampling}, after division by \(H\), gives
\begin{equation}\label{circle:eq:factorraw}
 \frac{R^2\sqrt{KL}}{HQ}\, P^{1/q} n_Q^{1-2/q}B_Q^{1/q}D_q,\qquad
 P\asymp H^4N^2Q^2/R^8 .
\end{equation}
Additionally the transformation errors contribute \(O_\epsilon(T^\epsilon M/\sqrt{HN})\). At the balanced length of \eqref{circle:eq:deepBQ}, \(P/(n_0t^2)\asymp W^2\). With \eqref{circle:eq:deepBQ}, the factor preceding \(D_q\) in \eqref{circle:eq:factorraw} is at most
\[
 \frac{M}{\sqrt{HN}}W^{2/q}t^{-2+8/q}.
\]
With \(B_Q\ll T^\epsilon\mathfrak b\) it is at most \(T^\epsilon M(HN)^{-1/2}W^{4/(3q)}t^{-2+20/(3q)}\). When using \eqref{circle:eq:wattext}, multiply the latter expression by the \(1/q\) power of the parenthesis there. For both \(q=8,12\) these powers of \(t\) absorb the factor \(t\) in \eqref{circle:eq:input12} and \eqref{circle:eq:input8}. Summing over \(Q\) costs a logarithm.

Put
\[
 p_a=\frac{1251}{2000},\quad p_l=\frac{37}{58},\quad
 p_x=\frac{641}{1000},\quad p_s=\frac{659}{1000},\quad
 p_m=\frac23,\quad p_r=\frac{640}{949}.
\]
If \(h\le s\) or \(p\le p_a\), the two classical inequalities of \cite[(2.2)]{CGZZ} apply: \(2(1+s)/7=\beta\), \((13p_a+3/2)/31<\beta\), and \(M^2/(HT)\le1\). For \(h\ge s,\ p_a\le p\le p_l\), use the argument of \cite[\S\S3--4]{CGZZ} with \(x=(11p+1)/15+\eta\) and \(J=\lceil T^x/M\rceil\). We record the checks since this differs from their fixed value of \(MJ\). With \(U=\rho/M\), their quantities \(a,b\) in (4.1) are \(\rho^5/(MJ)^6,\ \rho^4/(MJ)^5\). Substitution into (3.11) and (4.2) bounds the powers required to be negative by
\[
 \tfrac12-x,\ 5p-6x,\ \tfrac52-4p,\ 4p-5x,\ p+2-5x,\ 
 5p-4x-1-s,\ 9p-1-9x,\ 6p+\tfrac32-10x,\ 7x-6p.
\]
At \(\eta=0\) their respective maxima at \(p_a,p_l\) are \(-1/1500,-1/58\). The remaining requirement is \(11p+1-15x\le0\). Affinity and a sufficiently small positive \(\eta\) give power margins throughout. In particular \(J/U\ll1\), \(\rho(J/U)^7\ll1\), \(\rho(J/U)^6\gg1\), and \(\rho/U^5=o(1)\). The bounds in (4.2) needed below are
\[
 a,\ UJ^{-5},\ Jb,\ HJb^2,\ \rho b^2/U^3,\ \rho b/(HU^3)=o(1),
 \qquad H\rho b^3/U^3\ll1 .
\]
Here \(H/U=M^2/T\le1\), including \(M\asymp \sqrt T\). The diagonal part (4.5) is admissible since \(HUb^3=aHJb^2\). In their nonzero-integer branch let \(r_1\) be a dyadic value of the relative dual difference, \(U^4/\rho\ll r_1\ll a\). Then \(b/r_1\ll \rho b/U^4=UJ^{-5}=o(1)\), as required in the inversion (4.7). Put \(K_1=Ur_1,\ Z_1=\rho r_1/U^4,\ D_1=Hb^2/r_1\), and take \(Q_1=\lfloor c\rho b r_1/U^3\rfloor\) with \(c\) a suitably small absolute constant. If \(Q_1<2\), (4.9) gives \(B_{r_1}/(HU)\ll 1+H\rho b^3/U^3\). Otherwise \(Q_1D_1\ll cH\rho b^3/U^3\), and \(Q_1/(Hr_1)\ll\rho b/(HU^3)=o(1)\) with a power saving. Thus the Fourier cutoff, derivative ranges and stationary-phase errors of (4.11)--(4.17) remain valid. In particular \(Hr_1\) grows by a power of \(T\) on these nonempty ranges. The remaining terms in (4.18) are \(Q_1/\sqrt{Z_1K_1}\ll(\rho b^2/U^3)^{1/2}\) and \((Q_1/(Hr_1))^{1/2}\); hence \(B\ll_\epsilon T^\epsilon HU\). Formula (3.4) gives exponents \((1+8p+6x)/30\le9/29+O(\eta)\) and \(x-p/2<\beta\). The balance making \(H\rho b^3/U^3\ll1\) is exactly \(15x\ge11p+1\).

For \(p\ge p_l,\ h\ge s\) set
\begin{equation}\label{circle:eq:globalvars}
 \begin{gathered}
 a=(8p-5)/35,\qquad z_i=(5-22p)/35,\qquad w_i=3a,\\
 y_i=(10-9p)/35,\qquad A_i=(10-p)/30,\qquad D=5-p-10m .
 \end{gathered}
\end{equation}
Here \(D\) measures the length transition \(HM^9=T^4\). If \(N\asymp N_{\rm I}T^d\), the exponents of \(N,W,Y\) are
\[
 n=m+z_i+d,\qquad w=w_i+d/2,\qquad y=y_i+2d.
\]
The exponents of \(N_{\rm II}/N_{\rm I}\) and \(N_{\rm III}/N_{\rm I}\) are respectively \(3D/35\) and \(a-D/15\). The standard length is \(N_{\rm I}\) if \(D\le0\), and \(\min(N_{\rm II},N_{\rm III})\) otherwise.

We first dispose of the branch on which the standard length is \(N_{\rm III}\). The first term of \cite[(5.4)]{CGZZ} then has exponent \(c=(14-4p-7m)/27\). Its companion in the separate fourth-power term has exponent \(3c/2-\tau/2\), so both suffice whenever \(c\le\beta\). For a second bound, apply the \(B\)-process to the exponent pair \((771/8116,1499/2029)\) of \cite[p.~285]{Sargos}, obtaining, to an arbitrarily small loss,
\[
 (k,\ell)=(969/4058,4829/8116).
\]
The derivative of the shifted reciprocal phase has size \(\asymp \rho/M\), which grows by a power here, and its higher derivatives have the monomial asymptotics verified in \cite[proof of Proposition~2.2]{CGZZ}. Hence \(kp+(\ell-k)m\) is admissible uniformly on the original subintervals. At its intersection with \(c\), the common exponent is \([14(\ell-k)+(11k-4\ell)p]/[7+27(\ell-k)]\). Since \(11k>4\ell\) and \(p\le1-\beta\), the bound follows from
\[
 \beta>\frac{10\ell-3k}{7+23\ell-16k}=\frac{6068}{19553}.
\]
In the other two standard branches \(c\le A_i\) for the first term in (5.4), by (5.5) there. Thus for \(p\ge p_r\) both terms suffice, since \(A_i\le\beta\).

For completeness, the hypotheses for these uses of the standard length extend to \(\tau\in[\beta,1-p_l]\). In the computations of \cite[(5.6) and the two displays flanking it]{CGZZ}, use \(m\ge\tau+s\). The least of the three exponents of \(N\) is bounded below by the minimum of
\[
 \tau+s+(22\tau-17)/35,\quad (6\tau+s-1)/7,\quad(6\tau+5s-2)/3.
\]
The upper bounds for the powers of \(H/R^2,H/N,R/H,N/M,HN^3T/M^4,H^2N^3/(MR^4)\), in that order, are maxima of the following pairs:
\[
\begin{gathered}
 ((8-33\tau)/70,(1-3\tau-s)/3),\quad
 ((17-57\tau)/35,(2-6\tau-2s)/3),\\
 (3(8\tau-3)/35,(3\tau-2s-1)/6),\quad
 ((22\tau-17)/35,(-\tau-6s-1)/7),\\
 ((31\tau-16)/35,(\tau-1)/5),\quad
 ((8\tau-3)/7,(8\tau-3)/16).
\end{gathered}
\]
At \(\tau=\beta,1-p_l\), the respective lower bounds are \(193/1898,69375/385294\), and the largest upper bounds are \(-1/146,-3/464\). This verifies Watt's size conditions at the standard length independently of the original choice of \(\beta\).

On \([p_x,p_s]\) and \([p_s,p_m]\) keep the standard length and apply respectively \eqref{circle:eq:input12} and \eqref{circle:eq:input8}. The bounds at \(d=0\) are
\begin{align*}
 A_i-w_i/9+(2w_i-y_i/3)_+/4,\qquad
 A_i-w_i/18+G(w_i,y_i),\\
 G(w,y)=(2w-y/2)_+/4+(2w-9y/16)_+/8,\qquad u_+=\max(u,0).
\end{align*}
At \(d\ge0\) the affine parts decrease by \(4d/9,5d/12\), respectively. The correction in the first expression increases by at most \(d/12\), and \(G\) is nonincreasing in \(d\). The ratio \(y/w=4+(2-3p)/w\) moves towards 4. At \(d=0\), \(y>4w\) throughout the first interval, and \(4\le y/w<5\) throughout the second; these conditions persist. The two endpoint values of the first expression are \(65257/210000,130513/420000\), and those of the second are \(4341/14000,13/42\). All four are \(<777/2500<\beta\); convexity in \(p\) gives the interior. Also \(K_0=N/R=Y/W\gg W^2\) in these ranges.

It remains to choose \(N\) on \([p_l,p_x]\) and \([p_m,p_r]\) when the standard length is not \(N_{\rm III}\). Those branches satisfy
\[
 -p\le D\le 105a/16+O(1/\log T).
\]
For \(D\le0\) take \(d=a\), so \(N\asymp M\rho^{-2/5}\), \(y=p/5\), \(w=4p/5-1/2\), and \(X_0\ll Y\). Use \eqref{circle:eq:deepBQ}. For \(D\ge0\) take \(d=a-D/15-\eta\), so that \(N\ll N_{\rm III}\); use \eqref{circle:eq:wattext}. Transformations and the latter spacing estimate require, with \(r=(3m-n-1)/2\),
\begin{equation}\label{circle:eq:sizegeom}
 n>1/10,\quad 0<r<h<n<m,\quad 2r>h,\quad
 h+3n+1<4m,\quad n-r>2w .
\end{equation}
On \(D\ge0\) we need in addition \(2h+3n\le m+4r\).
Here and below all checks involving \(\eta\) may first be made at \(\eta=0\). On each of the two \(p\)-intervals the affine inequalities in \eqref{circle:eq:sizegeom} take their minimum at an endpoint \(p\) and one of \(D=-p,0,105a/16\). Substituting \(m=(5-p-D)/10,\ d=a-D_+/15\) at these vertices gives
\[
 \min\{n-1/10,r,h-r,n-h,m-n,2r-h,4m-h-3n-1,n-r-2w\}\ge 9/928>1/200 .
\]
For the additional inequality, \(m+4r-2h-3n=D/3\) on \(D\ge0\) at these choices of length before perturbation; decreasing \(d\) by \(\eta\) gains \(5\eta\) in this inequality. Up to \(O(\eta)\) we have \(d\ge3D/35\) on this branch. These facts ensure that the losses due to integer endpoints and the fixed constants in Watt's hypotheses are harmless.

On \([p_l,p_x]\), \(y>6w\) at all these vertices, hence everywhere by affinity. The twelve-moment factor in \eqref{circle:eq:input12} costs only \(T^\epsilon t\). For \(D\le0\) and \(D\ge0\) the resulting exponents are respectively
\[
 m-(h+n)/2+w/6,\qquad
 A_i-w_i/9-4d/9+(7/36)(d-3D/35)+O(\eta).
\]
Both equal \(5/12-p/6+O(\eta)\le 9/29+O(\eta)\).

On \([p_m,p_r]\) the same vertex test on linear inequalities yields \(3796/1125\le y/w\le4\), strictly inside the eighth-moment range. For \(D\le0\) the eight-moment exponent is
\begin{equation}\label{circle:eq:deep8}
 E=m-(h+n)/2+w/4+G(w,y).
\end{equation}
It is independent of \(m\). For \(D\ge0\) it is
\begin{equation}\label{circle:eq:shal8}
 A_i-w_i/18-5d/12+(7/24)(d-3D/35)+G(w_i+d/2,y_i+2d)+O(\eta).
\end{equation}
At \(D=0\) this agrees with \eqref{circle:eq:deep8} up to \(O(\eta)\). With \(\eta=0\), the affine part in \eqref{circle:eq:shal8} has slope \(-1/60\) in \(D\). The first positive part in \(G\) is constant in \(D\), and the second has slope at most \(1/960\), so its maximum occurs at \(D=0\). At \(p=p_m\), \eqref{circle:eq:deep8} equals \(37/120<\beta\). Near the right endpoint \(p\ge80/119\) both positive parts are active, since their arguments are \(3p/2-1\) and \(119p/80-1\). Inserting them gives \(E=59p/128\). The increasing first-spacing bound and the previously decreasing bound \(A_i\) meet when
\[
 \frac{59p}{128}=\frac{10-p}{30},\qquad p=\frac{640}{949},\qquad E=\frac{295}{949}.
\]
Convexity of \eqref{circle:eq:deep8} gives the same upper bound on the whole interval. The error \(M/\sqrt{HN}\) is dominated by the displayed main bounds before the exponent optimization. Finally absorb \(O(\eta)\) and all logarithmic factors into \(\epsilon\). The common reduction in Section~\ref{circle:sec:overview}, with Fourier cutoff \(\lfloor MT^{-\beta}\rfloor\) for \(M\ge2T^\beta\), now yields both discrepancy bounds from \eqref{circle:eq:input12}--\eqref{circle:eq:input8}, with $T=X$ for the circle and $T=4X$ for the divisor error.
\end{proof}

\section{Algebraic rigidity and the question of iteration}\label{circle:sec:outlook}
A finer analysis of the radial rows and a more
elaborate use of the algebraic structure already
present in the argument may lead to a marginal
improvement in the exponent. We do not pursue
this refinement here, as it would substantially
lengthen the paper without, in the author's view,
introducing a substantially new idea.

The author is more interested in identifying
new algebraic structures that can be exploited
to obtain further cancellation.

The third transformation has exposed relations not conveniently available after the first two. This raises a tempting question: can the process continue? The preceding argument contains two different sorts of iteration. The first is a fixed sequence of phase transformations, each of which changes which arithmetic information is visible. The second is the three-scale recursion in the eighth moment, which reduces nearby angular interactions to finer ones while estimating separated interactions by integer-strip counts. The latter is a proved component of the argument; a sequence of further phase transformations that yields successive improvements is a different, open problem.

A simple model isolates the algebraic part of the question. Suppose that on an interval away from the zeros of a fixed polynomial \(Q\), a frequency map provides the linear space
\[
 \mathcal V_d=\{P(s)/Q(s):\deg P\le d\}.
\]
For a signed frequency functional \(\mathcal D\) supported on two angular intervals of width \(\delta\), suppose its action on a controlled basis of \(\mathcal V_d\) is \(O(\delta^d)\). Taking \(F_v(s)=(s-v)^d/Q(s)\), with \(v\) the center of one interval, makes that interval's contribution \(O(\delta^d)\) provided the number and weights of the points are bounded. At distance \(k\delta\), on a nondegenerate subinterval where \(|F'_v|\asymp(k\delta)^{d-1}\), a two-point signed difference may then yield an angular tolerance of order \(\delta/k^{d-1}\), after accounting for the radial difference and the signed Taylor remainder. In the cubic case the argument of Section~\ref{circle:sec:eight} supplies precisely these additional controls and removes the dependence of the strip's slope on the freezing cell. For larger \(d\) the corresponding controls do not follow just from dimension counting.

This suggests asking whether a further transformation can produce a phase family with more usable exact arithmetic characters and a higher-order finite-dimensional normal form, while preserving control of the sampling set. A successful iterative scheme would need, at each step, (i) a uniform transformation with all boundary and amplitude errors controlled, (ii) an anisotropic finite-window estimate retaining the exact integer constraints, (iii) a quantitative count of the surviving resonances, including repeated rays, and (iv) a choice of lengths for which the second-spacing cost does not erase the gain. One would then need a uniform improvement rule for the resulting exponent, not merely a formal increase of dimension or moment order.

There is no automatic improvement from applying the \(B\)-process again: in a single nondegenerate variable, the Legendre transform is involutive up to the usual sign conventions. New information must come from the additional parameters, arithmetic coding, or a genuinely finer localization. Nor do the gains in the present three-scale recursion establish convergence toward \(1/4\). A general iteration would require a stable class of transformed phases and quantitative uniform bounds, which are not established here. Nevertheless, the combination of rational decomposition, higher-order geometry and algebraic cancellation offers a concrete direction for extending the classical method. The Farey dissection is not a theorem about what every eventual proof must do, but it has repeatedly revealed the arithmetic structure behind cancellation. It may well be one of the pieces of a proof at the conjectural scale $1/4$. The question is how much of that structure still remains hidden.

\section{A split distribution estimate for first spacing}\label{circle:sec:split-distribution}

There are two complementary refinements of the quadratic-cone first-spacing
problem. The earlier note \cite{Hu} separates the radial and transverse
contributions to the local square-function energy. Cen--Gao--Zhang--Zhang
\cite[Section~6 and Appendix~B]{CGZZ} instead preserve distinct distributional
contributions through the double large sieve. These refinements can be combined:
the radial energy has its own amplitude cutoff, whereas the diagonal energy
retains the sixth-power distribution bound of \cite{CGZZ}. This yields a
refinement of the first-spacing estimate itself, independently of any further
optimization of the discrepancy exponent.

\begin{proposition}\label{circle:prop:split-distribution}
Suppose that $1\le L<K\le\eta^{-1}\le KL$. Set $P_0=KL$ and
$Z=\eta K^2$. For $|a_{kl}|\le1$, let
\[
 F_a(x)=\sum_{k\sim K,\,l\sim L}a_{kl}
 e(lx_1+klx_2+l\sqrt{k}\,x_3),\qquad
 \mathcal B_\eta=[-1,1]^2\times
 \left[-\frac{1}{\eta L\sqrt K},\frac{1}{\eta L\sqrt K}\right].
\]
Define
\[
 \mathcal D_\eta(\lambda)=\sup_{|a_{kl}|\le1}
 \frac{|\{x\in\mathcal B_\eta:|F_a(x)|>\lambda\}|}{|\mathcal B_\eta|}.
\]
For each $\epsilon>0$, there exists a constant $C_\epsilon$ such that, writing
$\Lambda_R=C_\epsilon P_0^{\epsilon}P_0Z^{-1/4}$, we have
\begin{equation}\label{circle:eq:split-cone-distribution}
 \mathcal D_\eta(\lambda)\ll_\epsilon P_0^\epsilon
 \left(\frac{P_0^3}{\lambda^6}
 +\frac{KZL^2}{\lambda^4}
 +\frac{KL^3}{\lambda^4}\mathbf1_{\{\lambda\le\Lambda_R\}}\right).
\end{equation}
In particular, for each fixed $4<q<6$,
\begin{equation}\label{circle:eq:split-cone-moment}
 \sup_{|a_{kl}|\le1}\|F_a\|_{L^q_\#(\mathcal B_\eta)}^q
 \ll_{q,\epsilon}P_0^\epsilon
 \left(P_0^{q/2}+KZL^2P_0^{q-4}
 +KL^3(P_0Z^{-1/4})^{q-4}\right),
\end{equation}
where the norm is normalized by the measure of the box.
\end{proposition}

\begin{proof}
We may assume $K>4$, since otherwise $L$ and $K$ are bounded and the
trivial amplitude estimate suffices.
We use the cutoff $\chi$, normalization volume $V$, projected summands
$u_{\theta,kl}$ (with the coefficients $a_{kl}$ included in the
pair terms), coarse sectors $\vartheta\in\mathcal P_\Delta$, and
nonnegative convolution kernels $\psi_\vartheta$ from
\cite[Section~6]{CGZZ}. In particular,
$\Delta\asymp K\sigma$, $\sqrt Z\lesssim\Delta\lesssim K$, and
$\#\mathcal P_\Delta\lesssim K/\Delta$. With $f=\chi F_a$, their
(6.3)--(6.5) imply, for every $\delta>0$,
\[
 \lambda^4\frac{|\{x\in\mathcal B_\eta:|F_a(x)|>\lambda\}|}
 {|\mathcal B_\eta|}
 \ll_\delta P_0^\delta V^{-1}
 \sum_{\Delta,\vartheta}\int_{\{T_\vartheta\ge u\}}T_\vartheta^2,
 \qquad u=c_\delta P_0^{-\delta}\lambda^2\Delta^2/K^2,
\]
where $T_\vartheta=\psi_\vartheta*\sum_{\theta\subseteq\vartheta}|f_\theta|^2$.
The fixed radial subdivisions in that construction are harmless.

Expand $T_\vartheta=J_\vartheta+R_\vartheta+C_\vartheta$, grouping terms
according to $(k,l)=(k',l')$, $k=k'$ and $l\ne l'$, and $k\ne k'$,
respectively, in the expansion of $|f_\theta|^2$ before convolution.
These three quantities are real, but the latter two need not be nonnegative.
The elementary inequality
\[
 T_\vartheta^2\mathbf1_{\{T_\vartheta\ge u\}}
 \le9\sum_{X\in\{J_\vartheta,R_\vartheta,C_\vartheta\}}
 |X|^2\mathbf1_{\{|X|\ge u/3\}}
\]
follows by choosing a summand of largest absolute value. Thus the three
contributions may be estimated separately.

Write $w=Z/\Delta$ and $v=LZ/\Delta^2$, and let
$E_X(\Delta)=V^{-1}\sum_{\vartheta\in\mathcal P_\Delta}\|X_\vartheta\|_2^2$
for $X=J,R,C$. We claim that
\begin{equation}\label{circle:eq:split-cone-energies}
 E_J(\Delta)\ll K\Delta L^2,\qquad
 E_R(\Delta)\ll KL^2v,\qquad
 E_C(\Delta)\ll_\delta P_0^\delta K\Delta wL(1+v).
\end{equation}
Indeed, (6.8) of \cite{CGZZ} gives $|k-k'|\lesssim w$ and
$|l-l'|\lesssim v$ for every retained pair. Each frequency atom meets only
$O(1)$ finest sectors, and each product of two convolved pair terms has
integral $O(V)$ in absolute value, by the $L^4$ bounds used there.
Fourier support forces the exact relations (with one pair reversed when
necessary)
\[
 a=l_1'-l_1=-(l_2'-l_2),\qquad
 l_1d_1+l_2d_2=a(k_2'-k_1'),\qquad d_i=k_i'-k_i.
\]
All four angular indices lie in one interval of length $O(\Delta)$.
For the diagonal term there are $O(\Delta^2L^2)$ choices per sector.
For the radial term $d_1=d_2=0$ and $a\ne0$, so that $k_1'=k_2'$;
there are $O(\Delta L^2v)$ choices per sector (none when the allowed
nonzero difference range is empty). The restrictions on both pairs are
retained in this count.
For the transverse term both $d_i$ are nonzero; if the allowed nonzero
angular difference range is empty, this term is absent. Otherwise $w$
is bounded below by a positive absolute constant. Choose
$k_1',k_2',a,d_2,l_2$, in $O(\Delta^2(1+v)wL)$ ways.
For an admissible tuple the remaining product $l_1d_1$ is a specified
nonzero integer of size $O(KL)$. The divisor bound gives
$O_\delta(P_0^\delta)$ possibilities. All remaining indices are determined.
Multiplying by $O(K/\Delta)$ gives \eqref{circle:eq:split-cone-energies}.
The transverse count retains the two widths in (6.8), in the spirit of
\cite{Hu}, rather than discarding the radial difference restriction as in
\cite[Section~6.2]{CGZZ}. Here
$\Delta w(1+v)L=w^2L^2+\Delta wL$.

The elementary pointwise bounds from the same support restrictions give
\[
 \|J_\vartheta\|_\infty\ll\Delta L,\qquad
 \|R_\vartheta\|_\infty\ll\Delta Lv.
\]
For $J$, the threshold $|J_\vartheta|\ge u/3$ requires
$\Delta\ll_\delta P_0^\delta K^2L/\lambda^2$. Summing the geometric
series in \eqref{circle:eq:split-cone-energies} thus gives
$\sum E_J\ll_\delta P_0^\delta P_0^3/\lambda^2$ over the selected scales.
For $R$, the threshold requires
\[
 \lambda^2\ll_\delta P_0^\delta K^2L^2Z/\Delta^3
 \ll_\delta P_0^\delta P_0^2 Z^{-1/2}.
\]
Consequently the radial contribution vanishes above
$C_\delta P_0^{\delta/2}P_0 Z^{-1/4}$; at other amplitudes its total energy
is $O(KL^3)$, by the geometric sum of $v=LZ/\Delta^2$.
Finally, $w^2\lesssim Z$ and $\Delta w=Z$ imply
$E_C(\Delta)\ll_\delta P_0^\delta KZL^2$ for every scale.
There are $O(\log(2K))$ scales. Taking $\delta$ sufficiently small proves
\eqref{circle:eq:split-cone-distribution}, uniformly in the coefficients.

For \eqref{circle:eq:split-cone-moment}, use the layer-cake formula, the bound
$\mathcal D_\eta(\lambda)\le1$ for $\lambda\le\sqrt{P_0}$, and the
trivial amplitude bound $|F_a|\ll P_0$. Since $q<6$, the sixth-power
term integrated above $\sqrt{P_0}$ is $O_q(P_0^{q/2})$. Since $q>4$,
the transverse and radial terms are bounded by their respective upper
amplitude endpoints, $O(P_0)$ and $\Lambda_R$. Use smaller auxiliary
losses to absorb the power of $P_0^\epsilon$ in the latter endpoint.
\end{proof}

\begin{corollary}\label{circle:cor:split-distribution}
At $\eta=(KL)^{-1}$, for every fixed $4<q<6$,
\[
 \sup_{|a_{kl}|\le1}\|F_a\|_{L^q_\#(\mathcal B_\eta)}^q
 \ll_{q,\epsilon}(KL)^\epsilon
 \left((KL)^{q/2}+K^{q-2}L^{q-3}
 +K^{3q/4-2}L^{5q/4-2}\right).
\]
In particular, square-root order holds whenever
\[
 K^{q-4}\le L^{6-q},\qquad L^{3q-8}\le K^{8-q}.
\]
For example, $q=47/10$ is admissible throughout
$L^{61/33}\le K\le L^{13/7}$. For $L>1$, writing $K=L^r$, the largest
moment order permitted by these two conditions is
$(3+\sqrt{41})/2$, attained at $r=(1+\sqrt{41})/4$.
This extends the moment range of the earlier note; it is not asserted to be
the optimal square-root range for the discrete cone.
\end{corollary}
\begin{proof}
Substituting $Z=K/L$ into \eqref{circle:eq:split-cone-moment} gives the
three monomials displayed above. Dividing the latter two by $(KL)^{q/2}$
gives the respective ratios
\[
 \left(\frac{K^{q-4}}{L^{6-q}}\right)^{1/2},\qquad
 \left(\frac{L^{3q-8}}{K^{8-q}}\right)^{1/4}.
\]
For $K=L^r$ and $L>1$, the admissible interval is therefore
$(3q-8)/(8-q)\le r\le (6-q)/(q-4)$. This interval is nonempty precisely
when $q^2-3q-8\le0$ in the range $4<q<6$, which gives the stated endpoint
and the value of $r$ there.
\end{proof}

\subsection{The distributional large-sieve consequence}
In the notation of \cite[Lemma~B.1]{CGZZ}, put
$\mathfrak A=PB/n^2$, where $P$ is the box-volume factor in that lemma,
not $P_0$. If \eqref{circle:eq:split-cone-distribution} is the uniform distribution
input on the sampling box (also after integrating any additional physical
coordinate with uniformly bounded coefficients), then
\[
 \frac{|\mathcal S|}{n}\ll_\epsilon P_0^\epsilon
 \left[\mathfrak A^{1/6}P_0^{1/2}
 +(\mathfrak A KZL^2)^{1/4}
 +\min\{(\mathfrak A KL^3)^{1/4},P_0 Z^{-1/4}\}\right].
\]
Indeed, the normalized derivative sums used in the proof of
\cite[Lemma~B.1]{CGZZ} still have coefficients of modulus at most one.
For each such sum, the normalized integral of $|F|^2$ over $|F|>t$ is
bounded, by the tail-integral identity, by a constant times
\[
 P_0^\epsilon\left(P_0^3t^{-4}+KZL^2t^{-2}
       +KL^3t^{-2}\mathbf1_{\{t\le\Lambda_R\}}\right).
\]
Apply the cellwise estimate (B.3) of \cite{CGZZ} with this bound, and take
the truncation level $t$ to be a sufficiently large constant times
$P_0^\epsilon$ times the sum of the sixth-power and transverse thresholds
and the smaller of the ordinary radial threshold and $P_0 Z^{-1/4}$.
Here the auxiliary losses in the distribution estimate and in $\Lambda_R$
are first chosen smaller than $\epsilon$. If the smaller radial threshold
is the cutoff, choose $t>\Lambda_R$, so that the radial tail is absent;
otherwise its ordinary fourth-power bound suffices. The other two terms
are balanced as in (B.3). The diagonal sixth-power contribution is
unchanged. No improvement of that contribution, or of the final circle
and divisor exponents, is asserted here.
\researchpart{Counting billiard trajectories between two points}
\section{Introduction}\label{flat:sec:intro}

Given two points $x$ and $y$ in the interior $P$ of a bounded simple polygon in the Euclidean plane, how many billiard trajectories of length at most $R$ start at $x$ and arrive at $y$? Throughout Part~III we allow $P$ to be nonconvex, denote its area by $A$, and write $N_R(x,y)$ for the number of unit-speed billiard trajectories starting at $x$ and visiting $y$ at some time $t \in (0,R]$ without ever meeting a vertex of $P$. A trajectory is counted with multiplicity according to its arrival times, so that $N_R(x,y)$ counts pairs $(\theta,t) \in S^1 \times (0,R]$ of initial velocity directions and arrival times at $y$ along regular billiard paths from $x$.

For a rectangle of side lengths $a$ and $b$, reflecting the table repeatedly across its sides unfolds every regular trajectory from $x$ to $y=(y_1,y_2)$ into an unbroken straight line segment in $\R^2$ from $x$ to one of the reflected images $(2ma \pm y_1, 2nb \pm y_2)$ with $m,n \in \Z$. Excluding the null set of targets $y$ for which one of these segments passes through a lattice corner $(ma,nb)$, the unfolded copies tile the plane without branching, and counting lattice translates inside the disk of radius $R$ about $x$ immediately gives
\[
 N_R(x,y) = \frac{\pi R^2}{ab} + O_{a,b}(R).
\]
As soon as one leaves rectangles and the three integrable tiling triangles, this planar lattice argument collapses. Any finite sequence of reflections across the sides of $P$ still determines a reflected image of $y$ in $\R^2$, yet the straight segment joining $x$ to that image need not intersect the prescribed sides in the prescribed order; unfolding across distinct vertices branches around cone singularities of angle exceeding $2\pi$, and overlapping sheets cover the plane infinitely many times without forming a discrete lattice.

Despite the failure of naive planar unfolding, an elementary Jacobian identity predicts that the leading asymptotic density $\pi R^2 / A$ should be universal across all simple polygons. For every fixed $x \in P$, the directions hitting a vertex in finite time form a countable subset of $S^1$; on each finite sequence of side reflections (a \emph{reflection word}), unfolding is locally an isometry, so the polar change of variables $(\theta,t) \mapsto y$ from initial direction and travel time to the endpoint has Jacobian $t$. Summing over all admissible reflection words integrates $t \dd t \dd\theta$ over the disk of radius $R$ up to a countable set of rays, yielding the exact spatial mean
\begin{equation}\label{flat:eq:intro-mean}
 \int_P N_R(x,y)\dd y = \pi R^2
 \qquad \text{for every } x \in P.
\end{equation}
Thus the candidate main term $\pi R^2 / A$ involves no unknown geometric or dynamical constant. Turning~\eqref{flat:eq:intro-mean} into an asymptotic formula for individual pairs $(x,y)$, however, requires ruling out spatial concentration: the endpoint map from the velocity disk at $x$ to $P$ is locally area-preserving up to the polar weight $t$, so $N_R(x,y)$ could in principle pile up on small subsets of $P$ while vanishing on most of the table.

For point-to-point counting itself, the best general bound previously known was obtained by Gutkin and Rams~\cite{GutkinRams2009}, who combined measure-pullback identities equivalent to~\eqref{flat:eq:intro-mean} (see~\cite[Appendix, Corollary~13]{GutkinRams2009} in the arXiv version) with a Borel--Cantelli lemma for monotone $L^1$ families~\cite[Lemma~2]{GutkinRams2009} to show that for every fixed $x \in P$ and almost every $y \in P$,
\[
 N_R(x,y) \ll_{P,x,y,\eps} R^2(\log R)^{1+\eps}
 \qquad (\eps > 0).
\]
This captures the quadratic order of growth up to logarithmic factors, but because it relies solely on the first moment~\eqref{flat:eq:intro-mean}, it cannot detect cancellation in $N_R(x,y) - \pi R^2/A$ or identify an asymptotic main term.

Much more is known about the broader dynamics of polygonal billiards and flat surfaces, beginning with the unfolding construction of Zemlyakov and Katok~\cite{ZK75} and Katok's proof~\cite{Kat87} that polygonal billiards have zero topological entropy and subexponential growth of generalized diagonals (trajectories joining vertices). When every interior angle of $P$ is a rational multiple of $\pi$, the linear parts of reflections across the sides generate a finite dihedral group $H \subset \mathrm{O}(2)$, and unfolding reduces the billiard flow to the linear geodesic flow on a compact translation surface $X$ of genus $g \ge 1$. On translation surfaces, Kerckhoff, Masur, and Smillie~\cite{KMS86} proved directional unique ergodicity in almost every direction, Boshernitzan, Galperin, Kr\"uger, and Troubetzkoy~\cite{BGKT98} proved that periodic billiard points are dense in phase space, and Athreya and Forni~\cite{AF2008} (followed by quantitative mapping-class-group refinements of Arana-Herrera~\cite{AranaHerrera2026}) established polynomial deviation bounds for ergodic integrals of smooth functions along typical trajectories. In parallel, Eskin and Masur~\cite{EM2001} proved quadratic asymptotics for saddle connections and periodic cylinders on almost every surface in a stratum, Nevo, R\"uhr, and Weiss~\cite{NRW2020} obtained power-saving remainders for almost every surface in an affine invariant locus, and Dozier~\cite{Dozier2019} established qualitative spatial equidistribution of saddle connections on every fixed translation surface. Very recently, Forni~\cite{Forni2026} studied periodic orbits in general polygons via deformations of the unit tangent bundle, while Solan~\cite{Solan2026,SolanBilliards2026} and Zhang~\cite{ZhangX2026} investigated expanding circles and periodic cylinder families in rational billiards. For irrational polygons, classical results of Kerckhoff--Masur--Smillie~\cite{KMS86}, Vorobets~\cite{Vor97}, and Chaika and Forni~\cite{CF26} established ergodicity and weak mixing for residual or Baire-generic angle parameters, and recent preprints of OpenAI~\cite{OAE,OAW}, building on horizontal differential identities of Forni and Moll~\cite{FM}, proved ergodicity and weak mixing for \emph{every} triangle (and hence, by doubling~\cite{HuErg,HuWM}, every simple polygon) having at least one angle irrational in units of $\pi$.

None of these results yields point-to-point counting asymptotics, because three distinct obstructions arise as one moves from rational tables to general polygons and finally to prescribed starting points:
\begin{enumerate}[label=(\arabic*),leftmargin=2.1em,itemsep=.25em]
\item \emph{Fixed surfaces and singular point-mass overlaps in the rational case.} Even on a fixed compact translation surface $X$, the Siegel--Veech and $\mathrm{SL}_2(\R)$-mixing machinery of~\cite{EM2001,NRW2020} applies to \emph{almost every} surface in an invariant locus, whereas unfolding a given rational polygon fixes a single surface $X$ (often outside Veech or generic loci) together with regular marked points $p,q \in X$ that need not carry periodic cylinders. Moreover, single-orbit deviation bounds~\cite{AF2008,AranaHerrera2026} control integrals of $H^1$ test functions along one ray, whereas $N_B(p,q;R)$ is a point evaluation counting how many local sheets of the endpoint map at $p$ cover the same target $q$. Passing to the spatial second moment converts this into counting intersections of \emph{pairs} of rays from $p$, where the change of variables from target $q$ to directions $(\theta,\phi)$ has inverse Jacobian $ST / |\sin(\theta-\phi)|$---blowing up near the diagonal $\theta \equiv \phi \pmod\pi$ precisely where single-orbit Sobolev bounds also deteriorate.

\item \emph{Loss of compact unfolding and a single-scale regularization barrier for general polygons.} When an interior angle of $P$ is an irrational multiple of $\pi$, the reflection group $H \subset \mathrm{O}(2)$ is infinite and the translation unfolding has infinite area and infinite genus; there is no compact translation surface and no $\mathrm{SL}_2(\R)$ renormalization. Working instead on the compact two-sheeted Euclidean cone double $M$ of $P$, one can express $N_R(x,y)/(\pi R^2)$ as the kernel of a spectral multiplier $K_R = J^* m(R|D|) J$ of the geodesic flow generator $D$. However, the qualitative cohomological-equation and angular-Fourier method of~\cite{FM,OAE} hits a scaling impasse as soon as one seeks an effective decay rate for low-frequency projections. To differentiate horizontally on $M \setminus V$ at spatial regularization radius $\epsilon$, one must discard trajectories coming within $O(\epsilon)$ of the cone vertices $V$ during $[0,T]$; by Liouville invariance, the discarded set has measure $O(T\epsilon)$. On the surviving set, the horizontal energy identity bounds the squared gradient of each angular Fourier mode by $O((T\epsilon)^{-1})$. Because $(T\epsilon) \cdot (T\epsilon)^{-1} = 1$, no single choice of $(\epsilon,T)$ makes both the vertex-visit error and the transverse gradient small. Furthermore, operator-norm decay on $L^2(P)$ does not control the Hilbert--Schmidt norm $\|K_R - \Pi\|_{L^2(P^2)}$ of the two-point kernel across arbitrarily fine spatial scales.

\item \emph{Blow-up of singular source densities near Hausdorff dimension zero.} A second-moment bound in $L^2(P \times P)$ leaves an exceptional set of pairs $(x,y)$ of planar measure zero, which could still contain every pair $(x,y)$ with $x$ lying on a given line segment or smooth curve in $P$. To upgrade the result to all sources $x$ outside a set of Hausdorff dimension zero, Frostman's lemma requires replacing $dx$ by an arbitrary probability measure $\mu$ satisfying $\mu(B(x,r)) \le C_\mu r^d$ with $0 < d \ll 1$. Regularizing $\mu$ on disks of radius $h$ produces an $L^2$ norm of size $O(h^{d/2 - 1})$; since following folded trajectories up to time $R$ forces $h \ll R^{-1}$, this polynomial blow-up overwhelms any logarithmic saving from $L^2(P \times P)$, while the singular measure $\mu$ offers no direct bound on the probability that trajectories from $\supp\mu$ pass within $O(h)$ of a vertex.
\end{enumerate}

\medskip\noindent\textbf{Main results.}
Our flagship theorem overcomes both the irrational-angle barrier and the singular-source barrier, establishing the universal point-to-point asymptotic for every simple polygon outside a source set of Hausdorff dimension zero, together with joint velocity equidistribution in the presence of an irrational angle.

\begin{theorem}\label{flat:thm:main}
For every bounded simple polygon $P$ of area $A$, there exists a Borel set $E \subset P$ of Hausdorff dimension zero such that, for every $x \in P \setminus E$ and Lebesgue-almost every $y \in P$,
\begin{equation}\label{flat:eq:intro-asym}
 N_R(x,y) \sim \frac{\pi R^2}{A} \qquad \text{as } R \to \infty.
\end{equation}
If at least one interior angle of $P$ is an irrational multiple of $\pi$, then for every $x \in P \setminus E$ and almost every $y \in P$, the initial and final velocity directions of the trajectories counted by $N_R(x,y)$ become jointly equidistributed on $S^1 \times S^1$ with respect to the product of the uniform measures as $R \to \infty$; moreover, for every $x \in P \setminus E$ and almost every initial direction $\theta \in S^1$, the forward billiard trajectory from $(x,\theta)$ is equidistributed in $P \times S^1$ with respect to $A^{-1}\dd x \dd\theta/(2\pi)$.
\end{theorem}

In particular, because any regular $C^1$ curve (such as a line segment) in $P$ has Hausdorff dimension one and is locally bi-Lipschitz, its intersection with $E$ has arclength zero:~\eqref{flat:eq:intro-asym} holds for arclength-almost every $x$ on any prescribed curve in $P$ and almost every $y \in P$. Throughout Part~III, all radii $R$ are real and convergence holds through the continuum of real radii $R \to \infty$, not merely along a discrete sequence. The null set of targets $y$ in Theorem~\ref{flat:thm:main} necessarily depends on $x$: one cannot in general take $y = x$, and indeed even at the center $x = (1/2,1/2)$ of the unit square $(0,1)^2$, vertex shadowing permanently alters the leading constant to $N_R(x,x) = \frac{2}{3}\pi R^2 + O(R)$ (Proposition~\ref{flat:prop:square-diagonal}).

Theorem~\ref{flat:thm:main} rests on a quantitative maximal inequality in $L^2(P \times P)$ when both endpoints are averaged with respect to area. Write
\[
 K_R(x,y) = \frac{N_R(x,y)}{\pi R^2}, \qquad \Pi(x,y) = \frac{1}{A},
\]
and use the same symbols $K_R$ and $\Pi$ for the corresponding integral operators on $L^2(P)$, so that $\Pi$ is the orthogonal projection onto constant functions.

\begin{theorem}\label{flat:thm:L2-main}
Let $P$ be a bounded simple polygon of area $A$. For every $L \ge 3$,
\begin{equation}\label{flat:eq:L2-maximal}
 \left\|\sup_{R \ge L} |K_R - \Pi|\right\|_{L^2(P \times P)}
 \ll_P (\log L)^{-1/4},
\end{equation}
where the supremum is taken pointwise in $(x,y)$ over all real $R \ge L$. Consequently, for $R \ge 3$,
\begin{equation}\label{flat:eq:L2-moment}
 \int_{P \times P} N_R(x,y)^2 \dd x \dd y
 = \pi^2 R^4 + O_P\!\left(\frac{R^4}{(\log R)^{1/2}}\right),
\end{equation}
and for almost every $(x,y) \in P \times P$ and every $\gamma > 1/2$,
\begin{equation}\label{flat:eq:L2-loglog}
 \left|N_R(x,y) - \frac{\pi R^2}{A}\right|
 \ll_{P,x,y,\gamma}
 \frac{R^2(\log\log(10+R))^\gamma}{(\log R)^{1/4}}
 \qquad (R \ge 3);
\end{equation}
in particular, for every $0 < \beta < 1/4$,
\begin{equation}\label{flat:eq:L2-ae}
 N_R(x,y) = \frac{\pi R^2}{A} + O_{P,x,y,\beta}\!\left(\frac{R^2}{(\log R)^\beta}\right).
\end{equation}
\end{theorem}

The pointwise maximal control in~\eqref{flat:eq:L2-maximal} is essential even for qualitative almost-everywhere convergence: a single-radius second-moment bound of order $(\log R)^{-1/2}$ as in~\eqref{flat:eq:L2-moment} fails to sum over dyadic radii $R = 2^j$, whereas~\eqref{flat:eq:L2-maximal} permits Borel--Cantelli extraction along the doubly exponential scale $L_j = \exp(2^j)$. In Section~\ref{flat:sec:directions} we extend~\eqref{flat:eq:L2-maximal} to the angularly weighted kernels $K_R^{a,b}(x,y)$ testing Fourier modes $(a,b) \in \Z^2 \setminus \{(0,0)\}$ of the initial and final velocities (Theorem~\ref{flat:thm:angles}), recovering ergodicity of irrational-angle polygonal billiards as an immediate diagonal consequence (Corollary~\ref{flat:cor:ergodic}) and identifying the group-averaged $(u,\sigma u)$ limiting law for rational polygons (Proposition~\ref{flat:prop:rational-directions}). Controlling the dependence on $(a,b)$ also yields a uniform $O(R^2(\log R)^{-\beta})$ ($0 < \beta < 1/8$) discrepancy bound over all single-direction arcs $I \subset S^1$ and over double arcs $I \times J$ relative to the spatially averaged directional measure $\overline{\nu}_R$ (Theorem~\ref{flat:thm:arc-discrepancy}), while a continued-fraction construction on right triangles (Proposition~\ref{flat:prop:slow-triangle}) demonstrates that uncentered double-arc convergence to uniform product measure can be arbitrarily slow.

When $P$ is a rational polygon, compact unfolding becomes available, allowing us to eliminate the exceptional source set altogether ($E = \varnothing$) and upgrade the logarithmic remainder in~\eqref{flat:eq:L2-ae} to a polynomial power saving whose exponent depends only on the genus of the unfolded surface. We formulate the result directly on compact translation surfaces. Let $X$ be a compact connected translation surface of area $A$, and let $B \subset X$ be a finite set containing all cone singularities of $X$ (allowing $B$ to include regular marked points as well, since vertices of $P$ may unfold to regular points of $X$). For $p,q \in X \setminus B$, let $N_B(p,q;R)$ count unit-speed geodesic segments from $p$ to $q$ of length in $(0,R]$ whose images avoid $B$, counted with arrival multiplicities as above. As in~\eqref{flat:eq:intro-mean}, the polar area formula gives
\begin{equation}\label{flat:eq:flat-mean}
 \int_X N_B(p,q;R)\dd q = \pi R^2.
\end{equation}

\begin{theorem}\label{flat:thm:flat-main}
For every integer $g \ge 2$ there exists $\eta_g > 0$ such that the following holds. If $X$ is a compact connected translation surface of genus $g$ and area $A$, and $B \subset X$ is a finite set containing all singularities of $X$, then for every $p \in X \setminus B$ and every $R \ge 2$,
\begin{equation}\label{flat:eq:flat-variance}
 \int_X \left|N_B(p,q;R) - \frac{\pi R^2}{A}\right|^2 \dd q
 \ll_{X,B,p} R^{4 - \eta_g}.
\end{equation}
Consequently, for almost every $q \in X$ and every $0 < \delta < \eta_g/3$,
\begin{equation}\label{flat:eq:flat-pointwise}
 N_B(p,q;R) = \frac{\pi R^2}{A} + O_{X,B,p,q,\delta}(R^{2-\delta})
 \qquad (R \ge 2).
\end{equation}
If $X$ has genus $g = 1$, the corresponding bounds in~\eqref{flat:eq:flat-variance} and~\eqref{flat:eq:flat-pointwise} are $O_X(R^2)$ and $O_X(R)$, respectively.
\end{theorem}

\begin{corollary}\label{flat:cor:rational-billiards}
Let $P$ be a rational simple polygon of area $A$, and let $g \ge 1$ be the genus of its connected translation surface obtained by unfolding. If $g \ge 2$, then for every $x \in P$ and every $R \ge 2$,
\begin{equation}\label{flat:eq:billiard-variance}
 \int_P \left|N_R(x,y) - \frac{\pi R^2}{A}\right|^2 \dd y
 \ll_{P,x} R^{4 - \eta_g},
\end{equation}
and for almost every $y \in P$ and every $0 < \delta < \eta_g/3$,
\begin{equation}\label{flat:eq:billiard-pointwise}
 N_R(x,y) = \frac{\pi R^2}{A} + O_{P,x,y,\delta}(R^{2-\delta})
 \qquad (R \ge 2).
\end{equation}
If $g = 1$, the corresponding bounds in~\eqref{flat:eq:billiard-variance} and~\eqref{flat:eq:billiard-pointwise} are $O_P(R^2)$ and $O_P(R)$, respectively.
\end{corollary}

Notice that the saving exponent $\eta_g$ in Theorem~\ref{flat:thm:flat-main} depends only on the genus $g$ and is independent of the number and placement of additional regular marks in $B$ (which affect only the implied constant). Theorem~\ref{flat:thm:flat-main} and Corollary~\ref{flat:cor:rational-billiards} first appeared in earlier versions of Part~III (\href{https://arxiv.org/abs/2612.02554v2}{arXiv:2612.02554v1--v2}; see~\cite{Hu2026PartIII}). They address a genuinely different counting statistic from periodic trajectory families~\cite{SolanBilliards2026,ZhangX2026} or saddle connections~\cite{EM2001,Dozier2019,NRW2020}: even if one sets $q = p$, a geodesic segment counted here need not close smoothly with its initial velocity.

\medskip\noindent\textbf{Arithmetic motivation and vertex clearance.}
Two number-theoretic questions motivated the formulation of these flat-surface counting problems. First, on the unmarked unit torus $X = \R^2/\Z^2$, lifting $p,q$ to $\widetilde{p},\widetilde{q} \in \R^2$ identifies $N_{\varnothing}(p,q;R) = \#\{m \in \Z^2 : 0 < |m + \widetilde{q} - \widetilde{p}| \le R\}$ with the shifted Gauss circle problem; varying $(p,q)$ varies the disk center and yields an intrinsic formulation of the circle problem on higher-genus flat surfaces where no underlying lattice exists.

Second, in the Lonely Runner Conjecture, writing $\|u\| = \dist(u,\Z)$ for nonzero integer speeds $v_1,\dots,v_n$, one seeks a time $t$ with $\min_{1 \le j \le n} \|t v_j\| \ge 1/(n+1)$. Studying overlaps of $r$-tuples of bad-time Bohr sets $w = (v_1,\dots,v_r)$ via Tao's duality estimate~\cite[Section~2, Lemma~2.2]{Tao2018} yields, for $0 < \delta < 1/2$,
\[
 \bigl|\{t \in [0,1] : \|t v_j\| \le \delta \text{ for } 1 \le j \le r\}\bigr|
 \asymp_r \delta^r \, \#\bigl\{m \in \Z^r : m \cdot w = 0,\ |m|_\infty \le \delta^{-1}\bigr\},
\]
reducing bad-time overlap as $\delta \downarrow 0$ to counting short integer relations in expanding cubes (already a planar lattice-point problem for $r = 3$). Geometrically, $t \mapsto tv$ defines a closed geodesic on $(\R/\Z)^n$, and for any subtorus $H$ not lying in a coordinate hyperplane, setting $\delta(H) = \max_{z \in H}\min_{1 \le j \le n}\|z_j\| = \frac{1}{2} - \dist_\infty(H,(\frac{1}{2},\dots,\frac{1}{2}))$, Giri and Kravitz~\cite[Theorem~1.4]{GiriKravitz2026} proved that every accumulation point of $\delta(H)$ over $k$-dimensional subtori ($1 \le k < n$) is attained by a $(k+1)$-dimensional subtorus. An analogous clearance property holds for closed geodesics on any translation surface $X$: if $B \subset X$ is nonempty and finite, and $s > 0$ is the shortest $B$-saddle-connection length, then every regular closed geodesic $\gamma$ satisfies
\[
 \max_{p \in \gamma} \min_{b \in B} d_X(p,b) \ge \frac{s}{2},
\]
since open balls of radius $s/2$ around lifts of $B$ in the universal cover are pairwise disjoint while the $1$-Lipschitz developing map sends the periodic lift $\widetilde{\gamma} : \R \to \widetilde{X}$ onto an entire Euclidean line. By contrast, point-to-point counting is governed by the \emph{minimum} vertex clearance along a trajectory: a single passage within distance $d$ of a vertex can split a geodesic across a cone singularity when an endpoint moves by $d$, a sensitivity quantified in our second-moment vertex-visit bounds (Lemma~\ref{flat:lem:vertex-counts}).

\medskip\noindent\textbf{Ideas of the proofs.}
The two branches of Part~III employ genuinely distinct mechanisms tailored to the geometry available in each setting:
\begin{itemize}[leftmargin=1.6em,itemsep=.3em]
\item \emph{Transverse Jacobian cancellation and two-stage $\mathrm{SL}_2(\R)$ compression on translation surfaces (Sections~\ref{flat:sec:unfolding-equidist}--\ref{flat:sec:transverse}).} On a unit-area surface $X$ of genus $g \ge 2$, expanding $\mathcal{E}(R) = \int_X (N_R(q) - \pi R^2)^2 \dd q \ge 0$ reduces Theorem~\ref{flat:thm:flat-main} to an upper bound $\int_X N_R(q)^2 \dd q \le \pi^2 R^4 + O(R^{4-\eta})$, where the exact leading constant $\pi^2$ is decisive. We split ordered pairs of rays from $p$ to $q$ at an angular threshold $d(\theta,\phi) = |\sin(\theta-\phi)| = u$:
  \begin{enumerate}[label=(\alph*),leftmargin=1.5em,itemsep=.15em]
  \item For \emph{transverse pairs} ($d > u$), changing variables from $q$ to $(\theta,\phi)$ on overlapping local branches introduces the weight $ST / d(\theta,\phi)$. Rather than requiring mixing of a product flow, we majorize discrete crossings in distance-adapted flat charts of scale $h \asymp \dist(q,B\cup\{p\})$ by a positive forward time-window integral over $(S,S+h) \times (T,T+h)$ (automatically capturing crossings near the horizon $R$ by integrating to $R+h$). Integrating twice along single rays via a uniform directional equidistribution property~\eqref{flat:eq:D}---derived from Arana-Herrera's Sobolev criterion~\cite{AranaHerrera2026} and exponential horocycle-to-circle large-deviation bounds from~\cite{EMM2015,AAEKMU2021}---produces a marginal whose flat Jacobian $d(\theta,\phi)$ cancels the singular denominator $1/d(\theta,\phi)$ identically, recovering $\int_0^{2\pi}\!\int_0^{2\pi}\!\int_0^R\!\int_0^R st \dd s \dd t \dd\theta \dd\phi = \pi^2 R^4$, while weighted occupation time along the first ray absorbs the $h^{-2}$ Sobolev cost of the local window.
  \item For \emph{nearly parallel pairs} ($d \le u$, compare~\cite{AFM2023,Fenves2026}), where the angular Jacobian degenerates, collinearity becomes an asset: rotating one displacement near the vertical over an angular arc of width $w = \max\{u,R^{-2}\}$ and applying $a_{\log D} = \operatorname{diag}(D,D^{-1})$ with $D = w^{-1/2}$ simultaneously compresses \emph{both} segments to length $O(R\sqrt{w})$ on the deformed surface $Y_\alpha = a_{\log D} r_\alpha X$. Because the marked systole on $Y_\alpha$ may shrink, we bound the resulting short count by a second directional compression and collapse the iterated average back to a single fixed-surface circle moment of order $< 2$ via the Cartan decomposition $a_{\log H} r_\varphi a_{\log D} = k_1 a_\tau k_2$ (after making regular marks singular through a cyclic degree-$3$ branched cover). This yields the sharp upper bound $\int_X P_{R,u}\dd q \ll R^{4+\eps}(u + R^{-2})$, which balances the transverse error $R^{4-\kappa}u^{-1/2}$ at $u \asymp R^{-2\kappa/3}$.
  \end{enumerate}

\item \emph{Multiscale dyadic smoothing, Schatten-$S_4$ family bounds, and Frostman iteration on general polygons (Sections~\ref{flat:sec:double-multiscale}--\ref{flat:sec:frostman}).} On the two-sheeted cone double $M$ of an arbitrary polygon $P$, we break the single-scale $(T\epsilon)\cdot(T\epsilon)^{-1} = 1$ barrier by recognizing that an outer time average $F = D_T^* D_T J f$ is already nearly flow-invariant over all sub-scales $T_i \ll T$. Choosing $n \asymp \log T$ dyadic smoothing radii $\epsilon_i \in [T^{-1/2}, T^{-1/4}]$ paired with times $T_i = s/\epsilon_i$ keeps every vertex-cut set $G(T_i,\epsilon_i)^c$ at fixed measure $O(s)$, and we average the smoothed fields $w = n^{-1}\sum_i w_i$ \emph{before} taking the horizontal gradient norm. In the polarized angular identity $\frac{1}{2}\langle \nabla u_\ell, \nabla v_\ell\rangle = \langle Xu, L_\ell v\rangle + \langle L_\ell u, Xv\rangle$ for $\epsilon_i \le \epsilon_j$, the first term gains the geometric ratio $\epsilon_i/\epsilon_j$; in the second, we exploit $X w_j = S_{\epsilon_j} X g_j$ to transfer the coarser convolution $S_{\epsilon_j}$ onto the fixed finer field $w_i$ inside the vertex-safe region and bound the sum over $j \ge i$ by a cone-sector Littlewood--Paley square function, saving $n^{-1/2} \asymp (\log T)^{-1/2}$ in gradient energy (Lemma~\ref{flat:lem:multiradius}).

To pass from operator norms to the $L^2(P^2)$ kernel norm without losing powers of the dyadic Haar mesh $h$, we factor $(J P_h)^* E_b J P_k$ into Schatten $S_4$ norms at each endpoint and apply the multiscale estimate simultaneously to arbitrary orthonormal families $f_1,\dots,f_k \in H_h$: a unit-time occupation bound reduces the $\ell^2$-vector supremum from $O(h^{-1})$ to $O(h^{-1/2})$, yielding summable singular-value decay $\|E_{1/T} J P_h\|_{S_4} \ll h^{1/4}(\log T)^{-1/8}\log^{1/4}(2/h)$ at coarse scales (Proposition~\ref{flat:prop:family-S4}), complemented by a single-radius $S_4$ bound at fine scales $h < (\log L)^{-3}$ (Proposition~\ref{flat:prop:fine-S4}) and parallel-transport geodesic endpoint deformation below $h_R \asymp R^{-2}$ (Lemma~\ref{flat:lem:endpoint-deform}). A trace-balanced finite-rank spectral maximal inequality (Lemma~\ref{flat:lem:spectral-max}) then controls the supremum over all real radii $R \ge L$.

Finally, for a $d$-dimensional Frostman source measure $\mu$, we overcome the $h^{d/2-1}$ density blow-up by an inductive $O(1/d)$-step time-averaging bootstrap (Proposition~\ref{flat:prop:frostman-bootstrap}): starting from a unit-time Riesz-potential smoothing $\|D_1 W_h\|_2 \ll h^{-(1-d)/2}$, each stage lengthens the averaging time from $h^{-\lambda_i}$ to $h^{-\lambda_{i+1}}$ ($\lambda_{i+1} - \lambda_i \le d/4$) while bounding the newly discarded vertex-visiting trajectories via the shorter-time $L^2 + L^1$ decomposition already established at step $i$, driving the $L^2$ density loss exponent down from $1-d$ to $b_* = d/32 < d/4$ and controlling both vertex visits under $\mu$ and two-scale maximal pairings via a Fefferman--Stein flow maximal inequality.
\end{itemize}

\medskip\noindent\textbf{Limitations and open questions.}
Four limitations of our results highlight the remaining obstructions:
\begin{enumerate}[label=(\roman*),leftmargin=2.1em,itemsep=.2em]
\item \emph{Logarithmic vs.\ polynomial savings in general polygons.} Because $[T^{-1/2}, T^{-1/4}]$ (or any pair of positive powers of $T^{-1}$) contains only $n \asymp \log T$ dyadic radii, the square-function mechanism in Lemma~\ref{flat:lem:multiradius} can save at most a power of $\log T$, yielding $(\log L)^{-1/8}$ per endpoint and $(\log L)^{-1/4}$ in~\eqref{flat:eq:L2-maximal}. In Section~\ref{flat:sec:spectral-criterion} (Theorem~\ref{flat:thm:power-criterion}) we prove that obtaining a polynomial saving $\int_{P^2}|N_R - \pi R^2/A|^2 \ll R^{4-\delta}$ for a polygon $P$ is equivalent to polynomial decay of the scale-weighted low-frequency Schatten functional $b(T) = \|E_{1/T} J W\|_{S_4}^2$; whether $b(T)$ decays polynomially under Diophantine conditions on the angles of $P$---or whether any polygon fails to have a power saving---remains open. (The Liouville triangles of Proposition~\ref{flat:prop:slow-triangle} obstruct only functions of velocity direction, whereas $b(T)$ tests mean-zero functions of position.)
\item \emph{Exponent losses on translation surfaces.} Passing from single-ray equidistribution exponent $\kappa$ in~\eqref{flat:eq:D} to the pointwise remainder~\eqref{flat:eq:flat-pointwise} incurs two losses: balancing the true near-parallel pair count $\asymp u R^4$ against the transverse error $R^{4-\kappa} u^{-1/2}$ reduces $\kappa$ to $\eta_g \approx 2\kappa/3$ in the variance (recoverable only if one subtracts the expected contribution of near-parallel pairs rather than bounding their raw count), and passing from a single radius to all real radii via monotonicity subdivisions further reduces $\eta_g/2$ to $\eta_g/3$ (see~\eqref{flat:eq:fixed-max}).
\item \emph{Whether $E = \varnothing$ holds for arbitrary polygons.} Unlike rational polygons (Corollary~\ref{flat:cor:rational-billiards}, where $E = \varnothing$), our Frostman bootstrap in Section~\ref{flat:sec:frostman} relies critically on the spatial gain $H^{d/2}$ in~\eqref{flat:eq:frostman-gain}, requiring positive parameter headroom $b_* < q < d/2$ and step increments $\lambda_{i+1} - \lambda_i \le d/4$. For a Dirac point mass ($d = 0$) this window collapses, leaving open how to bound near-vertex visits from an arbitrary deterministic starting point $x \in P$ without spatial averaging.
\item \emph{Failure on the diagonal $y = x$.} Even when $E = \varnothing$, the off-diagonal asymptotic $\pi R^2 / A$ need not hold at $y = x$: at the center of the unit square, unfolded vertices shadow exactly one third of all return lattice vectors, giving $N_R(x,x) = \frac{2}{3}\pi R^2 + O(R)$ (Proposition~\ref{flat:prop:square-diagonal}).
\end{enumerate}

\medskip\noindent\textbf{Organization of Part~III.}
Sections~\ref{flat:sec:unfolding-equidist}--\ref{flat:sec:transverse} treat translation surfaces and rational polygons: Section~\ref{flat:sec:unfolding-equidist} carries out the Katok--Zemlyakov unfolding reduction from Theorem~\ref{flat:thm:flat-main} to Corollary~\ref{flat:cor:rational-billiards}, sets up the endpoint-overlap decomposition, and proves the uniform directional equidistribution property~\eqref{flat:eq:D}; Section~\ref{flat:sec:near-parallel} establishes the marked-systole bounds, uniform peak bound, and simultaneous $\mathrm{SL}_2(\R)$ compression of nearly parallel pairs; and Section~\ref{flat:sec:transverse} analyzes the forward crossing window on distance-adapted charts to complete Theorem~\ref{flat:thm:flat-main}. Sections~\ref{flat:sec:double-multiscale}--\ref{flat:sec:frostman} treat arbitrary simple polygons: Section~\ref{flat:sec:double-multiscale} sets up the spectral representation on the cone double $M$ and proves the multiscale gradient inequality and orthonormal-family Schatten $S_4$ estimates; Section~\ref{flat:sec:deform-maximal} proves the vertex-visit second-moment bounds, parallel-transport geodesic endpoint deformation, finite-rank spectral maximal inequality, and Theorem~\ref{flat:thm:L2-main}; Section~\ref{flat:sec:directions} establishes the joint velocity distribution theorems and arc discrepancy bounds together with the Liouville right-triangle counterexample; and Section~\ref{flat:sec:frostman} develops the multi-stage Frostman time-averaging bootstrap to prove Theorem~\ref{flat:thm:main}. Finally, Section~\ref{flat:sec:spectral-criterion} proves the spectral equivalence for power savings and analyzes the diagonal return count in the square. Throughout, $A \ll_\alpha B$ and $A = O_\alpha(B)$ mean $|A| \le C(\alpha) B$, $A \asymp_\alpha B$ means $A \ll_\alpha B \ll_\alpha A$, and in Sections~\ref{flat:sec:double-multiscale}--\ref{flat:sec:spectral-criterion} implied constants may depend on the fixed polygon $P$ unless further subscripts are indicated.

\medskip\noindent\textbf{Acknowledgments.}
Thanks to Hao Yin for the 2016 discussion at USTC on infinitesimal deformations in inverse spectral problems for convex planar domains that first led to the point-to-point billiard counting question and, upon taking traces, to returning paths (for related work on periodic trajectories and diffraction, see Hezari, Lu, and Rowlett~\cite{HLR}). Thanks to Giovanni Forni for pointing out that OpenAI's arguments for ergodicity and weak mixing in triangles with an irrational angle~\cite{OAE,OAW} apply unchanged to the polygonal billiards and Euclidean cone surfaces treated in the author's expository notes~\cite{HuErg,HuWM}. Thanks to Guillaume Tahar for his encouragement and comments on earlier drafts and for drawing the author's attention to Forni's work~\cite{Forni2026} on periodic billiard trajectories. Thanks also to Noah Kravitz for discussions on formulating a flat-surface analogue of his results with Vikram Giri on Lonely Runner spectra~\cite{GiriKravitz2026}.

\medskip\noindent\textbf{AI Statement.}
The point-to-point billiard counting problem originated in a 2016 discussion with Hao Yin at USTC concerning infinitesimal boundary deformations in an inverse spectral problem for planar convex domains, where trying to express heat-kernel variations along polygonal billiard paths led the author to ask for effective asymptotics on the number of trajectories joining two prescribed points. A second motivation came from number theory: viewing the shifted Gauss circle problem on a torus without an underlying lattice, together with Tao's Bohr-set overlap reduction in the Lonely Runner Conjecture~\cite{Tao2018}---which reduces bad-time overlaps to counting short integer relations in expanding cubes---and the work of Giri and Kravitz~\cite{GiriKravitz2026} on accumulation points of Lonely Runner subtorus spectra, which suggested flat-surface questions about vertex clearance along geodesics.

In the first stage of the AI-assisted investigation (reported in earlier versions of Part~III~\cite{Hu2026PartIII}), the author worked with GPT-6.2 on compact translation surfaces and rational polygons. The author proposed studying the spatial second moment by counting intersections and sheet overlaps of pairs of long geodesic rays from the source, using directional variation to recover the exact leading constant $\pi^2 R^4$ and combining bilinear transverse overlap ideas from harmonic analysis with dynamical renormalization on moduli space. Through iterative exploration, the author and GPT-6.2 separated the pair count into transverse and nearly parallel regimes, developing the localized positive forward time-window kernel for transverse crossings (coupling quantitative Teichm\"uller recurrence with Arana-Herrera's deviation estimate so that the marginal Jacobian cancels the singular angular denominator) and the two-stage $\mathrm{SL}_2(\R)$ systolic compression with Cartan circle averaging for nearly parallel pairs, yielding Theorem~\ref{flat:thm:flat-main} and Corollary~\ref{flat:cor:rational-billiards}.

Following the release of GPT-6.3, the author made further attempts with GPT-6.3 to move beyond rational polygons, where infinite-sheeted unfolding removes any compact translation surface or $\mathrm{SL}_2(\R)$ action. In this second stage, the investigation with GPT-6.3 produced the quantitative $L^2(P \times P)$ point-to-point asymptotic for arbitrary simple polygons (including polygons with irrational angles, Theorem~\ref{flat:thm:L2-main}) as well as the Frostman-measure refinement reducing the exceptional set of starting points to Hausdorff dimension zero (Theorem~\ref{flat:thm:main}).

It was only after these proofs had been obtained that the author recognized their close relationship to the horizontal differential operators of Forni and Moll~\cite{FM} and to OpenAI's preprints on ergodicity and weak mixing of triangular billiards with an irrational angle~\cite{OAE,OAW}. In recent days, while studying the preprints~\cite{OAE,OAW} in depth and preparing the expository notes~\cite{HuErg,HuWM} extending those qualitative arguments to Euclidean cone surfaces and general polygons, the author saw clearly why obtaining an effective rate requires pairing logarithmically many dyadic smoothing radii via a square-function estimate (Lemma~\ref{flat:lem:multiradius}), estimating orthonormal families simultaneously in $S_4$ (Proposition~\ref{flat:prop:family-S4}), and iterating the time-averaging decomposition in stages for singular Frostman measures (Proposition~\ref{flat:prop:frostman-bootstrap})---though while one can follow the telescoping cancellation in Lemma~\ref{flat:lem:horizontal-energy} once the angular cutoff is given, how one originally arrives at that cutoff, especially for nonzero time frequencies in~\cite{OAW}, remains mysterious to the author. Armed with this understanding, the author rewrote the entire proof with AI assistance: GPT-6.2 and GPT-6.3 assisted in mathematical exploration and intermediate verification, Claude Opus~4.6 assisted in drafting the earlier full manuscript and figures from the author's manuscripts and explanations, Gemini~4 Carbon assisted in reorganizing, expanding the mathematical exposition and diagrams, and auditing Part~III, and Gemini~4 Neon assisted with final revisions and integration into the present third version. While the author has checked the steps of the rewritten proof and takes full responsibility for the mathematical content of Part~III, the quantitative arguments for arbitrary polygons have not yet undergone independent external verification.

\section{Unfolding, endpoint overlaps, and directional equidistribution}\label{flat:sec:unfolding-equidist}

We begin with the rational-polygon and translation-surface branch of Part~III (Theorem~\ref{flat:thm:flat-main} and Corollary~\ref{flat:cor:rational-billiards}), where a fixed starting point is permitted and the finite reflection holonomy group provides a compact flat unfolding. In this section we carry out the Katok--Zemlyakov unfolding reduction, reformulate the spatial variance of $N_B(p,q;R)$ as excess sheet overlap split at an angular threshold $u$, and establish the uniform single-segment equidistribution input~\eqref{flat:eq:D} via quantitative Teichm\"uller recurrence.

\subsection{Katok--Zemlyakov unfolding and rational polygons}\label{flat:subsec:unfolding}

\begin{figure}[!htbp]
\centering
{\setlength{\fboxsep}{2pt}\colorbox{white}{%
\begin{tikzpicture}
\node[pan] at (0,4.42) {\textcolor{Pine}{A}\quad Two reflections in $P$};
\node[pan] at (6.3,4.42) {\textcolor{Pine}{B}\quad Unfolded straight connection on $X$};
\begin{scope}[shift={(0,0.61)},x=2.51cm,y=2.51cm]
 \fill[Fog] (0,0) rectangle (2,1);
 \draw[Ink, line width=.8pt] (0,0) rectangle (2,1);
 \draw[Pine,trace] (.4,.4)--(1.461538,1)--(2,.695652)--(1.3,.3);
 \draw[Pine,trace,smallarr] (.4,.4)--(.975,.725);
 \draw[Pine,trace,smallarr] (2,.695652)--(1.63,.48652);
 \node[hot] at (.4,.4) {};
 \node[lab,below left] at (.4,.4) {$x$};
 \node[hot,fill=Rust] at (1.3,.3) {};
 \node[lab,below=2pt] at (1.3,.3) {$y$};
 \node[rdot] at (1.461538,1) {};
 \node[rdot] at (2,.695652) {};
 \node[sub,above] at (1.461538,1.022) {1};
 \node[sub,right] at (2.02,.695652) {2};
\end{scope}
\begin{scope}[shift={(6.3,0)},x=1.89cm,y=1.89cm]
 \fill[Fog] (0,0) rectangle (2,1);
 \fill[Sea] (0,1) rectangle (2,2);
 \fill[Sand] (2,1) rectangle (4,2);
 \draw[Ink,line width=.8pt] (0,0) rectangle (4,2);
 \draw[Dusk,dashed,line width=.55pt] (0,1)--(4,1) (2,0)--(2,2);
 \draw[Pine,trace] (.4,.4)--(2.7,1.7);
 \draw[Pine,trace,smallarr] (.4,.4)--(1.015,.7476);
 \draw[Pine,trace,smallarr] (2,1.304348)--(2.452,1.5598);
 \node[rdot] at (1.461538,1) {};
 \node[rdot] at (2,1.304348) {};
 \node[sub,above left] at (1.46,1.01) {1};
 \node[sub,below right] at (2,1.30) {2};
 \node[hot] at (.4,.4) {};
 \node[lab,below left] at (.4,.4) {$p$};
 \foreach \s/\t/\j in {1.3/.3/1,2.7/.3/2,1.3/1.7/3,2.7/1.7/4}{
  \node[hot,fill=Rust] at (\s,\t) {};
  \node[lab,right] at (\s+.04,\t) {$q_{\j}$};
 }
\end{scope}
\end{tikzpicture}%
}}
\caption{A billiard trajectory from $x$ to $y$ undergoing two reflections, and its straight lift from $p$ to $q_4$ on the four-sheeted unfolded torus $X$, where $q_1,\dots,q_4$ are the lifts of $y$.}\label{flat:fig:rect}
\end{figure}
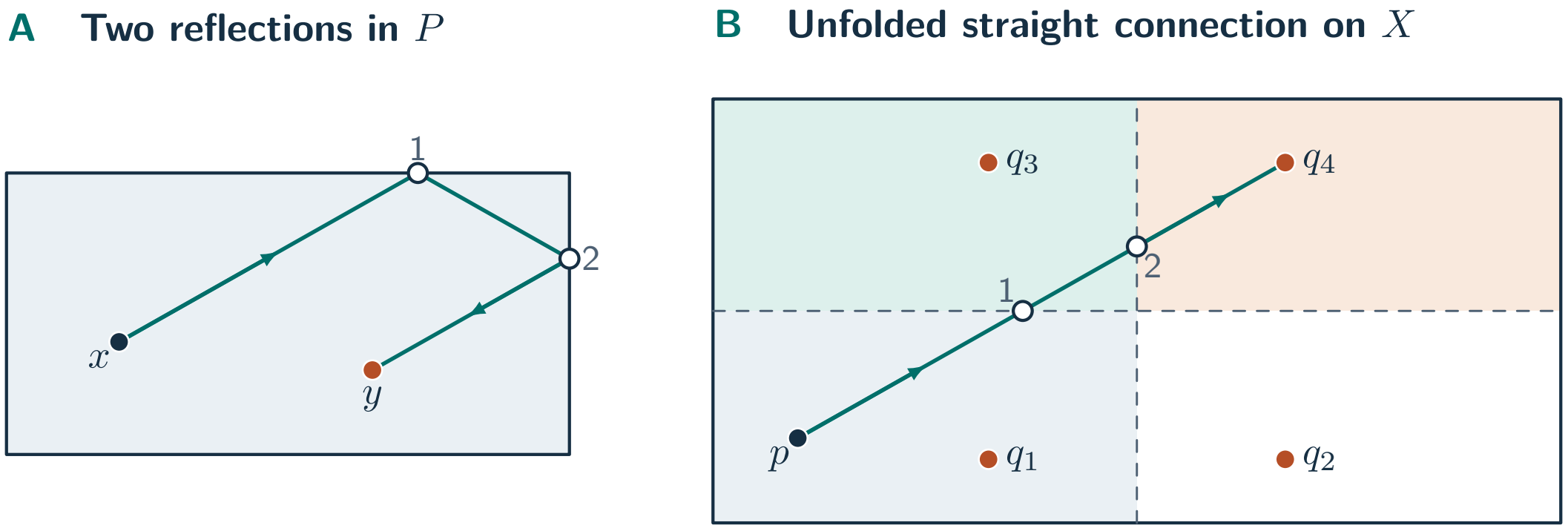

For a rectangle, the four lattice translates in Section~\ref{flat:sec:intro} correspond to the four sign choices of the velocity components, or equivalently to gluing four reflected copies of the rectangle into a flat torus (Figure~\ref{flat:fig:rect}): one fixes a single lift $p$ of $x$, and counts straight geodesic segments from $p$ to all four lifts $q_1,\dots,q_4$ of $y$. The same finite-group folding identity deduces Corollary~\ref{flat:cor:rational-billiards} from Theorem~\ref{flat:thm:flat-main} for any rational polygon.

\begin{proof}[Proof of Corollary~\ref{flat:cor:rational-billiards} assuming Theorem~\ref{flat:thm:flat-main}]
Because every interior angle of $P$ is a rational multiple of $\pi$, the linear reflections $r_e \in \mathrm{O}(2)$ across lines through the origin parallel to the sides $e$ of $P$ generate a finite dihedral group $H \subset \mathrm{O}(2)$ of order $k = |H|$~\cite{ZK75}. For each $h \in H$, equip the transformed copy $h(\overline{P}) \times \{h\} \subset \R^2 \times H$ with the standard Euclidean translation structure of $\R^2$. If a side $e$ of $P$ lies on the line $\{z \in \R^2 : r_e z + b_e = z\}$, then $(h r_e)(z) = h(z) - h(b_e)$ for all $z \in e$, so gluing $h(e) \times \{h\}$ to $(h r_e)(e) \times \{h r_e\}$ via translation by $-h(b_e)$ identifies $h(z)$ with $(h r_e)(z)$ across opposite sides of the common segment direction. Since $P$ is connected and the reflections $\{r_e\}$ generate $H$, the resulting quotient $X$ is a compact connected translation surface of area $kA$ and genus $g \ge 1$. Let $B \subset X$ consist of all images of vertices of $P$ under these identifications (some of which may have cone angle $2\pi$ and hence be regular points of $X$).

Fix one lift $p \in X \setminus B$ of $x \in P$, and denote the $k$ lifts of $y \in P$ by $q_1(y),\dots,q_k(y) \in X \setminus B$. Continuation as a straight line across a glued edge of $X$ projects under folding to specular reflection in the corresponding side of $P$, establishing a bijection between regular billiard trajectories from $x$ to $y$ of length in $(0,R]$ and $B$-avoiding geodesic segments from $p$ to $\{q_1(y),\dots,q_k(y)\}$ of length in $(0,R]$:
\begin{equation}\label{flat:eq:unfolding-count}
 N_R(x,y) = \sum_{i=1}^k N_B\bigl(p,q_i(y);R\bigr).
\end{equation}
The expected main terms on the right sum to $k \cdot \frac{\pi R^2}{kA} = \frac{\pi R^2}{A}$. Writing $e_i(y) = N_B(p,q_i(y);R) - \frac{\pi R^2}{kA}$ and applying Cauchy--Schwarz gives
\[
 \int_P \left|\sum_{i=1}^k e_i(y)\right|^2 \dd y
 \le k \sum_{i=1}^k \int_P |e_i(y)|^2 \dd y
 = k \int_X \left|N_B(p,q;R) - \frac{\pi R^2}{kA}\right|^2 \dd q,
\]
since each branch $y \mapsto q_i(y)$ is an area-preserving bijection onto an open sheet of $X$ and the glued seams have area zero. Applying Theorem~\ref{flat:thm:flat-main} to $(X,B,p)$ yields~\eqref{flat:eq:billiard-variance} (and the $O_P(R^2)$ bound independent of $x$ when $g = 1$); intersecting the $k$ full-measure target sets pulls~\eqref{flat:eq:flat-pointwise} back to~\eqref{flat:eq:billiard-pointwise} for almost every $y \in P$.
\end{proof}

\subsection{Endpoint sheets, excess overlap, and the angular split}\label{flat:subsec:overlap-split}

Throughout the remainder of this section and Sections~\ref{flat:sec:near-parallel}--\ref{flat:sec:transverse}, we assume that $X$ has unit area ($A = 1$) and genus $g \ge 2$ (rescaling and the elementary genus-one lattice argument are completed at the end of Section~\ref{flat:sec:transverse}). Fix $p \in X \setminus B$, write $N_R(q) = N_B(p,q;R)$, and set $V = B \cup \{p\}$. Distinguishing $V$ from $B$ is essential: we mark $p$ in $V$ when bounding short connections from $p$ via saddle-connection geometry, whereas in $N_R(q)$ a geodesic segment from $p$ is permitted to pass through $p$ again at intermediate positive times so long as it avoids $B$.

Let $E(v)$ denote the endpoint on $X$ of the geodesic segment starting at $p$ with displacement vector $v \in \R^2$ ($0 < |v| \le R$), defined on the open subset of the radius-$R$ disk for which the segment avoids $B$. Because $E$ is locally a translation in flat charts, we may partition its domain in $\{0 < |v| \le R\}$ into countably many disjoint measurable pieces on each of which $E$ is injective, and denote their images by $A_i \subset X$. The area formula and Tonelli's theorem give, without assuming a priori finiteness of the second moment,
\begin{equation}\label{flat:eq:overlap-sheets}
 N_R = \sum_i \one_{A_i}, \qquad
 \int_X N_R^2 \dd q = \sum_{i,j} \Area(A_i \cap A_j), \qquad
 \sum_i \Area(A_i) = \pi R^2.
\end{equation}
Thus the spatial variance of $N_R$ measures precisely the excess pairwise overlap of the endpoint sheets $A_i$ beyond that of independent uniform sets:
\begin{equation}\label{flat:eq:excess-overlap}
 \mathcal{E}(R) \coloneqq \int_X \bigl(N_R(q) - \pi R^2\bigr)^2 \dd q
 = \sum_{i,j} \Area(A_i \cap A_j) - \pi^2 R^4 \ge 0.
\end{equation}
Since $\mathcal{E}(R) \ge 0$ automatically, proving~\eqref{flat:eq:flat-variance} reduces to bounding $\sum_{i,j}\Area(A_i \cap A_j)$ from above by $\pi^2 R^4 + O(R^{4-\eta})$.

\begin{figure}[!htbp]
\centering
{\setlength{\fboxsep}{2pt}\colorbox{white}{%
\begin{tikzpicture}[x=1cm,y=1cm]
\node[pan] at (0,5.22) {\textcolor{Pine}{A}\quad Initial displacements at $p$};
\node[pan] at (8.58,5.22) {\textcolor{Pine}{B}\quad Three overlapping sheets on $X$};
\begin{scope}[shift={(.46,.47)},x=1.62cm,y=1.62cm]
\draw[axis,smallarr] (-.15,0)--(3,0);
\draw[axis,smallarr] (0,-.12)--(0,2.78);
\foreach \j in {1,2}{\draw[axis,densely dashed] (\j,0)--(\j,2.65) (0,\j)--(2.84,\j);}
\foreach \x/\y/\c/\i in {2.51/.41/Pine/1,.51/2.41/Ocean/2,2.51/1.41/Rust/3}{
\fill[\c!13] (\x,\y) circle[radius=.118];
\draw[\c] (\x,\y) circle[radius=.118];
\draw[\c,trace,smallarr] (0,0)--(\x,\y);
\node[lab,text=\c,anchor=west,xshift=6pt] at (\x,\y) {$U_{\i}$};}
\node[hot] at (0,0){};
\node[sub,below left] at (0,0){$0$};
\end{scope}
\draw[smallarr,line width=.85pt,Ink] (5.93,2.55)--(7.99,2.55) node[midway,above,lab] {$E$};
\node[sub,align=center] at (6.96,2.11){local\\translation};
\begin{scope}[shift={(9.07,0.38)},x=2.09cm,y=2.09cm]
\fill[Fog] (0,0) rectangle (1,2) (1,0) rectangle (2,1);
\fill[Sea] (0,0) rectangle (1,1);
\draw[Rule,densely dashed] (1,0)--(1,1)--(0,1);
\draw[Ink,line width=.7pt] (0,0)--(2,0)--(2,1)--(1,1)--(1,2)--(0,2)--cycle;
\foreach \x/\y/\n/\a in {0/.5/a/east,2/.5/a/west,0/1.5/b/east,1/1.5/b/west,.5/0/c/north,.5/2/c/south,1.5/0/d/north,1.5/1/d/south}
\node[sub,anchor=\a] at (\x,\y){$\n$};
\foreach \x/\y in {0/0,1/0,2/0,2/1,1/1,1/2,0/2,0/1}\fill[Ink] (\x,\y) circle (1pt);
\draw[fill=white,draw=Ink,dashed] (.72,.65) circle[radius=.118];
\draw[trace,Pine] (0.21000,0.24000)--(1.00000,0.36904);
\draw[trace,smallarr,Pine] (0.56550,0.29807)--(0.69980,0.32001);
\draw[trace,Pine] (1.00000,0.36904)--(2.00000,0.53239);
\draw[trace,smallarr,Pine] (1.45000,0.44255)--(1.62000,0.47032);
\draw[trace,Pine] (0.00000,0.53239)--(0.72000,0.65000);
\draw[trace,smallarr,Pine] (0.32400,0.58531)--(0.44640,0.60531);
\draw[trace,Ocean] (0.21000,0.24000)--(0.37083,1.00000);
\draw[trace,smallarr,Ocean] (0.28237,0.58200)--(0.30971,0.71120);
\draw[trace,Ocean] (0.37083,1.00000)--(0.58245,2.00000);
\draw[trace,smallarr,Ocean] (0.46606,1.45000)--(0.50203,1.62000);
\draw[trace,Ocean] (0.58245,0.00000)--(0.72000,0.65000);
\draw[trace,Rust] (0.21000,0.24000)--(1.00000,0.68378);
\draw[trace,smallarr,Rust] (0.56550,0.43970)--(0.69980,0.51515);
\draw[trace,Rust] (1.00000,0.68378)--(1.56291,1.00000);
\draw[trace,Rust] (1.56291,0.00000)--(2.00000,0.24554);
\draw[trace,Rust] (0.00000,0.24554)--(0.72000,0.65000);
\draw[trace,smallarr,Rust] (0.32400,0.42755)--(0.44640,0.49630);
\node[hot] at (.21,.24) {};
\node[rdot] at (.72,.65) {};
\node[lab,fill=white,inner sep=.6pt] at (.125,.135) {$p$};
\node[lab,fill=white,inner sep=.6pt] at (.795,.77) {$q$};
\node[sub] at (.54,.82) {$U$};
\end{scope}
\node[lab,anchor=west,text=Pine] at (11.67,4.01){$E(U_1)=U$};
\node[lab,anchor=west,text=Ocean] at (11.67,3.54){$E(U_2)=U$};
\node[lab,anchor=west,text=Rust] at (11.67,3.07){$E(U_3)=U$};
\end{tikzpicture}%
}}
\caption{Three preimages of $q$ under the endpoint map $E$ on an L-shaped genus-two translation surface (edges with matching letters are identified by translation). Disjoint velocity disks $U_1,U_2,U_3$ map by local translation onto the same target disk $U$.}\label{flat:fig:sheets}
\end{figure}
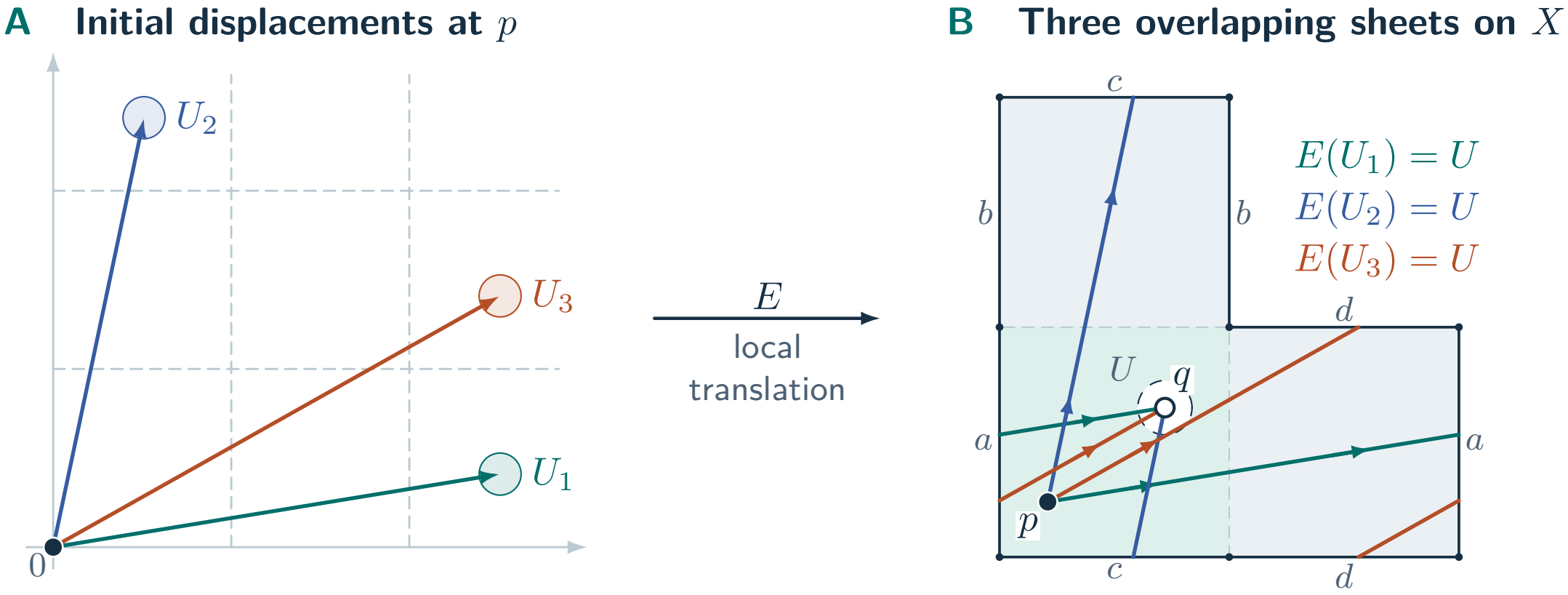

To see concretely how distinct velocity sheets overlap, consider the genus-two L-shaped square-tiled surface of Figure~\ref{flat:fig:sheets}, built from three unit squares labeled $0,1,2$ (lower-left, lower-right, upper-left) with rightward horizontal permutation $(0\,1)$ and upward vertical permutation $(0\,2)$. Taking $p = (0.21,0.24)$ and $q = (0.72,0.65)$ in square $0$ with $\Delta = q - p$, the displacements $\Delta + (2,0)$, $\Delta + (0,2)$, and $\Delta + (2,1)$ all connect $p$ to $q$ without meeting any corner, and small disks $U_1,U_2,U_3$ around them translate isometrically under $E$ onto the same disk $U$ around $q$.

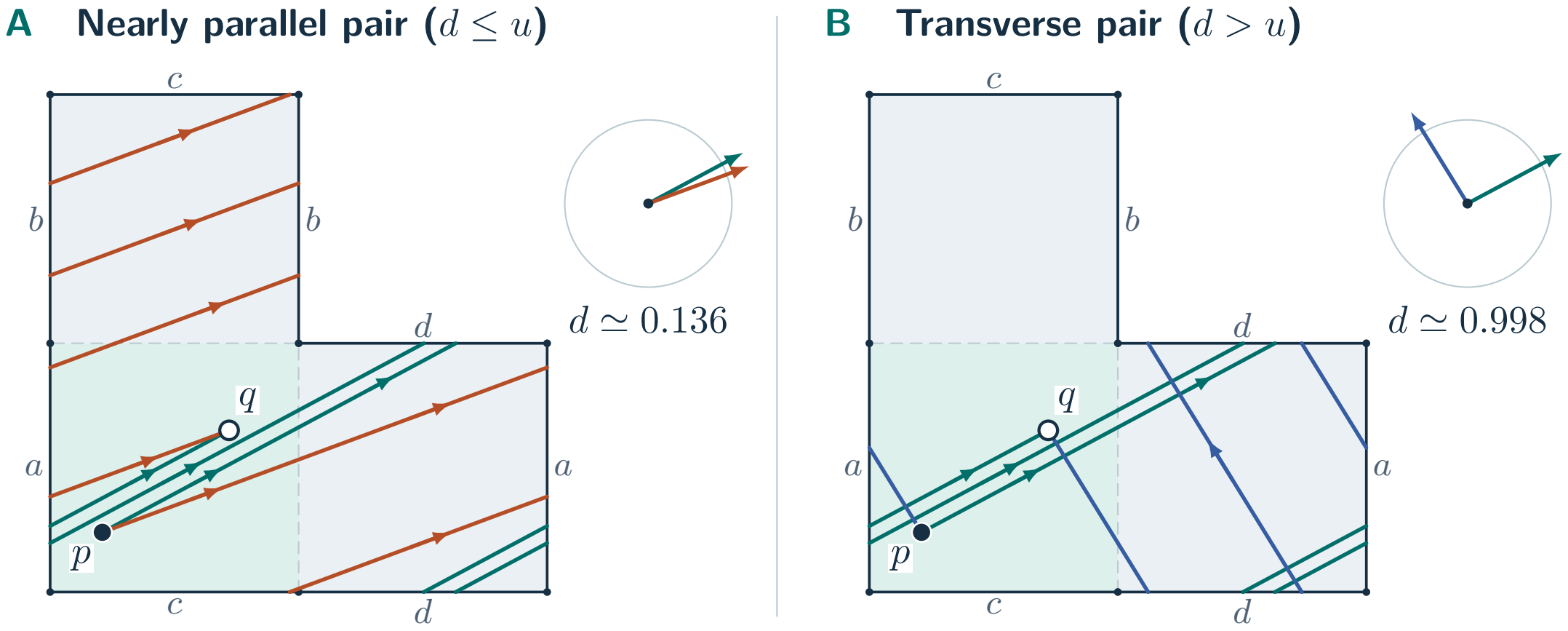
\begin{figure}[!htbp]
\centering
{\setlength{\fboxsep}{2pt}\colorbox{white}{%
\begin{tikzpicture}[x=1cm,y=1cm]
\node[pan] at (0.0,5.56) {\textcolor{Pine}{A}\quad Nearly parallel pair ($d \le u$)};
\begin{scope}[shift={(0.42,0.42)},x=2.26cm,y=2.26cm]
\fill[Fog] (0,0) rectangle (1,2) (1,0) rectangle (2,1);
\fill[Sea] (0,0) rectangle (1,1);
\draw[Rule,densely dashed] (1,0)--(1,1)--(0,1);
\draw[Ink,line width=.7pt] (0,0)--(2,0)--(2,1)--(1,1)--(1,2)--(0,2)--cycle;
\foreach \x/\y/\n/\a in {0/.5/a/east,2/.5/a/west,0/1.5/b/east,1/1.5/b/west,.5/0/c/north,.5/2/c/south,1.5/0/d/north,1.5/1/d/south}
\node[sub,anchor=\a] at (\x,\y){$\n$};
\foreach \x/\y in {0/0,1/0,2/0,2/1,1/1,1/2,0/2,0/1}\fill[Ink] (\x,\y) circle (1pt);
\draw[trace,Pine] (0.21000,0.24000)--(1.00000,0.66215);
\draw[trace,smallarr,Pine] (0.56550,0.42997)--(0.69980,0.50173);
\draw[trace,Pine] (1.00000,0.66215)--(1.63224,1.00000);
\draw[trace,smallarr,Pine] (1.28451,0.81418)--(1.39199,0.87162);
\draw[trace,Pine] (1.63224,0.00000)--(2.00000,0.19652);
\draw[trace,Pine] (0.00000,0.19652)--(1.00000,0.73089);
\draw[trace,smallarr,Pine] (0.45000,0.43698)--(0.62000,0.52783);
\draw[trace,Pine] (1.00000,0.73089)--(1.50361,1.00000);
\draw[trace,Pine] (1.50361,0.00000)--(2.00000,0.26525);
\draw[trace,Pine] (0.00000,0.26525)--(0.72000,0.65000);
\draw[trace,smallarr,Pine] (0.32400,0.43839)--(0.44640,0.50380);
\draw[trace,Rust] (0.21000,0.24000)--(1.00000,0.53246);
\draw[trace,smallarr,Rust] (0.56550,0.37161)--(0.69980,0.42132);
\draw[trace,Rust] (1.00000,0.53246)--(2.00000,0.90266);
\draw[trace,smallarr,Rust] (1.45000,0.69905)--(1.62000,0.76198);
\draw[trace,Rust] (0.00000,0.90266)--(0.26295,1.00000);
\draw[trace,Rust] (0.26295,1.00000)--(1.00000,1.27286);
\draw[trace,smallarr,Rust] (0.59462,1.12279)--(0.71992,1.16917);
\draw[trace,Rust] (0.00000,1.27286)--(1.00000,1.64306);
\draw[trace,smallarr,Rust] (0.45000,1.43945)--(0.62000,1.50238);
\draw[trace,Rust] (0.00000,1.64306)--(0.96419,2.00000);
\draw[trace,smallarr,Rust] (0.43389,1.80368)--(0.59780,1.86436);
\draw[trace,Rust] (0.96419,0.00000)--(1.00000,0.01326);
\draw[trace,Rust] (1.00000,0.01326)--(2.00000,0.38346);
\draw[trace,smallarr,Rust] (1.45000,0.17985)--(1.62000,0.24278);
\draw[trace,Rust] (0.00000,0.38346)--(0.72000,0.65000);
\draw[trace,smallarr,Rust] (0.32400,0.50340)--(0.44640,0.54871);
\node[hot] at (.21,.24) {};
\node[rdot] at (.72,.65) {};
\node[lab,fill=white,inner sep=.6pt] at (.125,.135) {$p$};
\node[lab,fill=white,inner sep=.6pt] at (.795,.77) {$q$};
\end{scope}
\begin{scope}[shift={(5.86,3.95)}]
\draw[Rule] (0,0) circle (.76);
\draw[smallarr,trace,Pine] (0,0)--(0.87315,0.46659);
\draw[smallarr,trace,Rust] (0,0)--(0.92842,0.34370);
\fill[Ink] (0,0) circle(1.3pt);
\node[lab] at (0,-1.05) {$d\simeq 0.136$};
\end{scope}
\node[pan] at (7.45,5.56) {\textcolor{Pine}{B}\quad Transverse pair ($d > u$)};
\begin{scope}[shift={(7.87,0.42)},x=2.26cm,y=2.26cm]
\fill[Fog] (0,0) rectangle (1,2) (1,0) rectangle (2,1);
\fill[Sea] (0,0) rectangle (1,1);
\draw[Rule,densely dashed] (1,0)--(1,1)--(0,1);
\draw[Ink,line width=.7pt] (0,0)--(2,0)--(2,1)--(1,1)--(1,2)--(0,2)--cycle;
\foreach \x/\y/\n/\a in {0/.5/a/east,2/.5/a/west,0/1.5/b/east,1/1.5/b/west,.5/0/c/north,.5/2/c/south,1.5/0/d/north,1.5/1/d/south}
\node[sub,anchor=\a] at (\x,\y){$\n$};
\foreach \x/\y in {0/0,1/0,2/0,2/1,1/1,1/2,0/2,0/1}\fill[Ink] (\x,\y) circle (1pt);
\draw[trace,Pine] (0.21000,0.24000)--(1.00000,0.66215);
\draw[trace,smallarr,Pine] (0.56550,0.42997)--(0.69980,0.50173);
\draw[trace,Pine] (1.00000,0.66215)--(1.63224,1.00000);
\draw[trace,smallarr,Pine] (1.28451,0.81418)--(1.39199,0.87162);
\draw[trace,Pine] (1.63224,0.00000)--(2.00000,0.19652);
\draw[trace,Pine] (0.00000,0.19652)--(1.00000,0.73089);
\draw[trace,smallarr,Pine] (0.45000,0.43698)--(0.62000,0.52783);
\draw[trace,Pine] (1.00000,0.73089)--(1.50361,1.00000);
\draw[trace,Pine] (1.50361,0.00000)--(2.00000,0.26525);
\draw[trace,Pine] (0.00000,0.26525)--(0.72000,0.65000);
\draw[trace,smallarr,Pine] (0.32400,0.43839)--(0.44640,0.50380);
\draw[trace,Ocean] (0.21000,0.24000)--(0.00000,0.57966);
\draw[trace,Ocean] (2.00000,0.57966)--(1.74012,1.00000);
\draw[trace,Ocean] (1.74012,0.00000)--(1.12187,1.00000);
\draw[trace,smallarr,Ocean] (1.46191,0.45000)--(1.35680,0.62000);
\draw[trace,Ocean] (1.12187,0.00000)--(1.00000,0.19711);
\draw[trace,Ocean] (1.00000,0.19711)--(0.72000,0.65000);
\node[hot] at (.21,.24) {};
\node[rdot] at (.72,.65) {};
\node[lab,fill=white,inner sep=.6pt] at (.125,.135) {$p$};
\node[lab,fill=white,inner sep=.6pt] at (.795,.77) {$q$};
\end{scope}
\begin{scope}[shift={(13.31,3.95)}]
\draw[Rule] (0,0) circle (.76);
\draw[smallarr,trace,Pine] (0,0)--(0.87315,0.46659);
\draw[smallarr,trace,Ocean] (0,0)--(-0.52061,0.84206);
\fill[Ink] (0,0) circle(1.3pt);
\node[lab] at (0,-1.05) {$d\simeq 0.998$};
\end{scope}
\draw[Rule] (7.03,.2)--(7.03,5.65);
\end{tikzpicture}%
}}
\caption{A nearly parallel pair and a transverse pair from $p$ to $q$ on the surface of Figure~\ref{flat:fig:sheets} (which may be rescaled to unit area without altering angles). Insets depict the initial unit tangent vectors; the green segment is shared by both pairs.}\label{flat:fig:angular-split}
\end{figure}

Write $\T = \R/(2\pi\Z)$ with Lebesgue measure of total mass $2\pi$, set $e_\theta = (\cos\theta,\sin\theta)$, and let $\gamma_\theta$ be the unit-speed ray from $p$ in direction $\theta$, stopped at its first hit of $B$. Given a threshold $0 < u \le 1/2$, we decompose the ordered pairs of segments counted by $N_R(q)^2$ according to their angular determinant
\[
 d = d(\theta,\phi) \coloneqq |\sin(\theta - \phi)|.
\]
Let $P_{R,u}(q)$ count the \emph{nearly parallel} ordered pairs with $d(\theta,\phi) \le u$ (including the diagonal $\theta = \phi$ and all parallel or antiparallel arrivals), and let $F_{R,u}(q)$ count the \emph{transverse} pairs with $d(\theta,\phi) > u$, so that $N_R^2 = P_{R,u} + F_{R,u}$ identically. Notice that $d(\theta,\phi) \le u$ constrains only the global tangent directions, not the spatial proximity of the two paths along the surface: on the L-shaped surface of Figure~\ref{flat:fig:sheets}, the connections $v_1 = \Delta + (4,2)$, $v_2 = \Delta + (6,2)$, and $v_3 = \Delta + (-2,2)$ illustrate a nearly parallel pair $(v_1,v_2)$ and a transverse pair $(v_1,v_3)$ reaching the same target $q$ (Figure~\ref{flat:fig:angular-split}).

Two systolic estimates requiring no equidistribution will control near-angle pairs and omitted singular neighborhoods: in Section~\ref{flat:sec:near-parallel} we show that for every $\eps > 0$,
\begin{equation}\label{flat:eq:overview-peak}
 \sup_{q \in X \setminus B} N_R(q) \ll_{X,V,\eps} R^{2+\eps}
 \qquad (R \ge 2)
\end{equation}
and
\begin{equation}\label{flat:eq:overview-near}
 \int_X P_{R,u}(q)\dd q \ll_{X,V,\eps} R^{4+\eps}(u + R^{-2}).
\end{equation}
Because we will let $u = R^{-a} \to 0$ as $R \to \infty$,~\eqref{flat:eq:overview-near} forces $P_{R,u}$ to be negligible compared with $\pi^2 R^4$, so the entire main term must emerge from $F_{R,u}$.

To extract $\pi^2 R^4$ from $F_{R,u}$, we isolate the exact simultaneous directional equidistribution property required of individual straight segments. Equip smooth functions on $X$ with the rotation-invariant flat Sobolev norm
\begin{equation}\label{flat:eq:flat-sobolev}
 \|f\|_{H^1(X)}^2 = \int_X \bigl(|f|^2 + |\partial_x f|^2 + |\partial_y f|^2\bigr)\dd q.
\end{equation}
We say that $X$ satisfies condition~\eqref{flat:eq:D} with exponents $b,\kappa > 0$ if for every $R \ge 2$ there exists a measurable set $G_R \subset \T$ such that
\begin{equation}\label{flat:eq:D-bad}
 |\T \setminus G_R| \ll_X R^{-b},
\end{equation}
and, for every direction $\theta \in G_R$, every nonsingular geodesic segment $\gamma$ on $X$ of direction $\theta$ and length $0 < L \le R$, and every smooth test function $f \in H^1(X)$ supported away from the singularities,
\begin{equation*}\label{flat:eq:D}\tag{D}
 \left|\int_0^L f\bigl(\gamma(t)\bigr)\dd t - L \int_X f \dd q\right|
 \ll_X R^{1-\kappa} \|f\|_{H^1(X)}.
\end{equation*}
Crucially, while $G_R$ may depend on $R$, the same good set $G_R$ and implied constant must hold simultaneously for all initial points, all segment lengths $0 < L \le R$, and all test functions $f$: in Section~\ref{flat:sec:transverse} we fix one ray $\gamma_\theta$ first and integrate a localized crossing kernel defined by $\gamma_\theta$ along the second ray $\gamma_\phi$. Forbidding additional regular points in $B$ merely restricts the class of admissible segments.

\begin{proposition}\label{flat:prop:transfer}
Suppose $X$ has area one and genus $g \ge 2$, and satisfies~\eqref{flat:eq:D} with exponents $b,\kappa > 0$. Then for every
\begin{equation}\label{flat:eq:transfer-exponents}
 0 < \eta < \min\{b, 2\kappa/3, 1\},
\end{equation}
the variance bound~\eqref{flat:eq:flat-variance} holds with exponent $\eta$ (and implied constant also depending on $\eta$), and~\eqref{flat:eq:flat-pointwise} holds for almost every $q \in X$ and every $0 < \delta < \eta/3$. In particular, one may take $\eta = \frac{1}{2}\min\{b,\kappa,1\}$.
\end{proposition}

Proposition~\ref{flat:prop:transfer} is proved at the end of Section~\ref{flat:sec:transverse} after establishing~\eqref{flat:eq:overview-peak},~\eqref{flat:eq:overview-near}, and the transverse intersection estimate.

\subsection{Teichm\"uller recurrence and uniform segment equidistribution}\label{flat:subsec:teichmuller}

We now verify that every compact translation surface of genus $g \ge 2$ satisfies~\eqref{flat:eq:D} with exponents depending only on its unmarked stratum. Let $\mathcal{H}$ be a unit-area stratum of Abelian differentials of genus $g \ge 2$, and write
\[
 a_v = \begin{pmatrix} e^v & 0 \\ 0 & e^{-v} \end{pmatrix}, \qquad
 h_u = \begin{pmatrix} 1 & u \\ 0 & 1 \end{pmatrix}, \qquad
 r_\alpha = \begin{pmatrix} \cos\alpha & -\sin\alpha \\ \sin\alpha & \cos\alpha \end{pmatrix}.
\]
To apply Arana-Herrera's effective Sobolev deviation theorem~\cite[Theorem~5.6]{AranaHerrera2026}, we first establish an exponential measure bound on the set of rotation angles $\alpha$ whose Teichm\"uller trajectory spends more than a prescribed fraction of $[0,t]$ outside a compact subset of $\mathcal{H}$.

\begin{lemma}\label{flat:lem:recurrence}
For every $0 < \lambda < 1$ there exist a compact set $K_\lambda \subset \mathcal{H}$ and an exponent $c_\lambda > 0$, depending only on $\mathcal{H}$ and $\lambda$, such that for every $X \in \mathcal{H}$ and $t > 0$,
\begin{equation}\label{flat:eq:circle-ld}
 \Bigl|\Bigl\{\alpha \in \T : \bigl|\{v \in [0,t] : a_v r_\alpha X \notin K_\lambda\}\bigr| > \lambda t\Bigr\}\Bigr|
 \ll_{X,\lambda} e^{-c_\lambda t}.
\end{equation}
\end{lemma}

\begin{proof}
Let $\alpha_0 : \mathcal{H} \to [1,\infty)$ be the $\mathrm{SO}(2)$-invariant contraction height function on $\mathcal{H}$ with empty exceptional locus constructed in~\cite[Proposition~2.13 and Remark~2.14]{EMM2015}; the verification that $\alpha_0$ satisfies the discrete contraction hypothesis required below is given in the proof of~\cite[Proposition~5.5]{AAEKMU2021}. The function $\alpha_0$ is finite and locally bounded on $\mathcal{H}$, and every sublevel set $Q_M = \{\alpha_0 \le M\}$ is compact.

We first bound infrequent visits to $Q_M$ at equally spaced times along a horocycle segment. By the finite-time covering estimate of~\cite[Proposition~3.9]{AAEKMU2021}, for any $0 < \tau, a < 1$ we can choose $M$ and $t_0 > 1$ (with $e^{t_0} \in \N$) independently of $X$ so that, for every $N \ge 1$,
\begin{equation}\label{flat:eq:discrete-ld}
 \Bigl|\Bigl\{u \in [-1,1] : \#\{1 \le j \le N : a_{jt_0} h_u X \notin Q_M\} \ge \tau N\Bigr\}\Bigr|
 \le 2 C(X)\bigl[2 C_1 (2a)^\tau\bigr]^N,
\end{equation}
because that proposition covers the exceptional parameter set using at most $C(X)(2C_1)^N$ times $(2a)^{\tau N} e^{2Nt_0}$ intervals of radius $e^{-2Nt_0}$, where $C_1$ depends only on $\mathcal{H}$ and $C(X) = \max\{1, \alpha_0(X)/M\}$.

Set $\tau = \lambda/2$ and choose $a \in (0,1)$ so small that $w = 2C_1(2a)^\tau < 1$. Fix the resulting $M$ and $t_0$, and thicken $Q_M$ backward along the flow to the compact set
\[
 \widehat{Q} = \bigcup_{-t_0 \le s \le 0} a_s Q_M.
\]
For $t \ge t_0$, put $N = \lceil t/t_0\rceil$, so $t \le Nt_0 \le 2t$. Whenever $a_{jt_0} h_u X \in Q_M$, we have $a_v h_u X = a_{v - jt_0}(a_{jt_0} h_u X) \in \widehat{Q}$ throughout $v \in [(j-1)t_0, jt_0]$ (Figure~\ref{flat:fig:recurrence}). Spending total time greater than $\lambda t$ outside $\widehat{Q}$ during $[0,t] \subset [0,Nt_0]$ therefore forces strictly more than $(\lambda t)/t_0 \ge \tau N$ missed samples $a_{jt_0} h_u X \notin Q_M$ among $1 \le j \le N$. By~\eqref{flat:eq:discrete-ld}, the horocycle measure of such $u \in [-1,1]$ is at most $2 C(X) w^N \ll_X e^{-ct}$ with $c = (-\log w)/t_0 > 0$.

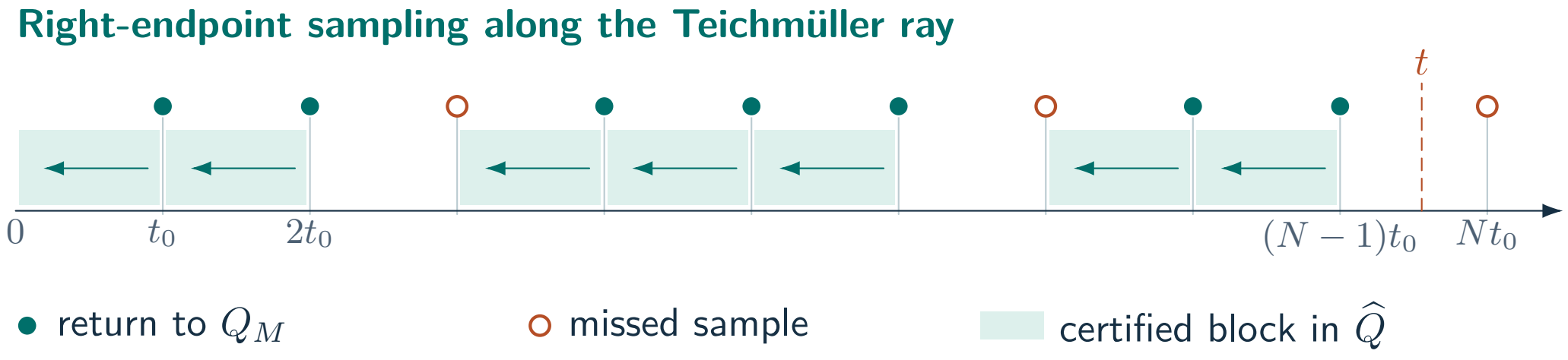
\begin{figure}[!htbp]
\centering
{\setlength{\fboxsep}{2pt}\colorbox{white}{%
\begin{tikzpicture}[x=1cm,y=1cm]
\node[pan] at (0,2.6){\textcolor{Pine}{Right-endpoint sampling along the Teichm\"uller ray}};
\foreach \j in {1,...,10}{
\pgfmathsetmacro{\X}{1.28*\j}
\draw[Rule] (\X,.97)--(\X,1.91);
}
\foreach \j in {1,2,4,5,6,8,9}{
\pgfmathsetmacro{\X}{1.28*\j}
\fill[Sea] (\X-1.25,1.05) rectangle (\X-.03,1.7);
\draw[Pine,smallarr] (\X-.13,1.37)--(\X-1.04,1.37);
\node[hot,fill=Pine] at (\X,1.91){};}
\foreach \j in {3,7,10}{\node[rdot,draw=Rust] at (1.28*\j,1.91){};}
\draw[Ink,smallarr] (0,1)--(13.46,1);
\foreach \j/\t in {0/0,1/t_0,2/2t_0,9/(N-1)t_0,10/Nt_0}{\node[sub,below] at (1.28*\j,.98){$\t$};}
\draw[Rust,densely dashed] (12.23,1)--(12.23,2.11) node[lab,above,text=Rust] {$t$};
\node[hot,fill=Pine] at (.1,0){};
\node[lab,anchor=west] at (.28,0){return to $Q_M$};
\node[rdot,draw=Rust] at (4.56,0){};
\node[lab,anchor=west] at (4.73,0){missed sample};
\fill[Sea] (8.39,-.12) rectangle (8.94,.12);
\node[lab,anchor=west] at (9,0){certified block in $\widehat{Q}$};
\end{tikzpicture}%
}}
\caption{Each return $a_{jt_0} h_u X \in Q_M$ certifies that the preceding block $[(j-1)t_0,jt_0]$ lies inside $\widehat{Q}$ (including the final block up to $Nt_0 \ge t$). At $t = \log R$, exponential decay $w^N$ in renormalization steps becomes a power saving $R^{-b}$ in angular measure.}\label{flat:fig:recurrence}
\end{figure}

To transfer this horocycle bound to rotations, use for $|\alpha| \le \pi/4$ the exact matrix factorization
\begin{equation}\label{flat:eq:rotation-horocycle}
 a_v r_\alpha = B_{v,\alpha} a_v h_{-\tan\alpha}, \qquad
 B_{v,\alpha} = \begin{pmatrix} \cos\alpha & 0 \\ e^{-2v}\sin\alpha & \sec\alpha \end{pmatrix}.
\end{equation}
For $v \ge 0$ and $|\alpha| \le \pi/4$, the matrices $B_{v,\alpha}$ lie in a fixed compact subset $\mathcal{B} \subset \mathrm{SL}_2(\R)$, so $a_v h_{-\tan\alpha} X \in \widehat{Q}$ implies $a_v r_\alpha X \in \mathcal{B}\widehat{Q}$. Since $\alpha \mapsto u = -\tan\alpha$ maps $[-\pi/4,\pi/4]$ onto $[-1,1]$ with bounded Jacobian distortion, applying the horocycle estimate to the four quarter-turn surfaces $r_{j\pi/2} X$ ($j = 0,1,2,3$) establishes~\eqref{flat:eq:circle-ld} with $K_\lambda = \mathcal{B}\widehat{Q}$ and $c_\lambda = c$ for $t \ge t_0$. Increasing the implied constant covers $0 < t < t_0$.
\end{proof}

Applying Lemma~\ref{flat:lem:recurrence} at two recurrence scales constructs the quantitative return itinerary needed for Arana-Herrera's Sobolev estimate.

\begin{proposition}\label{flat:prop:D}
For every unit-area stratum $\mathcal{H}$ of genus $g \ge 2$, there exist $b_{\mathcal{H}}, \kappa_{\mathcal{H}} > 0$ such that every $X \in \mathcal{H}$ satisfies~\eqref{flat:eq:D} with exponents $b_{\mathcal{H}}$ and $\kappa_{\mathcal{H}}$.
\end{proposition}

\begin{proof}
Apply~\cite[Theorem~5.6]{AranaHerrera2026} with recurrence fraction $1/4$ and the compact set $K = K_{1/4} \subset \mathcal{H}$ supplied by Lemma~\ref{flat:lem:recurrence} for $\lambda = 1/4$, yielding stratum constants $\rho_1, \epsilon_1, \kappa_1 > 0$. Recall the itinerary hypotheses required of a surface $Y \in \mathcal{H}$ on $[0,t]$: besides spending time at most $t/4$ outside $K$ during $[0,t]$, the orbit $a_v Y$ must visit a second compact set $K' \subset \mathcal{H}$ at times
\[
 s_0 = \rho t < s_1 < \dots < s_N < s_{N+1} = t, \qquad a_{s_j} Y \in K' \quad (1 \le j \le N),
\]
for some $N \ge 1$ such that
\[
 s_{j+1} - s_j \ge s \quad (1 \le j < N), \qquad
 s_{j+1} - s_j \le \epsilon s_j \quad (0 \le j \le N),
\]
with $0 < \rho < \rho_1$ and $0 < \epsilon < \epsilon_1$. Here $K'$ and $s > 0$ may be chosen freely (affecting the implied constant in~\eqref{flat:eq:AH} below while leaving $\kappa_1$ unchanged), and the lower gap bound applies only to consecutive return times $1 \le j < N$.

To guarantee such an itinerary simultaneously across all good directions, fix
\[
 \rho = \min\{1/2, \rho_1/2\}, \qquad
 \epsilon = \min\{1/2, \epsilon_1/2\}, \qquad
 n = \left\lceil \frac{4(1-\rho)}{\epsilon\rho}\right\rceil, \qquad
 \ell = \frac{1-\rho}{n} \le \frac{\epsilon\rho}{4},
\]
and apply Lemma~\ref{flat:lem:recurrence} a second time with $\lambda' = \ell/4$ to obtain a compact set $K' = K_{\ell/4} \subset \mathcal{H}$. Excluding a measurable set of angles $\alpha \in \T$ of measure $O_X(e^{-bt})$ (where $b = \min\{c_{1/4}, c_{\ell/4}\} > 0$ depends only on $\mathcal{H}$), every remaining $\alpha$ satisfies both
\begin{equation}\label{flat:eq:two-recurrences}
 \bigl|\{v \in [0,t] : a_v r_\alpha X \notin K\}\bigr| \le \frac{t}{4}
 \qquad\text{and}\qquad
 \bigl|\{v \in [0,t] : a_v r_\alpha X \notin K'\}\bigr| \le \frac{\ell t}{4}.
\end{equation}
Partition $[\rho t, t]$ into $n$ equal subintervals of length $\ell t$. Because the middle third of each subinterval has length $\ell t/3 > \ell t/4$, it cannot lie wholly outside $\{v : a_v r_\alpha X \in K'\}$, so we may pick $s_j$ in the middle third of the $j$-th subinterval with $a_{s_j} r_\alpha X \in K'$ ($1 \le j \le n$). Consecutive interior returns then satisfy $2\ell t/3 \le s_{j+1} - s_j \le 4\ell t/3$, while the end gaps satisfy $s_1 - s_0 \le 2\ell t/3$ and $s_{n+1} - s_n \le 2\ell t/3$. Whenever $t \ge 3/(2\ell)$, we may take $s = 1$, and every gap ($0 \le j \le n$) obeys
\[
 s_{j+1} - s_j \le \frac{4\ell t}{3} \le \frac{\epsilon\rho t}{3} \le \epsilon s_j.
\]

Let $F_\alpha : X \to Y_\alpha = r_\alpha X$ be the flat rotation map, and put $f_\alpha = f \circ F_\alpha^{-1}$. For every $f \in H^1(X)$, every $A_0 > 0$, and every nonsingular vertical segment $\widetilde{\gamma}$ of length $A_0 e^t$ on $Y_\alpha$,~\cite[Theorem~5.6]{AranaHerrera2026} now yields
\begin{equation}\label{flat:eq:AH}
 \left|\int_{\widetilde{\gamma}} f_\alpha - A_0 e^t \int_{Y_\alpha} f_\alpha \dd q\right|
 \ll_{K',1} \max\{1, A_0\} \min\{1, \sys(Y_\alpha)\}^{-1}
 \|f_\alpha\|_{H^1(Y_\alpha)} e^{(1-\kappa_1)t},
\end{equation}
where $\sys$ denotes the shortest saddle-connection length and the Sobolev norm in~\cite[(4.2)]{AranaHerrera2026} coincides with~\eqref{flat:eq:flat-sobolev}. Because $F_\alpha$ is an area-preserving isometry, $\sys(Y_\alpha) = \sys(X)$, $\|f_\alpha\|_{H^1(Y_\alpha)} = \|f\|_{H^1(X)}$, and $\int_{Y_\alpha} f_\alpha \dd q = \int_X f \dd q$. Setting $t = \log R$, $\alpha = \pi/2 - \theta$ (which rotates direction $\theta$ to the vertical $(0,1)$), and $A_0 = L/R \in (0,1]$ gives $\max\{1,A_0\} = 1$ and proves~\eqref{flat:eq:D} with $\kappa_{\mathcal{H}} = \kappa_1$ and $b_{\mathcal{H}} = b$. Note that the measurable set $G_R$ is defined directly by the two measure inequalities~\eqref{flat:eq:two-recurrences} at $\alpha = \pi/2 - \theta$ (requiring no measurable selection of the times $s_j$, and taking $G_R = \varnothing$ when $\log R < 3/(2\ell)$), so it works simultaneously for all segments and test functions.
\end{proof}

\section{Marked systoles, \texorpdfstring{$\mathrm{SL}_2(\R)$}{SL2(R)} compression, and nearly parallel pairs}\label{flat:sec:near-parallel}

When two segments from $p$ to $q$ have directions satisfying $d(\theta,\phi) = |\sin(\theta-\phi)| \le u$, the angular change of variables $(q_1,q_2) \mapsto (\theta,\phi)$ degenerates. Instead, we exploit the affine action of $\mathrm{SL}_2(\R)$: a single diagonal compression $a_{\log D}$ shortens one connection of length $\asymp D$ (or \emph{both} connections of a nearly parallel pair simultaneously), reducing the count to short connections controlled by negative powers of a marked systole.

\subsection{Branched covers and circle moments of the marked systole}\label{flat:subsec:marked-systole}

Let $W$ be a finite set on a translation surface $Y$ containing all cone singularities of $Y$, with $|W| \ge 2$. A \emph{$W$-saddle connection} is a geodesic segment on $Y$ with endpoints in $W$ and interior disjoint from $W$. Write $\ell_W(Y)$ for the shortest length among all $W$-saddle connections on $Y$, and put
\[
 l_W(Y) = \min\{1, \ell_W(Y)\}.
\]
By the \emph{marked type} of $(Y,W)$ we mean the genus $g$ of $Y$ together with the tuple of cone orders of the points of $W$ (a regular marked point having order zero). For $M \in \mathrm{SL}_2(\R)$, the natural affine homeomorphism $F_M : Y \to MY$ transports $W$, $B$, and all connection endpoints while preserving multiplicities, and we abbreviate $l_W(MY) = l_{F_M(W)}(MY)$.

\begin{lemma}\label{flat:lem:marked-inputs}
For each marked type with $|W| \ge 2$ and each $s > 1$, the number of $W$-saddle connections of length at most $2$ on any unit-area surface $Y$ of that marked type satisfies
\begin{equation}\label{flat:eq:disk-count}
 \#\{\text{$W$-saddle connections on $Y$ of length $\le 2$}\} \ll_s l_W(Y)^{-s},
\end{equation}
uniformly over all $(Y,W)$ of that marked type. Moreover, for each fixed unit-area marked surface $(X,W)$ and each $1 \le s' < 2$,
\begin{equation}\label{flat:eq:circle-moment}
 \sup_{t \ge 0} \int_\T l_W(a_t r_\alpha X)^{-s'} \dd\alpha < \infty.
\end{equation}
\end{lemma}

\begin{proof}
Standard stratum estimates count saddle connections between genuine zeros of an Abelian differential. To turn all regular marks in $W$ into genuine singularities in an $\mathrm{SL}_2(\R)$-equivariant manner, we pass to a connected cyclic cover $\widetilde{Y} \to Y$ of degree $3$, totally branched over every point of $W$. Concretely, define a homomorphism $H_1(Y \setminus W; \Z) \to \Z/3\Z$ by sending all $2g$ handle generators to $0$ and assigning residues to small positively oriented loops around the points of $W$ in pairs $(1,-1)$ when $|W| \ge 2$ is even, or as one triple $(1,1,1)$ followed by pairs $(1,-1)$ when $|W| \ge 3$ is odd. In either case the loop residues sum to $0$ in $\Z/3\Z$ and generate $\Z/3\Z$, so the resulting unbranched $3$-sheeted cover of $Y \setminus W$ is connected and extends across $W$ with ramification index $3$ at every $w \in W$. Pullback of the Abelian differential sends a mark of order $k \ge 0$ to a zero of order $3k + 2 \ge 2$; by Riemann--Hurwitz, $\widetilde{Y}$ has genus $\widetilde{g} = 3g - 2 + |W|$, so its unmarked stratum is fixed entirely by the marked type of $(Y,W)$.

Every $W$-saddle connection on $Y$ lifts to three saddle connections on $\widetilde{Y}$, and every saddle connection on $\widetilde{Y}$ projects to a $W$-saddle connection on $Y$. Rescaling lengths by $1/\sqrt{3}$ normalizes $\widetilde{Y}$ to unit area and scales all lengths (including the systole) by $1/\sqrt{3}$, while holonomy multiplicities are bounded in terms of the stratum orders since each zero emits only finitely many outgoing rays in a given direction. Applying~\cite[Theorem~2.2]{NRW2020} (recording~\cite[Theorem~5.1]{EM2001}) to the disk of radius $2/\sqrt{3}$ on the normalized cover proves~\eqref{flat:eq:disk-count}. Fixing this cover over $(X,W)$ and noting that the branched-cover construction commutes with the $\mathrm{SL}_2(\R)$ action,~\cite[Theorem~2.3]{NRW2020} yields~\eqref{flat:eq:circle-moment}.
\end{proof}

\subsection{Sector separation and the uniform target peak bound}\label{flat:subsec:peak-bound}

To bound $N_B^Y(p,q;2)$ uniformly over all targets $q \in Y \setminus B$, one cannot mark both $p$ and $q$ in Lemma~\ref{flat:lem:marked-inputs}, because the two-point systole $l_{B \cup \{p,q\}}(Y)$ collapses to zero as $q \to p$. Instead, we mark only $V = B \cup \{p\}$ and separate preimages of $q$ geometrically in the velocity disk at $p$.

Observe first that on any surface $Y$ of genus $g \ge 2$, every regular closed geodesic of period $a > 0$ satisfies
\begin{equation}\label{flat:eq:period-systole}
 l_W(Y) \le a
\end{equation}
for every mark set $W$ containing the singularities of $Y$: if the closed geodesic meets $W$, consecutive visits partition it into $W$-saddle connections of length at most $a$; otherwise it sweeps out a maximal flat cylinder in $Y \setminus W$ of circumference $a$ whose boundary cannot be empty (an unbordered flat cylinder would fill a torus, contradicting $g \ge 2$) and therefore contains a $W$-saddle connection of length at most $a$.

\begin{lemma}\label{flat:lem:short-peak}
Let $Y$ have unit area and genus $g \ge 2$, let $p \in Y \setminus B$, and put $V = B \cup \{p\}$. For every $\rho > 0$,
\begin{equation}\label{flat:eq:short-peak}
 \sup_{q \in Y \setminus B} N_B^Y(p,q;2) \ll_\rho l_V(Y)^{-2-\rho},
\end{equation}
with implied constant depending only on the marked type of $(Y,V)$ and $\rho$.
\end{lemma}

\begin{proof}
Set $l = l_V(Y) \le 1$. In the disk $\{|v| \le 2\}$ of the tangent plane at $p$, cut along every full radial ray from $0$ to $|v| = 2$ that encounters $V$ at some time in $(0,2]$ (including rays returning to $p$). The initial segment of each such ray up to its first encounter with $V$ is a $V$-saddle connection of length at most $2$, so by~\eqref{flat:eq:disk-count} there are $k = O_\rho(l^{-1-\rho})$ such rays. Cut along the four coordinate axes as well; this partitions $\{0 < |v| \le 2\}$ minus the radial cuts into at most $k + 4$ convex sectors of opening angle at most $\pi/2$.

Inside any single open sector (including its outer circular arc), $E$ misses $V$ and is locally a translation. If $E(z) = E(w) = q$ for distinct vectors $z \neq w$ in the same sector, convexity places the straight chord $[z,w]$ inside the sector, so $E([z,w])$ is a $V$-avoiding geodesic starting and ending at $q$ with parallel initial and final tangent vectors---that is, a regular closed geodesic of period $|z - w|$. By~\eqref{flat:eq:period-systole}, $|z - w| \ge l_V(Y) = l$, so open disks of radius $l/3$ around all preimages of $q$ in that sector are pairwise disjoint and lie inside the $(l/3)$-neighborhood of the convex sector. Enlarging a planar convex set of area $A_i$ and perimeter $P_i$ by $l/3$ yields area $A_i + (l/3)P_i + \pi l^2/9$. Since the sectors have total area $4\pi = O(1)$ and total perimeter $O(k + 1)$, dividing by $\pi l^2/9$ bounds the total number of preimages off the cuts by
\[
 O\bigl(l^{-2} + (k+1)l^{-1} + (k+1)\bigr) = O\bigl(l^{-2} + (k+1)l^{-1}\bigr).
\]
Along any single cut ray, two arrivals at $q$ share the same tangent direction and are therefore separated by a regular closed geodesic of period at least $l$, contributing at most $O(1/l)$ arrivals per ray and $O((k+1)/l)$ across all cuts. Substituting $k = O_\rho(l^{-1-\rho})$ proves~\eqref{flat:eq:short-peak}.
\end{proof}

Combining Lemma~\ref{flat:lem:short-peak} with dyadic diagonal compression and the circle moment~\eqref{flat:eq:circle-moment} yields the uniform polynomial peak bound~\eqref{flat:eq:overview-peak}.

\begin{proposition}\label{flat:prop:peak}
For each fixed $(X,B,p)$ of unit area and genus $g \ge 2$, and every $\eps > 0$,
\begin{equation}\label{flat:eq:peak}
 \sup_{q \in X \setminus B} N_R(q) \ll_{X,V,\eps} R^{2+\eps}
 \qquad (R \ge 2).
\end{equation}
\end{proposition}

\begin{proof}
Consider first connections whose displacement vector $v$ lies in the dyadic annulus $D/2 < |v| \le D$ with $D \ge 2$. On an angular arc of $\alpha \in \T$ of measure $\gg D^{-2}$, the rotated vector $r_\alpha v = (v_x,v_y)$ makes angle at most $D^{-2}$ with the vertical, so $|v_x| \le D^{-1}$ and $|v_y| \le D$. Applying $a_{\log D}$ compresses $r_\alpha v$ into the disk of radius $2$, since $|a_{\log D} r_\alpha v| = |(Dv_x, D^{-1}v_y)| \le \sqrt{2} \le 2$ (Figure~\ref{flat:fig:compression}).

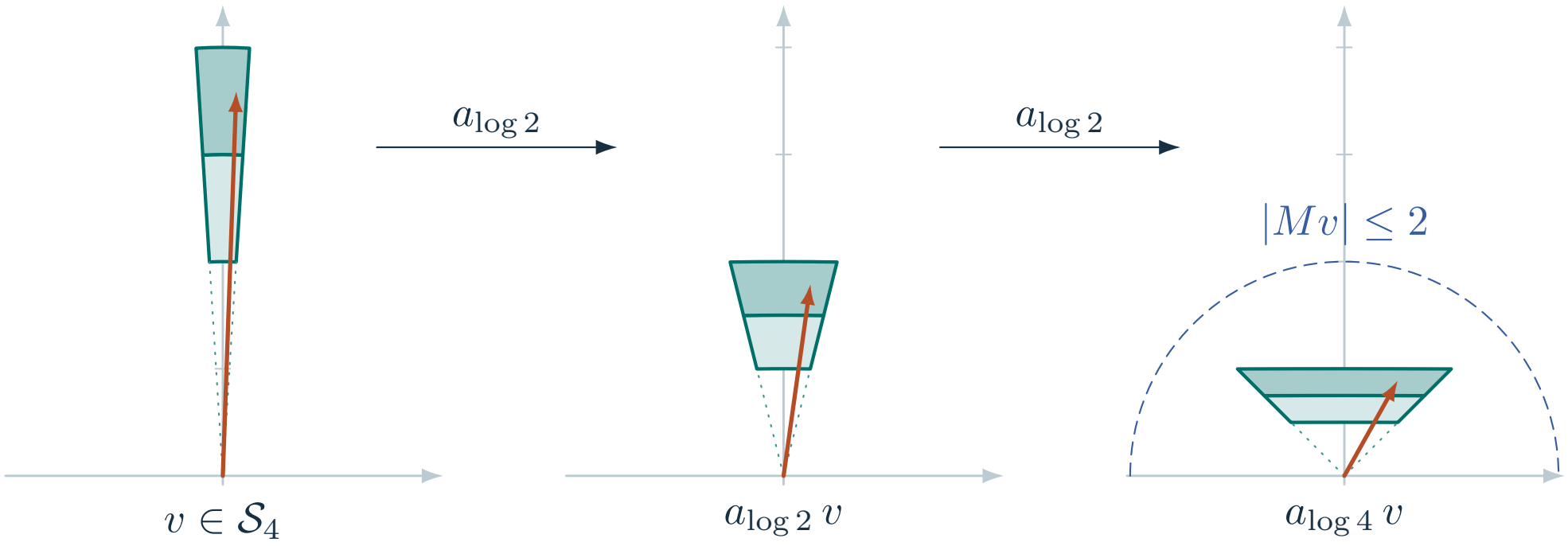
\begin{figure}[!htbp]
\centering
{\setlength{\fboxsep}{2pt}\colorbox{white}{%
\begin{tikzpicture}[x=1cm,y=1cm]
\begin{scope}[shift={(2.12,0)},x=.89cm,y=.89cm]
\draw[axis,smallarr] (-2.03,0)--(2.06,0);\draw[axis,smallarr] (0,-.08)--(0,4.4);
\foreach \yy in {1,2,3,4}{\draw[Rule] (-.07,\yy)--(.07,\yy);}
\draw[fill=Pine!16,draw=Pine,line width=.8pt] (-0.12476,1.99611)--(-0.06241,1.99903)--(0.00000,2.00000)--(0.06241,1.99903)--(0.12476,1.99611)--(0.18713,2.99416)--(0.09361,2.99854)--(0.00000,3.00000)--(-0.09361,2.99854)--(-0.18713,2.99416)--cycle;
\draw[fill=Pine!35,draw=Pine,line width=.8pt] (-0.18713,2.99416)--(-0.09361,2.99854)--(0.00000,3.00000)--(0.09361,2.99854)--(0.18713,2.99416)--(0.24951,3.99221)--(0.12482,3.99805)--(0.00000,4.00000)--(-0.12482,3.99805)--(-0.24951,3.99221)--cycle;
\draw[Pine!75,dotted] (0,0)--(0.12476,1.99611) (0,0)--(-0.12476,1.99611);
\draw[Rust,trace,smallarr] (0,0)--(0.12600,3.60000);
\node[lab] at (0,-.42) {$v\in\mathcal{S}_4$};
\end{scope}
\begin{scope}[shift={(6.78,0)},x=.89cm,y=.89cm]
\draw[axis,smallarr] (-2.03,0)--(2.06,0);\draw[axis,smallarr] (0,-.08)--(0,4.4);
\foreach \yy in {1,2,3,4}{\draw[Rule] (-.07,\yy)--(.07,\yy);}
\draw[fill=Pine!16,draw=Pine,line width=.8pt] (-0.24951,0.99805)--(-0.12482,0.99951)--(0.00000,1.00000)--(0.12482,0.99951)--(0.24951,0.99805)--(0.37427,1.49708)--(0.18723,1.49927)--(0.00000,1.50000)--(-0.18723,1.49927)--(-0.37427,1.49708)--cycle;
\draw[fill=Pine!35,draw=Pine,line width=.8pt] (-0.37427,1.49708)--(-0.18723,1.49927)--(0.00000,1.50000)--(0.18723,1.49927)--(0.37427,1.49708)--(0.49903,1.99611)--(0.24963,1.99903)--(0.00000,2.00000)--(-0.24963,1.99903)--(-0.49903,1.99611)--cycle;
\draw[Pine!75,dotted] (0,0)--(0.24951,0.99805) (0,0)--(-0.24951,0.99805);
\draw[Rust,trace,smallarr] (0,0)--(0.25200,1.80000);
\node[lab] at (0,-.42) {$a_{\log 2}\,v$};
\end{scope}
\begin{scope}[shift={(11.44,0)},x=.89cm,y=.89cm]
\draw[axis,smallarr] (-2.03,0)--(2.06,0);\draw[axis,smallarr] (0,-.08)--(0,4.4);
\foreach \yy in {1,2,3,4}{\draw[Rule] (-.07,\yy)--(.07,\yy);}
\draw[Ocean,densely dashed] (-2,0) arc(180:0:2);
\node[lab,text=Ocean] at (0,2.35){$|Mv|\le 2$};
\draw[fill=Pine!16,draw=Pine,line width=.8pt] (-0.49903,0.49903)--(-0.24963,0.49976)--(0.00000,0.50000)--(0.24963,0.49976)--(0.49903,0.49903)--(0.74854,0.74854)--(0.37445,0.74963)--(0.00000,0.75000)--(-0.37445,0.74963)--(-0.74854,0.74854)--cycle;
\draw[fill=Pine!35,draw=Pine,line width=.8pt] (-0.74854,0.74854)--(-0.37445,0.74963)--(0.00000,0.75000)--(0.37445,0.74963)--(0.74854,0.74854)--(0.99805,0.99805)--(0.49927,0.99951)--(0.00000,1.00000)--(-0.49927,0.99951)--(-0.99805,0.99805)--cycle;
\draw[Pine!75,dotted] (0,0)--(0.49903,0.49903) (0,0)--(-0.49903,0.49903);
\draw[Rust,trace,smallarr] (0,0)--(0.50400,0.90000);
\node[lab] at (0,-.42) {$a_{\log 4}\,v$};
\end{scope}
\draw[Ink,smallarr] (3.4,2.73)--(5.4,2.73) node[midway,above,lab] {$a_{\log 2}$};
\draw[Ink,smallarr] (8.08,2.73)--(10.08,2.73) node[midway,above,lab] {$a_{\log 2}$};
\end{tikzpicture}%
}}
\caption{Area-preserving short-vector compression of a thin annular sector $\mathcal{S}_4$ ($2 < |v| \le 4$, half-angle $\arctan(1/16)$) under $a_{\log 4} = (a_{\log 2})^2$: each step doubles horizontal width and halves vertical height, mapping $\mathcal{S}_4$ into $\{|Mv| \le 2\}$.}\label{flat:fig:compression}
\end{figure}

Writing $N_{(D/2,D]}(q)$ for the count in this annulus and $B_\alpha,p_\alpha,q_\alpha$ for the images of $B,p,q$ on $a_{\log D} r_\alpha X$, integrating over $\alpha \in \T$ and applying Lemma~\ref{flat:lem:short-peak} gives
\[
 N_{(D/2,D]}(q)
 \ll D^2 \int_\T N_{B_\alpha}^{a_{\log D} r_\alpha X}(p_\alpha,q_\alpha;2)\dd\alpha
 \ll_\rho D^2 \int_\T l_V(a_{\log D} r_\alpha X)^{-2-\rho}\dd\alpha.
\]
Although the exponent $2 + \rho$ exceeds the integrability threshold $2$ of~\eqref{flat:eq:circle-moment}, the least singular value of $a_{\log D} r_\alpha$ is $D^{-1}$, which implies the deterministic floor $l_V(a_{\log D} r_\alpha X) \ge l_V(X)/D$. Hence, choosing $\rho,\rho' > 0$ with $\rho' < 1$ and $\rho + \rho' \le \eps$,
\[
 l_V(a_{\log D} r_\alpha X)^{-2-\rho}
 \ll_{X,V,\rho,\rho'} D^{\rho + \rho'} l_V(a_{\log D} r_\alpha X)^{-(2-\rho')}.
\]
Applying~\eqref{flat:eq:circle-moment} with $s' = 2 - \rho' < 2$ yields $N_{(D/2,D]}(q) \ll_{X,V,\eps} D^{2+\eps}$ uniformly in $q \in X \setminus B$. Thus $U(D) = D^{-2-\eps}\sup_{q \notin B} N_D(q)$ obeys $U(D) \le 2^{-2-\eps} U(D/2) + C_{X,V,\eps}$ for all $D \ge 2$; since $U$ is bounded on $[1,2]$ by~\eqref{flat:eq:short-peak}, iteration proves~\eqref{flat:eq:peak}.
\end{proof}

\subsection{Cartan circle averaging and simultaneous pair compression}\label{flat:subsec:joint-compression}

When two segments from $p$ to $q$ have directions within $\arcsin u$ modulo $\pi$, a single affine deformation $Y_\alpha = a_{\log D} r_\alpha X$ ($D \asymp u^{-1/2}$) shortens both to intermediate length $L \asymp R\sqrt{u}$. Because the implied constant in Proposition~\ref{flat:prop:peak} depends on the systole of $Y_\alpha$---which can degenerate for bad angles $\alpha$---we need an angle-averaged peak majorant across the family $\{Y_\alpha\}_{\alpha \in \T}$.

\begin{lemma}\label{flat:lem:double-average}
Let $D \ge 1$, $L \ge 2$, and $Y_\alpha = a_{\log D} r_\alpha X$ with induced marks $B_\alpha, p_\alpha, V_\alpha$. For each $\eps > 0$ there exists a nonnegative measurable function $K_{D,L}(\alpha)$ on $\T$ such that
\begin{equation}\label{flat:eq:double-peak}
 N_{B_\alpha}^{Y_\alpha}(p_\alpha,q;L) \le K_{D,L}(\alpha) \quad (q \in Y_\alpha \setminus B_\alpha), \qquad
 \int_\T K_{D,L}(\alpha)\dd\alpha \ll_{X,V,\eps} L^2 (DL)^\eps.
\end{equation}
\end{lemma}

\begin{proof}
Applying the annular bound from the proof of Proposition~\ref{flat:prop:peak} to $Y = Y_\alpha$ at dyadic scales $H = 2^j$ ($1 \le j \le \lceil \log_2 L\rceil$) together with Lemma~\ref{flat:lem:short-peak} for lengths $\le 1$ produces a $q$-independent measurable majorant $K_{D,L}(\alpha)$ constructed as a sum over $H$ of integrals $H^2 \int_\T l_V(a_{\log H} r_\varphi Y_\alpha)^{-2-\rho}\dd\varphi$ plus $O_{V,\rho}(l_V(Y_\alpha)^{-2-\rho})$.

Choose $\rho,\sigma > 0$ with $\sigma < 1$ and $\rho + \sigma \le \eps$. For each fixed $H$ and $\varphi$, take the Cartan ($\mathrm{KAK}$) decomposition
\[
 a_{\log H} r_\varphi a_{\log D} = k_1 a_\tau k_2,
 \qquad k_1,k_2 \in \mathrm{SO}(2), \quad 0 \le \tau \le \log(HD),
\]
where the upper bound on $\tau$ follows by submultiplicativity of operator norms. Because rotations preserve the marked systole and right multiplication by $k_2$ is absorbed by Haar invariance of $\dd\alpha$ on $\T$, keeping the outer $\alpha$-average collapses the two-stage deformation back to a single circle average on the original surface $X$:
\begin{equation}\label{flat:eq:cartan-circle}
 \int_\T l_V(a_{\log H} r_\varphi a_{\log D} r_\alpha X)^{-(2-\sigma)}\dd\alpha
 = \int_\T l_V(a_\tau r_\alpha X)^{-(2-\sigma)}\dd\alpha
 \ll_{X,V,\sigma} 1,
\end{equation}
uniformly in $H,D,\varphi$ by~\eqref{flat:eq:circle-moment}. Using the singular-value floor $l_V(a_{\log H} r_\varphi a_{\log D} r_\alpha X) \ge l_V(X)/(HD)$ to peel off the excess exponent $\rho + \sigma$ as before yields
\[
 \iint_{\T^2} l_V(a_{\log H} r_\varphi a_{\log D} r_\alpha X)^{-2-\rho}\dd\alpha\dd\varphi
 \ll_{X,V,\rho,\sigma} (HD)^{\rho + \sigma},
\]
with the same bound at $H = 1$ for the short-length term. Multiplying by $H^2$ and summing over dyadic $H \le 2L$ establishes~\eqref{flat:eq:double-peak}.
\end{proof}

We can now prove that~\eqref{flat:eq:overview-near} gives the true order of magnitude of $\int_X P_{R,u}\dd q$ up to $R^\eps$.

\begin{proposition}\label{flat:prop:joint-near}
For every $R \ge 2$, $0 < u \le 1/2$, and $\eps > 0$,
\begin{equation}\label{flat:eq:joint-near}
 c R^4(u + R^{-2}) \le \int_X P_{R,u}(q)\dd q \ll_{X,V,\eps} R^{4+\eps}(u + R^{-2}),
\end{equation}
where $c > 0$ is an absolute constant for unit-area surfaces.
\end{proposition}

\begin{proof}
Put
\begin{equation}\label{flat:eq:joint-scales}
 w = \max\{u, R^{-2}\}, \qquad D = w^{-1/2} \ge 1, \qquad L = 4 R \sqrt{w} \ge 4,
\end{equation}
so that $DL = 4R$. If $(v,v')$ are the displacements of an ordered pair counted by $P_{R,u}$, their directions differ modulo $\pi$ by at most $\arcsin u \le 2u$. On an arc of rotations $\alpha \in \T$ of measure $\gg w$, the rotated vector $r_\alpha v$ makes angle at most $w/8$ with the vertical; both $r_\alpha v$ and $r_\alpha v'$ then make angle at most $2u + w/8 \le \frac{17}{8}w$ with the vertical, so their horizontal components have modulus at most $\frac{17}{8}wR$ and their vertical components have modulus at most $R$. Applying $a_{\log D}$ maps both vectors to lengths at most $\sqrt{(17/8)^2 + 1}\, R\sqrt{w} < 4R\sqrt{w} = L$, regardless of their relative lengths or whether they point in nearly equal or nearly opposite directions (Figure~\ref{flat:fig:joint}).

\begin{figure}[!htbp]
\centering
{\setlength{\fboxsep}{2pt}\colorbox{white}{%
\begin{tikzpicture}[x=1cm,y=1cm]
\node[pan] at (0.5,4.63){\textcolor{Pine}{A}\quad Rotate the near-parallel pair};
\begin{scope}[shift={(2.55,.34)},x=.54cm,y=.54cm]
\draw[axis,smallarr] (-.45,0)--(5.2,0);\draw[axis,smallarr] (0,-.1)--(0,7.39);
\fill[Sea] (0,0)--(0,5.11353)--(0.94260,6.87748)--cycle;
\draw[Rule,dashed] (0,5.11353)--(0.94260,6.87748);
\draw[Pine,line width=1.12pt,smallarr] (0,0)--(0.00000,5.11353) node[lab,text=Pine,left] {$r_\alpha v_1$};
\draw[Rust,line width=1.12pt,smallarr] (0,0)--(0.94260,6.87748) node[lab,text=Rust,right] {$r_\alpha v_2$};
\node[hot] at (0,0){};
\end{scope}
\node[pan] at (7.66,4.63){\textcolor{Pine}{B}\quad Compress both by one matrix $a_{\log D}$};
\begin{scope}[shift={(9.71,.34)},x=.54cm,y=.54cm]
\draw[axis,smallarr] (-.45,0)--(5.2,0);\draw[axis,smallarr] (0,-.1)--(0,7.39);
\fill[Sea] (0,0)--(0,1.88429)--(2.55799,2.53429)--cycle;
\draw[Rule,dashed] (0,1.88429)--(2.55799,2.53429);
\draw[Rule,densely dashed] (0,0)--(0.94260,6.87748)--(0,5.11353)--cycle;
\node[sub,anchor=west] at (1.2,6.1){before compression};
\draw[Pine,line width=1.12pt,smallarr] (0,0)--(0.00000,1.88429) node[lab,text=Pine,left] {$Mv_1$};
\draw[Rust,line width=1.12pt,smallarr] (0,0)--(2.55799,2.53429) node[lab,text=Rust,right] {$Mv_2$};
\node[hot] at (0,0){};
\end{scope}
\draw[smallarr,Ink] (5.15,2.34)--(7.96,2.34) node[lab,midway,above]{$a_{\log D}$};
\node[sub] at (6.55,1.99){$D = u^{-1/2} \simeq 2.71$};
\end{tikzpicture}%
}}
\caption{Simultaneous shortening of the nearly parallel pair $(v_1,v_2)$ from Figure~\ref{flat:fig:angular-split}A: after rotating $v_1$ near the vertical, a single matrix $M = a_{\log D}$ ($D = u^{-1/2}$) reduces both lengths from $O(R)$ to $O(R\sqrt{u})$ while preserving the shaded triangle area (half their determinant).}\label{flat:fig:joint}
\end{figure}
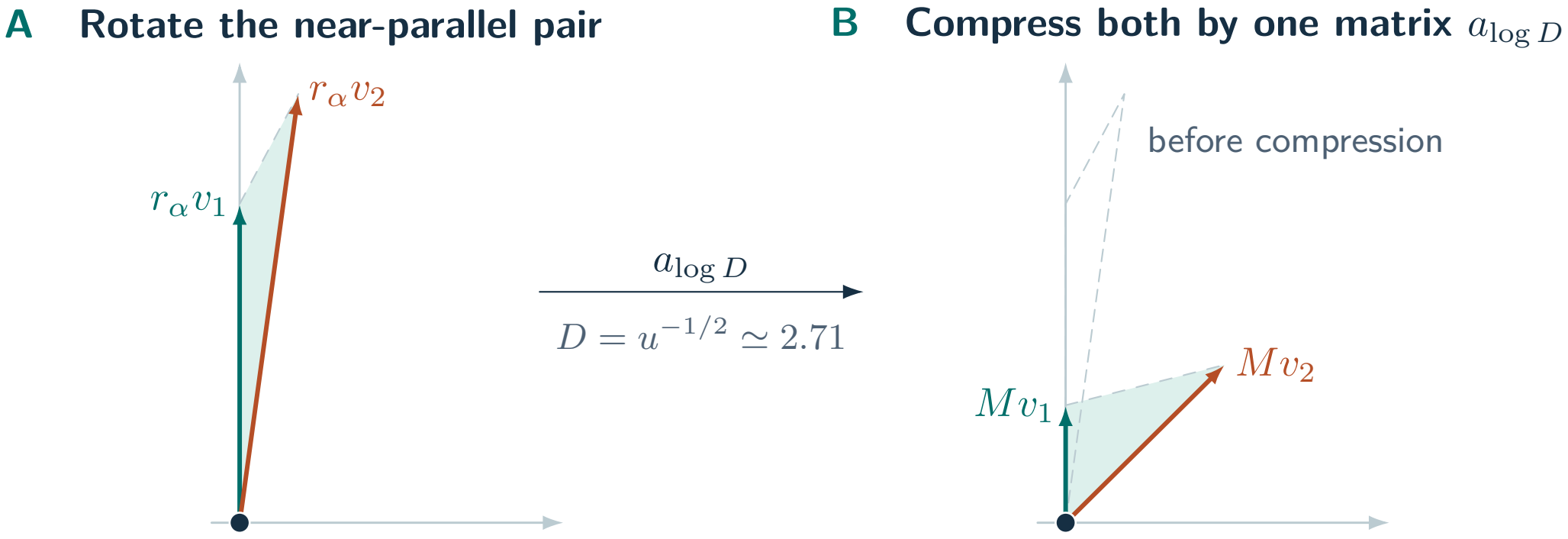

For each $\alpha$, the area-preserving affine map $X \to Y_\alpha$ acts injectively on ordered pairs of arrivals (rescaling travel time along each direction by a positive scalar). Integrating over $\alpha$ and $q$ via Tonelli's theorem gives
\begin{equation}\label{flat:eq:joint-reduction}
 \int_X P_{R,u}(q)\dd q
 \ll w^{-1} \int_\T \int_{Y_\alpha} N_{B_\alpha}^{Y_\alpha}(p_\alpha,q;L)^2 \dd q \dd\alpha.
\end{equation}
Bounding one factor of $N_{B_\alpha}^{Y_\alpha}(p_\alpha,q;L)$ by $K_{D,L}(\alpha)$ and integrating the remaining factor over $q \in Y_\alpha$ via the exact mean identity~\eqref{flat:eq:flat-mean} (which equals $\pi L^2$ on every unit-area $Y_\alpha$), Lemma~\ref{flat:lem:double-average} yields
\[
 \int_X P_{R,u}(q)\dd q
 \ll_{X,V,\eps} w^{-1} \cdot \pi L^2 \cdot L^2 (DL)^\eps
 \ll R^{4+\eps} w = R^{4+\eps} \max\{u, R^{-2}\},
\]
because $DL = 4R$ keeps the combined two-stage singular-value loss bounded by $R^\eps$.

For the matching lower bound, partitioning $\T$ into $k = \lceil 2\pi/u\rceil$ equal arcs of length $\le u$ and writing $n_j(q)$ for the count of segments in the $j$-th arc gives $P_{R,u}(q) \ge \sum_{j=1}^k n_j(q)^2 \ge N_R(q)^2/k$, whose integral is $\gg u R^4$ by Cauchy--Schwarz and~\eqref{flat:eq:flat-mean}; meanwhile the diagonal pairs alone satisfy $P_{R,u}(q) \ge N_R(q)$, integrating to $\pi R^2$.
\end{proof}

\section{Transverse intersections and the translation-surface variance}\label{flat:sec:transverse}

We now turn to the transverse pairs $F_{R,u}(q)$ ($d(\theta,\phi) > u$), from which the principal term $\pi^2 R^4$ must emerge. Rather than fixing $q$ and varying $(\theta,\phi)$, we pass via the angular Jacobian to fixed pairs of rays $(\gamma_\theta,\gamma_\phi)$ and majorize their discrete crossings by a positive forward time-window kernel amenable to two applications of~\eqref{flat:eq:D}.

\subsection{The angular Jacobian and exceptional directions}\label{flat:subsec:angular-jacobian}

Let $\Sigma_p \subset \T$ denote the set of directions in which the ray from $p$ eventually hits $B$. Because each first hit of $B$ determines a relative homotopy class and hence a nonzero holonomy vector fixing the ray direction, $\Sigma_p$ is countable. Deleting $\Sigma_p$ removes a planar null set from the velocity disk at $p$ and an area-zero union of countable line segments from $X$, leaving all angular and spatial integrals unchanged; in particular,
\begin{equation}\label{flat:eq:first-moment}
 \int_X N_R(q)\dd q = \pi R^2.
\end{equation}
For $\theta,\phi \in \T \setminus \Sigma_p$ with $d(\theta,\phi) = |\sin(\theta-\phi)| > 0$ and any smooth cutoff $\psi \ge 0$ on $X$, define the time-weighted crossing sum
\begin{equation}\label{flat:eq:intersection-sum}
 S_R^\psi(\theta,\phi) = \sum_{\substack{0 < S,T \le R \\ \gamma_\theta(S) = \gamma_\phi(T)}}
 ST\,\psi\bigl(\gamma_\theta(S)\bigr).
\end{equation}

\begin{lemma}\label{flat:lem:pair-area}
For every $0 < u < 1$ and every nonnegative measurable $\psi$ on $X$,
\begin{equation}\label{flat:eq:pair-area}
 \int_X \psi(q) F_{R,u}(q)\dd q
 = \int_{d(\theta,\phi) > u} \frac{S_R^\psi(\theta,\phi)}{d(\theta,\phi)} \dd\theta \dd\phi.
\end{equation}
\end{lemma}

\begin{proof}
On the overlap $A_i \cap A_j$ of two injective branches of $E$ in~\eqref{flat:eq:overlap-sheets}, write the two inverse displacement maps in flat coordinates as $S(q) e_{\theta(q)}$ and $T(q) e_{\phi(q)}$. Because each local inverse branch is a translation, displacing $q$ by $\delta q$ shifts $\theta(q)$ by $(e_\theta^\perp \cdot \delta q)/S(q)$ and $\phi(q)$ by $(e_\phi^\perp \cdot \delta q)/T(q)$, giving the Jacobian determinant
\[
 \left|\det \frac{\partial(\theta,\phi)}{\partial q}\right|
 = \frac{|\sin(\theta - \phi)|}{S(q)T(q)} = \frac{d(\theta,\phi)}{S(q)T(q)}.
\]
Applying the area formula to $q \mapsto (\theta(q),\phi(q))$ on $\{q \in A_i \cap A_j : d(\theta(q),\phi(q)) > u\}$ and summing over all ordered pairs $(i,j)$ counts each crossing time pair $(S,T) \in (0,R]^2$ once and yields~\eqref{flat:eq:pair-area}.
\end{proof}

Because our forward time window will follow each ray up to distance $h \le 1$ past time $R$, we apply condition~\eqref{flat:eq:D} at horizon $R + 1$ and set $G_{R+1}^* = G_{R+1} \setminus \Sigma_p$. Pairs in which either direction falls outside $G_{R+1}^*$ are bounded directly in the target variable without dividing by $d(\theta,\phi)$.

\begin{lemma}\label{flat:lem:bad-first}
Let $N_R^{\mathrm{bad}}(q)$ count segments from $p$ to $q$ of length in $(0,R]$ whose initial direction lies outside $G_{R+1}^*$. For every $\eps > 0$,
\begin{equation}\label{flat:eq:bad-first}
 \int_X 2 N_R^{\mathrm{bad}}(q) N_R(q)\dd q \ll_{X,V,\eps} R^{4 - b + \eps}.
\end{equation}
\end{lemma}

\begin{proof}
Restricting the polar Jacobian identity to $\T \setminus G_{R+1}^*$ yields $\int_X N_R^{\mathrm{bad}}(q)\dd q = \frac{1}{2} R^2 |\T \setminus G_{R+1}|$, which is $O_X(R^{2-b})$ by~\eqref{flat:eq:D-bad}; multiplying by the uniform peak bound~\eqref{flat:eq:peak} on $N_R(q)$ yields~\eqref{flat:eq:bad-first} (covering all ordered pairs with at least one bad direction, including $d = 0$).
\end{proof}

For any good direction $\theta \in G_{R+1}^*$, any horizon $T_0 \le R + 1$, and any smooth $f \in H^1(X)$ supported away from the singularities, integrating by parts in~\eqref{flat:eq:D} against the weight $t$ yields
\begin{equation}\label{flat:eq:weighted-D}
 \int_0^{T_0} t f\bigl(\gamma_\theta(t)\bigr)\dd t
 = \frac{T_0^2}{2} \int_X f \dd q + O_X\bigl(R^{2-\kappa}\|f\|_{H^1(X)}\bigr),
\end{equation}
since writing $F(s) = \int_0^s f(\gamma_\theta(t))\dd t - s\int_X f\dd q$ expresses the discrepancy as $T_0 F(T_0) - \int_0^{T_0} F(s)\dd s$ with $\sup_{0 \le s \le T_0}|F(s)| \ll_X R^{1-\kappa}\|f\|_{H^1(X)}$.

\subsection{Forward time windows and occupation-time compensation}\label{flat:subsec:forward-window}

\begin{figure}[!htbp]
\centering
{\setlength{\fboxsep}{2pt}\colorbox{white}{%
\begin{tikzpicture}[x=1cm,y=1cm]
\node[pan] at (0,3.84){\textcolor{Pine}{A}\quad Looking forward past a crossing $Q$};
\node[pan] at (7.6,3.84){\textcolor{Pine}{B}\quad Disjoint forward time window};
\draw[Rule,densely dashed] (1.96,1.28) circle(1.23);
\draw[Pine,smallarr,trace] (.13,.74)--(5.99,2.47) node[lab,right,text=Pine] {$e_\theta$};
\draw[Ocean,smallarr,trace] (2.86,.03)--(.57,3.21) node[lab,right,text=Ocean] {$e_\phi$};
\draw[Pine,line width=2.4pt] (1.96,1.28)--(4.72,2.095);
\draw[Ocean,line width=2.4pt] (1.96,1.28)--(.775,2.925);
\draw[Ink] ($(1.96,1.28)+(16.45:.64)$) arc(16.45:125.78:.64);
\node[lab] at (2.27,2.15){$\phi-\theta$};
\node[hot] at (1.96,1.28){};
\node[lab,below] at (1.96,1.21){$Q$};
\node[rdot,draw=Pine] at (4.72,2.095){};
\node[lab,below right] at (4.6,2.03){$z=Q+ae_\theta$};
\node[rdot,draw=Ocean] at (.775,2.925){};
\node[lab,right] at (.9,2.95){$w=Q+ce_\phi$};
\draw[Rule] (7.11,.15)--(7.11,3.8);
\begin{scope}[shift={(8.15,.51)}]
\fill[Sea] (1,.78) rectangle (3.63,2.59);
\draw[axis,smallarr] (0,0)--(5.23,0) node[right,lab] {$x$};
\draw[axis,smallarr] (0,0)--(0,3.03) node[left,lab] {$y$};
\foreach \x/\t in {1/S,3.63/S+h}{\draw[Rule,densely dashed] (\x,2.59)--(\x,0) node[sub,below] {$\t$};}
\foreach \y/\t in {.78/T,2.59/T+h}{\draw[Rule,densely dashed] (3.63,\y)--(0,\y) node[sub,left] {$\t$};}
\draw[Pine,trace] (1,.78) rectangle (3.63,2.59);
\node[hot] at (1,.78){};
\node[lab] at (2.32,1.71){$(S+a,T+c)$};
\end{scope}
\end{tikzpicture}%
}}
\caption{Replacing a transverse crossing $Q = \gamma_\theta(S) = \gamma_\phi(T)$ inside a flat chart $U$ by the forward time square $(S,S+h) \times (T,T+h)$: points $z,w \in U$ reconstruct $Q$ uniquely by flowing backward for $a,c \in (0,h)$, while $(S+a)(T+c) \ge ST$ majorizes crossings even when $S$ or $T$ is close to $R$.}\label{flat:fig:window}
\end{figure}
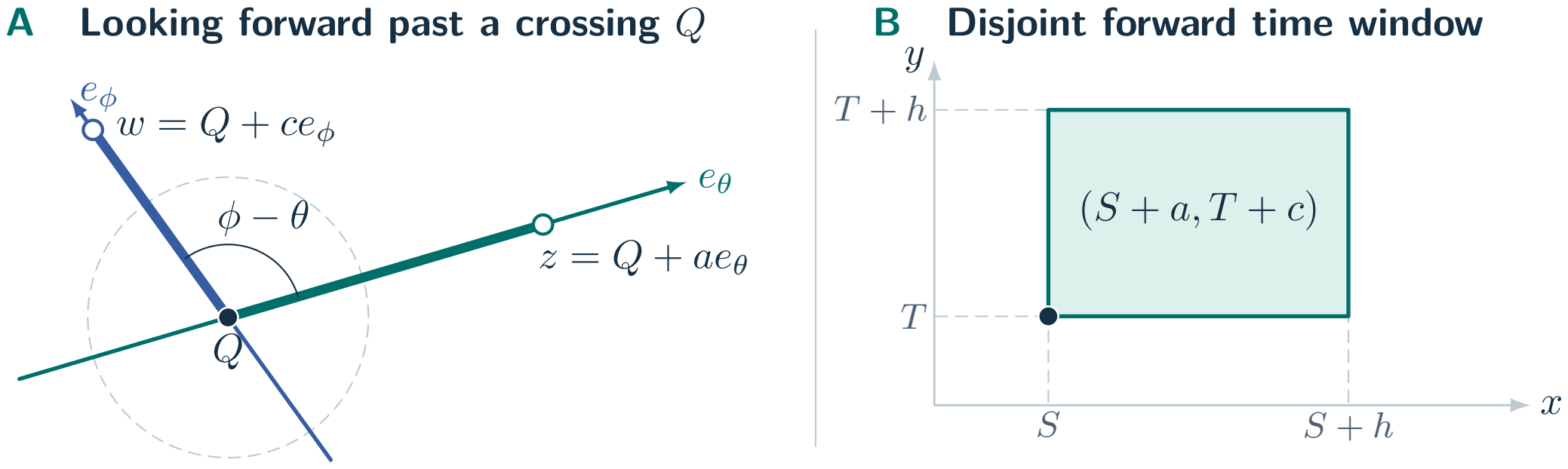

To apply~\eqref{flat:eq:weighted-D} twice to $S_R^\psi(\theta,\phi)$, we replace each discrete crossing at times $(S,T) \in (0,R]^2$ by a smooth average over the \emph{forward} time square $(S,S+h) \times (T,T+h)$ (Figure~\ref{flat:fig:window}): because $(S+a)(T+c) \ge ST$ for $a,c > 0$, extending the integration horizon slightly from $R$ to $T_0 = R + h$ majorizes every crossing up to time $R$ cleanly without any boundary cutoff loss near $t = R$.

Fix $0 < h \le 1$, an embedded flat translation chart $U \subset X \setminus V$, and a smooth cutoff $\psi$ whose support has diameter $O(h)$, whose $4h$-neighborhood lies inside $U$, and which satisfies
\begin{equation}\label{flat:eq:cutoff-bounds}
 0 \le \psi \le 1, \qquad |\nabla\psi| \ll h^{-1},
\end{equation}
with fixed implied constants.

\begin{lemma}\label{flat:lem:one-sided}
Under the local chart and cutoff hypotheses~\eqref{flat:eq:cutoff-bounds}, for all $\theta,\phi \in G_{R+1}^*$ with $d = d(\theta,\phi) > 0$,
\begin{equation}\label{flat:eq:one-sided-local}
 S_R^\psi(\theta,\phi) \le \frac{(R+h)^4 d}{4} \int_X \psi \dd q
 + O_X\!\left(R^{4-\kappa} d^{-1/2}\bigl(1 + R^{-\kappa} h^{-2}\bigr)\right).
\end{equation}
\end{lemma}

\begin{proof}
Fix a nonnegative $\chi \in C_c^\infty((0,1))$ with $\int_0^1 \chi(s)\dd s = 1$, and set $\chi_h(a) = h^{-1}\chi(a/h)$. Since $d > 0$, any pair of points $z,w \in U$ determines a unique triple $(a,c,Q)$ in the flat coordinate plane of $U$ satisfying $Q = z - a e_\theta = w - c e_\phi$; define
\[
 J_{\theta,\phi}^+(z,w) = \psi(Q)\chi_h(a)\chi_h(c)
\]
on $U \times U$ (extending $\psi$ by zero outside $U$) and $J_{\theta,\phi}^+ = 0$ outside $U \times U$. Because $a,c \in (0,h)$ on the support, both $z$ and $w$ remain within distance $h$ of $\supp\psi$ (well inside the $4h$-margin in $U$), so $J^+ = J_{\theta,\phi}^+$ is smooth on $X \times X$.

For fixed $z \in U$, the affine map $(a,c) \mapsto w = z - a e_\theta + c e_\phi$ has Jacobian $d$, so $J^+(z,\cdot)$ has support area $O(h^2 d)$ and amplitude $O(h^{-2})$, while differentiating the inverse map $w \mapsto (a,c,Q)$ introduces a factor $O(d^{-1})$ and gives $|\nabla_w J^+(z,w)| \ll h^{-3} d^{-1}$. Integrating over $w$ yields
\begin{equation}\label{flat:eq:plus-norms}
 \sup_{z \in X} \|J^+(z,\cdot)\|_{H^1(X)} \ll h^{-2} d^{-1/2}, \qquad
 \|M^+\|_{H^1(X)} \ll d, \qquad
 \int_X M^+(z)\dd z = d \int_X \psi \dd q,
\end{equation}
where the spatial marginal
\[
 M^+(z) = \int_X J^+(z,w)\dd w = d \int_0^h \chi_h(a) \psi(z - a e_\theta)\dd a
\]
loses all singular dependence on $d^{-1}$, being supported on area $O(h^2)$ with amplitude $O(d)$ and gradient $O(d/h)$.

Set $T_0 = R + h \le R + 1$ and form the nonnegative double orbit integral
\[
 I_{T_0}^+ = \int_0^{T_0}\!\int_0^{T_0} xy \, J_{\theta,\phi}^+\bigl(\gamma_\theta(x),\gamma_\phi(y)\bigr)\dd y \dd x.
\]
Each crossing $Q = \gamma_\theta(S) = \gamma_\phi(T)$ with $0 < S,T \le R$ and $\psi(Q) > 0$ produces a forward square $(S,S+h) \times (T,T+h) \subset (0,T_0)^2$; these squares are pairwise disjoint because for any $(x,y)$ in such a square, the backward segments of length $h$ from $\gamma_\theta(x)$ and $\gamma_\phi(y)$ lie entirely inside the single embedded Euclidean chart $U$ and therefore intersect transversely in at most one point $Q$. Integrating over $(a,c) \in (0,h)^2$ on each crossing square contributes $(S + \mu_h)(T + \mu_h)\psi(Q) \ge ST\psi(Q)$ (where $\mu_h = \int_0^h a\chi_h(a)\dd a > 0$), and nonnegativity of $J^+$ gives
\begin{equation}\label{flat:eq:positive-majorization}
 S_R^\psi(\theta,\phi) \le I_{T_0}^+.
\end{equation}

If one integrated the $y$-error from~\eqref{flat:eq:weighted-D} trivially over $x \in [0,T_0]$, the $h^{-2}$ factor in~\eqref{flat:eq:plus-norms} would cost $R^2 h^{-2}$. Instead, observe that $J^+(z,\cdot)$ vanishes identically unless $z$ lies in the $h$-neighborhood of $\supp\psi$. Smoothing the indicator of the $(3h/2)$-neighborhood of $\supp\psi$ at scale $h/2$ produces a smooth cutoff $0 \le \zeta \le 1$ equal to $1$ on the $h$-neighborhood, supported in the $2h$-neighborhood (area $O(h^2)$), and satisfying $|\nabla\zeta| \ll h^{-1}$, whence $\int_X \zeta \dd q \ll h^2$ and $\|\zeta\|_{H^1(X)} \ll 1$. Applying~\eqref{flat:eq:weighted-D} first to the inner $y$-integral at $z = \gamma_\theta(x)$ gives $\frac{1}{2} T_0^2 M^+(z) + O_X(R^{2-\kappa} h^{-2} d^{-1/2} \zeta(z))$. Applying~\eqref{flat:eq:weighted-D} along $\gamma_\theta$ to the occupation test $\zeta$ gives
\begin{equation}\label{flat:eq:occupation}
 \int_0^{T_0} x \zeta\bigl(\gamma_\theta(x)\bigr)\dd x \ll_X R^2 h^2 + R^{2-\kappa},
\end{equation}
whose $R^2 h^2$ term cancels $h^{-2}$ and leaves an integrated error $O_X(R^{4-\kappa} d^{-1/2}(1 + R^{-\kappa} h^{-2}))$ without requiring any smoothness of the inner remainder in $z$. Applying~\eqref{flat:eq:weighted-D} once more to the smooth marginal $M^+$ using~\eqref{flat:eq:plus-norms} produces the principal term $\frac{1}{4} T_0^4 d \int_X \psi \dd q + O_X(R^{4-\kappa} d)$, completing~\eqref{flat:eq:one-sided-local}.
\end{proof}

\subsection{Distance-adapted charts and completion of \texorpdfstring{Theorem~\ref{flat:thm:flat-main}}{Theorem III.1.3}}\label{flat:subsec:flat-conclusion}

When we divide~\eqref{flat:eq:one-sided-local} by $d(\theta,\phi)$ in Lemma~\ref{flat:lem:pair-area}, the factor $d$ in the main term cancels the singular denominator identically. To sum the chart errors $h_i^{-2}$ without blowing up near the marked points $V = B \cup \{p\}$, we cover $X \setminus B_{2r}(V)$ by flat charts whose radii grow proportionally to $\dist(q,V)$.

\begin{proposition}\label{flat:prop:sharp-far}
For all sufficiently small $r > 0$, there exists a smooth cutoff $0 \le \Psi \le 1$ on $X$, equal to $1$ whenever $\dist(q,V) \ge 2r$ and vanishing near $V$, such that
\begin{equation}\label{flat:eq:sharp-far}
 \int_X \Psi(q) F_{R,u}^{\mathrm{good}}(q)\dd q
 \le \pi^2 R^4 + O_{X,V}\!\left(R^3 + R^{4-\kappa} u^{-1/2}\bigl(\log(2/r) + R^{-\kappa} r^{-2}\bigr)\right),
\end{equation}
where $F_{R,u}^{\mathrm{good}}$ counts transverse pairs ($d > u$) with both initial directions in $G_{R+1}^*$.
\end{proposition}

\begin{proof}
Fix $r_0 = r_0(X,V) > 0$ small enough that the $4r_0$-disks around points of $V$ are disjoint embedded flat cones. On each dyadic annulus $2^j r \le \dist(q,V) \le 2^{j+1} r$ ($r \le 2^j r \le r_0$), a maximal separated net yields a cover by $O_{X,V}(1)$ embedded flat translation disks of radius proportional to $2^j r$ (since cone angles at $V$ are fixed), while $O_{X,V}(1)$ fixed charts cover $\{\dist(q,V) > r_0\}$. Taking smooth nonnegative bumps supported on slightly smaller concentric disks with $4h_i$-margins inside the $i$-th chart ($h_i \asymp 2^j r$, $0 < h_i \le 1$) whose sum is $\ge 1$ on $\{\dist(q,V) \ge 2r\}$, and dividing each bump by $F(\sum_k \widetilde{\psi}_k)$ for a smooth function $F(s) \ge \max\{s, s_0\}$ satisfying $F(s) = s$ for $s \ge 1$, produces smooth cutoffs $\psi_i$ obeying~\eqref{flat:eq:cutoff-bounds} at scale $h_i$ such that $\Psi = \sum_i \psi_i \le 1$ everywhere, $\Psi = 1$ on $\{\dist(q,V) \ge 2r\}$, and
\begin{equation}\label{flat:eq:adaptive-sums}
 \sum_i 1 \ll_{X,V} \log(2/r), \qquad
 \sum_i h_i^{-2} \ll_{X,V} r^{-2}.
\end{equation}

Applying~\eqref{flat:eq:pair-area} (restricted to $\theta,\phi \in G_{R+1}^*$) and Lemma~\ref{flat:lem:one-sided} to each $\psi_i$, dividing by $d$, and integrating over $\{(\theta,\phi) \in \T^2 : d(\theta,\phi) > u\}$ yields main term at most $\frac{1}{4}(2\pi)^2(R + h_i)^4 \int_X \psi_i \dd q$ and error $O_X(R^{4-\kappa} u^{-1/2}(1 + R^{-\kappa} h_i^{-2}))$, since $\iint_{d > u} d^{-3/2}\dd\theta\dd\phi \ll u^{-1/2}$. Because $\sum_i \psi_i = \Psi \le 1$, $\Area(X) = 1$, and $h_i \le 1$, the main terms sum to at most $\pi^2(R+1)^4 = \pi^2 R^4 + O(R^3)$, and summing the errors via~\eqref{flat:eq:adaptive-sums} gives~\eqref{flat:eq:sharp-far}.
\end{proof}

\begin{proof}[Proof of Proposition~\ref{flat:prop:transfer}]
With $\Psi$ from Proposition~\ref{flat:prop:sharp-far}, the omitted $2r$-neighborhood of $V$ has area $O_{X,V}(r^2)$, so the uniform peak bound~\eqref{flat:eq:peak} gives
\begin{equation}\label{flat:eq:omitted-region}
 \int_X (1 - \Psi) N_R^2 \dd q \ll_{X,V,\eps} r^2 R^{4 + 2\eps}.
\end{equation}
Combining~\eqref{flat:eq:joint-near} for $P_{R,u}$, Lemma~\ref{flat:lem:bad-first} for bad directions, and~\eqref{flat:eq:sharp-far}--\eqref{flat:eq:omitted-region} for good transverse pairs, and subtracting $\pi^2 R^4$ via~\eqref{flat:eq:excess-overlap}, we arrive at the variance budget
\begin{equation}\label{flat:eq:master-budget}
 R^{-4}\mathcal{E}(R) \ll_{X,V,\eps}
 R^\eps(u + R^{-2}) + r^2 R^{2\eps} + R^{-b+\eps}
 + R^{-\kappa} u^{-1/2}\bigl(\log(2/r) + R^{-\kappa} r^{-2}\bigr) + R^{-1}.
\end{equation}
Put $u = R^{-a}$ and $r = R^{-c}$ with $0 < a < 1$ and $c > 0$. Table~\ref{flat:tab:exponents} lists the six power-saving exponents on the right of~\eqref{flat:eq:master-budget}.

\begin{table}[!htbp]
\centering
\caption{Power-saving exponents in $R^{-4}\mathcal{E}(R)$ under $u = R^{-a}$ and $r = R^{-c}$.}\label{flat:tab:exponents}
\begin{tabular}{lc}
\toprule
Error source & Power saving beyond $R^4$ \\
\midrule
Nearly parallel pairs ($d \le u$) & $a - \eps$ \\
Omitted $2r$-neighborhood of $V$ & $2c - 2\eps$ \\
Exceptional directions ($\T \setminus G_{R+1}^*$) & $b - \eps$ \\
Transverse window, occupation main term & $\kappa - a/2$ \\
Transverse window, occupation remainder & $2\kappa - a/2 - 2c$ \\
Extended time horizon $T_0 = R + h_i$ & $1$ \\
\bottomrule
\end{tabular}
\end{table}

Given $0 < \eta < \min\{b, 2\kappa/3, 1\}$, set
\[
 \lambda = \frac{1}{10}\min\bigl\{b - \eta,\, \kappa - \tfrac{3}{2}\eta,\, 1 - \eta\bigr\} > 0, \qquad
 a = \eta + \lambda, \qquad
 c = \frac{\eta + \lambda}{2}, \qquad
 \eps = \frac{\lambda}{8}.
\]
Then $0 < a < 1$ and every exponent in Table~\ref{flat:tab:exponents} strictly exceeds $\eta$ (for instance, $2\kappa - a/2 - 2c = 2\kappa - \frac{3}{2}(\eta + \lambda) \ge \eta + 2(\kappa - \frac{3}{2}\eta) - \frac{3}{2}\lambda > \eta$), absorbing $\log(2/r) \ll \log R$ and yielding $\mathcal{E}(R) \ll_{X,V,\eta} R^{4-\eta}$ for all $R \ge 2$ (small $R$ being covered by~\eqref{flat:eq:peak}).

To deduce~\eqref{flat:eq:flat-pointwise} across all real radii $R \ge 2$, fix $0 < \delta < \eta/3$ and subdivide each dyadic interval $[M,2M]$ ($M = 2^j$) into $\lceil M^\delta\rceil$ equal subintervals. By Chebyshev's inequality and $\mathcal{E}(R) \ll R^{4-\eta}$, the set of targets $q$ where $|N_R(q) - \pi R^2| > M^{2-\delta}$ at a given grid point has area $O(M^{2\delta - \eta})$, so the union over all $\lceil M^\delta\rceil + 1$ grid points in $[M,2M]$ has area $O(M^{3\delta - \eta})$, which is summable over $j \ge 1$. By Borel--Cantelli, for almost every $q \in X$ the bound holds at all grid points for all sufficiently large $j$; since $R \mapsto N_R(q)$ is nondecreasing and $\pi R^2$ varies by $O(M^{2-\delta})$ across each subinterval of length $O(M^{1-\delta})$, the bound extends to all real $R \ge 2$. Intersecting over a countable sequence $\delta_m \uparrow \eta/3$ yields a single full-area set of targets.
\end{proof}

\begin{proof}[Proof of Theorem~\ref{flat:thm:flat-main}]
For $g \ge 2$, take $b_g$ and $\kappa_g$ to be the minima of $b_{\mathcal{H}}$ and $\kappa_{\mathcal{H}}$ from Proposition~\ref{flat:prop:D} over the finitely many unmarked unit-area strata $\mathcal{H}$ of genus $g$, and choose any $0 < \eta_g < \min\{b_g, 2\kappa_g/3, 1\}$ (e.g.\ $\eta_g = \frac{1}{2}\min\{b_g,\kappa_g,1\}$), which is independent of $B$. Rescaling a surface $X$ of area $A$ by $A^{-1/2}$ replaces $R$ by $R/\sqrt{A}$ on a unit-area surface, scales $\dd q$ by $A$, and transfers~\eqref{flat:eq:flat-variance}--\eqref{flat:eq:flat-pointwise} directly (with $2 \le R < 2\sqrt{A}$ covered by monotonicity and~\eqref{flat:eq:peak} at radius $2$).

For $g = 1$, $X = \R^2/\Lambda$ is a flat torus of area $A$. Exclude $q = p$ and the projection to $X$ of the countable union of rays in $\R^2$ starting at a fixed lift $\widetilde{p}$ of $p$ and passing through any lift $\widetilde{b} \in \pi^{-1}(B)$; this excluded set has area zero. For every remaining $q \in X$, no straight segment from $\widetilde{p}$ to $\widetilde{q} + \Lambda$ can meet $\pi^{-1}(B)$, so $N_B(p,q;R) = \#\{\lambda \in \Lambda : 0 < |\widetilde{q} + \lambda - \widetilde{p}| \le R\}$. Fixing a bounded fundamental parallelogram of $\Lambda$ of area $A$ contained in a disk of radius $H$ around $0$, the disjoint translates centered at counted lattice points contain the disk of radius $\max\{0, R - H\}$ and lie inside the disk of radius $R + H$. Comparing areas gives $N_B(p,q;R) = \pi R^2 / A + O_X(R)$ uniformly in $(p,q)$ for all $R \ge 2$ (noting $\pi(R+H)^2/A = O_X(1) \le O_X(R)$ when $2 \le R < H$), and integrating the square gives $O_X(R^2)$.
\end{proof}

\begin{remark}\label{flat:rem:flat-maximal}
The dyadic grid subdivision at the end of the proof of Proposition~\ref{flat:prop:transfer} also yields an $L^2(X)$ maximal inequality across all real radii on a genus-$g \ge 2$ translation surface: setting $\mathcal{K}_R(q) = N_B(p,q;R)/(\pi R^2)$, subdividing $[M,2M]$ ($M = 2^j L$) into $\lceil M^{\eta_g/3}\rceil$ equal subintervals, bounding the grid maximum in $L^2(X)$ by the square function (squared norm $O(M^{\eta_g/3 - \eta_g}) = O(M^{-2\eta_g/3})$), and using monotonicity in between gives
\begin{equation}\label{flat:eq:fixed-max}
 \left\|\sup_{R \ge L} |\mathcal{K}_R - A^{-1}|\right\|_{L^2(X)}
 \ll_{X,B,p} L^{-\eta_g/3} \qquad (L \ge 2),
\end{equation}
and the identical $O_{P,x}(L^{-\eta_g/3})$ maximal bound holds in $L^2(P)$ for rational polygons of unfolding genus $g \ge 2$.
\end{remark}

\section{The Euclidean cone double, multiscale smoothing, and Schatten bounds}\label{flat:sec:double-multiscale}

We now turn to arbitrary bounded simple polygons $P$ of area $A$, dropping all rationality assumptions on the interior angles. Throughout Sections~\ref{flat:sec:double-multiscale}--\ref{flat:sec:spectral-criterion}, $P$ is fixed and implied constants may depend on $P$. Because unfolding $P$ across its sides generally produces an infinite-area surface with infinitely many sheets, we fold all reflections back onto a compact \emph{two-sheeted} surface that records velocity directions explicitly, and replace Teichm\"uller renormalization by spectral analysis of the geodesic flow coupled with multiscale spatial smoothing.

\subsection{The two-sheeted double, spectral multipliers, and Haar meshes}\label{flat:subsec:double-setup}

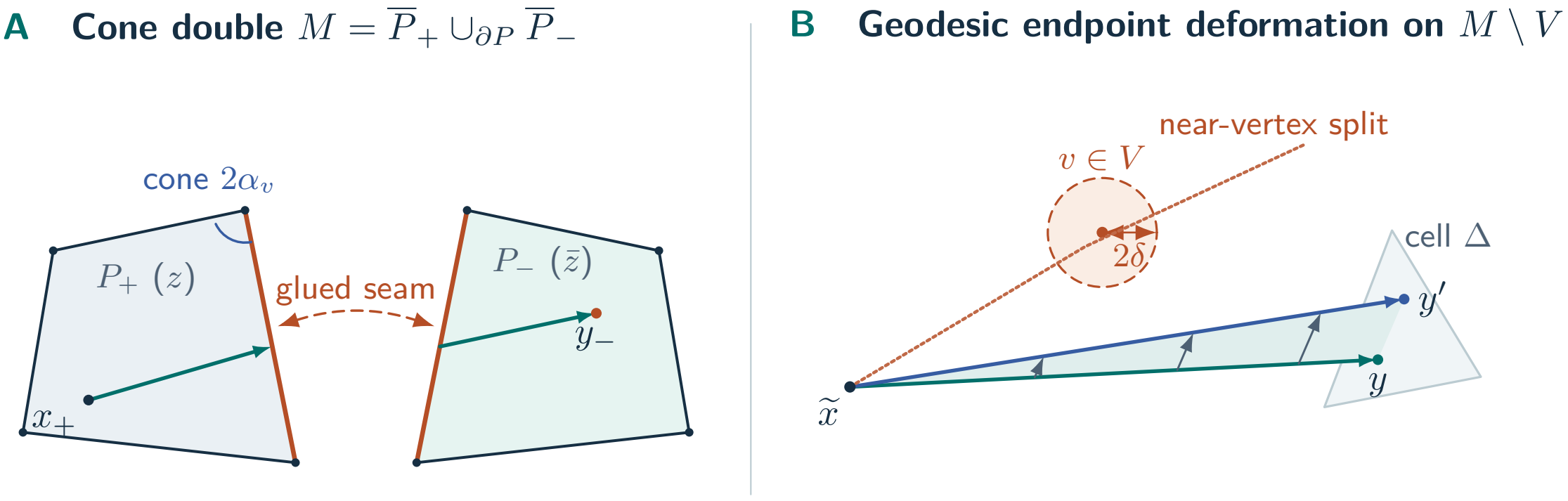
\begin{figure}[!htbp]
\centering
{\setlength{\fboxsep}{2pt}\colorbox{white}{%
\begin{tikzpicture}[x=1cm,y=1cm]
\node[pan] at (0.0,4.55) {\textcolor{Pine}{A}\quad Cone double $M = \overline{P}_+ \cup_{\partial P} \overline{P}_-$};
\begin{scope}[shift={(0.20,0.45)},scale=0.95]
  \fill[Fog] (0,0.3)--(2.7,0.0)--(2.2,2.5)--(0.3,2.1)--cycle;
  \draw[Ink,line width=.75pt] (0,0.3)--(2.7,0.0)--(2.2,2.5)--(0.3,2.1)--cycle;
  \node[sub] at (1.22,1.82) {$P_+$ ($z$)};
  \fill[Sea!75] (3.9,0.0)--(6.6,0.3)--(6.3,2.1)--(4.4,2.5)--cycle;
  \draw[Ink,line width=.75pt] (3.9,0.0)--(6.6,0.3)--(6.3,2.1)--(4.4,2.5)--cycle;
  \node[sub] at (5.15,1.98) {$P_-$ ($\bar{z}$)};
  \draw[Rust,line width=1.25pt] (2.7,0.0)--(2.2,2.5);
  \draw[Rust,line width=1.25pt] (3.9,0.0)--(4.4,2.5);
  \draw[Rust,densely dashed,<->,line width=.65pt] (2.52,1.35) to[bend left=18] node[midway,above,sub,text=Rust] {glued seam} (4.08,1.35);
  \draw[Pine,trace,smallarr] (0.65,0.62)--(2.47,1.15);
  \draw[Pine,trace,smallarr] (4.13,1.15)--(5.68,1.48);
  \fill[Ink] (0.65,0.62) circle (1.5pt) node[lab,below left=1pt] {$x_+$};
  \fill[Rust] (5.68,1.48) circle (1.5pt) node[lab,below=1.5pt] {$y_-$};
  \foreach \vx/\vy in {0/0.3,2.7/0.0,2.2/2.5,0.3/2.1,3.9/0.0,6.6/0.3,6.3/2.1,4.4/2.5}{
    \fill[Ink] (\vx,\vy) circle (1.2pt);
  }
  \draw[Ocean,line width=.65pt] (2.2,2.5) ++(205:0.32) arc(205:281:0.32);
  \node[sub,text=Ocean] at (1.85,2.80) {cone $2\alpha_v$};
\end{scope}
\draw[Rule] (7.05,0.15)--(7.05,4.58);
\node[pan] at (7.40,4.55) {\textcolor{Pine}{B}\quad Geodesic endpoint deformation on $M \setminus V$};
\begin{scope}[shift={(7.65,0.45)},scale=0.95]
  \fill[Fog!70,draw=Rule,line width=.6pt] (5.05,0.55)--(6.60,0.85)--(5.72,2.30)--cycle;
  \node[sub] at (6.28,2.26) {cell $\Delta$};
  \fill[Sand!80,draw=Rust,densely dashed,line width=.6pt] (2.85,2.28) circle (0.54);
  \fill[Rust] (2.85,2.28) circle (1.6pt);
  \node[sub,text=Rust] at (2.85,3.02) {$v \in V$};
  \draw[Rust,<->,line width=.5pt] (2.85,2.28)--(3.39,2.28) node[midway,below=1pt,sub,text=Rust] {$2\delta$};
  \fill[Pine!12] (0.35,0.75)--(5.58,1.02)--(5.84,1.62)--cycle;
  \draw[Pine,trace,smallarr] (0.35,0.75)--(5.58,1.02);
  \draw[Ocean,trace,smallarr] (0.35,0.75)--(5.84,1.62);
  \foreach \t in {0.35,0.62,0.85}{
    \pgfmathsetmacro{\xa}{0.35 + \t*(5.58-0.35)}
    \pgfmathsetmacro{\ya}{0.75 + \t*(1.02-0.75)}
    \pgfmathsetmacro{\xb}{0.35 + \t*(5.84-0.35)}
    \pgfmathsetmacro{\yb}{0.75 + \t*(1.62-0.75)}
    \draw[Dusk,smallarr,line width=.55pt] (\xa,\ya)--(\xb,\yb);
  }
  \draw[Rust!85,densely dotted,line width=.85pt] (0.35,0.75)--(2.68,2.14)--(4.85,3.15);
  \node[sub,text=Rust] at (4.55,3.34) {near-vertex split};
  \fill[Ink] (0.35,0.75) circle (1.6pt) node[lab,below left=1pt] {$\widetilde{x}$};
  \fill[Pine] (5.58,1.02) circle (1.5pt) node[lab,below=1.5pt] {$y$};
  \fill[Ocean] (5.84,1.62) circle (1.5pt) node[lab,right=1.5pt] {$y'$};
\end{scope}
\end{tikzpicture}%
}}
\caption{\textbf{A:} Gluing $\overline{P}_+$ and $\overline{P}_-$ along corresponding sides turns billiard reflections into straight geodesic crossings on the compact cone surface $M$ of cone angles $2\alpha_v$. \textbf{B:} Parallel-transport deformation $\Gamma(u,\sigma) = \exp_{\gamma(u)}(u\sigma v(u))$ matches $2\delta$-vertex-clear trajectories from $x$ to $y$ and $y'$ inside a mesh-$h_R$ cell $\Delta$, whereas trajectories entering the $2\delta$-disk around $v \in V$ can split across the cone point.}\label{flat:fig:cone-deform}
\end{figure}

Let $M$ denote the oriented Euclidean cone double of $P$, constructed by gluing two oppositely oriented copies $\overline{P}_+$ and $\overline{P}_-$ of $\overline{P}$ along corresponding boundary edges (Figure~\ref{flat:fig:cone-deform}A). At a vertex of $P$ with interior angle $\alpha \in (0,2\pi)$, $M$ carries a cone point of total angle $2\alpha$. We retain every vertex in the finite set $V \subset M$, even when $\alpha = \pi$ gives cone angle $2\pi$. Write $SM$ for the unit tangent bundle over $M \setminus V$, and for $z \in SM$ denote by $r(z)$ the distance on $M$ from the base point of $z$ to $V$. In oriented flat local coordinates on $M \setminus V$, define the normalized Liouville measure
\[
 \dd\nu = \frac{\dd a}{2}\,\frac{\dd\theta}{2\pi},
 \qquad \nu(SM) = A,
\]
where $\dd a$ is Euclidean area on $M$ (of total area $2A$). Writing $p : M \to \overline{P}$ for the canonical folding map, our normalization makes the pullback lift
\[
 J : L^2(P) \longrightarrow L^2(SM,\nu), \qquad
 (Jf)(z) = f\bigl(p(\operatorname{base} z)\bigr)
\]
an exact isometry, where values on the measure-zero seam edges $\partial P$ are disregarded. Crossing a seam edge in a straight line on $M$ projects under $p$ to specular reflection in that side of $P$.

We first record a uniform linear bound on reflection counts that holds for both convex and nonconvex simple polygons.

\begin{lemma}\label{flat:lem:reflection-words}
Every regular billiard segment in $P$ of length at most $t$ consists of at most $C_P(1 + t)$ straight pieces. In particular, for fixed $x,y \in P$ there are only finitely many arrivals in any bounded time interval.
\end{lemma}

\begin{proof}
Cover $M$ by finitely many flat interior disks meeting at most one seam edge and punctured cone disks centered at the vertices $V$. Inside a cone disk of total angle $2\alpha$, developing a $V$-avoiding geodesic segment into the Euclidean plane gives a straight line missing the origin; its polar argument varies monotonically by less than $\pi$, while successive seam rays are separated by angle $\alpha$, so the segment crosses at most $\lceil \pi/\alpha\rceil + 1 = O_P(1)$ seam edges before leaving the cone disk. Subdividing any trajectory of length $t$ into subsegments shorter than a Lebesgue number of this finite cover bounds the total number of reflections by $C_P(1 + t)$ (and rules out any accumulation of reflections in finite time). Consequently, at most finitely many reflection words occur up to time $t$, and unfolding along each fixed word determines a single reflected image of $y$ in $\R^2$, hence at most one initial direction and travel time from $x$.
\end{proof}

By Lemma~\ref{flat:lem:reflection-words}, admissibility for each reflection word is a Borel condition on $(x,y)$ and $R \mapsto N_R(x,y)$ is right-continuous, reducing the pointwise supremum in~\eqref{flat:eq:L2-maximal} to rational radii. Unfolding each countable family of words also shows that for every base point, only countably many directions ever hit $V$ in forward or backward time. Hence the unit-speed geodesic flow $\Phi_t$ is defined for all $t \in \R$ on a full-measure invariant subset of $SM$ and preserves $\nu$ (by local planar development). Pullback $U_t F = F \circ \Phi_t$ defines a strongly continuous unitary group on $L^2(SM,\nu)$. Writing $U_t = e^{itD}$ with self-adjoint generator $D$, set
\[
 E(I) = \one_I(|D|), \qquad E_b = E([0,b]), \qquad
 D_T = \frac{1}{T}\int_0^T U_t \dd t, \qquad B_T = D_T J.
\]
Because the spectral multiplier of $D_T$ at frequency $\lambda \in \R$ has modulus $|\sin(T\lambda/2)/(T\lambda/2)|$, which is bounded below by $2/\pi$ on $[-1/T,1/T]$, the functional calculus yields
\begin{equation}\label{flat:eq:spectral-bound}
 \|E_{1/T} F\|_2 \ll \|D_T F\|_2 \qquad (T > 0,\ F \in L^2(SM,\nu)).
\end{equation}

To express $K_R$ spectrally, integrate against a bounded test function $f$ on $P$ using the polar Jacobian $t$ on each reflection word:
\[
 \int_P K_R(x,y) f(y)\dd y
 = \frac{1}{\pi R^2}\int_0^{2\pi}\!\int_0^R t f\Bigl(p\bigl(\operatorname{base}\Phi_t(x_+,\theta)\bigr)\Bigr)\dd t \dd\theta,
\]
or in operator form on $L^2(P)$, $K_R = \frac{2}{R^2}\int_0^R t J^* U_t J \dd t$. Reversing initial velocities preserves $\nu$ and shows $J^* U_t J = J^* U_{-t} J$. By the spectral theorem,
\begin{equation}\label{flat:eq:multiplier}
 K_R = J^* m(R|D|) J, \qquad
 m(v) = 2\int_0^1 u\cos(uv)\dd u = 2\left(\frac{\sin v}{v} + \frac{\cos v - 1}{v^2}\right), \quad m(0) = 1.
\end{equation}
Thus $K_R$ is self-adjoint on $L^2(P)$ and satisfies $K_R 1 = 1$, while the integral and closed forms in~\eqref{flat:eq:multiplier} immediately give
\begin{equation}\label{flat:eq:m-decay}
 |m(v)| \ll (1 + v)^{-1}, \qquad
 \int_0^Y |m'(v)|\dd v \ll \log(2 + Y)
 \qquad (v,Y \ge 0).
\end{equation}

Decay of $m(R|D|)$ away from zero directs attention to the low-frequency operators $E_b J$ for small $b > 0$. Because operator-norm bounds on $K_R - \Pi$ do not control the Hilbert--Schmidt norm $\|K_R - \Pi\|_{S_2} = \|K_R - \Pi\|_{L^2(P^2)}$ of its integral kernel, we decompose $L^2(P)$ across dyadic spatial scales. Fix a finite triangulation of $P$, and refine it repeatedly by joining the midpoints of the three sides of every triangle; after $j \ge 0$ midpoint subdivisions, write $h = 2^{-j}$ for the dyadic mesh scale, so every cell has diameter $O(h)$ and area $\asymp h^2$. Let $Q_h$ be the orthogonal projection in $L^2(P)$ onto functions constant on each level-$h$ triangle, and define the detail projections $P_1 = Q_1 - \Pi$, $P_h = Q_h - Q_{2h}$ for $h < 1$, and $H_h = \operatorname{ran} P_h$. Then
\begin{equation}\label{flat:eq:haar}
 Q_h = \Pi + \sum_{h \le k \le 1} P_k, \qquad
 \dim H_h \ll h^{-2}, \qquad
 \|f\|_\infty \ll h^{-1}\|f\|_2 \quad (f \in H_h),
\end{equation}
where sums over spatial scales always run over dyadic powers of $2$. For $h < 1$, every $f \in H_h$ has integral zero on each triangle of level $2h$ (a \emph{parent} triangle), allowing us to pick a local orthonormal Haar basis of $H_h$ in which each basis element is supported on a single parent triangle (three basis elements per parent). Writing $\|\cdot\|_{S_q}$ for the Schatten $q$-norm ($\ell^q$ norm of singular values), H\"older's inequality for Schatten norms decouples the two endpoints via
\[
 \bigl\|(J P_h)^* E_b J P_k\bigr\|_{S_2} \le \|E_b J P_h\|_{S_4}\,\|E_b J P_k\|_{S_4}.
\]

\subsection{Polarized horizontal identity and multi-radius averaging}\label{flat:subsec:multiradius}

If a field $F \in L^2(SM,\nu)$ is nearly invariant along geodesic orbits, why must each of its angular Fourier modes vary slowly across the base polygon? We extract this transverse regularity from a polarized form of the horizontal differential identity of Forni--Moll and OpenAI~\cite{FM,OAE}. In any oriented flat chart on $M \setminus V$, set
\[
 X = \cos\theta\,\partial_1 + \sin\theta\,\partial_2, \qquad
 Y = -\sin\theta\,\partial_1 + \cos\theta\,\partial_2, \qquad
 \partial = \tfrac{1}{2}(\partial_1 - i\partial_2), \qquad
 \bar{\partial} = \tfrac{1}{2}(\partial_1 + i\partial_2),
\]
where horizontal base differentiation $\nabla = (\partial_1,\partial_2)$ transports directions parallel to themselves. Expanding $w = \sum_{j \in \Z} w_j e^{ij\theta}$, a coordinate rotation by $\varphi$ multiplies $w_j$ by $e^{-ij\varphi}$, $\partial$ by $e^{-i\varphi}$, and $\bar{\partial}$ by $e^{i\varphi}$, so $\partial w_j$ and $\bar{\partial} w_{j+2}$ transform by the identical factor $e^{-i(j+1)\varphi}$. Using $X = e^{i\theta}\partial + e^{-i\theta}\bar{\partial}$ and $-iY = e^{i\theta}\partial - e^{-i\theta}\bar{\partial}$ gives
\[
 (Xw)_{j+1} = \partial w_j + \bar{\partial} w_{j+2}, \qquad
 (-iYw)_{j+1} = \partial w_j - \bar{\partial} w_{j+2}.
\]
Pairing these two expressions produces a telescoping difference of horizontal energies along modes of the same parity $j = \ell, \ell+2, \dots$. We take inner products linear in the first argument and pair individual angular coefficients against $\dd a / 2$.

\begin{lemma}\label{flat:lem:horizontal-energy}
Fix $\ell \in \Z$, and define the truncated horizontal operator $L_\ell$ by
\[
 (L_\ell w)_{j+1} = \partial w_j - \bar{\partial} w_{j+2} \quad (j = \ell, \ell+2, \ell+4, \dots),
\]
with all other angular modes equal to zero. If $u,v \in L^2(SM,\nu)$ have compact base support in $M \setminus V$ and square-integrable horizontal first derivatives, then
\begin{equation}\label{flat:eq:energy-eq}
 \tfrac{1}{2}\langle \nabla u_\ell, \nabla v_\ell\rangle
 = \langle Xu, L_\ell v\rangle + \langle L_\ell u, Xv\rangle.
\end{equation}
In particular, $\|L_\ell w\|_2 \le \|\nabla w\|_2$ and $\|\nabla w_\ell\|_2^2 \le 4\|Xw\|_2 \|\nabla w\|_2$ uniformly in $\ell \in \Z$.
\end{lemma}

\begin{proof}
For smooth compactly supported sections on $M \setminus V$, the global $1$-form $u_j \dd\overline{v_j}$ is invariant under constant unitary chart transitions, so Stokes' theorem on $\dd(u_j \dd\overline{v_j})$ gives $\langle \partial u_j, \partial v_j\rangle = \langle \bar{\partial} u_j, \bar{\partial} v_j\rangle = \frac{1}{4}\langle \nabla u_j, \nabla v_j\rangle$, which extends to the stated horizontal Sobolev class by local mollification. At output mode $j + 1$ ($j \in \ell + 2\N_0$), the cross terms in $\langle (Xu)_{j+1}, (L_\ell v)_{j+1}\rangle + \langle (L_\ell u)_{j+1}, (Xv)_{j+1}\rangle$ cancel algebraically, leaving
\[
 2\langle \partial u_j, \partial v_j\rangle - 2\langle \bar{\partial} u_{j+2}, \bar{\partial} v_{j+2}\rangle
 = \tfrac{1}{2}\langle \nabla u_j, \nabla v_j\rangle - \tfrac{1}{2}\langle \nabla u_{j+2}, \nabla v_{j+2}\rangle.
\]
Summing over $j = \ell, \ell+2, \dots$ telescopes to~\eqref{flat:eq:energy-eq} since $\|\nabla w_k\|_2 \to 0$ as $k \to \infty$. Because $L_\ell w$ is an orthogonal angular projection of $-iYw$, $\|L_\ell w\|_2 \le \|Yw\|_2 \le \|\nabla w\|_2$, and Cauchy--Schwarz at $u = v = w$ gives the remaining bound.
\end{proof}

To apply~\eqref{flat:eq:energy-eq} away from the cone singularities $V$ and later transfer smoothing across inner products, fix a smooth radial mollifier $\rho \ge 0$ supported in the unit disk of $\R^2$ with $\int_{\R^2}\rho = 1$, and put $\rho_\epsilon(v) = \epsilon^{-2}\rho(v/\epsilon)$. Choose $K > 1$ large enough (depending only on $M$) that for all sufficiently small $\epsilon > 0$, every point of $M$ at distance $r > K\epsilon$ from $V$ has an embedded flat disk of radius $2\epsilon$. At base points with $r > K\epsilon$, define $S_\epsilon$ by flat convolution against $\rho_\epsilon$ using parallel transport of tangent directions; set $S_\epsilon = 0$ where $r \le K\epsilon$. By Jensen's inequality $\|S_\epsilon v\|_2 \le \|v\|_2$ for all $v \in L^2(SM,\nu)$. Whenever $g$ is supported in $\{r \ge (K+4)\epsilon\}$, $S_\epsilon g$ vanishes identically near the artificial cutoff $\{r = K\epsilon\}$, commutes with all horizontal derivatives and angular projections, satisfies
\begin{equation}\label{flat:eq:smooth}
 \|S_\epsilon g\|_2 + \epsilon\|\nabla S_\epsilon g\|_2 \ll \|g\|_2, \qquad
 X S_\epsilon g = S_\epsilon X g,
\end{equation}
and obeys $\langle v, S_\epsilon g\rangle = \langle S_\epsilon v, g\rangle$ for every $v \in L^2(SM,\nu)$ (by segment reversal inside the flat convolution region). Across a dyadic family of radii, the single-scale gradient bound $\epsilon\|\nabla S_\epsilon v\|_2 \ll \|v\|_2$ upgrades to a square-function inequality.

\begin{lemma}\label{flat:lem:square-function}
For any geometric sequence of sufficiently small radii $\epsilon = 2^{-m}\epsilon_0$ and every $v \in L^2(SM,\nu)$,
\begin{equation}\label{flat:eq:sq-eq}
 \sum_\epsilon \epsilon^2 \|\nabla S_\epsilon v\|_{L^2(r > K\epsilon)}^2 \ll \|v\|_2^2,
\end{equation}
where each horizontal gradient is evaluated inside the open region $\{r > K\epsilon\}$.
\end{lemma}

\begin{proof}
Cover punctured neighborhoods of the cone points $V$ by finitely many narrow radial sectors, enlarging each sector slightly in angle and outer radius so that the enlarged sector still develops isometrically into $\R^2$; increasing $K$ ensures that any $\epsilon$-disk centered in an original sector at $r > K\epsilon$ lies inside its enlarged sector. Cover the remaining compact portion of $M \setminus V$ by finitely many pairs of concentric flat disks. Extending $v$ by zero outside each enlarged patch and applying Plancherel in the planar base coordinates for each fixed direction reduces~\eqref{flat:eq:sq-eq} to the Littlewood--Paley multiplier bound
\[
 \sup_{\xi \in \R^2} \sum_\epsilon |\epsilon\xi|^2 |\widehat{\rho}(\epsilon\xi)|^2 < \infty,
\]
which holds by geometric growth $|\epsilon\xi|^2$ as $\epsilon|\xi| \to 0$ and rapid decay of $\widehat{\rho}$ as $\epsilon|\xi| \to \infty$. Integrating over $\theta$ and summing over the finite patch cover proves~\eqref{flat:eq:sq-eq}.
\end{proof}

Following~\cite{OAE}, fix $L_* > K + 10$ and for $T \ge 1$ define the vertex-safe trajectory set
\[
 G(T,\epsilon) = \bigl\{z \in SM : r(\Phi_t z) > L_*\epsilon \text{ for all } 0 \le t \le T\bigr\}.
\]
Because $t \mapsto r(\Phi_t z)$ is $1$-Lipschitz, any $z \notin G(T,\epsilon)$ visits $\{r \le (L_* + 1)\epsilon\}$ (which has $\nu$-measure $O(\epsilon^2)$) at one of the $\lfloor T/\epsilon\rfloor + 1$ grid times $j\epsilon \in [0,T]$, so $\nu$-invariance and a union bound give
\begin{equation}\label{flat:eq:vertex-cut}
 \nu\bigl(G(T,\epsilon)^c\bigr) \ll T\epsilon.
\end{equation}
If $a \in L^2(SM,\nu)$ vanishes outside $G(T,\epsilon)$, then $g = D_T^* a = T^{-1}\int_0^T U_{-t} a \dd t$ and its flow derivative $Xg = (a - U_{-T}a)/T$ are both supported in $\{r \ge L_*\epsilon\}$, so~\eqref{flat:eq:smooth} and Lemma~\ref{flat:lem:horizontal-energy} give for $w = S_\epsilon g$ (without requiring any boundary regularity of $G(T,\epsilon)$):
\begin{equation}\label{flat:eq:single-avg}
 \|\nabla w_\ell\|_2^2 \ll (T\epsilon)^{-1}\|a\|_2^2 \qquad (\ell \in \Z).
\end{equation}

Comparing~\eqref{flat:eq:vertex-cut} and~\eqref{flat:eq:single-avg} exhibits the single-scale barrier: making $T\epsilon$ small inflates $(T\epsilon)^{-1}$. When $F$ is already nearly flow-invariant up to time $T$, however, we may average $F$ across \emph{many} sub-scales simultaneously. Let $\epsilon_1 < \dots < \epsilon_n$ be all dyadic numbers in $[T^{-1/2}, T^{-1/4}]$ ($n \asymp \log T$ for large $T$). Given $T^{-1/8} \le s \le 1$, lock every scale to the common vertex-cut budget $\epsilon_i T_i = s$:
\[
 T_i = \frac{s}{\epsilon_i}, \qquad G_i = G(T_i,\epsilon_i),
\]
and set
\begin{equation}\label{flat:eq:approximants}
 a_i = \one_{G_i} F, \qquad g_i = D_{T_i}^* a_i, \qquad w_i = S_{\epsilon_i} g_i, \qquad
 w = \frac{1}{n}\sum_{i=1}^n w_i.
\end{equation}
We formulate the resulting gain for fields $F$ taking values in an arbitrary finite-dimensional Hilbert space (with dimension-independent implied constants) so that it applies directly to orthonormal families in Section~\ref{flat:subsec:family-S4}.

\begin{lemma}\label{flat:lem:multiradius}
Suppose $F$ takes values in a finite-dimensional Hilbert space and satisfies $\|F\|_\infty \le H$, $\|F\|_2 \le V_0$, and $\|U_t F - F\|_\infty \le 2H|t|/T$ for all $t \in \R$. With~\eqref{flat:eq:approximants} for large $T$ and $T^{-1/8} \le s \le 1$, one has
\begin{align}
 \|g_i - F\|_1 &\ll Hs, &
 \|g_i - F\|_2 &\ll H\sqrt{s}, \label{flat:eq:approx-error}\\
 \|g_i\|_2 + \|w_i\|_2 + \epsilon_i\|\nabla w_i\|_2 &\ll V_0, &
 \|X g_i\|_2 + \|X w_i\|_2 &\ll H\epsilon_i / \sqrt{s}, \label{flat:eq:derivatives}
\end{align}
and, for every angular mode $\ell \in \Z$,
\begin{equation}\label{flat:eq:comparison}
 \|\nabla w_\ell\|_2^2 \ll \frac{H V_0}{\sqrt{s n}}.
\end{equation}
\end{lemma}

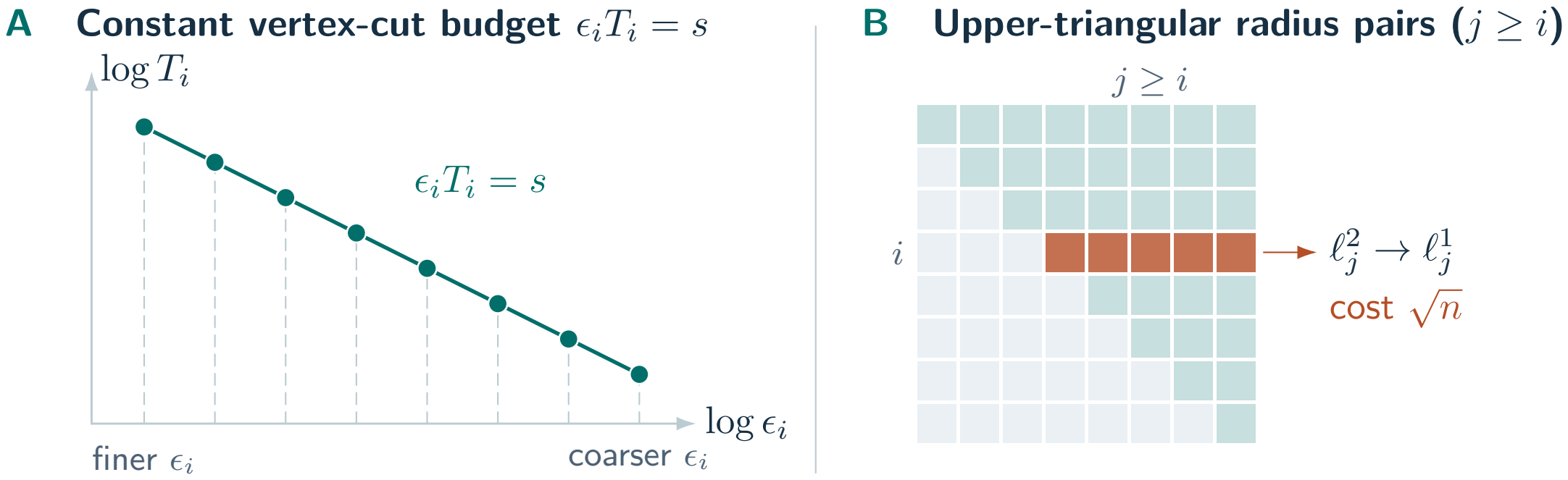
\begin{figure}[!htbp]
\centering
{\setlength{\fboxsep}{2pt}\colorbox{white}{%
\begin{tikzpicture}[x=1cm,y=1cm]
\node[pan] at (0,4.38){\textcolor{Pine}{A}\quad Constant vertex-cut budget $\epsilon_i T_i = s$};
\begin{scope}[shift={(.8,.75)}]
\draw[axis,smallarr] (0,0)--(5.52,0) node[lab,right] {$\log\epsilon_i$};
\draw[axis,smallarr] (0,0)--(0,3.22) node[lab,right] {$\log T_i$};
\draw[Pine,trace] (.48,2.71)--(5,.45);
\foreach \i in {0,...,7}{\pgfmathsetmacro{\xx}{.48+.645714*\i}\pgfmathsetmacro{\yy}{2.71-.322857*\i}
\draw[Rule,densely dashed] (\xx,0)--(\xx,\yy);
\node[hot,fill=Pine] at (\xx,\yy){};}
\node[lab,text=Pine] at (3.55,2.21){$\epsilon_i T_i = s$};
\node[sub] at (.48,-.33){finer $\epsilon_i$};
\node[sub] at (5,-.33){coarser $\epsilon_i$};
\end{scope}
\draw[Rule] (7.41,.3)--(7.41,4.38);
\node[pan] at (7.82,4.38){\textcolor{Pine}{B}\quad Upper-triangular radius pairs ($j \ge i$)};
\begin{scope}[shift={(8.34,3.66)},x=.39cm,y=-.39cm]
\foreach \i in {0,...,7}{\foreach \j in {0,...,7}{
\ifnum\i>\j\fill[Fog] (\j,\i) rectangle ++(.91,.91);
\else\fill[Pine!22] (\j,\i) rectangle ++(.91,.91);\fi}}
\foreach \j in {3,...,7}{\fill[Rust!80] (\j,3) rectangle ++(.91,.91);}
\node[sub] at (-.46,3.46){$i$};
\node[sub] at (5.45,-.53){$j\ge i$};
\draw[Rust,smallarr] (8.1,3.45)--(9.35,3.45);
\node[lab,anchor=west] at (9.44,3.45){$\ell^2_j \to \ell^1_j$};
\node[lab,text=Rust,anchor=west] at (9.44,4.75){cost $\sqrt{n}$};
\end{scope}
\end{tikzpicture}%
}}
\caption{Pairing $n \asymp \log T$ dyadic smoothing radii in Lemma~\ref{flat:lem:multiradius}: fixing $\epsilon_i T_i = s$ keeps each vertex-cut measure $\nu(G_i^c) \ll s$, while transferring $S_{\epsilon_j}$ onto the row-fixed field $w_i$ bounds each row sum $j \ge i$ at cost $\sqrt{n}$ via Lemma~\ref{flat:lem:square-function}, yielding a net $n^{-1/2}$ gradient energy gain.}\label{flat:fig:scales}
\end{figure}

\begin{proof}
Replacing $F$ by $a_i = \one_{G_i}F$ costs $O(Hs)$ in $L^1$ and $O(H\sqrt{s})$ in $L^2$ by~\eqref{flat:eq:vertex-cut}, while replacing $F$ by $D_{T_i}^* F$ costs $O(H T_i/T) \le O(H s T^{-1/2})$ pointwise; together these yield~\eqref{flat:eq:approx-error}. Contraction and~\eqref{flat:eq:smooth} give the first part of~\eqref{flat:eq:derivatives}, and comparing $a_i - U_{-T_i}a_i$ with $F - U_{-T_i}F$ gives
\[
 \|X g_i\|_2 = T_i^{-1}\|a_i - U_{-T_i}a_i\|_2
 \ll H\left(\frac{\sqrt{s}}{T_i} + \frac{1}{T}\right) \ll \frac{H\epsilon_i}{\sqrt{s}},
\]
which passes to $X w_i = S_{\epsilon_i} X g_i$.

Now expand $\|\nabla w_\ell\|_2^2 = n^{-2}\sum_{i,j=1}^n \langle \nabla(w_i)_\ell, \nabla(w_j)_\ell\rangle$. By symmetry it suffices to estimate pairs $i \le j$ ($\epsilon_i \le \epsilon_j$) using the polarized identity~\eqref{flat:eq:energy-eq} summed over components. In the first term of~\eqref{flat:eq:energy-eq},~\eqref{flat:eq:derivatives} gives the convergent geometric ratio
\begin{equation}\label{flat:eq:fine-pair}
 \bigl|\langle X w_i, L_\ell w_j\rangle\bigr|
 \ll \frac{H\epsilon_i}{\sqrt{s}} \cdot \frac{V_0}{\epsilon_j}
 = \frac{H V_0}{\sqrt{s}}\,\frac{\epsilon_i}{\epsilon_j}.
\end{equation}
Estimating $\langle L_\ell w_i, X w_j\rangle$ the same way would produce the divergent ratio $\epsilon_j/\epsilon_i$. Instead, because $X w_j = S_{\epsilon_j} X g_j$ with $\supp(X g_j) \subset \{r \ge L_*\epsilon_j\}$, we move the coarser convolution $S_{\epsilon_j}$ across the pairing onto $L_\ell w_i$ and commute it with $L_\ell$ on $\{r > K\epsilon_j\}$:
\begin{equation}\label{flat:eq:coarse-pair}
 \bigl|\langle L_\ell w_i, X w_j\rangle\bigr|
 = \bigl|\langle L_\ell S_{\epsilon_j} w_i, X g_j\rangle_{r > K\epsilon_j}\bigr|
 \ll \frac{H}{\sqrt{s}}\,\epsilon_j \|\nabla S_{\epsilon_j} w_i\|_{L^2(r > K\epsilon_j)}.
\end{equation}
For each fixed $i$, the ratios~\eqref{flat:eq:fine-pair} sum over $j \ge i$ to at most $2$, while in~\eqref{flat:eq:coarse-pair} the input field $w_i$ is independent of $j \ge i$ (Figure~\ref{flat:fig:scales}B), so Cauchy--Schwarz and Lemma~\ref{flat:lem:square-function} (summed over vector components) yield
\[
 \sum_{j \ge i} \epsilon_j \|\nabla S_{\epsilon_j} w_i\|_{L^2(r > K\epsilon_j)}
 \le \sqrt{n}\left(\sum_{j \ge i} \epsilon_j^2 \|\nabla S_{\epsilon_j} w_i\|_{L^2(r > K\epsilon_j)}^2\right)^{1/2}
 \ll \sqrt{n}\,\|w_i\|_2 \ll \sqrt{n}\,V_0.
\]
Summing over $1 \le i \le n$ and dividing by $n^2$ saves a factor of $1/\sqrt{n}$ and establishes~\eqref{flat:eq:comparison}.
\end{proof}

Applied to a single function $f \in H_h$, Lemma~\ref{flat:lem:multiradius} already produces a logarithmic decay rate at fixed spatial scale $h$, though with an unfavorable factor $h^{-1}$.

\begin{proposition}\label{flat:prop:single-S4}
For $T \ge 3$ and every dyadic $0 < h \le 1$,
\begin{equation}\label{flat:eq:single-S4}
 \|E_{1/T} J P_h\|_{S_4} \ll h^{-1}(\log T)^{-1/12}.
\end{equation}
\end{proposition}

\begin{proof}
For unit-norm $f \in H_h$, write $\|B_T f\|_2^2 = \langle F, Jf\rangle$ with $F = D_T^* D_T Jf$, so $\|F\|_2 \le 1$, $\|F\|_\infty \le H = C_P/h$ ($H \ge 1$), and $\|U_t F - F\|_\infty \le 2H|t|/T$. Applying Lemma~\ref{flat:lem:multiradius} for large $T$ with $V_0 = 1$ and $s = n^{-1/3}$ gives $\|\nabla w_0\|_2 \ll H^{1/2}(sn)^{-1/4} \le H(sn)^{-1/4}$. By the scalar Poincar\'e inequality on the connected double $M$ (comparing sheet averages across an interior seam disk) and orthogonality of $Jf$ to constants and nonzero angular modes, $|\langle w, Jf\rangle| \ll H(sn)^{-1/4}$.

To remove the convolution in $\langle w_i, Jf\rangle = \langle g_i, S_{\epsilon_i} Jf\rangle$, observe that $Jf$ is piecewise constant on lifted mesh-$h$ triangles, so $S_{\epsilon_i} Jf - Jf$ vanishes outside $\epsilon_i$-strips of area $O(h\epsilon_i)$ along cell edges; Jensen's inequality and segment reversal bound its $L^2$ norm by
\begin{equation}\label{flat:eq:strip}
 \|S_{\epsilon_i} Jf - Jf\|_{L^2(r \ge L_*\epsilon_i)} \ll \min\bigl\{1, (\epsilon_i/h)^{1/2}\bigr\}.
\end{equation}
Combining~\eqref{flat:eq:approx-error} and~\eqref{flat:eq:strip} gives $\|B_T f\|_2^2 \ll H((sn)^{-1/4} + \sqrt{s}) + T^{-1/8} h^{-1/2} \ll H n^{-1/6}$. By~\eqref{flat:eq:spectral-bound}, $\|E_{1/T} J P_h\|_{\mathrm{op}} \ll h^{-1/2} n^{-1/12}$, and multiplying by $(\operatorname{rank} P_h)^{1/4} \ll h^{-1/2}$ from~\eqref{flat:eq:haar} proves~\eqref{flat:eq:single-S4}.
\end{proof}

\subsection{Orthonormal-family Schatten bounds across spatial scales}\label{flat:subsec:family-S4}

The factor $h^{-1}$ in Proposition~\ref{flat:prop:single-S4} arises from bounding every singular value of $E_{1/T} J P_h$ by the largest one and from using the static $L^\infty$ bound $O(h^{-1})$. Treating an arbitrary orthonormal family $f_1,\dots,f_k \in H_h$ simultaneously as a vector-valued field $\mathbf{f} = (f_1,\dots,f_k)$ and exploiting unit-time flow occupation converts $h^{-1}$ into a summable positive power $h^{1/4}$ across all coarse and moderately fine scales $h \ge (\log T)^{-B}$.

\begin{proposition}\label{flat:prop:family-S4}
Fix $B > 0$. For $T \ge 3$, every dyadic $h \ge (\log T)^{-B}$, and every orthonormal family $f_1,\dots,f_k \in H_h$,
\begin{equation}\label{flat:eq:family-eq}
 \sum_{a=1}^k \|B_T f_a\|_2^2 \ll_{P,B} \sqrt{hk}\,(\log T)^{-1/4}, \qquad
 \|E_{1/T} J P_h\|_{S_4} \ll_{P,B} h^{1/4}(\log T)^{-1/8}\log^{1/4}(2/h).
\end{equation}
\end{proposition}

\begin{proof}
Set $\mathbf{f} = (f_1,\dots,f_k) : P \to \C^k$, $N = h^{-2}$, and $H = h^{-1/2}$. Applying Bessel's inequality to the $L^2$-normalized cell indicator $|C|^{-1/2}\one_C$ shows $|\mathbf{f}(x)|^2 \ll N$ almost everywhere, whereas averaging along the flow for time $t \ge 1$ improves the $\C^k$-norm by $h^{1/2}$:
\begin{equation}\label{flat:eq:short-occ}
 \|D_t J\mathbf{f}\|_\infty \ll H = h^{-1/2} \qquad (t \ge 1).
\end{equation}
Indeed, for $1/2 \le t \le 1$, any regular trajectory consists of $O_P(1)$ straight segments by Lemma~\ref{flat:lem:reflection-words}, each meeting a mesh-$h$ triangle $C$ in length $O(h)$, so its occupation times $\ell_C$ satisfy $\max_C \ell_C \ll h$ and $\sum_C \ell_C = t$. Relative to the orthonormal cell indicators $|C|^{-1/2}\one_C$, the averaging functional has squared norm $\sum_C \ell_C^2/(t^2|C|) \ll (\max_C \ell_C)/(t h^2) \ll h^{-1}$, proving~\eqref{flat:eq:short-occ} on $[1/2,1]$ by Bessel's inequality (even if the integrand carries a unit-modulus phase), and partitioning $[0,t]$ into subintervals of length in $[1/2,1]$ extends~\eqref{flat:eq:short-occ} to all $t \ge 1$.

Now set $S = \sum_{a=1}^k \|B_T f_a\|_2^2$ and $\mathbf{F} = D_T^* D_T J\mathbf{f}$. By~\eqref{flat:eq:short-occ} and endpoint translation of the outer average, $\|\mathbf{F}\|_\infty \ll H$, $\|\mathbf{F}\|_2 \le \sqrt{S}$, and $\|U_t \mathbf{F} - \mathbf{F}\|_\infty \ll H|t|/T$. Retaining $V_0 = \sqrt{S}$ in order to bootstrap $S$, choose
\begin{equation}\label{flat:eq:balance}
 s = \frac{\sqrt{hk}\,n^{-1/4}}{H^2} = h^{3/2} k^{1/2} n^{-1/4}
 \qquad (n \asymp \log T).
\end{equation}
For $1 \le k \le \dim H_h \ll h^{-2}$ and $h \ge (\log T)^{-B}$, we have $T^{-1/8} \le s \le 1$ once $T \ge T_0(P,B)$ (smaller $T$ being covered by contraction since $h$ is bounded below there). Applying Lemma~\ref{flat:lem:multiradius} to $\mathbf{F}$ produces fields $\mathbf{a}_i,\mathbf{g}_i,\mathbf{w}_i,\mathbf{w}$ satisfying
\begin{equation}\label{flat:eq:family-gradient}
 \|\nabla \mathbf{w}_0\|_2^2 \ll H\sqrt{\frac{S}{sn}}.
\end{equation}
Because every component of $\mathbf{f} \in H_h^k$ has mean zero on each parent triangle when $h < 1$ (where the rescaled Poincar\'e constant is $O(h)$), or global mean zero on $M$ when $h = 1$, subtracting local parent averages (or the global mean) from $\mathbf{w}_0$ and using $\|J\mathbf{f}\|_2 = \sqrt{k}$ gives
\begin{equation}\label{flat:eq:family-test}
 \bigl|\langle \mathbf{w}, J\mathbf{f}\rangle\bigr|
 \ll h\sqrt{k}\left(\frac{H^2 S}{sn}\right)^{1/4}.
\end{equation}

To control the replacement errors $\mathbf{e}_i = \mathbf{g}_i - \mathbf{F}$ without incurring $\sqrt{N} = h^{-1}$ from $\|J\mathbf{f}\|_\infty$, we apply~\eqref{flat:eq:short-occ} a second time: because $\mathbf{g}_i$ and $\mathbf{F}$ are already averages over intervals of lengths $T_i$ and $T$, inserting a unit-time average $D_1^*$ shifts them by $\|(I - D_1^*)\mathbf{e}_i\|_\infty \ll H(T_i^{-1} + T^{-1})$, whence~\eqref{flat:eq:approx-error} and~\eqref{flat:eq:short-occ} give
\[
 \bigl|\langle \mathbf{e}_i, J\mathbf{f}\rangle\bigr|
 \le \bigl|\langle \mathbf{e}_i, D_1 J\mathbf{f}\rangle\bigr| + \bigl|\langle (I - D_1^*)\mathbf{e}_i, J\mathbf{f}\rangle\bigr|
 \ll H^2 s + H\sqrt{N}\,(T_i^{-1} + T^{-1}) \ll_{P,B} H^2 s,
\]
since $T_i^{-1} \le T^{-1/8}$ dominates any fixed power of $\log T$. Likewise, moving $S_{\epsilon_i}$ onto $J\mathbf{f}$ in $\langle \mathbf{w}_i - \mathbf{g}_i, J\mathbf{f}\rangle$, the difference $S_{\epsilon_i} J\mathbf{f} - J\mathbf{f}$ has size $O(\sqrt{N})$ on edge strips of total area $O(\epsilon_i/h)$, while $\|\mathbf{g}_i\|_\infty \ll H$, giving $|\langle \mathbf{w}_i - \mathbf{g}_i, J\mathbf{f}\rangle| \ll H\sqrt{N}\,\epsilon_i/h \le h^{-5/2} T^{-1/4} \ll_{P,B} H^2 s$. Combining~\eqref{flat:eq:family-test} with these error bounds yields
\begin{equation}\label{flat:eq:family-close}
 S = \langle \mathbf{F}, J\mathbf{f}\rangle
 \ll_{P,B} h\sqrt{k}\left(\frac{H^2 S}{sn}\right)^{1/4} + H^2 s.
\end{equation}
With $D_* = \sqrt{hk}\,n^{-1/4}$, our choice~\eqref{flat:eq:balance} gives $H^2 s = D_*$ and $h\sqrt{k}(H^2/(sn))^{1/4} = D_*^{3/4}$, so $S/D_* \ll_{P,B} (S/D_*)^{1/4} + 1$, proving the first bound in~\eqref{flat:eq:family-eq}. Taking $f_1,\dots,f_k$ to be the first $k$ right singular vectors of $E_{1/T} J P_h$ on $H_h$ gives $k\sigma_k^2 \le \sum_{a=1}^k \sigma_a^2 \ll_{P,B} \sqrt{hk}\,n^{-1/4}$ via~\eqref{flat:eq:spectral-bound}, whence $\sum_{k \le \dim H_h} \sigma_k^4 \ll_{P,B} h n^{-1/2}\log(2/h)$ and taking fourth roots completes~\eqref{flat:eq:family-eq}.
\end{proof}

To sum over arbitrarily fine scales $h < (\log T)^{-3}$ in Theorem~\ref{flat:thm:L2-main}, we supplement Proposition~\ref{flat:prop:family-S4} with a scale-decaying $S_4$ bound that needs only a single smoothing radius paired with a short-time $\dot{H}^{-1}(\R^2)$ line-integral estimate.

\begin{lemma}\label{flat:lem:short-scale}
For every dyadic $0 < h \le 1$, $0 < \tau \le 1$, and $b > 0$,
\begin{equation}\label{flat:eq:short-eq}
 \|B_\tau P_h\|_{\mathrm{op}} \ll (h/\tau)^{1/2}\log(2/h), \qquad
 \|E_b J P_h\|_{S_4} \ll \max(1,b)^{1/2}\log(2/h).
\end{equation}
\end{lemma}

\begin{proof}
For $\tau \le h$ contraction suffices, so assume $h < \tau \le 1$. Extending $f \in H_h$ by zero to $\R^2$, mean-zero cancellation on each parent triangle and Poincar\'e's inequality give $\|f\|_{\dot{H}^{-1}(\R^2)} \ll h\|f\|_2$ by duality. For any bounded interval $I \subset \R$, the planar directional multiplier $\int_I e^{it\xi\cdot u}\dd t$ is bounded by $\min(|I|, 2/|\xi\cdot u|)$, whose square integrates over $u \in S^1$ to $O(|I|/|\xi|)$; Plancherel therefore gives
\begin{equation}\label{flat:eq:free-line}
 \int_{\R^2}\!\int_{S^1} \left|\int_I f(x + tu)\dd t\right|^2 \dd u \dd x
 \ll |I|\int_{\R^2}\frac{|\widehat{f}(\xi)|^2}{|\xi|}\dd\xi
 \ll |I|\,\|f\|_2\|f\|_{\dot{H}^{-1}(\R^2)} \ll |I| h \|f\|_2^2.
\end{equation}
To allow subintervals $I(x,u) \subseteq [0,\tau]$ where a fixed reflection word holds, dyadically subdivide $[0,\tau]$ down to mesh $\le h$ ($O(\log(2/h))$ levels): any subinterval is a union of at most two dyadic blocks per level plus two boundary remainders of length $\le h$ (controlled directly by Cauchy--Schwarz), so applying~\eqref{flat:eq:free-line} level by level and summing over the $O_P(1)$ reflection words occurring up to time $1$ (Lemma~\ref{flat:lem:reflection-words}) proves the first bound in~\eqref{flat:eq:short-eq}. Setting $\tau = \min(1,b^{-1})$ in~\eqref{flat:eq:spectral-bound} and multiplying by $(\operatorname{rank} P_h)^{1/4} \ll h^{-1/2}$ yields the second.
\end{proof}

\begin{proposition}\label{flat:prop:fine-S4}
For every dyadic $0 < h \le 1$,
\begin{equation}\label{flat:eq:fine-S4}
 \|E_{h^{2/5}} J P_h\|_{S_4} \ll h^{1/20}\log^{1/2}(2/h).
\end{equation}
\end{proposition}

\begin{proof}
Assume $h$ is small and set $T = h^{-2/5}$, $\epsilon = h^{6/5}$, and $G = G(T,\epsilon)$. Partitioning $[0,T]$ into subintervals of length in $[1/2,1]$ and applying Lemma~\ref{flat:lem:short-scale} gives $\|B_T P_h\|_{\mathrm{op}} \ll h^{1/2}\log(2/h)$. Since $\|B_T P_h\|_{S_4}^4 \le \|B_T P_h\|_{\mathrm{op}}^2 \|B_T P_h\|_{S_2}^2$, it suffices to improve the trivial squared Hilbert--Schmidt bound $O(h^{-1})$ over a local parent-supported orthonormal Haar basis $\{\psi\}$ of $H_h$ to
\begin{equation}\label{flat:eq:fine-trace}
 \sum_\psi \|B_T \psi\|_2^2 \ll h^{-4/5}.
\end{equation}
Pointwise, occupation times $\ell_C \ll h$ ($\sum_C \ell_C \le 1$) on each unit-length subinterval and $|\psi| \ll h^{-1}$ give $\sum_\psi |B_T \psi|^2 \ll h^{-1}$, so $G^c$ (measure $O(T\epsilon) = O(h^{4/5})$ by~\eqref{flat:eq:vertex-cut}) contributes $O(h^{-1/5})$. On $G$, pairing $D_T S_\epsilon J\psi$ against a unit vector $a$ supported on $G$, moving $S_\epsilon$ onto $D_T^* a$, subtracting parent means from $(S_\epsilon D_T^* a)_0$, and applying~\eqref{flat:eq:single-avg} gives $\|\one_G D_T S_\epsilon J\psi\|_2^2 \ll h^2(T\epsilon)^{-1} = h^{6/5}$. Finally, $e_\psi = J\psi - S_\epsilon J\psi$ has amplitude $O(h^{-1})$, projects into diameter $O(h)$, and vanishes outside edge strips and vertex disks of area $O(h\epsilon)$, so $\|e_\psi\|_2^2 \ll \epsilon/h$ and unit-time occupation duration $O(h)$ gives $\|D_T e_\psi\|_2^2 \ll h\|e_\psi\|_2^2 \ll \epsilon = h^{6/5}$. Summing $O(h^{6/5})$ over the $O(h^{-2})$ Haar basis functions proves~\eqref{flat:eq:fine-trace}, and~\eqref{flat:eq:spectral-bound} transfers $\|B_T P_h\|_{S_4}$ to~\eqref{flat:eq:fine-S4}.
\end{proof}

\section{Geodesic endpoint deformation and spectral maximal inequalities}\label{flat:sec:deform-maximal}

To assemble the dyadic Schatten bounds of Section~\ref{flat:sec:double-multiscale} into Theorem~\ref{flat:thm:L2-main}, two ingredients remain: truncating the Haar expansion of $K_R$ at mesh $h_R \asymp R^{-2}$ by deforming regular trajectories within small endpoint triangles, and controlling the pointwise supremum over $R \ge L$ of spectral multipliers on finite-rank blocks.

\subsection{Near-vertex second moments and parallel-transport deformation}\label{flat:subsec:deform}

Moving an endpoint by $\delta \asymp R^{-2}$ preserves reflection words except possibly for trajectories of length within $\delta$ of $R$ or trajectories passing within $O(\delta)$ of a vertex. Because trajectories are counted with multiplicity in $L^2(P^2)$, we need a second-moment bound on the vertex-visiting count $N_{R,d}(x,y)$, defined as the number of arrivals in $N_R(x,y)$ whose folded trajectory enters the Euclidean $d$-neighborhood of some vertex of $P$ at any time in $[0,t]$ (including $t = 0$ or $t$).

\begin{lemma}\label{flat:lem:vertex-counts}
For $R \ge 2$ and $0 < d$ sufficiently small in terms of $P$,
\begin{align}
 R^{-4}\int_{P^2} N_R(x,y)^2 \dd x \dd y &\ll \log(2R), \label{flat:eq:counts-all}\\
 R^{-4}\int_{P^2} N_{R,d}(x,y)^2 \dd x \dd y &\ll R^{-1} + Rd\log(2R). \label{flat:eq:counts-vertex}
\end{align}
\end{lemma}

\begin{proof}
For any ordered pair of trajectories from $x$ to $y$ of lengths $\le R$, let $d_i$ and $d_e$ be the absolute sines of the angles between their initial velocities at $x$ and between their final velocities at $y$, respectively. Let $S_x$ count initial directions at $x$ whose ray hits a vertex for the first time at length $\le R$. Emitting reversed rays of length $\le R$ into the interior sector of angle $\alpha_v$ at each vertex $v$ and integrating the polar Jacobian $t$ gives the first-hit identity of Gutkin and Rams~\cite[Theorem~2, (15)]{GutkinRams2009}:
\begin{equation}\label{flat:eq:first-hit}
 \int_P S_x \dd x = \frac{R^2}{2}\sum_{v \in V} \alpha_v.
\end{equation}

Set $v_0 = R^{-2}$ and partition $S^1$ into arcs $I$ of length $\asymp c_P v_0$ ($c_P > 0$ small). Writing $S_{x,I}$ and $N_I(x,y)$ for the restrictions of $S_x$ and $N_R(x,y)$ to initial directions in $I$, we have
\begin{equation}\label{flat:eq:sector-bound}
 \int_P N_I(x,y)\dd y = \tfrac{1}{2}|I|R^2, \qquad
 \operatorname*{ess\,sup}_{y \in P} N_I(x,y) \ll R(1 + S_{x,I}).
\end{equation}
Indeed, cutting the velocity sector of radius $R$ and angle $I$ along its $S_{x,I}$ full first-hit radial rays and then slicing perpendicularly to the central direction of $I$ at a small fixed spacing $\delta_0$ produces $O_P(R(1 + S_{x,I}))$ convex pieces of diameter $O(\delta_0 + R|I|) = O(\delta_0 + c_P)$. Choosing $\delta_0$ and $c_P$ small enough that every piece has image diameter below a Lebesgue number of a flat- and cone-disk cover of $M$, planar development shows that the endpoint map on each piece is injective on flat disks and has multiplicity $O_P(1)$ on punctured cone disks (since a convex planar image missing $0$ spans argument $< \pi$). Pairing arcs with $d_i \le v_0$ via $2N_I N_{I'} \le N_I^2 + N_{I'}^2$ and using~\eqref{flat:eq:first-hit}--\eqref{flat:eq:sector-bound} bounds all pairs with $\max(d_i,d_e) \le v_0$ (including the diagonal) by
\begin{equation}\label{flat:eq:small-angles}
 C\int_P \sum_I \int_P N_I(x,y)^2 \dd y \dd x
 \ll R^3 v_0 \int_P (v_0^{-1} + S_x)\dd x \ll R^3.
\end{equation}

Group the remaining pairs into the $O(\log(2R))$ dyadic bands $v \le \max(d_i,d_e) < 2v$ ($v_0 \le v < 1$). By path reversal (which swaps $x \leftrightarrow y$, $d_i \leftrightarrow d_e$, and preserves the near-vertex condition), it suffices to treat pairs with $d_e \ge d_i$, so that simultaneously $d_e \ge v > 0$ and $d_i = |\sin(\theta-\phi)| < 2v$. For fixed $x$ and two reflection words, unfolding maps $x$ to fixed reflected points $x_1,x_2 \in \R^2$, so $\nabla_y \theta$ and $\nabla_y \phi$ are unit normals to the final velocities divided by the travel lengths $t_1,t_2 \le R$; hence $|\det\partial(\theta,\phi)/\partial y| = d_e/(t_1 t_2) \ge v/R^2$. Meanwhile, for fixed $(x,\theta,\phi)$, $d_e \ge v > 0$ ensures that the arriving straight segments at $y$ meet strictly transversely (at most once per pair of straight pieces), giving at most $O(R^2)$ crossings by Lemma~\ref{flat:lem:reflection-words}, while $|\sin(\theta-\phi)| < 2v$ confines $\phi$ to arcs of measure $O(v)$ that cancel $v^{-1}$ in the inverse Jacobian $R^2/v$. For any measurable initial set $\mathcal{B} \subset P \times S^1$, the area formula therefore yields
\begin{equation}\label{flat:eq:angle-bands}
 \int_{P^2} \#\bigl\{\text{band-$v$ pairs with } d_e \ge d_i \text{ and } (x,\theta) \in \mathcal{B}\bigr\}\dd x \dd y
 \ll \frac{R^2}{v} \cdot R^2 \cdot v|\mathcal{B}| = R^4|\mathcal{B}|.
\end{equation}
Taking $\mathcal{B} = P \times S^1$ ($|\mathcal{B}| \ll 1$) and summing over the $O(\log(2R))$ bands with~\eqref{flat:eq:small-angles} proves~\eqref{flat:eq:counts-all}; restricting $\mathcal{B}$ to trajectories visiting the $d$-neighborhood of $V$ by time $R$ gives $|\mathcal{B}| \ll Rd$ by~\eqref{flat:eq:vertex-cut}, proving~\eqref{flat:eq:counts-vertex}.
\end{proof}

Let $h_R$ be the unique dyadic scale satisfying $\frac{1}{2}R^{-2} < h_R \le R^{-2}$.

\begin{lemma}\label{flat:lem:endpoint-deform}
For every $R \ge 2$,
\begin{equation}\label{flat:eq:tail-eq}
 \|K_R - Q_{h_R} K_R Q_{h_R}\|_{S_2}^2 \ll R^{-1}\log(2R).
\end{equation}
\end{lemma}

\begin{proof}
For large $R$, choose $\delta = C_0 h_R$ bounding all level-$h_R$ triangle diameters. Fix $x \in P$, lift $x$ to a fixed sheet $\widetilde{x} \in M \setminus V$, and let $y,y'$ lie in the interior of the same level-$h_R$ triangle $\Delta \subset P$. Any trajectory from $x$ to $y$ of length $\le R - \delta$ not counted by $N_{R,2\delta}(x,y)$ lifts from $\widetilde{x}$ to a constant-speed geodesic $\gamma : [0,1] \to M \setminus V$ maintaining distance $> 2\delta$ from $V$. Because $\Delta^\circ \subset P$ avoids $\partial P$, $\gamma(1)$ lies in one of the two Euclidean copies $\Delta_\pm^\circ \subset M$; parallel-transporting the straight displacement $v = y'_\pm - y_\pm$ ($|v| \le \delta$) backward along $\gamma$ to a parallel vector field $v(u)$ defines the deformed family (Figure~\ref{flat:fig:cone-deform}B)
\begin{equation}\label{flat:eq:deform-map}
 \Gamma(u,\sigma) = \exp_{\gamma(u)}\bigl(u\sigma v(u)\bigr), \qquad 0 \le u,\sigma \le 1.
\end{equation}
Since $|u\sigma v(u)| \le \delta < 2\delta$, every transverse segment avoids $V$; developing overlapping flat disks along each transverse segment shows that $u \mapsto \Gamma(u,\sigma)$ is an affinely parametrized geodesic on $M \setminus V$ with initial velocity $\dot{\gamma}(0) + \sigma v(0)$, terminal point $y_\pm + \sigma v \in \Delta_\pm^\circ$, and length $\le |\dot{\gamma}(0)| + |v| \le R$.

To verify injectivity at $\sigma = 1$, observe that on the open subset $\mathcal{U} \subset T_{\widetilde{x}} M$ (including $0$) of velocities whose unit-time geodesic avoids $V$, $\exp_{\widetilde{x}} : \mathcal{U} \to M \setminus V$ is a local isometry. If two deformed trajectories agree as folded paths at $\sigma = 1$, uniqueness of lifts starting at $\widetilde{x}$ forces their lifts to share the same terminal sheet $\Delta_\pm^\circ$ and hence the same endpoint path $y_\pm + \sigma v$ for all $\sigma \in [0,1]$; by continuity and local injectivity of $\exp_{\widetilde{x}}$, the set of $\sigma \in [0,1]$ where their initial velocities $\dot{\Gamma}_i(0,\sigma)$ agree is closed and open, forcing agreement at $\sigma = 0$ (and showing that forward and reverse matchings agree wherever both apply). Consequently,
\begin{equation}\label{flat:eq:count-comparison}
 N_R(x,y) - N_R(x,y') \le N_{R,2\delta}(x,y) + \bigl(N_R(x,y) - N_{R-\delta}(x,y)\bigr),
\end{equation}
and symmetrically with $y,y'$ swapped. For the terminal shell $N_R - N_{R-\delta}$,~\eqref{flat:eq:small-angles} still holds while in~\eqref{flat:eq:angle-bands} restricting arrival times to $[R-\delta,R]$ ($\delta \le 1$) reduces the number of straight-piece pairs per $(x,\theta,\phi)$ from $O(R^2)$ to $O(1)$, giving
\begin{equation}\label{flat:eq:shell-bound}
 \int_{P^2} (N_R - N_{R-\delta})^2 \dd x \dd y \ll R^3 + R^2\log(2R).
\end{equation}
Dividing~\eqref{flat:eq:count-comparison} by $\pi R^2$, averaging over $y' \in \Delta$ via Jensen's inequality, and applying~\eqref{flat:eq:counts-vertex} (with $d = 2\delta \asymp R^{-2}$) and~\eqref{flat:eq:shell-bound} gives $\|K_R(I - Q_{h_R})\|_{S_2}^2 \ll R^{-1}\log(2R)$; writing $K_R - Q_{h_R} K_R Q_{h_R} = K_R(I - Q_{h_R}) + (I - Q_{h_R}) K_R Q_{h_R}$ and using self-adjointness and $\|Q_{h_R}\|_{\mathrm{op}} \le 1$ proves~\eqref{flat:eq:tail-eq} (with bounded $R$ covered by~\eqref{flat:eq:counts-all}).
\end{proof}

\subsection{Finite-rank spectral maximal inequality and proof of \texorpdfstring{Theorem~\ref{flat:thm:L2-main}}{Theorem III.1.2}}\label{flat:subsec:L2-proof}

To pass from fixed-frequency Schatten bounds to a pointwise supremum over all $R \ge L$ in~\eqref{flat:eq:multiplier}, we prove a general maximal inequality for finite-rank operators against a projection-valued spectral measure, allowing distinct measure spaces at the two endpoints for later use with Frostman measures in Section~\ref{flat:sec:frostman}.

Let $A_i : L^2(X_i,\mu_i) \to \mathcal{H}$ ($i = 1,2$) be bounded operators of finite ranks $r_1,r_2$, let $\mathcal{E}$ be a projection-valued measure on $[0,\infty)$ acting on $\mathcal{H}$ (allowing $\mathcal{E}([0,\infty)) \le I$), fix $0 < b \le \infty$, put $F = [0,b] \cap [0,\infty)$, and define
\[
 W = 2 + r_1 + r_2, \qquad d_i = \|\mathcal{E}(F) A_i\|_{S_4}, \qquad
 B = \min\Bigl\{d_1 d_2,\, \sqrt{\min(r_1,r_2)}\,\|A_1\|_{\mathrm{op}}\|A_2\|_{\mathrm{op}}\Bigr\}.
\]
Representing kernels in fixed orthonormal bases of $\operatorname{ran} A_1^*$ and $\operatorname{ran} A_2^*$, write $M(a)$ for the integral kernel of $A_1^*(\int_F a \dd\mathcal{E}) A_2$ and $M_I = M(\one_I)$.

\begin{lemma}\label{flat:lem:spectral-max}
In $L^2(\mu_1 \times \mu_2)$, for every $C^1$ multiplier $q$ on $[0,\infty)$ obeying~\eqref{flat:eq:m-decay},
\begin{align}
 \left\|\sup_{0 \le t \le b} |M_{[0,t]}|\right\|_2 &\ll (\log W) B, \label{flat:eq:prefix-max}\\
 \left\|\sup_{\substack{0 \le t \le b \\ R > 0}} \bigl|M\bigl(\one_{[0,t]}\,q(R\,\cdot)\bigr)\bigr|\right\|_2 &\ll_q (\log W)^2 B, \label{flat:eq:weighted-max}
\end{align}
with the full interval $F = [0,\infty)$ permitted when $b = \infty$.
\end{lemma}

\begin{proof}
Set $C_i(I) = A_i^* \mathcal{E}(I) A_i$ for $I \subseteq F$. For any pairwise disjoint family $I_j \subseteq F$, Schatten H\"older, Cauchy--Schwarz, and $\operatorname{Tr}(C_i(I_j) C_i(I_k)) \ge 0$ yield $\sum_j \|M_{I_j}\|_2^2 \le \prod_{i=1}^2 (\sum_j \operatorname{Tr}(C_i(I_j)^2))^{1/2} \le d_1^2 d_2^2$, while orthogonality of $\mathcal{E}(I_j)$ also gives $\sum_j \|M_{I_j}\|_2^2 \le \|A_1\|_{\mathrm{op}}^2 \sum_j \|\mathcal{E}(I_j)A_2\|_{S_2}^2 \le r_2 \|A_1\|_{\mathrm{op}}^2 \|A_2\|_{\mathrm{op}}^2$ (and symmetrically with $1 \leftrightarrow 2$), whence
\begin{equation}\label{flat:eq:disjoint-sq}
 \sum_j \|M_{I_j}\|_2^2 \le B^2.
\end{equation}

Assume $s_i = \operatorname{Tr} C_i(F) > 0$ for $i = 1,2$ (otherwise $M \equiv 0$), and normalize the scalar spectral control measure $\mu(I) = s_1^{-1}\operatorname{Tr} C_1(I) + s_2^{-1}\operatorname{Tr} C_2(I)$ so that $\mu(F) = 2$. By Cauchy--Schwarz over interval partitions and projection orthogonality, the scalar kernel total variation $V_I(x,y)$ on $I$ satisfies $V_I(x,y) \le \sqrt{C_1(I)(x,x) C_2(I)(y,y)}$, so AM--GM and the trace inequalities $s_i \le \sqrt{r_i}\,d_i^2$ and $s_i \le r_i\|A_i\|_{\mathrm{op}}^2$ give
\begin{equation}\label{flat:eq:variation-L2}
 \|V_I\|_2 \le \sqrt{\operatorname{Tr} C_1(I)\operatorname{Tr} C_2(I)}
 \le \tfrac{1}{2}\sqrt{s_1 s_2}\,\mu(I) \le \tfrac{1}{2}\sqrt{W}\,B\,\mu(I).
\end{equation}
Partition $F$ from left to right into $O(W)$ disjoint intervals by isolating every heavy atom $\mu(\{\lambda\}) > 1/W$ as a singleton and, on each complementary gap, closing a block as soon as its $\mu$-mass reaches $1/W$ (including the right endpoint). Every non-singleton small block then has $\mu(I) \le 2/W$, so any prefix $[0,t] \cap F$ differs from a union of complete blocks by at most part of one small block, whose error is bounded by $\max_{I\text{ small}} V_I$ with squared $L^2$ norm $\le \sum_{I\text{ small}} \|V_I\|_2^2 \ll W B^2 \sum_{I\text{ small}} \mu(I)^2 \ll B^2$. Padding to $2^m = O(W)$ complete blocks, every block prefix decomposes into at most one dyadic block at each of the $m = O(\log W)$ tree levels; bounding each level maximum by its $\ell^2$ sum via~\eqref{flat:eq:disjoint-sq} proves~\eqref{flat:eq:prefix-max}.

Finally, splitting $[0,t]$ at $W/R$, Stieltjes integration by parts on $R\lambda \le W$ bounds the low part by $(\|q\|_\infty + \int_0^W |q'(v)|\dd v)\sup_{0 \le u \le b}|M_{[0,u]}| \ll_q (\log W)\sup_{u}|M_{[0,u]}|$, while on $R\lambda > W$ the decay $|q(R\lambda)| \ll_q W^{-1}$ bounds the tail by $O_q(W^{-1} V_F)$, whose $L^2$ norm is $O_q(W^{-1/2} B)$ by~\eqref{flat:eq:variation-L2}, proving~\eqref{flat:eq:weighted-max}.
\end{proof}

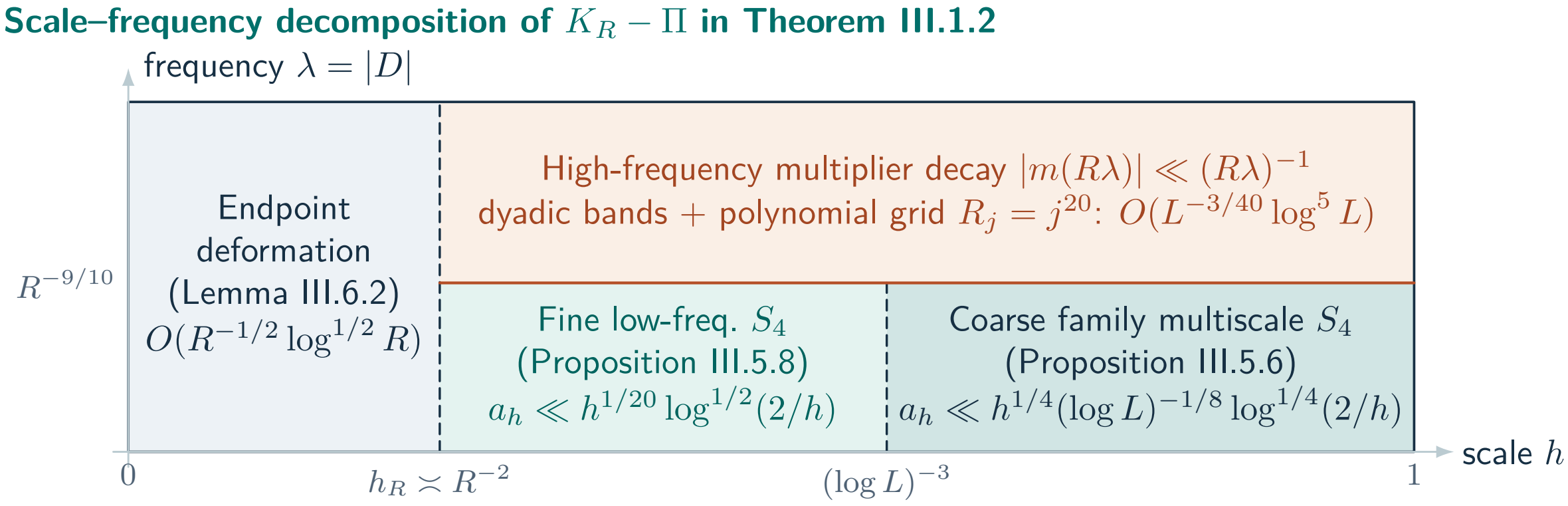
\begin{figure}[!htbp]
\centering
{\setlength{\fboxsep}{2pt}\colorbox{white}{%
\begin{tikzpicture}[x=1cm,y=1cm]
\node[pan] at (0.0,4.88){\textcolor{Pine}{Scale--frequency decomposition of $K_R - \Pi$ in Theorem~\ref{flat:thm:L2-main}}};
\begin{scope}[shift={(1.25,0.62)}]
  \fill[Fog!85] (0,0) rectangle (3.10,3.48);
  \fill[Sea!80] (3.10,0) rectangle (7.55,1.68);
  \fill[Pine!18] (7.55,0) rectangle (12.80,1.68);
  \fill[Sand!75] (3.10,1.68) rectangle (12.80,3.48);
  \draw[Ink,line width=.7pt] (0,0) rectangle (12.80,3.48);
  \draw[Ink,densely dashed,line width=.65pt] (3.10,0)--(3.10,3.48);
  \draw[Ink,densely dashed,line width=.65pt] (7.55,0)--(7.55,1.68);
  \draw[Rust,line width=.8pt] (3.10,1.68)--(12.80,1.68);
  \draw[axis,smallarr] (-0.15,0)--(13.20,0) node[right,lab] {scale $h$};
  \draw[axis,smallarr] (0,-0.15)--(0,3.82) node[right=2pt,lab] {frequency $\lambda = |D|$};
  \node[sub,below=2pt] at (0,0) {$0$};
  \node[sub,below=2pt] at (3.10,0) {$h_R \asymp R^{-2}$};
  \node[sub,below=2pt] at (7.55,0) {$(\log L)^{-3}$};
  \node[sub,below=2pt] at (12.80,0) {$1$};
  \node[sub,left=2pt] at (0,1.68) {$R^{-9/10}$};
  \node[lab,align=center] at (1.55,1.74) {Endpoint\\deformation\\(Lemma~\ref{flat:lem:endpoint-deform})\\$O(R^{-1/2}\log^{1/2} R)$};
  \node[lab,align=center,text=Pine!90!black] at (5.32,0.84) {Fine low-freq.\ $S_4$\\(Proposition~\ref{flat:prop:fine-S4})\\$a_h \ll h^{1/20}\log^{1/2}(2/h)$};
  \node[lab,align=center,text=Ink] at (10.18,0.84) {Coarse family multiscale $S_4$\\(Proposition~\ref{flat:prop:family-S4})\\$a_h \ll h^{1/4}(\log L)^{-1/8}\log^{1/4}(2/h)$};
  \node[lab,align=center,text=Rust!90!black] at (7.95,2.58) {High-frequency multiplier decay $|m(R\lambda)| \ll (R\lambda)^{-1}$\\dyadic bands + polynomial grid $R_j = j^{20}$: $O(L^{-3/40}\log^5 L)$};
\end{scope}
\end{tikzpicture}%
}}
\caption{Partition of spatial Haar scales $h$ and flow spectral frequencies $\lambda = |D|$ in the proof of Theorem~\ref{flat:thm:L2-main}: scales below $h_R \asymp R^{-2}$ are removed geometrically by geodesic deformation; above $R^{-9/10}$, decay of $m(R\lambda)$ yields a power saving summed along $R_j = j^{20}$; below $R^{-9/10}$, fine and coarse Schatten-$S_4$ estimates sum over all $h,k \ge h_R$ via Lemma~\ref{flat:lem:spectral-max} to $(\log L)^{-1/4}$.}\label{flat:fig:phase-scales}
\end{figure}

\begin{proof}[Proof of Theorem~\ref{flat:thm:L2-main}]
Assume $L$ is large and put $n = \log L$. Since $K_R \Pi = \Pi K_R = \Pi$, expanding $Q_{h_R} K_R Q_{h_R} - \Pi$ via~\eqref{flat:eq:multiplier} and~\eqref{flat:eq:haar} produces dyadic blocks $(J P_h)^* m(R|D|) J P_k$ with $h_R \le h,k \le 1$. Split the spectrum of $|D|$ at $\lambda = R^{-9/10}$ (Figure~\ref{flat:fig:phase-scales}). Because $h_R^{2/5} > 2^{-2/5} R^{-4/5} \ge R^{-9/10}$ for $R \ge L \ge 16$, every pair $(h,k)$ occurring at radius $R$ satisfies $R^{-9/10} \le b \coloneqq \min(L^{-9/10}, h^{2/5}, k^{2/5})$. Notice $\log(1/b) \ge \frac{9}{10}n$, so for $h \ge n^{-3}$ we have $h \ge (\log(1/b))^{-4}$ for large $L$; Propositions~\ref{flat:prop:family-S4} (with $T = 1/b$ and $B = 4$) and~\ref{flat:prop:fine-S4} (using $E_b \le E_{h^{2/5}}$) therefore give $\|E_b J P_h\|_{S_4} \ll a_h$, where
\begin{equation}\label{flat:eq:scale-weights}
 a_h =
 \begin{cases}
  h^{1/4} n^{-1/8}\log^{1/4}(2/h), & h \ge n^{-3},\\
  h^{1/20}\log^{1/2}(2/h), & h < n^{-3}.
 \end{cases}
\end{equation}
Applying~\eqref{flat:eq:weighted-max} to each $(h,k)$ with $A_1 = J P_h$, $A_2 = J P_k$, and $q = m$ bounds the $L^2(P^2)$ norm of the supremum over $R \ge L$ of the low-frequency block $\lambda \le R^{-9/10}$ by $O(\log^2(2/(hk))\,a_h a_k)$. Since $3/20 > 1/8$, summing the two geometric ranges gives $\sum_{h \le 1} \log^2(2/h) a_h \ll n^{-1/8} + n^{-3/20}\log^{5/2}(2n) \ll n^{-1/8}$, so the sum $Y_R$ of all low-frequency blocks obeys
\begin{equation}\label{flat:eq:low-freq}
 \left\|\sup_{R \ge L} |Y_R|\right\|_{L^2(P^2)} \ll n^{-1/4} = (\log L)^{-1/4}.
\end{equation}

For the high-frequency remainder $\lambda > R^{-9/10}$ at fixed $R$, Schatten H\"older bounds each $(h,k)$ block on a spectral band $I$ by $(\sup_{\lambda \in I}|m(R\lambda)|)\|E(I) J P_h\|_{S_4}\|E(I) J P_k\|_{S_4}$. By~\eqref{flat:eq:m-decay} and Lemma~\ref{flat:lem:short-scale}, $(R^{-9/10},1]$ contributes $O(R^{-1/10}\log^2(2R))$; each dyadic band $(B,2B]$ ($1 \le B < R^6$) contributes $O((RB)^{-1} \cdot B\log^2(2R)) = O(R^{-1}\log^2(2R))$; and $(R^6,\infty)$ contributes $O(R^{-7} \cdot h_R^{-1}) = O(R^{-5})$. Summing over the $O(\log^2(2R))$ pairs $(h,k)$ and $O(\log(2R))$ bands, and adjoining the endpoint deformation error $O(R^{-1/2}\log^{1/2}(2R))$ from Lemma~\ref{flat:lem:endpoint-deform}, gives
\begin{equation}\label{flat:eq:high-freq}
 K_R - \Pi = Y_R + Z_R, \qquad \|Z_R\|_{L^2(P^2)} \ll R^{-1/10}\log^5(2R).
\end{equation}
Along the polynomial grid $R_j = j^{20} \ge L/2$,
\[
 \sum_{R_j \ge L/2} \|Z_{R_j}\|_2^2
 \ll \sum_{j \ge (L/2)^{1/20}} j^{-4}\log^{10}(2j)
 \ll L^{-3/20}\log^{10}(2L).
\]
For intermediate real radii $R_j \le R \le R_{j+1}$, monotonicity of $N_R(x,y)$ gives
\begin{equation}\label{flat:eq:grid-mono}
 (R_j/R)^2 K_{R_j} \le K_R \le (R_{j+1}/R)^2 K_{R_{j+1}},
\end{equation}
where $(R_{j+1}/R_j)^2 - 1 = O(1/j) = O(L^{-1/20})$; combining this grid interpolation with~\eqref{flat:eq:low-freq} proves~\eqref{flat:eq:L2-maximal} (bounded $L \ge 3$ following from~\eqref{flat:eq:counts-all} and monotonicity). Orthogonality of $K_R - \Pi$ to $\Pi$ in $L^2(P^2)$ immediately implies~\eqref{flat:eq:L2-moment}, and applying~\eqref{flat:eq:L2-maximal} with Chebyshev's inequality at the doubly exponential radii $L_j = \exp(2^j)$ with thresholds $2^{-j/4}(1 + j)^\gamma$ ($\gamma > 1/2$) gives summable exceptional measures $O(\sum_j (1+j)^{-2\gamma}) < \infty$, yielding~\eqref{flat:eq:L2-loglog} and~\eqref{flat:eq:L2-ae} by Borel--Cantelli.
\end{proof}

\begin{remark}\label{flat:rem:single-vs-family}
Had one used the single-function bound~\eqref{flat:eq:single-S4} in place of the orthonormal-family bound~\eqref{flat:eq:family-eq}, balancing $n^{-1/12} h^{-1} = h^{1/20}$ at $h = n^{-5/63}$ would give the sum $\sum_h \log^2(2/h) a_h \ll n^{-1/252}\log^C(2n)$, yielding only $(\log L)^{-\beta}$ for $\beta < 1/126$ in~\eqref{flat:eq:L2-maximal}. Estimating orthonormal families simultaneously eliminates the dimension loss across spatial scales.
\end{remark}

\section{Joint velocity distributions and Diophantine arc discrepancy}\label{flat:sec:directions}

In a rational polygon, the initial velocity of any trajectory determines its final velocity up to the finite reflection group $H \subset \mathrm{O}(2)$. As soon as at least one interior angle of $P$ is an irrational multiple of $\pi$, $H$ becomes dense in $\mathrm{O}(2)$; we show that for almost every pair $(x,y)$, the initial and final velocities then become asymptotically independent on $S^1 \times S^1$, while subtle Diophantine phenomena govern uniform discrepancy over pairs of arcs.

\subsection{Signed spectral multipliers, parallel sections, and velocity laws}\label{flat:subsec:velocity-laws}

For each regular billiard trajectory $\gamma$ from $x$ to $y$, denote by $\theta_i(\gamma)$ and $\theta_e(\gamma)$ the angles in $\T$ of its initial velocity at $x$ and its forward arrival velocity at $y$ in the physical table $P$. For $(a,b) \in \Z^2$, define the angularly weighted kernel
\begin{equation}\label{flat:eq:angular-kernel}
 K_R^{a,b}(x,y) = \frac{1}{\pi R^2}\sum_{\substack{\gamma : x \to y \\ 0 < t_\gamma \le R}} e^{-ia\theta_i(\gamma) + ib\theta_e(\gamma)}.
\end{equation}

\begin{theorem}\label{flat:thm:angles}
If at least one interior angle of $P$ is an irrational multiple of $\pi$, then for every fixed $(a,b) \in \Z^2 \setminus \{(0,0)\}$ and every $L \ge 3$,
\begin{equation}\label{flat:eq:angles-eq}
 \left\|\sup_{R \ge L} |K_R^{a,b}|\right\|_{L^2(P^2)} \ll_{P,a,b} (\log L)^{-1/4}.
\end{equation}
Consequently, for almost every $(x,y) \in P^2$, the initial and final directions of a uniformly chosen arrival counted by $N_R(x,y)$ converge jointly in distribution as $R \to \infty$ (through all real radii) to $\sigma \otimes \sigma$ on $S^1 \times S^1$, where $\sigma$ is normalized arclength $\dd\theta/(2\pi)$.
\end{theorem}

Let $\theta_P(z)$ be the physical velocity angle in $P$ corresponding to $z \in SM$, and define the isometric angular mode lifts
\begin{equation}\label{flat:eq:angular-modes}
 J_m : L^2(P) \longrightarrow L^2(SM,\nu), \qquad
 (J_m f)(z) = e^{im\theta_P(z)} f\bigl(p(\operatorname{base} z)\bigr)
 \quad (m \in \Z,\ J_0 = J).
\end{equation}
Using the complex coordinate $z$ of $P$ on the first sheet $P_+$ and its conjugate $\bar{z}$ on the second sheet $P_-$ (both positively oriented on $M$), $\theta_P$ equals $\theta$ on $P_+$ and $-\theta$ on $P_-$, so $J_m f$ occupies only angular Fourier modes $m$ and $-m$. With the signed self-adjoint flow generator $D$ ($U_t = e^{itD}$), the polar Jacobian calculation of~\eqref{flat:eq:multiplier} gives
\begin{equation}\label{flat:eq:signed-phase}
 K_R^{a,b} = J_a^* m_+(RD) J_b, \qquad
 m_+(v) = 2\int_0^1 u e^{ivu}\dd u,
\end{equation}
where $v \mapsto m_+(\pm v)$ obeys~\eqref{flat:eq:m-decay} on $[0,\infty)$, allowing Lemma~\ref{flat:lem:spectral-max} to be applied separately on the positive and negative half-axes of $D$.

Irrationality of an angle enters at a single place: a Poincar\'e inequality on the spatial constant layer for nonzero angular modes. Let $\mathcal{P}_\ell$ denote orthogonal projection in mode $\ell$ onto \emph{parallel sections}---sections constant on each open sheet and matching across seam interiors. Compactness and the Poincar\'e inequality on each Lipschitz polygonal sheet $P_\pm$ give
\begin{equation}\label{flat:eq:parallel-poincare}
 \|w_\ell - \mathcal{P}_\ell w_\ell\|_2 \ll_{P,\ell} \|\nabla w_\ell\|_2,
\end{equation}
since any sequence of unit-norm sections orthogonal to $\operatorname{ran}\mathcal{P}_\ell$ with gradients tending to zero converges in $L^2$ on $P_+$ and $P_-$ to constants $c_+,c_-$ which, on small flat disks straddling each side of angle $\theta_E$, must satisfy the seam transition relation $c_+ = e^{-2i\ell\theta_E} c_-$ (as unfolding from $\bar{z}$ across direction $\theta_E$ rotates by $2\theta_E$). When two sides enclose an angle $\alpha \notin \pi\mathbb{Q}$, combining their seam relations forces $c_+ = e^{\pm 2i\ell\alpha} c_+$, so $\operatorname{ran}\mathcal{P}_\ell = \{0\}$ for every $\ell \neq 0$ (as in~\cite{FM,OAE}).

\begin{proposition}\label{flat:prop:angular-family}
For every simple polygon $P$ and every $m \in \Z$, the bounds of Propositions~\ref{flat:prop:family-S4} and~\ref{flat:prop:fine-S4} and Lemma~\ref{flat:lem:short-scale} remain valid with $J_m$ in place of $J$ and $D_T J_m$ in place of $B_T$, uniformly in $m \in \Z$. If $P$ has an interior angle irrational in units of $\pi$ and $m \neq 0$, these bounds also hold on the full coarsest projection $Q_1$ in place of $P_1$, with constants allowed to depend on $P$ and $m$.
\end{proposition}

\begin{proof}
Unit-modulus angular phases leave the short-time occupation bound~\eqref{flat:eq:short-occ} and all bounds in Lemma~\ref{flat:lem:multiradius} unchanged, while Lemmas~\ref{flat:lem:horizontal-energy} and~\ref{flat:lem:square-function} are uniform in $\ell = \pm m$. On mean-zero spaces $H_h$ ($h < 1$) or $H_1$, subtracting parent or single-sheet means requires no seam compatibility and stays uniform in $m$; when $\Pi$ is included in $Q_1$ for $m \neq 0$ under an irrational angle,~\eqref{flat:eq:parallel-poincare} with $\mathcal{P}_{\pm m} = 0$ supplies the Poincar\'e bound. Including $\epsilon_i$-strips along $\partial P$ (total area $O(\epsilon_i/h)$) when removing $S_{\epsilon_i}$, and noting that the angular phase is constant along each straight segment in Lemma~\ref{flat:lem:short-scale}, completes all three estimates.
\end{proof}

Along matched trajectories in the parallel-transport deformation~\eqref{flat:eq:deform-map} of length $\ge 1$, the initial and final unit velocity vectors change by $O(\delta) = O(h_R)$, shifting $e^{-ia\theta_i + ib\theta_e}$ by $O((|a|+|b|)h_R)$, while paths of length $< 1$ are dominated by $2 N_2$. Combined with~\eqref{flat:eq:count-comparison} and reversal $K_R^{a,b}(x,y) = (-1)^{b-a} K_R^{-b,-a}(y,x)$, Lemma~\ref{flat:lem:endpoint-deform} generalizes for all $P$ and $a,b \in \Z$ to
\begin{equation}\label{flat:eq:angular-tail}
 \|K_R^{a,b} - Q_{h_R} K_R^{a,b} Q_{h_R}\|_{S_2}
 \ll_P \bigl(R^{-1/2} + (|a|+|b|)R^{-2}\bigr)\sqrt{\log(2R)}.
\end{equation}

\begin{proof}[Proof of Theorem~\ref{flat:thm:angles}]
For $(a,b) \neq (0,0)$, retain the full coarse layer $Q_1$ on any side with nonzero angular index and drop $\Pi$ on any side of index $0$ (since $U_t J_0 1 = J_0 1$ is orthogonal to $J_m f$ for $m \neq 0$). Applying Proposition~\ref{flat:prop:angular-family}, Lemma~\ref{flat:lem:spectral-max} on the two signed half-axes of~\eqref{flat:eq:signed-phase}, and~\eqref{flat:eq:angular-tail} establishes~\eqref{flat:eq:angles-eq} on the grid $R_j = j^{20}$. Between grid points $R_j \le R \le R_{j+1}$, the modulus of newly arriving phase terms is bounded by the unweighted arrival increment:
\begin{equation}\label{flat:eq:grid-increments}
 \bigl|K_R^{a,b} - (R_j/R)^2 K_{R_j}^{a,b}\bigr|
 \le (R_{j+1}/R_j)^2 K_{R_{j+1}} - K_{R_j}
 \ll_P j^{-1} + |K_{R_j} - \Pi| + |K_{R_{j+1}} - \Pi|,
\end{equation}
so Theorem~\ref{flat:thm:L2-main} extends~\eqref{flat:eq:angles-eq} to all real radii $R \ge L$. Dividing $K_R^{a,b}(x,y) \to 0$ by $K_R(x,y) \to 1/A$ simultaneously across all $(a,b) \neq (0,0)$ yields weak convergence to $\sigma \otimes \sigma$ by Weyl's criterion.
\end{proof}

Specializing~\eqref{flat:eq:angles-eq} to diagonal Fourier indices $a = b = m \neq 0$ immediately recovers OpenAI's ergodicity theorem~\cite{OAE} (extended to polygons by doubling~\cite{HuErg}), clarifying why directional modes are indispensable: in a rectangle, $\cos(2\theta)$ is nonconstant and flow-invariant even though unweighted point-to-point counts equidistribute with $O(R)$ remainder.

\begin{corollary}\label{flat:cor:ergodic}
If at least one interior angle of $P$ is an irrational multiple of $\pi$, then the unit-speed billiard flow on $P \times S^1$ is ergodic with respect to $(A^{-1}\dd x) \otimes \sigma$.
\end{corollary}

\begin{proof}
By dominated convergence in the spectral theorem, $m_+(RD) \to E(\{0\}) = E_0$ strongly as $R \to \infty$. Hence $\|E_0 J_m f\|_2^2 = \lim_{R \to \infty} \langle K_R^{m,m} f, f\rangle = 0$ for all $m \neq 0$ by~\eqref{flat:eq:angles-eq}, and for $m = 0$ with $\int_P f = 0$ by Theorem~\ref{flat:thm:L2-main}. Since $\operatorname{span}\{J_m f : m \in \Z,\ f \in L^2(P)\}$ is dense in the folded billiard subspace of $L^2(SM,\nu)$, every flow-invariant function is constant.
\end{proof}

Notice that $m_+(R\lambda) = O_\lambda(R^{-1})$ decays automatically at every nonzero eigenvalue $\lambda \neq 0$, so $K_R^{a,b}$ sees only the zero-frequency eigenspace; ruling out nonzero eigenfunctions (weak mixing) requires twisting the time integral by $e^{-i\lambda t}$, which couples adjacent angular modes of opposite parity~\cite{OAW,HuWM}.

For completeness, the same decomposition determines the limiting joint velocity law for rational polygons as well.

\begin{proposition}\label{flat:prop:rational-directions}
If $P$ is rational with linear reflection group $H \subset \mathrm{O}(2)$, then for almost every $(x,y) \in P^2$ the empirical joint distribution of $(\theta_i,\theta_e)$ converges weakly as $R \to \infty$ to the law of $(u, \sigma u)$, where $(u,\sigma)$ is uniform on $S^1 \times H$.
\end{proposition}

\begin{proof}
On the double of a rational polygon, parallel fields descending to the folded phase space correspond bijectively to $H$-invariant functions of physical velocity direction. Orthogonal projection onto parallel fields sends $J_m f$ to the lift of
\begin{equation}\label{flat:eq:group-average}
 \left(\frac{1}{A}\int_P f(x)\dd x\right) g_m(u), \qquad
 g_m(u) = \frac{1}{|H|}\sum_{\sigma \in H} e^{im\arg(\sigma u)}.
\end{equation}
Splitting $J_m = J_m^\parallel + J_m^\perp$, flow invariance of $J_m^\parallel$ makes the parallel block in~\eqref{flat:eq:signed-phase} equal to the constant kernel $c_{a,b}/A$, where
\[
 c_{a,b} = \int_{S^1}\overline{g_a(u)}g_b(u)\dd\sigma(u)
 = \frac{1}{|H|}\sum_{\sigma \in H}\int_{S^1} e^{-ia\arg u + ib\arg(\sigma u)}\dd\sigma(u),
\]
while~\eqref{flat:eq:parallel-poincare} gives decay of $K_R^{a,b} - c_{a,b}/A$ in $L^2(P^2)$ at rate $(\log L)^{-1/4}$ exactly as in Theorem~\ref{flat:thm:angles}.
\end{proof}

\subsection{Uniform arc discrepancy and a Liouville slow-convergence construction}\label{flat:subsec:arc-discrepancy}

Because the implied constant in~\eqref{flat:eq:angles-eq} depends ineffectively on $(a,b)$ via the compactness proof of~\eqref{flat:eq:parallel-poincare}, one might ask whether uniform logarithmic error bounds still hold for trajectories restricted to arcs $I,J \subset S^1$. Form the normalized empirical directional measure and its spatial average:
\[
 \nu_R^{x,y} = \frac{A}{\pi R^2}\sum_{\substack{\gamma : x \to y \\ 0 < t_\gamma \le R}} \delta_{(\theta_i(\gamma),\theta_e(\gamma))}, \qquad
 \overline{\nu}_R = \frac{1}{A^2}\int_{P^2} \nu_R^{x,y}\dd x \dd y.
\]
By~\eqref{flat:eq:intro-mean} restricted to initial arcs (and path reversal for final arcs), $\overline{\nu}_R$ is a probability measure on $S^1 \times S^1$ whose two marginals are both identically equal to $\sigma$. Subtracting $\overline{\nu}_R$ annihilates the constant-by-constant spatial block $\Pi K_R^{a,b}\Pi$, allowing Proposition~\ref{flat:prop:angular-family} to apply with constants \emph{uniform} in $(a,b)$!

\begin{theorem}\label{flat:thm:arc-discrepancy}
Let $P$ be any bounded simple polygon. For every $0 < \beta < 1/8$ and $L \ge 3$,
\[
 \left\|\sup_{R \ge L} \sup_{I,J \subset S^1} \bigl|\nu_R^{x,y}(I \times J) - \overline{\nu}_R(I \times J)\bigr|\right\|_{L^2(P^2)}
 \ll_{P,\beta} (\log L)^{-\beta},
\]
where $I,J$ range over all arcs of $S^1$, and for almost every $(x,y) \in P^2$ the inner supremum over $I,J$ is $O_{P,x,y,\beta}((\log R)^{-\beta})$ for all $R \ge 3$. In particular, since $\overline{\nu}_R(I \times S^1) = \sigma(I) = |I|/(2\pi)$, the initial-arc count $N_R(x,y;I)$ satisfies
\[
 \sup_{I \subset S^1}\left|N_R(x,y;I) - \frac{|I|R^2}{2A}\right|
 \ll_{P,x,y,\beta} R^2(\log R)^{-\beta}
\]
for almost every $(x,y) \in P^2$, and the identical bound holds for final-direction arcs.
\end{theorem}

\begin{proof}
Set $n = \log L$ and $H = \lceil n\rceil$. The Fourier coefficients $\Delta_R^{a,b}(x,y) = \int e^{-ia\theta_i + ib\theta_e}\dd(\nu_R^{x,y} - \overline{\nu}_R)$ have kernel $A(K_R^{a,b} - \Pi K_R^{a,b}\Pi)$, in which every spatial block has mean-zero projection on at least one endpoint. Using the $m$-uniform bounds of Proposition~\ref{flat:prop:angular-family} on the mean-zero endpoint (summing to $O(n^{-1/8})$) and $\|E_c J_m \Pi\|_{S_4} \le 1$ on any $\Pi$ factor, together with~\eqref{flat:eq:angular-tail}--\eqref{flat:eq:grid-increments} for $|a|,|b| \le H$, gives $\sup_{|a|,|b| \le H}\|\sup_{R \ge L}|\Delta_R^{a,b}|\|_2 \ll n^{-1/8}\log^C(2n)$.

Approximating $\one_{I \times J}$ from above and below by enlarging or shrinking $I$ and $J$ by $H^{-1/2}$ at both ends, convolving with the product $F_H \otimes F_H$ of degree-$H$ Fej\'er kernels ($F_H(\theta) \ll (H\theta^2)^{-1}$), and adding or subtracting $C H^{-1/2}$ produces trigonometric polynomials whose integrals against $\overline{\nu}_R$ differ by $O(H^{-1/2})$ (using the exact uniform marginals of $\overline{\nu}_R$) and whose Fourier coefficients are bounded by $O((1+|a|)^{-1}(1+|b|)^{-1})$ uniformly over all arcs $I,J$. Pulling $\sup_{I,J}$ inside the $L^2(P^2)$ norm at logarithmic cost $\sum_{|a|,|b| \le H} (1+|a|)^{-1}(1+|b|)^{-1} \ll \log^2(2H)$ yields the $L^2$ maximal bound for all $\beta < 1/8$, and Borel--Cantelli at $L_j = \exp(2^j)$ completes the proof.
\end{proof}

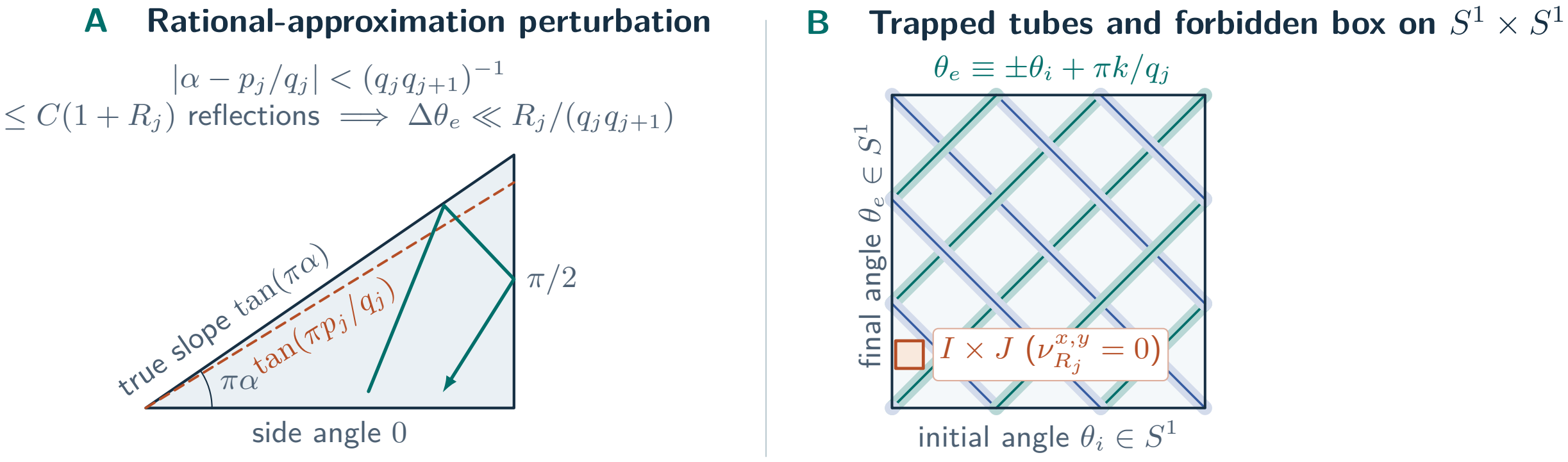
\begin{figure}[!htbp]
\centering
{\setlength{\fboxsep}{2pt}\colorbox{white}{%
\begin{tikzpicture}[x=1cm,y=1cm]
\node[pan] at (0.0,4.62){\textcolor{Pine}{A}\quad Rational-approximation perturbation};
\begin{scope}[shift={(0.65,0.65)},scale=0.95]
  \fill[Fog] (0,0)--(4.0,0)--(4.0,2.75)--cycle;
  \draw[Ink,line width=.8pt] (0,0)--(4.0,0)--(4.0,2.75)--cycle;
  \draw[Rust,densely dashed,line width=.75pt] (0,0)--(4.0,2.45);
  \draw[Pine,trace,smallarr] (2.42,0.18)--(3.24,2.20)--(4.0,1.40)--(3.22,0.16);
  \node[sub,below=2pt] at (2.0,0) {side angle $0$};
  \node[sub,right=2pt] at (4.0,1.40) {$\pi/2$};
  \node[sub,above left,rotate=34.5] at (2.15,1.56) {true slope $\tan(\pi\alpha)$};
  \node[sub,text=Rust,below right,rotate=31.5] at (1.02,0.58) {$\tan(\pi p_j/q_j)$};
  \draw[Ink] (0.72,0) arc(0:34.5:0.72);
  \node[sub] at (1.02,0.28) {$\pi\alpha$};
  \node[sub,align=center] at (2.1,3.38) {$|\alpha - p_j/q_j| < (q_j q_{j+1})^{-1}$\\$\le C(1+R_j)$ reflections $\implies \Delta\theta_e \ll R_j/(q_j q_{j+1})$};
\end{scope}
\draw[Rule] (7.05,0.15)--(7.05,4.65);
\node[pan] at (7.45,4.62){\textcolor{Pine}{B}\quad Trapped tubes and forbidden box on $S^1 \times S^1$};
\begin{scope}[shift={(8.35,0.65)},scale=0.95]
  \fill[Fog!50] (0,0) rectangle (3.4,3.4);
  \foreach \sh in {0, 1.133, 2.267}{
    \draw[Pine!28,line width=4.2pt] (0,\sh)--(3.4-\sh,3.4);
    \ifdim\sh pt>0pt
      \draw[Pine!28,line width=4.2pt] (3.4-\sh,0)--(3.4,\sh);
    \fi
    \draw[Pine,line width=.7pt] (0,\sh)--(3.4-\sh,3.4);
    \ifdim\sh pt>0pt
      \draw[Pine,line width=.7pt] (3.4-\sh,0)--(3.4,\sh);
    \fi
    \draw[Ocean!22,line width=4.2pt] (0,\sh)--(\sh,0);
    \draw[Ocean!22,line width=4.2pt] (\sh,3.4)--(3.4,\sh);
    \draw[Ocean,line width=.65pt] (0,\sh)--(\sh,0);
    \draw[Ocean,line width=.65pt] (\sh,3.4)--(3.4,\sh);
  }
  \fill[Sand,draw=Rust,line width=.9pt] (0.04,0.43) rectangle (0.34,0.73);
  \node[sub,text=Rust,fill=white,draw=Rust!45,rounded corners=1.5pt,inner sep=1.8pt,right] at (0.44,0.58) {$I \times J$ ($\nu_{R_j}^{x,y} = 0$)};
  \draw[Ink,line width=.75pt] (0,0) rectangle (3.4,3.4);
  \node[sub,below=2pt] at (1.7,0) {initial angle $\theta_i \in S^1$};
  \node[sub,rotate=90,above=2pt] at (0,1.7) {final angle $\theta_e \in S^1$};
  \node[sub,text=Pine] at (1.75,3.68) {$\theta_e \equiv \pm\theta_i + \pi k/q_j$};
\end{scope}
\end{tikzpicture}%
}}
\caption{Diophantine obstruction to uncentered double-arc rates (Proposition~\ref{flat:prop:slow-triangle}): when $q_{j+1} \gg R_j$, every trajectory of length $\le R_j$ has its $(\theta_i,\theta_e)$ confined to narrow tubes around the $2q_j$ rational holonomy lines $\theta_e \equiv \pm\theta_i + \pi k/q_j$, leaving the off-lattice square $I \times J$ centered at $(0,\pi/(2q_j))$ completely empty uniformly for all $(x,y) \in P^2$.}\label{flat:fig:diophantine-shadow}
\end{figure}

When $P$ has an irrational angle, $\overline{\nu}_R \rightharpoonup \sigma \otimes \sigma$ weakly by Theorem~\ref{flat:thm:angles}, yet one \emph{cannot} replace $\overline{\nu}_R(I \times J)$ in Theorem~\ref{flat:thm:arc-discrepancy} by $\sigma(I)\sigma(J)$ with any uniform rate: super-fast rational approximations to an irrational angle trap all trajectories of length $\le R_j$ near $2q_j$ diagonal reflection lines on $S^1 \times S^1$ (Figure~\ref{flat:fig:diophantine-shadow}).

\begin{proposition}\label{flat:prop:slow-triangle}
Given any positive function $\psi(R) \to 0$ as $R \to \infty$, there exist a right triangle $P$ with an irrational angle and a sequence of radii $R_j \to \infty$ such that
\[
 \inf_{x,y \in P}\ \sup_{I,J \subset S^1}
 \frac{\bigl|\nu_{R_j}^{x,y}(I \times J) - \sigma(I)\sigma(J)\bigr|}{\psi(R_j)}
 \longrightarrow \infty \qquad \text{as } j \to \infty.
\]
\end{proposition}

\begin{proof}
For $\alpha$ varying in a fixed compact subinterval of $(0,1/2)$ of positive length, consider the right triangle $P_\alpha$ with vertices $(0,0)$, $(1,0)$, and $(1,\tan(\pi\alpha))$, whose side angles modulo $\pi$ are $0$, $\pi/2$, and $\pi\alpha$. Because all angles and side lengths stay bounded away from $0$, Lemma~\ref{flat:lem:reflection-words} supplies a uniform constant $C$ such that every trajectory of length $\le R$ undergoes at most $C(1 + R)$ reflections. If $|\alpha - p/q| \le \epsilon$, replacing $\pi\alpha$ by $\pi p/q$ in each linear reflection matrix along an arbitrary reflection word changes the output angle by at most $2\pi\epsilon$ per reflection without needing the same word to occur on $P_{p/q}$, whence
\[
 \dist_{S^1}\bigl(\theta_e,\, \{\pm\theta_i + \pi k/q : k \in \Z\}\bigr) \le 2\pi C(1 + R)\epsilon.
\]
Whenever $2\pi C(1 + R)\epsilon < \pi/(20q)$, no trajectory of length $\le R$ between \emph{any} $x,y \in P_\alpha$ can simultaneously have $\theta_i$ in the arc $I$ of radius $\pi/(20q)$ centered at $0$ and $\theta_e$ in the arc $J$ of radius $\pi/(20q)$ centered at $\pi/(2q)$ (Figure~\ref{flat:fig:diophantine-shadow}B), whereas $\sigma(I)\sigma(J) = 1/(400q^2)$. Constructing $\alpha$ inductively by choosing continued-fraction partial quotients so that at step $j$, $R_j > R_{j-1} + 1$ satisfies $\psi(R_j) < 1/(j q_j^2)$ and the next denominator satisfies $q_{j+1} > 40 C(1 + R_j)$ gives $|\alpha - p_j/q_j| < (q_j q_{j+1})^{-1}$ and bounds the quotient below by $j/400 \to \infty$ uniformly in $(x,y)$.
\end{proof}

\section{Frostman source measures and exceptional sets of dimension zero}\label{flat:sec:frostman}

The $L^2(P \times P)$ maximal inequalities of Theorems~\ref{flat:thm:L2-main} and~\ref{flat:thm:angles} leave an exceptional set of endpoint pairs $(x,y)$ of planar measure zero. Such an exceptional set could still contain $C \times P$ for an entire line segment or smooth curve $C \subset P$. To prove that the exceptional set of starting points $E \subset P$ in Theorem~\ref{flat:thm:main} has Hausdorff dimension zero, we replace area measure in the first variable by an arbitrary Borel probability measure $\mu$ compactly supported in the open polygon $P$ and obeying a $d$-dimensional Frostman ball bound
\begin{equation}\label{flat:eq:frostman-ball}
 \mu\bigl(B(x,r)\bigr) \le C_\mu r^d
 \qquad (x \in \R^2,\ 0 < r \le 1)
\end{equation}
for some $d > 0$. Throughout this section, the null set of targets $y$ is permitted to depend on the source $x$.

\begin{theorem}\label{flat:thm:frostman}
Let $\mu$ be a Borel probability measure compactly supported in $P$ satisfying~\eqref{flat:eq:frostman-ball} for some $d > 0$. There exists $\eta = \eta(d) > 0$ such that, for every $L \ge 3$,
\begin{equation}\label{flat:eq:frostman-mixed}
 \int_P \!\int_P \sup_{R \ge L}\left|K_R(x,y) - \frac{1}{A}\right|\dd y \dd\mu(x)
 \ll_{P,\mu,d} (\log L)^{-\eta}.
\end{equation}
If at least one interior angle of $P$ is an irrational multiple of $\pi$, the same estimate holds with $K_R(x,y) - 1/A$ replaced by $K_R^{a,b}(x,y)$ for any fixed $(a,b) \in \Z^2 \setminus \{(0,0)\}$, with implied constant allowed to depend also on $a$ and $b$.
\end{theorem}

Decreasing $d$ if necessary, we assume $0 < d \le 1/2$ and fix for the remainder of the section the exponent hierarchy
\begin{equation}\label{flat:eq:frostman-params}
 c = 1 - d, \quad p = \frac{d}{16}, \quad q = \frac{d}{4}, \quad
 \alpha = 1 - \frac{d}{8}, \quad \lambda = 1 - \frac{d}{2}, \quad b_* = \frac{d}{32},
\end{equation}
so that
\[
 0 < \lambda < 1 - q + p < \alpha < 1 - b_*, \qquad 0 < b_* < q < \frac{d}{2}.
\]
In what follows, implicit constants may depend on $P$, $\mu$, $d$, and any fixed angular indices $(a,b)$.

To see why a new mechanism is required beyond Section~\ref{flat:sec:double-multiscale}, observe that convolving $\mu$ over disks of radius $h$ produces a density of size $O(h^{d-2})$ and hence an $L^2(P)$ norm of order $h^{d/2 - 1} = h^{-(1+c)/2}$. Following folded trajectories up to length $R$ without changing reflection words forces $h \asymp R^{-1/\alpha} \ll R^{-1}$, so this polynomial $L^2$ blow-up overwhelms any logarithmic decay. Averaging along the geodesic flow for one unit of time already gains $h^{1/2}$ via a planar Riesz-potential estimate, reducing the $L^2$ norm to $O(h^{-c/2})$. Even $O(h^{-c/2})$, however, is too large when paired by Cauchy--Schwarz against a discarded vertex-visit set of measure $O(t\epsilon) = O(h^q)$, because $q = d/4 < 1 - d = c$. We overcome this gap by lengthening the flow-averaging window in $\lceil 4/d - 2\rceil$ inductive stages from $1$ up to $h^{-\lambda}$, bounding the newly discarded vertex-visiting trajectories at each stage via the shorter-time $L^2 + L^1$ decomposition obtained at the previous stage until the $L^2$ loss exponent drops from $c$ to $b_* = d/32 < q$.

\subsection{Unit-time Riesz smoothing and the multi-stage time-averaging bootstrap}\label{flat:subsec:frostman-bootstrap}

Write $\pi_P(z) = p(\operatorname{base} z) \in \overline{P}$ for $z \in SM$, and for a sufficiently large constant $C_1 \ge 1$ define the regularized source majorant on $SM$:
\[
 W_h(z) = 1 + h^{-2}\int_P \one_{\{|x - \pi_P(z)| \le C_1 h\}}\dd\mu(x)
 \qquad (0 < h \le 1).
\]

\begin{lemma}\label{flat:lem:unit-frostman}
For every $t \ge 1$ and $0 < h \le 1$,
\[
 \|W_h\|_1 \ll 1, \qquad
 \|D_t W_h\|_2 + \|D_t^* W_h\|_2 \ll h^{-c/2}.
\]
\end{lemma}

\begin{proof}
Fubini's theorem gives $\|W_h\|_1 \ll 1$. For the $L^2$ estimate, partition $[0,t]$ into equal subintervals of length $\tau \in [1/2,1]$; by $\nu$-invariance and velocity reversal, it suffices to consider one interval $[0,\tau]$. Set $F(y) = h^{-2}\int_P \one_{\{|x - y| \le C_1 h\}}\dd\mu(x)$ for $y \in \R^2$. By Lemma~\ref{flat:lem:reflection-words}, at most $O_P(1)$ reflection words occur up to time $1$. Unfolding each word identifies the orbit integral of $F$ with an integral over part of a unit-length Euclidean line segment up to a planar isometry; since $F \ge 0$, extending to the full segment of length $1$, absorbing the isometry into $(y,v) \in \R^2 \times S^1$, expanding the square, and passing to polar coordinates $w = (u - u')v$ ($\dd w = |w|\dd|w|\dd v$) yields
\begin{align*}
 \int_{\R^2 \times S^1}\left(\int_0^1 F(y + uv)\dd u\right)^2 \dd v \dd y
 &\ll \iint_{\R^2 \times \R^2} \frac{F(y) F(y')}{|y - y'|}\dd y \dd y'\\
 &\ll \iint_{P \times P} \frac{\dd\mu(x)\dd\mu(x')}{h + |x - x'|},
\end{align*}
where the second step uses $|y - y'| \ge |x - x'|/2$ when $|x - x'| > 4C_1 h$, and rescaling by $h^{-1}$ together with local planar integrability of $|y - y'|^{-1}$ when $|x - x'| \le 4C_1 h$. For each fixed $x \in P$,~\eqref{flat:eq:frostman-ball} bounds the integral over $|x - x'| \le h$ by $O(h^{d-1})$ and over each dyadic annulus $2^j h < |x - x'| \le \min\{1, 2^{j+1}h\}$ ($j \ge 0$) by $O((2^j h)^{d-1})$, while $|x - x'| > 1$ contributes $O(1)$ since $\mu(P) = 1$. Because $d - 1 = -c \le -1/2 < 0$, summing over $j \ge 0$ gives $O(h^{-c} + 1) = O(h^{-c})$, and taking square roots (with the constant $1$ in $W_h$ contributing $O(1)$) completes the proof.
\end{proof}

Because a general Frostman measure $\mu$ (such as arclength along a segment) may charge edges of our dyadic triangulation of $P$, we replace the discontinuous Haar projections $Q_h$ in this section by continuous piecewise-affine nodal projections. At each vertex $i$ of the level-$h$ midpoint triangulation of $\overline{P}$ (dyadic $0 < h \le 1$), let $\phi_i$ be the continuous hat function that is affine on every level-$h$ triangle, takes the value $1$ at vertex $i$, and vanishes at all other vertices. Define the symmetric nonnegative kernel and detail operators
\[
 \mathsf{Q}_h(x,u) = \sum_i \frac{\phi_i(x)\phi_i(u)}{\int_P \phi_i(y)\dd y}, \qquad
 \mathsf{P}_h = \mathsf{Q}_h - \mathsf{Q}_{2h} \quad (h < 1), \qquad
 \mathsf{P}_1 = \mathsf{Q}_1 - \Pi.
\]
Since $\sum_i \phi_i \equiv 1$, $\mathsf{Q}_h$ preserves constants and has rank $O(h^{-2})$; bounded aspect ratio of the midpoint triangles implies $\mathsf{Q}_h(x,u) = 0$ for $|x - u| > Ch$, $0 \le \mathsf{Q}_h(x,u) \ll h^{-2}$, and piecewise gradients $|\nabla_x \mathsf{Q}_h(x,u)| + |\nabla_u \mathsf{Q}_h(x,u)| \ll h^{-3}$. For every $v \in H^1(P)$,
\begin{equation}\label{flat:eq:nodal-poincare}
 \|\mathsf{P}_h v\|_{L^2(\mu)} \ll h^{d/2}\|\nabla v\|_{L^2(P)}, \qquad
 \|\mathsf{P}_h v\|_{L^2(P)} \ll h\|\nabla v\|_{L^2(P)}.
\end{equation}
Indeed, for $h < 1$ and $x$ in a level-$2h$ triangle $\Delta$, both $\mathsf{Q}_h(x,\cdot)$ and $\mathsf{Q}_{2h}(x,\cdot)$ are supported in the union $\Omega_\Delta$ of the level-$2h$ vertex stars of $\Delta$; $\Omega_\Delta$ is edge-connected with uniformly bounded rescaled Poincar\'e constant and bounded overlap across $\Delta$, so subtracting its mean $v_{\Omega_\Delta}$ gives $|\mathsf{P}_h v(x)| \ll h^{-1}\|v - v_{\Omega_\Delta}\|_{L^2(\Omega_\Delta)} \ll \|\nabla v\|_{L^2(\Omega_\Delta)}$, and squaring, integrating over $\Delta$ (which has $\mu$-mass $O(h^d)$ by~\eqref{flat:eq:frostman-ball} and area $O(h^2)$), and summing over $\Delta$ proves~\eqref{flat:eq:nodal-poincare} (for $h = 1$, apply the global Poincar\'e inequality on $P$).

Write $\mu_h(u) = (\mathsf{Q}_h \mu)(u) = \int_P \mathsf{Q}_h(x,u)\dd\mu(x)$, viewed as an area density on $P$, so that $J\mu_h \ll W_h$ once $C_1$ is chosen sufficiently large.

\begin{proposition}\label{flat:prop:frostman-bootstrap}
There exist $\xi = \xi(d) > 0$ and $\zeta_0 = \zeta_0(d) > 0$ such that, for all sufficiently small dyadic $h > 0$ and all $T \ge h^{-\lambda}$, there exist nonnegative functions $L_h, E_h \in L^1(SM,\nu)$ (possibly depending on $T$) satisfying
\begin{equation}\label{flat:eq:frostman-split}
 D_T W_h = L_h + E_h, \qquad
 \|L_h\|_2 \ll h^{-b_*/2}, \qquad
 \|E_h\|_1 \ll h^\xi,
\end{equation}
and the identical decomposition holds for $D_T^* W_h$. Moreover, for all sufficiently small dyadic scales $h \le H_0$ and all $T \ge h^{-\lambda}$, there exist nonnegative functions $L, E \in L^1(SM,\nu)$ such that
\begin{equation}\label{flat:eq:frostman-intermediate}
 D_T^* J\mu_h = L + E, \qquad
 \|L\|_2 \ll H_0^{-c/2}, \qquad
 \|E\|_1 \ll H_0^{\zeta_0}.
\end{equation}
\end{proposition}

\begin{proof}
Set $\lambda_0 = 0$, $b_0 = c = 1 - d$, and define inductively for $i \ge 1$
\[
 \lambda_i = \min\bigl\{\lambda_{i-1} + \tfrac{d}{4},\, \lambda\bigr\}, \qquad
 b_i = \max\bigl\{b_*,\, 1 - \tfrac{3d}{4} - \lambda_i\bigr\}.
\]
We claim by induction on $i \ge 0$ that for all sufficiently small dyadic $h$ and all $T \ge h^{-\lambda_i}$ (with $T \ge 1$ when $i = 0$), $D_T J\mu_h = L + E$ with $L,E \ge 0$, $\|L\|_2 \ll h^{-b_i/2}$, and $\|E\|_1 \ll h^{\xi_i}$ for some $\xi_i = \xi_i(d) > 0$. The base case $i = 0$ holds with $E = 0$ and $\xi_0 = 1$ by Lemma~\ref{flat:lem:unit-frostman} since $J\mu_h \ll W_h$. The sequence reaches $\lambda_i = \lambda = 1 - d/2$ (and hence $b_i = b_* = d/32$, since $1 - 3d/4 - \lambda = -d/4 < b_*$) in $i_* = \lceil 4/d - 2\rceil$ steps; Figure~\ref{flat:fig:exponents} illustrates the $14$-step trajectory of $(\lambda_i,b_i)$ when $d = 1/4$.

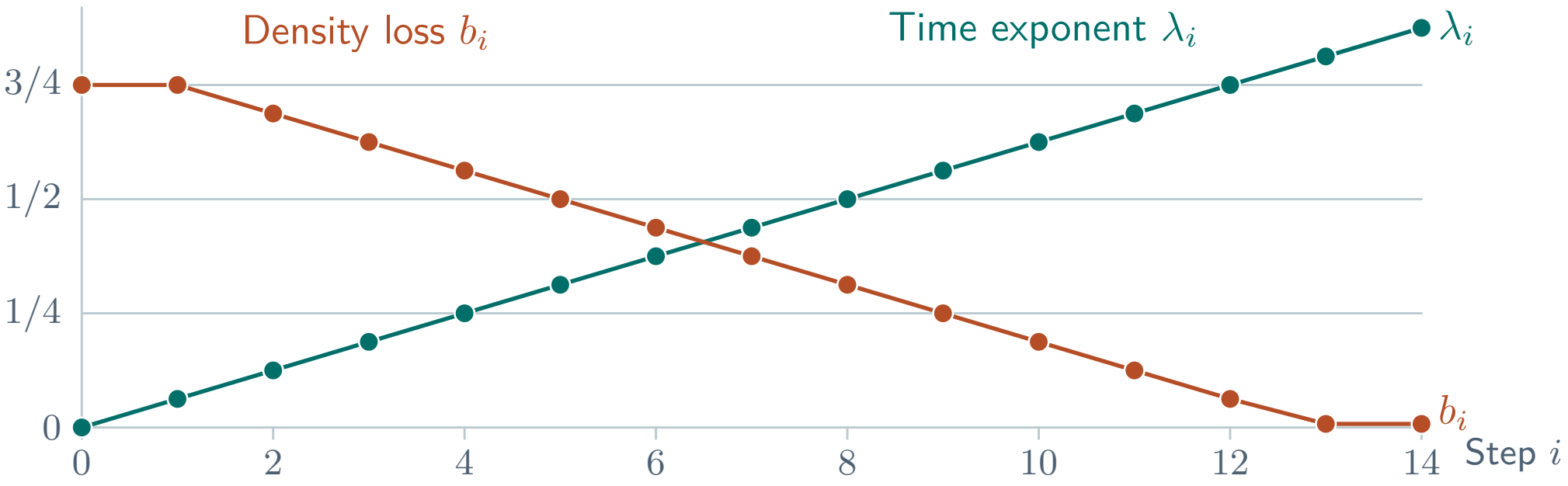
\begin{figure}[!htbp]
\centering
{\setlength{\fboxsep}{2pt}\colorbox{white}{%
\begin{tikzpicture}[x=.815cm,y=3.89cm]
  \foreach \yy/\num in {0/0,.25/{1/4},.5/{1/2},.75/{3/4}}{
   \draw[axis] (0,\yy)--(14,\yy);
   \node[sub,left] at (-.14,\yy) {$\num$};
  }
  \draw[axis] (0,0)--(0,.92);
  \foreach \ii in {0,2,...,14}{
    \draw[axis] (\ii,0)--(\ii,-.025);
    \node[sub,below] at (\ii,-.035) {$\ii$};
  }
  \node[sub,right] at (14.38,-.06) {Step $i$};
  \draw[Pine,trace] (0,0)--(14,.875);
  \draw[Rust,trace] (0,.75)--(1,.75)--(12,.0625)--(13,.0078125)--(14,.0078125);
  \foreach \ii in {0,...,14}{
    \pgfmathsetmacro{\yy}{min(.75,max(.0078125,(13-\ii)/16))}
    \node[hot,fill=Pine,inner sep=1.7pt] at (\ii,{\ii/16}) {};
    \node[hot,fill=Rust,inner sep=1.7pt] at (\ii,\yy) {};
  }
  \node[lab,right,text=Pine] at (14.08,.875) {$\lambda_i$};
  \node[lab,right,text=Rust] at (14.08,.033) {$b_i$};
  \node[lab,text=Rust] at (2.97,.863) {Density loss $b_i$};
  \node[lab,text=Pine] at (10.05,.87) {Time exponent $\lambda_i$};
\end{tikzpicture}%
}}
\caption{Evolution of the minimum averaging-time exponent $\lambda_i$ and the squared-$L^2$ density-loss exponent $b_i$ across the $14$-step bootstrap of Proposition~\ref{flat:prop:frostman-bootstrap} for $d = 1/4$: $\|L\|_2^2 \ll h^{-b_i}$ for $T \ge h^{-\lambda_i}$, reaching $b_{13} = b_{14} = b_* = 1/128$ at $\lambda_{14} = 7/8$.}\label{flat:fig:exponents}
\end{figure}

Assume the claim holds at step $i < i_*$ and put $\lambda' = \lambda_{i+1} > 0$. For a small dyadic scale $H$, choose $H^{-\lambda'} \le r \le 2H^{-\lambda'}$, $e = H^{1+p}$, $u_H = J(\mu_H - \mu_{2H})$, and $G = G(r,e)$ as in~\eqref{flat:eq:vertex-cut}, decomposing
\begin{equation}\label{flat:eq:frostman-increment}
 D_r u_H = \one_G D_r S_e u_H + \one_G D_r(I - S_e)u_H + \one_{G^c} D_r u_H.
\end{equation}
Pairing the first term against a unit vector $a_0 \in L^2(SM,\nu)$ and setting $w = S_e D_r^*(\one_G a_0)$, the support of $D_r^*(\one_G a_0)$ stays inside $\{r \ge L_* e\}$, allowing $S_e$ to move across the pairing to give $\int_P \mathsf{P}_H(J^* w)\dd\mu$ (up to conjugation). Only the zeroth angular mode of $w$ on each sheet contributes to $J^* w$, so~\eqref{flat:eq:single-avg} gives $\|\nabla w_0\|_2 \ll (re)^{-1/2}$ and~\eqref{flat:eq:nodal-poincare} yields
\begin{equation}\label{flat:eq:frostman-gain}
 \|\one_G D_r S_e u_H\|_2 \ll H^{d/2}(re)^{-1/2} \ll H^{-(1 + p - \lambda' - d)/2}.
\end{equation}
For the second term of~\eqref{flat:eq:frostman-increment}, compactness of $\supp\mu \subset P$ ensures that for small $H$ and $x \in \supp\mu$, $\supp\mathsf{Q}_H(x,\cdot)$ and $\supp\mathsf{Q}_{2H}(x,\cdot)$ remain strictly inside $P$ away from the seams $\partial P$; flat convolution at scale $e = H^{1+p}$ alters each kernel by $O(e H^{-3})$ on a set of area $O(H^2)$, so integrating in $\mu(x)$ and using $\nu$-invariance bounds $\|\one_G D_r(I - S_e)u_H\|_1 \ll e/H = H^p$.

For the vertex-cut term $\one_{G^c} D_r u_H$, estimate $J\mu_{h'}$ ($h' \in \{H,2H\}$) separately. Put $r_0 = H^{-\lambda_i} \le r$ (with $r_0 \ge (h')^{-\lambda_i}$ and $r_0 \ge 1$), and let $B_* = \{z \in SM : r(\Phi_t z) \le L_* e \text{ for some } t \in [-2r,2r]\}$, so $\nu(B_*) \ll re$ by~\eqref{flat:eq:vertex-cut}. Because $\Phi_{v - w'} G^c \subset B_*$ for all $0 \le v \le r$ and $0 \le w' \le r_0$, $\nu$-invariance gives $\int_{G^c} U_v J\mu_{h'}\dd\nu \le \int_{B_*} U_{w'} J\mu_{h'}\dd\nu$. Averaging over $v \in [0,r]$ and $w' \in [0,r_0]$ and applying the step-$i$ hypothesis to $D_{r_0} J\mu_{h'}$ with Cauchy--Schwarz on $B_*$ yields
\[
 \int_{G^c} D_r J\mu_{h'}\dd\nu
 \le \int_{B_*} D_{r_0} J\mu_{h'}\dd\nu
 \ll (re)^{1/2} H^{-b_i/2} + H^{\xi_i}
 \ll H^{(1 + p - \lambda' - b_i)/2} + H^{\xi_i}.
\]
Our parameter choice~\eqref{flat:eq:frostman-params} guarantees both
\[
 1 + p - \lambda' - b_i > 0 \qquad \text{and} \qquad
 1 + p - \lambda' - d < b_{i+1}:
\]
the first holds because $\lambda' \le d/4$ at $i = 0$ ($b_0 = 1 - d$), $\lambda' - \lambda_i \le d/4$ whenever $b_i = 1 - 3d/4 - \lambda_i$, and $\lambda' \le 1 - d/2$ when $b_i = b_* = d/32$; the second holds because $p = d/16 < d/4$. Thus the last two terms of~\eqref{flat:eq:frostman-increment} have combined $L^1$ norm $O(H^\zeta)$ with $\zeta = \min\{p, \xi_i, (1 + p - \lambda' - b_i)/2\} > 0$, and partitioning any interval $[0,T]$ ($T \ge H^{-\lambda'}$) into equal subintervals of length $r \in [H^{-\lambda'}, 2H^{-\lambda'}]$ extends the decomposition to $D_T u_H$.

Now set $\rho = b_*/(2c)$ and pick a dyadic intermediate scale $H_0 \asymp h^\rho$. Writing $D_T J\mu_h = D_T J\mu_{H_0} + \sum_{h \le H < H_0} D_T u_H$ for $T \ge h^{-\lambda'} \ge 1$, Lemma~\ref{flat:lem:unit-frostman} bounds $\|D_T J\mu_{H_0}\|_2 \ll H_0^{-c/2} \ll h^{-b_*/4} \le h^{-b_{i+1}/2}$, while the $L^2$ terms~\eqref{flat:eq:frostman-gain} sum geometrically to $O(h^{-b_{i+1}/2})$ (since $1 + p - \lambda' - d < b_{i+1}$ and $b_{i+1} > 0$) and the $L^1$ remainders sum to $O(H_0^\zeta) = O(h^{\xi_{i+1}})$ with $\xi_{i+1} = \rho\zeta > 0$. Splitting any nonnegative function $0 \le f \le |L| + |E|$ proportionally into $f|L|/(|L|+|E|)$ and $f|E|/(|L|+|E|)$ (zero where $|L| + |E| = 0$) makes both pieces nonnegative without increasing norms, completing the induction.

At the final step $\lambda' = \lambda = 1 - d/2$, we have $1 + p - \lambda - d = -7d/16 < 0$, so the $L^2$ bounds~\eqref{flat:eq:frostman-gain} are positive powers $O(H^{7d/32})$! Summing over $h \le H < H_0$ for \emph{any} sufficiently small dyadic $H_0 \ge h$ therefore gives $O(H_0^{7d/32}) \le O(H_0^{-c/2})$ in $L^2$ and $O(H_0^{\zeta_0})$ in $L^1$; adding $D_T J\mu_{H_0}$ and reversing velocities establishes~\eqref{flat:eq:frostman-intermediate}. Finally, for a fixed large dyadic multiple $C_4$, at every $x \in \supp\mu$ some level-$C_4 h$ hat function satisfies $\phi_i(x) \ge 1/3$, and its $O((C_4 h)^{-1})$ gradient keeps $\phi_i \ge 1/6$ throughout $B(x, C_1 h) \subset P$ for small $h$, whence $\mathsf{Q}_{C_4 h}(x,y) \gg h^{-2}$ on $B(x,C_1 h)$ and $W_h \le 1 + C J\mu_{C_4 h}$ pointwise. Applying the step-$i_*$ splitting to $D_T J\mu_{C_4 h}$, absorbing $1$ into $L_h$, and reversing velocities proves~\eqref{flat:eq:frostman-split}.
\end{proof}

\subsection{Endpoint matching, integrated flow maximal bounds, and two-scale decay}\label{flat:subsec:frostman-proof}

Because the spectral formula~\eqref{flat:eq:multiplier} determines $K_R(x,y)$ only up to planar null sets in $P^2$, we cannot evaluate it directly against the singular product measure $\dd\mu(x)\dd y$. Instead, we first use Proposition~\ref{flat:prop:frostman-bootstrap} to bound near-vertex visits from $\mu$ and match $K_R^{a,b}$ geometrically to its continuous nodal regularization $\mathsf{Q}_h K_R^{a,b} \mathsf{Q}_h$ at $h = h_R \in [R^{-1/\alpha}, 2R^{-1/\alpha})$.

Let $\widetilde{\mu}$ denote the lifted probability measure on $SM$ sampling $x \sim \mu$, either sheet over $x$ with probability $1/2$, and velocity angle uniformly on $S^1$. For any fixed large $C_2$ and large $R$, the $\widetilde{\mu}$-probability (and likewise the $(A^{-1} J\mu_h \dd\nu)$-probability) of entering $\{r \le C_2 h\}$ during $[0,R]$ satisfies
\begin{equation}\label{flat:eq:frostman-vertex}
 \widetilde{\mu}\bigl(\{z \in SM : r(\Phi_t z) \le C_2 h \text{ for some } 0 \le t \le R\}\bigr)
 \ll (R h^{1 - b_*})^{1/2} + h^\xi.
\end{equation}
Indeed, displacing the initial base point uniformly over its $h$-disk in $P$ without changing velocity direction produces a measure of $\nu$-density $O(W_h)$, and parallel transport on $M$ keeps the displaced ray within distance $h$ up to the first visit of the original ray to $\{r \le C_2 h\}$, forcing the displaced ray into $\{r \le (C_2 + 1)h\}$ during $[0,R]$ (vertex-hitting directions having measure zero at each source). Denoting the $[0,R]$ and $[-R,R]$ entrance sets to $\{r \le (C_2 + 1)h\}$ by $B$ and $B'$, we have $S = h^{-\lambda} \le R$ since $\lambda < \alpha$, and $\Phi_u B \subset B'$ for all $0 \le u \le S$; thus $\int_B W_h \dd\nu \le \int_{B'} D_S^* W_h \dd\nu \ll h^{-b_*/2}(Rh)^{1/2} + h^\xi$ by~\eqref{flat:eq:vertex-cut} and~\eqref{flat:eq:frostman-split}, proving~\eqref{flat:eq:frostman-vertex}.

\begin{lemma}\label{flat:lem:frostman-move}
Let $K = K_R^{a,b}$ (including $K_R^{0,0} = K_R$) and $h \in [R^{-1/\alpha}, 2R^{-1/\alpha})$ dyadic. There exists $\gamma = \gamma(d) > 0$ such that
\begin{equation}\label{flat:eq:frostman-move}
 \|K - \mathsf{Q}_h K \mathsf{Q}_h\|_{L^1(\mu \times \dd y)}
 \ll (R h^{1 - b_*})^{1/2} + h^\xi + \bigl(1 + |a| + |b|\bigr)h + R^{-2}
 \ll_{a,b} R^{-\gamma}.
\end{equation}
\end{lemma}

\begin{proof}
By the polar Jacobian $t$ on each reflection word, integrating in $y$ the normalized count of trajectories from $x$ that visit the $C_2 h$-neighborhood of the vertices during $[0,R]$ yields at most the $\widetilde{\mu}$-probability of entering that neighborhood by time $R$. We may therefore discard all such trajectories at cost~\eqref{flat:eq:frostman-vertex} under both $\mu$ and $\mu_h \dd x$.

Now consider $(x,y,x',y')$ with $\mathsf{Q}_h(x,x')\mathsf{Q}_h(y,y') \neq 0$, so $|x - x'| + |y - y'| \ll h$. Note that any trajectory arriving at $y$ (or $y'$) within $C_2 h$ of a vertex already enters the $C_2 h$-neighborhood of the vertices at its arrival time and has been discarded; when both $x$ and $y$ lie at distance $> C_2 h$ from all vertices (with $C_2$ large enough in terms of $P$), the straight segments $[x,x']$ and $[y,y']$ meet at most one side of $P$ and remain entirely inside $P$. Developing any surviving trajectory $\gamma$ from $x$ to $y$ of length in $[1, R - C_3 h]$ onto $\R^2$ parametrized on $[0,1]$, and displacing parameter $s \in [0,1]$ linearly by $\sigma((1-s)v_0 + s v_1)$ ($\sigma \in [0,1]$) between the developed endpoint shifts $v_0,v_1$ ($|v_0| + |v_1| \ll h$), defines a continuous family of vertex-avoiding geodesics whose lengths change by $O(h)$ (staying $\le R$ for $C_3$ large) and whose initial and final directions change by $O(h)$ (shifting $e^{-ia\theta_i + ib\theta_e}$ by $O((|a|+|b|)h)$). Fixing the initial sheet on $M$, local invertibility of $(z,v) \mapsto (z,\exp_z v)$ along regular geodesics ensures that this matching is bijective and symmetric between $(x,y)$ and $(x',y')$. Unmatched surviving trajectories have lengths $< 2$ or in $[R - 2C_3 h, R]$, whose $y$-integrals are $O(R^{-2})$ and $O(h/R)$. Integrating against $\mathsf{Q}_h(x,x')\mathsf{Q}_h(y,y')\dd\mu(x)\dd x'\dd y\dd y'$ (whose marginals are $\dd\mu(x)\dd y$ and $\mu_h(x')\dd x'\dd y'$) proves the first inequality in~\eqref{flat:eq:frostman-move}, and $\alpha < 1 - b_*$ gives a positive power saving $R^{-\gamma}$.
\end{proof}

To bound the error of inserting horizontal smoothings across all radii $R > 0$ simultaneously without taking norms before source integration, write $\mathcal{T}_R = \frac{2}{R^2}\int_0^R u U_u \dd u$, and let $\mathcal{M}$ be the centered Hardy--Littlewood maximal operator along the geodesic flow applied to absolute values, so $|\mathcal{T}_R H|, |\mathcal{T}_R^* H| \le 4\mathcal{M}H$.

\begin{lemma}\label{flat:lem:flow-max}
Let $\sigma$ be a finite nonnegative measure, let $0 \le H_x(z) \le C\ell^{-2}$ on $SM$ with $0 < \ell \le 1/2$, and set $u = 1 + \min\{1/2, 1/\log(2/\ell)\}$. For every fixed $2 \le r < \infty$,
\begin{align}
 \left\|\int \mathcal{M} H_x \dd\sigma(x)\right\|_r
 &\ll_{r,\sigma} \log(2/\ell)\left(1 + \left\|\int H_x \dd\sigma(x)\right\|_r\right), \label{flat:eq:flow-weighted}\\
 \left\|\int \mathcal{M} H_x \dd\sigma(x)\right\|_1
 &\ll_\sigma \log(2/\ell)\left(\iint H_x \dd\nu \dd\sigma(x)\right)^{1/u}. \label{flat:eq:flow-L1}
\end{align}
\end{lemma}

\begin{proof}
For $1 < u \le 3/2$ and any weight $w \ge 0$ on $SM$, we first verify the Fefferman--Stein inequality
\begin{equation}\label{flat:eq:FS-flow}
 \int_{SM} (\mathcal{M}H)^u w \dd\nu
 \ll \frac{1}{u - 1}\int_{SM} |H|^u \mathcal{M}w \dd\nu.
\end{equation}
On $\R$, covering any compact subset of $\{t : \mathcal{M}_{\R} h(t) > s\}$ ($s > 0$) by intervals on which the mean of $|h|$ exceeds $s$ and greedily selecting disjoint intervals $I$ in decreasing order of length so that their triples $3I$ cover the subset gives $w(3I) \ll |I|\inf_I \mathcal{M}_{\R} w$ and $|I| \le (2/s)\int_{I \cap \{|h| > s/2\}} |h|$; summing over $I$ and integrating against $u s^{u-1}\dd s$ yields~\eqref{flat:eq:FS-flow} on $\R$. Restricting maximal radii to $B$, integrating along orbits over $[-T,T]$ with $H$ cut off outside $[-T-B,T+B]$ while $\mathcal{M}w$ runs over the full orbit, integrating in $\nu$, and letting $T \to \infty$ then $B \to \infty$ transfers~\eqref{flat:eq:FS-flow} (and likewise strong $L^s(\nu)$ boundedness of $\mathcal{M}$ uniformly on compact subintervals of $(1,\infty)$) to $SM$.

Applying H\"older's inequality in $x$, duality in $L^{r/u}(\nu)$ against weights $w \ge 0$,~\eqref{flat:eq:FS-flow}, and uniform boundedness of $\mathcal{M}$ on $L^{(r/u)'}(\nu)$ gives
\[
 \left\|\int \mathcal{M} H_x \dd\sigma(x)\right\|_r^u
 \ll_{r,\sigma} \frac{1}{u - 1}\left\|\int H_x^u \dd\sigma(x)\right\|_{r/u}.
\]
Because $(C\ell^{-2})^{u-1} \ll 1$ for our choice of $u$ and $(u - 1)^{-1} \ll \log(2/\ell)$, we have $H_x^u \ll H_x$, and finiteness of $\nu(SM) = A$ yields~\eqref{flat:eq:flow-weighted}. Setting $w \equiv 1$ in~\eqref{flat:eq:FS-flow} paired with H\"older on the product space yields~\eqref{flat:eq:flow-L1}.
\end{proof}

Now expand $\mathsf{Q}_{h_R} K_R^{a,b} \mathsf{Q}_{h_R}$ into dyadic nodal differences $P'_h \in \{\mathsf{P}_h, \Pi\}$ and $P'_k \in \{\mathsf{P}_k, \Pi\}$ (assigning scale $1$ to $\Pi$), assuming $\ell = \min(h,k)$ is small so at least one factor annihilates constants. Because $P'_h$ and $P'_k$ have continuous kernels, $K_R^{a,b} = J_a^* \mathcal{T}_R J_b$ acts between them on $L^2(P)$ via the continuous representative
\[
 B_R(x,y) = \langle \mathcal{T}_R v_y, u_x\rangle, \qquad
 u_x = J_a P'_h(x,\cdot), \qquad v_y = J_b P'_k(y,\cdot),
\]
satisfying $\|u_x\|_1 + \|v_y\|_1 \ll 1$, $\int_P |u_x|\dd\mu(x) \ll W_h$, and $\int_P |v_y|\dd y \ll 1$. Since $\lambda < 1 - q + p < \alpha$, we set
\[
 \epsilon = \ell^{1+p}, \qquad t = \ell^{-1 + q - p} \ge \ell^{-\lambda}, \qquad
 t\epsilon = \ell^q, \qquad
 B'_R(x,y) = \langle \mathcal{T}_R D_t v_y, D_t u_x\rangle.
\]

\begin{proposition}\label{flat:prop:two-scale-block}
There exist $\kappa = \kappa(d) > 0$ and $\gamma_1 = \gamma_1(d) > 0$ such that
\begin{align}
 \|B_R - B'_R\|_{L^1(\mu \times \dd y)} &\ll R^{-\gamma_1} \qquad (R \ge \ell^{-\alpha}), \label{flat:eq:block-griderr}\\
 \left\|\sup_{R > 0} |B'_R|\right\|_{L^1(\mu \times \dd y)} &\ll_{a,b} \ell^\kappa. \label{flat:eq:block-fine}
\end{align}
\end{proposition}

\begin{proof}
The kernel $2u\one_{[0,R]}(u)/R^2$ of $\mathcal{T}_R$ has total variation $4/R$, so translating it by time differences in $[-t,t]$ when inserting $D_t$ on both factors changes the time weight in $L^1(\R)$ by $O(t/R)$; since $\iint |\langle U_s v_y, u_x\rangle|\dd y \dd\mu(x) \ll 1$ for every $s \in \R$ (integrating first in $y$),~\eqref{flat:eq:block-griderr} holds with $\gamma_1 = 1 - (1 - q + p)/\alpha > 0$.

To prove~\eqref{flat:eq:block-fine}, put $G = G(t,\epsilon)$ ($\nu(G^c) \ll \ell^q$) and smooth both time averages on $G$:
\[
 u'_x = \one_G D_t S_\epsilon u_x, \qquad
 v'_y = \one_G D_t S_\epsilon v_y.
\]
Let $A_1 : L^2(P,\mu) \to L^2(SM,\nu)$ and $A_2 : L^2(P,\dd y) \to L^2(SM,\nu)$ be the finite-rank operators with columns $u'_x$ and $v'_y$, of ranks $O(h^{-2})$ and $O(k^{-2})$. For any unit vector $a_0 \in L^2(SM,\nu)$, setting $w = S_\epsilon D_t^*(\one_G a_0)$ gives $\|\nabla w_m\|_2 \ll (t\epsilon)^{-1/2} = \ell^{-q/2}$ in every angular mode $m$ by~\eqref{flat:eq:single-avg}; since $A_1^* a_0 = P'_h J_a^* w$ and $A_2^* a_0 = P'_k J_b^* w$ pick out only modes $\pm a$ and $\pm b$ on the two sheets,~\eqref{flat:eq:nodal-poincare} (or simple $L^2$ contraction on $\Pi$ at scale $1$) yields
\begin{equation}\label{flat:eq:frostman-op}
 \|A_1\|_{\mathrm{op}} \ll h^{d/2}\ell^{-q/2}, \qquad
 \|A_2\|_{\mathrm{op}} \ll k \ell^{-q/2}.
\end{equation}
Applying the operator-norm branch of Lemma~\ref{flat:lem:spectral-max} ($\sqrt{\min(r_1,r_2)} \ll 1/\max(h,k)$) on the two spectral half-axes of $D$ with multiplier $m_+(v) = 2\int_0^1 u e^{ivu}\dd u$ gives
\begin{equation}\label{flat:eq:frostman-smooth}
 \left\|\sup_{R > 0} \bigl|\langle \mathcal{T}_R v'_y, u'_x\rangle\bigr|\right\|_{L^2(\mu \times \dd y)}
 \ll \log^2(2/\ell)\,\frac{h^{d/2} k}{\max(h,k)}\,\ell^{-q}
 \ll \log^2(2/\ell)\,\ell^{d/2 - q},
\end{equation}
using $h^{d/2 - 1} k \le k^{d/2}$ when $k < h$.

To bound the smoothing remainders $U_x = |D_t u_x - u'_x|$ and $V_y = |D_t v_y - v'_y|$, fix a large $C_5$, set $b_x(z) = C_5 h^{-2}\one_{\{|\pi_P(z) - x| \le C_5 h\}}$ and $F_x = D_t b_x$ (and analogously $b_y, F_y$ at scale $k$, or constant majorants at scale $1$), so $|u'_x|, |D_t u_x| \le F_x$, $|v'_y|, |D_t v_y| \le F_y$, $\int F_x \dd\mu(x) \ll D_t W_h$, and $\int F_y \dd y \ll 1$. We split $F_x = F_x^0 + F_x^1$ into nonnegative pieces obeying
\begin{equation}\label{flat:eq:splittwo}
 \left\|\int F_x^0 \dd\mu(x)\right\|_2 \ll \ell^{-b_*/2}, \qquad
 \left\|\int F_x^1 \dd\mu(x)\right\|_1 \ll \ell^{\xi'}
\end{equation}
with $\rho = b_*/(2c)$ and $\xi' = \rho\xi$: if $h \ge \ell^\rho$, Lemma~\ref{flat:lem:unit-frostman} gives $\|\int F_x \dd\mu\|_2 \ll h^{-c/2} \le \ell^{-b_*/4}$ with $F_x^1 = 0$; if $h < \ell^\rho$, then $t \ge \ell^{-\lambda} \ge h^{-\lambda}$, so splitting $F_x(z)$ proportionally to $L_h(z)$ and $E_h(z)$ from~\eqref{flat:eq:frostman-split} yields~\eqref{flat:eq:splittwo} since $h^\xi \le \ell^{\rho\xi}$.

Writing $Z_\epsilon = \{z \in SM : \dist(\pi_P(z), \partial P) \le C\epsilon\}$ ($\nu(Z_\epsilon) \ll \epsilon$), on $G$ every $\epsilon$-convolution disk avoids $V$: away from $Z_\epsilon$ the physical angular phase is parallel-constant and the piecewise nodal gradient gives $|S_\epsilon u_x - u_x| \ll (\epsilon/h) b_x \le \ell^p b_x$, while on $Z_\epsilon$ we bound by $b_x \one_{Z_\epsilon}$ (whose $L^1(\nu)$ integral on a $C_5 h$-disk is $O((h\epsilon)/h^2) = O(\epsilon/h) \le O(\ell^p)$). Thus
\[
 U_x \ll \one_{G^c} F_x + \ell^p F_x + D_t(b_x \one_{Z_\epsilon}),
\]
and analogously for $V_y$. Integrating in $\mu(x)$ and $\dd y$ and applying~\eqref{flat:eq:splittwo}, Cauchy--Schwarz on $G^c$, and Lemma~\ref{flat:lem:unit-frostman} gives $U = \int U_x \dd\mu(x)$ and $V = \int V_y \dd y$ satisfying $\|U\|_1 \ll \ell^\zeta$, $\|U\|_2 \ll \ell^{-c/2}$, and $V \ll \one_{G^c} + \ell^p + D_t \one_{Z_\epsilon}$ with $\zeta = \min\{(q - b_*)/2, p, \xi'\} > 0$.

Setting $M_1 = \int \mathcal{M} F_x \dd\mu(x)$, $M_{1,i} = \int \mathcal{M} F_x^i \dd\mu(x)$ ($i = 0,1$), and $M_2 = \int \mathcal{M} F_y \dd y$, all inputs to $\mathcal{M}$ are $O(\ell^{-2})$, so Lemma~\ref{flat:lem:flow-max} (using $1/u \ge 1/2$ in~\eqref{flat:eq:flow-L1} to avoid any strong $L^1$ maximal bound) gives $\|M_{1,0}\|_2 \ll \log(2/\ell)\ell^{-b_*/2}$, $\|M_{1,1}\|_1 \ll \log(2/\ell)\ell^{\xi'/2}$, $\|M_1\|_1 \ll \log(2/\ell)$, and $\|M_2\|_r \ll_r \log(2/\ell)$ for every $2 \le r < \infty$. Replacing $D_t u_x$ by $u'_x$ and then $D_t v_y$ by $v'_y$ yields
\[
 \iint \sup_{R > 0}\bigl|B'_R(x,y) - \langle \mathcal{T}_R v'_y, u'_x\rangle\bigr|\dd y \dd\mu(x)
 \ll \int_{SM} U M_2 \dd\nu + \int_{SM} V M_1 \dd\nu.
\]
Choosing $r \ge 2$ large enough that $(1 - 2/r)\zeta - c/r > 0$, H\"older and $L^1$--$L^2$ interpolation of $U$ bound $\int U M_2 \dd\nu$ by $O_r(\log(2/\ell)\,\ell^{(1-2/r)\zeta - c/r})$; splitting $M_1 \le M_{1,0} + M_{1,1}$ (with $V \ll 1$ on $M_{1,1}$, $\ell^p$ against $\|M_1\|_1$, and $\one_{G^c} + D_t \one_{Z_\epsilon}$ against $\|M_{1,0}\|_2$ via Cauchy--Schwarz and $\|D_t \one_{Z_\epsilon}\|_2 \le \nu(Z_\epsilon)^{1/2} \ll \epsilon^{1/2}$) bounds $\int V M_1 \dd\nu$ by $O(\log(2/\ell)(\ell^p + \ell^{(q-b_*)/2} + \ell^{(1+p-b_*)/2} + \ell^{\xi'/2}))$. Because $b_* < q < d/2$, combining this with~\eqref{flat:eq:frostman-smooth} establishes~\eqref{flat:eq:block-fine}.
\end{proof}

\begin{proof}[Proof of Theorem~\ref{flat:thm:frostman}]
Write $\Delta_R = K_R - 1/A$ (or $\Delta_R = K_R^{a,b}$ for fixed $(a,b) \neq (0,0)$ under an irrational angle), so $\|\sup_{R \ge L}|\Delta_R|\|_{L^2(\dd x \dd y)} \ll (\log L)^{-1/4}$ by Theorems~\ref{flat:thm:L2-main} and~\ref{flat:thm:angles}. Pick a dyadic coarse threshold $H \asymp (\log L)^{-1/16}$. Because $\mathsf{Q}_H$ is positive, symmetric, and contraction-preserving with $\|\mu_H\|_1 = 1$ and $\|\mu_H\|_\infty \ll H^{-2}$ ($\|\mu_H\|_2 \ll H^{-1}$),
\begin{equation}\label{flat:eq:frostman-coarse}
\begin{aligned}
 \left\|\sup_{R \ge L} |\mathsf{Q}_H \Delta_R \mathsf{Q}_H|\right\|_{L^1(\mu \times \dd y)}
 &\le \int_{P^2} \mu_H(x)\sup_{R \ge L}|\Delta_R(x,y)|\dd x \dd y\\
 &\ll H^{-1}(\log L)^{-1/4} \ll (\log L)^{-3/16}.
\end{aligned}
\end{equation}

For scales finer than $H$, restrict first to a polynomial grid $R_j = j^M \ge L/2$ ($M \in \N$ large) and expand $\mathsf{Q}_{h_R} \Delta_R \mathsf{Q}_{h_R}$ via $\mathsf{Q}_{h_R} = \Pi + \sum_{h_R \le h \le 1}\mathsf{P}_h$ at $R = R_j$. Blocks with both scales $\ge H$ sum identically to $\mathsf{Q}_H \Delta_R \mathsf{Q}_H$, while each of the $O(\log^2(2R))$ remaining blocks has $\ell = \min(h,k) \in [h_R, H)$ and annihilates constants on at least one side. By Lemma~\ref{flat:lem:frostman-move} and~\eqref{flat:eq:block-griderr}, replacing $\Delta_{R_j}$ by $\mathsf{Q}_H \Delta_{R_j}\mathsf{Q}_H$ plus the corresponding time-averaged blocks $B'_{R_j}$ incurs an $L^1(\mu \times \dd y)$ error $O(R_j^{-\gamma_2}\log^2(2R_j))$ ($\gamma_2 = \min(\gamma,\gamma_1) > 0$), which sums over $R_j \ge L/2$ to $O(L^{-\gamma_3})$ once $M\gamma_2 > 2$. Because the averaging time $t = \ell^{-1+q-p}$ in $B'_R$ is independent of $R$, we may take the supremum over $R > 0$ before summing~\eqref{flat:eq:block-fine} over $\ell < H$ (at most $O(\log(2/\ell))$ pairs $(h,k)$ per $\ell$), obtaining $\sum_{\ell < H} \ell^\kappa \log(2/\ell) \ll H^{\kappa/2} \ll (\log L)^{-\kappa/32}$. Interpolating between grid points $R_j \le R < R_{j+1}$ via~\eqref{flat:eq:grid-mono} and~\eqref{flat:eq:grid-increments} adds $O_M(L^{-1/M})$, proving~\eqref{flat:eq:frostman-mixed} with $\eta = \min(3/16, \kappa/32) > 0$.
\end{proof}

\subsection{Forward equidistribution of single trajectories outside dimension zero}\label{flat:subsec:single-ray}

Before deducing Theorem~\ref{flat:thm:main}, we establish the companion single-trajectory equidistribution theorem when $P$ has an irrational angle, making crucial use of the $h$-independent intermediate mesh $H_0$ in~\eqref{flat:eq:frostman-intermediate}.

\begin{theorem}\label{flat:thm:single-ray}
Suppose at least one interior angle of $P$ is an irrational multiple of $\pi$. There exists a Borel set $E_1 \subset P$ of Hausdorff dimension zero such that, for every $x \in P \setminus E_1$ and almost every initial direction $\theta \in S^1$, the forward billiard trajectory starting at $(x,\theta)$ is equidistributed in $P \times S^1$ with respect to $A^{-1}\dd x \dd\theta/(2\pi)$.
\end{theorem}

\begin{proof}
For $m \in \Z$ and $\psi \in C_c^\infty(P)$, center $f = J_m \psi - A^{-1}\int_{SM} J_m \psi \dd\nu$ and put $F_L(z) = \sup_{T \ge L}|D_T f(z)|$ along regular trajectories (taking the supremum over rational $T \ge L$ by continuity). Because $\psi$ vanishes near the seams $\partial P$, values of $f$ at parallel states within flat distance $O(h)$ differ by $O_f(h)$ even across seam crossings. We first check that in $L^2(SM,\nu)$,
\begin{equation}\label{flat:eq:ray-area}
 \|D_L f\|_2 + \|F_L\|_2 \ll_f (\log L)^{-1/8} \qquad (L \ge 3).
\end{equation}
Expanding $\psi$ in the orthogonal Haar decomposition down to dyadic mesh $h_0 \asymp (\log L)^{-1}$ leaves a smooth tail of $L^2$ norm $O_\psi(h_0)$, while Propositions~\ref{flat:prop:family-S4} ($k = 1$) and~\ref{flat:prop:angular-family} bound $\|D_L J_m P_h \psi\|_2 \ll_{P,m} h^{1/4}(\log L)^{-1/8}\|\psi\|_2$ at each level $h \ge h_0$ (including $Q_1$ when $m \neq 0$), summing to $\|D_L f\|_2 \ll_f (\log L)^{-1/8}$. Translating the time window via $|D_T f| \le |D_T D_{\sqrt{L}} f| + 2\|f\|_\infty \sqrt{L}/T$ ($T \ge L$) and applying the strong $L^2(\nu)$ flow maximal inequality to $D_{\sqrt{L}} f$ yields~\eqref{flat:eq:ray-area}.

Now fix a $d$-Frostman measure $\mu$ as in Theorem~\ref{flat:thm:frostman}. To follow trajectories up to time $T$ by displacing $x$ at scale $h \ll T^{-1}$ while keeping the density-averaging time $S = h^{-\lambda}$ negligible compared with $T$, choose $1 < \omega < \alpha/\lambda$ and work on a single geometric time block $L \le T \le L^\omega$ with dyadic $h \in [L^{-\omega/\alpha}, 2L^{-\omega/\alpha})$. By~\eqref{flat:eq:frostman-vertex} at $R = L^\omega$, the $\widetilde{\mu}$-probability of approaching within $C_2 h$ of $V$ during $[0,L^\omega]$ is $O(L^{-\delta})$ for some $\delta = \delta(d,\omega) > 0$. On the complementary event, averaging the source with $\mathsf{Q}_h$ at fixed initial velocity keeps the displaced trajectory parallel and within flat distance $O(h)$ throughout $[0,L^\omega]$, changing $D_T f$ by $O_f(h)$ uniformly for $T \in [L,L^\omega]$ and giving
\[
 \int_{SM} \sup_{L \le T \le L^\omega} |D_T f|\dd\widetilde{\mu}
 \le \int_{SM} (J\mu_h) F_L \dd\nu + O_f(L^{-\delta} + h).
\]
Set $S = h^{-\lambda}$, so $S/L \ll L^{\omega\lambda/\alpha - 1}$ with $\omega\lambda/\alpha - 1 < 0$. Since $|F_L \circ \Phi_v - F_L| \le 2\|f\|_\infty S/L$ for $0 \le v \le S$, averaging in $v \in [0,S]$ and applying~\eqref{flat:eq:frostman-intermediate} together with~\eqref{flat:eq:ray-area} and $F_L \le \|f\|_\infty$ yields
\[
 \int_{SM} (J\mu_h) F_L \dd\nu
 \le \int_{SM} (D_S^* J\mu_h) F_L \dd\nu + O_f(S/L)
 \ll_f H_0^{-c/2}(\log L)^{-1/8} + H_0^{\zeta_0} + L^{\omega\lambda/\alpha - 1}.
\]
Choosing the $h$-independent dyadic scale $H_0 \asymp (\log L)^{-1/8}$ (note $c = 1 - d < 1$, whence $H_0^{-c/2}(\log L)^{-1/8} \ll (\log L)^{-(1-c/2)/8}$) bounds the block supremum on $[L,L^\omega]$ by $O_f((\log L)^{-\tau})$ for some $\tau = \tau(d) > 0$. Summing the geometric series $\sum_{j \ge 0} (\omega^j \log L)^{-\tau} \ll (\log L)^{-\tau}$ across the blocks $[L^{\omega^j}, L^{\omega^{j+1}}]$ ($j \ge 0$) gives
\[
 \int_{SM} \sup_{T \ge L}|D_T f|\dd\widetilde{\mu} \ll_f (\log L)^{-\tau}.
\]

Intersecting over a countable family of pairs $(m,\psi)$ whose uncentered span is dense in $C_0(P \times S^1)$ yields weak convergence to the probability measure $A^{-1}\dd x \dd\theta/(2\pi)$ for $\mu$-almost every $x$ and almost every $\theta \in S^1$ (boundary reflection instants having zero time measure). Testing at rational times on this countable family shows that the set $E_1 \subset P$ of sources where a positive measure of directions fails to equidistribute is Borel; if $\dim_{\mathrm{H}} E_1 > 0$, Frostman's lemma for Borel sets~\cite[Theorem~8.8]{Mat95} with $0 < d < \min(1/2,\dim_{\mathrm{H}} E_1)$ supplies a compactly supported probability measure $\mu$ on $E_1 \subset P$ obeying~\eqref{flat:eq:frostman-ball}, contradicting the $\mu$-almost-everywhere convergence just proved.
\end{proof}

\begin{proof}[Proof of Theorem~\ref{flat:thm:main}]
For every Frostman measure $\mu$ obeying~\eqref{flat:eq:frostman-ball}, Theorem~\ref{flat:thm:frostman} and Borel--Cantelli at $L_j = \exp(2^j)$ yield $|K_R(x,y) - 1/A| \ll (\log R)^{-\beta}$ ($0 < \beta < \eta(d)$) for $(\mu \times \dd y)$-almost every $(x,y)$, and under an irrational angle $|K_R^{a,b}(x,y)| \ll (\log R)^{-\beta}$ simultaneously across all $(a,b) \in \Z^2 \setminus \{(0,0)\}$, implying joint velocity equidistribution on $S^1 \times S^1$ upon dividing by $K_R(x,y) \to 1/A$. Testing at rational radii across the countable family of modes $(a,b)$ and integrating the failure indicator over $y \in P$ shows that the set $E_0 \subset P$ of sources where at least one limit fails on a positive-area target set is Borel. If $\dim_{\mathrm{H}} E_0 > 0$, Frostman's lemma~\cite[Theorem~8.8]{Mat95} produces a compactly supported measure $\mu$ on $E_0$ satisfying~\eqref{flat:eq:frostman-ball} for $0 < d < \min(1/2,\dim_{\mathrm{H}} E_0)$, contradicting Fubini's theorem. Taking $E = E_0$ (or $E = E_0 \cup E_1$ from Theorem~\ref{flat:thm:single-ray} when $P$ has an irrational angle) completes the proof.
\end{proof}

\section{Spectral characterization of power savings and the diagonal anomaly}\label{flat:sec:spectral-criterion}

Comparing the polynomial remainder $O_{P,x}(R^{4-\eta_g})$ for rational polygons (Corollary~\ref{flat:cor:rational-billiards}) with the logarithmic remainder $O_P(R^4/(\log R)^{1/2})$ for general polygons (Theorem~\ref{flat:thm:L2-main}), it is natural to ask what governs the existence of a power saving $\int_{P^2}|N_R(x,y) - \pi R^2/A|^2\dd x \dd y \ll_P R^{4-\delta}$ ($\delta > 0$) on an arbitrary simple polygon $P$. We prove that a power saving in the spatial second moment is equivalent to polynomial decay near zero frequency of a monotone scale-weighted Schatten functional of the billiard flow, and conclude by computing the anomalous diagonal asymptotic $N_R(x,x)$ at the center of the unit square.

Using the orthogonal Haar detail projections $P_h$ of~\eqref{flat:eq:haar}, define the compact spatial weight
\[
 W = \sum_{j \ge 0} (1 + j)^{-3} P_{2^{-j}}
\]
and the two error functionals
\[
 e(T) = \|K_T - \Pi\|_{S_2}, \qquad
 b(T) = \|W J^* E_{1/T} J W\|_{S_2} = \|E_{1/T} J W\|_{S_4}^2.
\]
Here $W$ annihilates constant functions ($W\Pi = 0$), makes the dyadic sum over spatial scales converge at high frequencies, and is invertible on $\operatorname{ran}(Q_h - \Pi)$ with polynomial logarithmic cost $O(\log^3(2/h))$; unlike $e(T)$, the spectral functional $b(T)$ is manifestly nonincreasing in $T$.

\begin{theorem}\label{flat:thm:power-criterion}
For every $T \ge 2$,
\begin{align}
 b(T) &\ll T^{-1} + \frac{1}{T}\int_1^T e(r)\dd r, \label{flat:eq:power-first}\\
 e(T) &\ll \log^6(2T)\left(T^{-1} + \sum_{0 \le j \le \lfloor\log_2 T\rfloor} 2^{-j}\,b(T/2^j)\right). \label{flat:eq:power-second}
\end{align}
In particular, with $\sigma_*(f) = \sup\{a \in [0,1] : f(T) = O(T^{-a})\}$, one has $\sigma_*(b) = \sigma_*(e)$.
\end{theorem}

\begin{proof}
Although the spectral multiplier $m(r|D|)$ of $K_r$ changes sign, its Ces\`aro average in $r$ becomes nonnegative: integrating $K_r = \frac{2}{r^2}\int_0^r t J^* U_t J \dd t$ over $r \in (0,T)$ by Fubini's theorem ($\int_t^T 2t r^{-2}\dd r = 2(T-t)/T$) and using $J^* U_t J = J^* U_{-t} J$ yields in the weak operator sense
\[
 \frac{1}{T}\int_0^T K_r \dd r
 = \frac{2}{T^2}\int_0^T (T - t) J^* U_t J \dd t
 = B_T^* B_T.
\]
By~\eqref{flat:eq:spectral-bound}, $0 \le W J^* E_{1/T} J W \le C W B_T^* B_T W$ as positive self-adjoint operators (hence $\|W J^* E_{1/T} J W\|_{S_2} \le C\|W B_T^* B_T W\|_{S_2}$). Splitting $\frac{1}{T}\int_0^T W K_r W \dd r$ at $r = 1$, the interval $(0,1)$ equals $T^{-1} W B_1^* B_1 W$, whose $S_2$ norm is $T^{-1}\|B_1 W\|_{S_4}^2 \ll T^{-1}$ since $\|B_1 W\|_{S_4} \le \sum_{j \ge 0}(1+j)^{-3}\|B_1 P_{2^{-j}}\|_{S_4} < \infty$ by Lemma~\ref{flat:lem:short-scale} and~\eqref{flat:eq:haar}; on $[1,T]$ we replace $W K_r W$ by $W(K_r - \Pi)W$ since $W\Pi = 0$ and use $\|W\|_{\mathrm{op}} = 1$, proving~\eqref{flat:eq:power-first}.

For the converse~\eqref{flat:eq:power-second}, we sharpen Lemma~\ref{flat:lem:endpoint-deform} by choosing dyadic $h \in (\frac{1}{2}T^{-3}, T^{-3}]$ and angular threshold $v_0 = T^{-3}$, claiming that
\begin{equation}\label{flat:eq:finer-deform}
 \|K_T - Q_h K_T Q_h\|_{S_2} \ll T^{-1}\sqrt{\log(2T)}.
\end{equation}
Let $B(x,y)$ count trajectories in $N_T(x,y)$ that either pass within $2\delta = 2C_0 h \asymp T^{-3}$ of a vertex or arrive during $[T - \delta, T]$; by~\eqref{flat:eq:vertex-cut} (polar Jacobian $t \le T$ times vertex-visit measure $O(Th) = O(T^{-2})$) and shell area $O(T\delta) = O(T^{-2})$, we have $\int_{P^2} B \dd x \dd y \ll 1$. Restricting initial angles to arcs $I$ of length $\asymp c_P v_0$ and using $B_I \le N_I$ together with~\eqref{flat:eq:sector-bound}, $\int_P B_I(x,y)\dd y \ll v_0 T^2$, and~\eqref{flat:eq:first-hit} bounds the small-angle contribution by
\[
 \int_{P^2}\sum_I B_I^2 \dd x \dd y
 \ll T\int_{P^2} B \dd x \dd y + T\int_P \sum_I S_{x,I}\left(\int_P B_I(x,y)\dd y\right)\dd x
 \ll T + T^5 v_0 \ll T^2.
\]
On each of the $O(\log(2T))$ dyadic bands $v \le \max(d_i,d_e) < 2v$ ($v_0 \le v < 1$), near-vertex visits contribute $O(T^4 \cdot Th) = O(T^2)$ by~\eqref{flat:eq:angle-bands} while terminal-shell arrivals in $[T - \delta, T]$ contribute $O(T^2)$ as in~\eqref{flat:eq:shell-bound}. Summing over the bands, applying~\eqref{flat:eq:count-comparison} at both endpoints, and dividing by $T^4$ establishes~\eqref{flat:eq:finer-deform}.

Next we decompose $W(K_T - \Pi)W = W J^* m(T|D|)\one_{(0,\infty)}(|D|) J W$ spectrally. By~\eqref{flat:eq:m-decay} and Schatten H\"older, $(0,1/T]$ contributes $O(b(T))$ in $S_2$, each dyadic band $(2^{j-1}/T, 2^j/T]$ ($2^j/T \le 1$) contributes $O(2^{-j} b(T/2^j))$, and any remaining piece up to $1$ contributes $O(T^{-1})$. For frequencies above $1$, Lemma~\ref{flat:lem:short-scale} and $\operatorname{rank} P_{2^{-j}} \ll 2^{2j}$ give for $L \ge 1$ (splitting the sum at $j = \lfloor\log_2 L\rfloor$)
\[
 \|E_L J W\|_{S_4}
 \ll \sum_{j \ge 0} (1 + j)^{-3}\min\bigl\{2^{j/2},\, \sqrt{L}(1 + j)\bigr\}
 \ll \frac{\sqrt{L}}{\log(2L)},
\]
so each high-frequency band $(L,2L]$ ($L = 2^k \ge 1$) contributes $O((TL)^{-1} \cdot L/\log^2(2L)) = O(T^{-1}\log^{-2}(2L))$, which sums over $k \ge 0$ to $O(T^{-1})$. Since $W^{-1}$ has operator norm $(1 + \log_2(1/h))^3 \ll \log^3(2T)$ on $\operatorname{ran}(Q_h - \Pi)$, multiplying $Q_h(K_T - \Pi)Q_h = W^{-1} Q_h \cdot W(K_T - \Pi)W \cdot Q_h W^{-1}$ and combining with~\eqref{flat:eq:finer-deform} yields~\eqref{flat:eq:power-second}, from which $\sigma_*(b) = \sigma_*(e)$ follows immediately.
\end{proof}

Finally, we verify that even on the unit square, where $E = \varnothing$ and off-diagonal trajectories obey $N_R(x,y) = \pi R^2 + O(R)$, vertex shadowing permanently reduces the leading asymptotic constant on the diagonal $y = x$.

\begin{proposition}\label{flat:prop:square-diagonal}
At the center $x = (1/2,1/2)$ of the unit square $P = (0,1)^2$,
\begin{equation}\label{flat:eq:square-diagonal}
 N_R(x,x) = \frac{2}{3}\pi R^2 + O(R) \qquad (R \ge 1).
\end{equation}
\end{proposition}

\begin{proof}
Unfolding $P = (0,1)^2$ across its sides tiles $\R^2$ by unit squares whose vertices form $\Z^2$, while the reflected images of $x = (1/2,1/2)$ form $(1/2,1/2) + \Z^2$. Relative to $x$, return displacements are nonzero integer vectors $(m,n) \in \Z^2 \setminus \{(0,0)\}$ of length $\le R$, and the unfolded segment from $(0,0)$ to $(m,n)$ hits a vertex of $P$ if and only if it meets $(1/2,1/2) + \Z^2$. Factor $(m,n) = 2^j(u,v)$ with $j \ge 0$ and $u,v \in \Z$ not both even. If $u$ and $v$ are both odd, then $(u/2, v/2) \in (1/2,1/2) + \Z^2$ lies on the segment at parameter $2^{-(j+1)} \in (0,1/2]$. Conversely, if $s(2^j u, 2^j v) = (k + 1/2, \ell + 1/2)$ for some $s \in (0,1]$ and $k,\ell \in \Z$, then $(u,v)$ is positively proportional to the odd-coordinate vector $(2k+1, 2\ell+1)$, forcing $u$ and $v$ to share the same parity and hence both to be odd. Because one fourth of all integer pairs have both coordinates odd, the number of vertex-shadowed lattice vectors of length $\le R$ is
\[
 \sum_{0 \le j \le \log_2 R} \left(\frac{\pi(R/2^j)^2}{4} + O\!\left(\frac{R}{2^j}\right)\right)
 = \frac{\pi R^2}{3} + O(R),
\]
and subtracting this shadowed count from $\#\{(m,n) \in \Z^2 : 0 < m^2 + n^2 \le R^2\} = \pi R^2 + O(R)$ gives~\eqref{flat:eq:square-diagonal}.
\end{proof}


\end{document}